\documentclass[10pt,a4paper]{article} 
\usepackage{ifthen}
\usepackage{amsmath} 
\usepackage{amssymb}
\usepackage{latexsym} 
\usepackage{bbm} 
\usepackage{graphicx} 
\usepackage{pdfsync}
\usepackage{verbatim} 
\usepackage{fancyhdr}   
\usepackage{url}  
\usepackage[english]{babel}
\usepackage[utf8]{inputenc} 

\usepackage{needspace} 

\usepackage{xcolor}  
\usepackage[pdftex,%
a4paper=true,%
bookmarks=true,%
bookmarksnumbered=true,%
colorlinks=true,%
urlcolor=blue,%
pdfstartview=FitH%
]{hyperref} 
 
\usepackage{mathrsfs}
\usepackage{tikz}   

\hypersetup{
	colorlinks=true,     
	citecolor=red,
	linkcolor=blue,     
	}

\usepackage{ntheorem}
\newtheorem{theorem}{Theorem}[section]
\newtheorem{lemma}[theorem]{Lemma} 
\newtheorem{proposition}[theorem]{Proposition}
\newtheorem{corollary}[theorem]{Corollary}
\newtheorem{predefinition}[theorem]{Definition}
\newenvironment{definition}{\begin{predefinition}\upshape}{\end{predefinition}}
\newtheorem{preremark}[theorem]{Remark}
\newenvironment{remark}{\begin{preremark}\upshape}{\end{preremark}}

\usepackage{enumitem}
\newlist{assumptions}{enumerate}{1}
\setlist[assumptions,1]{label=(A\arabic*), ref=(A\arabic*)}
\newlist{properties}{enumerate}{1}
\setlist[properties,1]{label=(A\arabic*), ref=(A\arabic*), start=3}

\numberwithin{equation}{section}
\numberwithin{figure}{section}

\newcommand{\bp}{{\it Proof. }}
\newcommand{\bpt}{{\it Proof of Theorem }}

\newcommand{\bpc}{{\it Proof of Corollary }}
\newcommand{\bpl}{{\it Proof of Lemma }}
\newcommand{\ep}{\hfill $\square$\\}

\newcommand{\be}{\begin{equation}}
\newcommand{\ee}{\end{equation}}
\newcommand{\bea}{\begin{eqnarray}}
\newcommand{\eea}{\end{eqnarray}}
\newcommand{\bee}{\begin{eqnarray*}}
\newcommand{\eee}{\end{eqnarray*}}

\def\eps{\varepsilon}

\catcode`@=11
\def\supess{\mathop{\operator@font Sup\,ess}}
\catcode`@=12

\def\RR{\mathbb{R}}

\def\TT{\mathbb{T}}
\def\ds{\displaystyle}

\def\pa{\partial}
\def\na{\nabla}

\def\lim{\mathop{\rm lim}}

\def\supp{{\rm supp}~}
\def\sup{\mathop{\rm sup}}
\def\exp{{\rm exp}}

\def\la{\langle}

\def\ra{\rangle}

\newcommand{\ud}{\mathrm{d}}
\newcommand{\ue}{\mathrm{e}}
\newcommand{\ui}{\mathrm{i}}

\begin{document}

\renewcommand{\refname}{References}
\bibliographystyle{alpha}

\pagestyle{fancy}
\fancyhead[L]{ }
\fancyhead[R]{}
\fancyfoot[C]{}
\fancyfoot[L]{ }
\fancyfoot[R]{}
\renewcommand{\headrulewidth}{0pt} 
\renewcommand{\footrulewidth}{0pt}

\newcommand{\montitre}{Weak and strong solutions to Vlasov--Fokker--Planck--Navier--Stokes systems with general equilibria}

\newcommand{\auteur}{\textsc{Dahmane Dechicha and Taoufik Hmidi}}

\newcommand{\affiliation}{
Division of Science, New York University Abu Dhabi\\
Saadiyat Island, P.O. Box 129188, UAE\\
\url{dd3940@nyu.edu}; \url{th2644@nyu.edu}} 

\begin{center}
{\bfseries\LARGE \montitre\par}
\bigskip
{\large \auteur\par}
\medskip
{\small \affiliation\par}
\end{center}

 \begin{abstract}
 We study the Vlasov--Fokker--Planck equation coupled to the incompressible Navier--Stokes equations on the torus $\TT^d$, with velocity relaxation determined by a general prescribed equilibrium. For positive normalized equilibria with bounded logarithmic Laplacian, we construct global entropy--energy weak solutions in every dimension $d\geqslant2$. The initial kinetic density is only required to belong to $L^1\cap L^{1+\eps}$, for arbitrarily small $\eps>0$, together with finite entropy and suitable weighted-moment bounds. We also describe the large-time behavior of these weak solutions and their relaxation to suitable spatially homogeneous equilibria, whose uniqueness is established under assumptions satisfied by the classical examples. In dimension two, we establish weak uniqueness under a logarithmic \mbox{integrability} condition on a velocity-weighted density, using the Trudinger--Moser inequality. 
 We also prove local well-posedness for strong solutions in every dimension $d\geqslant 2$, with fluid regularity $H^s_x$, $s>\tfrac{d}{2}-1$, and kinetic perturbations in $L^2_v H^{\max\{0,s-1\}}_x$, without assuming initial velocity derivatives. Under a macroscopic coercivity condition satisfied by a broad class of equilibria, these solutions are global for sufficiently small perturbations of equilibrium. In dimension two, global strong well-posedness holds for arbitrary data in the same spaces, without any additional coercivity assumption.
The theory accommodates anisotropic Maxwellian, stretched-exponential, and heavy-tailed \mbox{equilibria}. In the Maxwellian case, our results improve upon earlier work by extending both weak existence and strong well-posedness to higher dimensions, weakening the initial integrability assumptions for weak solutions, and lowering the spatial regularity required for strong solutions.
 \end{abstract}

\medskip

\noindent{\bf 2020 Mathematics Subject Classification.}
35Q35, 35Q84, 35D30, 76T20.

\smallskip

\noindent{\bf Keywords.}
Vlasov--Fokker--Planck--Navier--Stokes system; general equilibria; global weak solutions; large-time behavior; strong well-posedness; weak uniqueness; entropy--energy estimates; macroscopic \mbox{coercivity}.

\tableofcontents

 \pagestyle{fancy}
\fancyhead[R]{\thepage}
\fancyfoot[C]{}
\fancyfoot[L]{}
\fancyfoot[R]{}
\renewcommand{\headrulewidth}{0.2pt} 
\renewcommand{\footrulewidth}{0pt} 

\thispagestyle{empty}

\section{Introduction}
\subsection{Model, motivation, and related literature}

Kinetic--fluid systems describe the interaction between a dispersed phase and a carrier fluid. At the mesoscopic level, the particles are represented by a nonnegative distribution function in phase space, while the surrounding fluid is governed by macroscopic balance laws. Such descriptions arise in the study of sprays, aerosols, suspensions, and sedimentation; see, for instance, \cite{williams1985combustion,o1981collective,desvillettes2010some,boudin2015modelling, Ertzbischoff-Han-Kwan} and the references therein. In the dilute regime considered here, the volume occupied by the particles is neglected, while the coupling retains equal and opposite force densities in the particle and fluid momentum balances. 

A classical example is the incompressible Vlasov--Fokker--Planck--Navier--Stokes (VFP--NS) system, which couples particle transport, Stokes drag, and Brownian diffusion in velocity to incompressible Navier--Stokes dynamics:
\begin{equation}\label{VFPNS-classical}
\left\{
\begin{array}{rcl}
\partial_t f+v\cdot\nabla_x f +\nabla_v\cdot\left[(u-v)f-\nabla_v f\right]
&=&0,\\[2mm]
\partial_t u+(u\cdot\nabla_x)u-\Delta_xu+\nabla_x p +\displaystyle\int_{\RR^d}(u-v)f\,\ud v &=&0,\\[2mm]
\nabla_x\cdot u&=&0,
\end{array}
\right.
\end{equation}
for $t>0$, $x\in\TT^d$, and $v\in\RR^d$. Here, $f(t,x,v)\geqslant0$ is the particle distribution, $u(t,x)\in\RR^d$ is the fluid velocity, and $p(t,x)$
is the pressure.

Kinetic--fluid systems have received sustained mathematical attention for more than two decades. Their theory encompasses both perturbative results and global existence results for large data.
In the perturbative setting, global classical well-posedness was established in~\cite{GHMZ}, and global mild solutions at low regularity were subsequently obtained in~\cite{Tan-Fan-2023}. Both works also prove exponential convergence to equilibrium. In dimension two, convergence to equilibrium for smooth solutions with large initial data was established in~\cite{He-2010}. For large data, global weak solutions in dimensions two and three, together with global classical solutions in dimension two, were constructed in~\cite{Chae-Kang}. Within the weak solution framework, uniqueness for a class of bounded solutions was proved in~\cite{Flandoli-Leocata-Ricci-2021} as part of a derivation of the system from interacting particles. Complementing these existence and uniqueness results, suitable weak solutions and partial regularity in the three-dimensional whole space were recently studied in~\cite{Duan-Shi-Wang-Yu-2026}. 

Beyond the incompressible diffusive setting considered here, the kinetic--fluid literature covers a range of related models and asymptotic regimes. For compressible couplings, global weak existence and relaxation have been studied in~\cite{Me-Va--GWS,Me-Va,Choi-Shvydkoy-2026}. Hydrodynamic limits in light- and fine-particle regimes have also been investigated in~\cite{GJV-2d,GJV-RN}, with a quantitative light-particle limit for VFP--NS established in~\cite{choi2026quantitative}. 
Another closely related direction concerns couplings without velocity diffusion, including the Vlasov--Stokes system~\cite{hamdache1998global} and the Vlasov--Navier--Stokes (VNS) system, for which global weak solutions were constructed in~\cite{Yu-2013}; further results appear in~\cite{choi2015global,boudin2017global,Danchin-VNS-2d}. In the three-dimensional whole space, a Fujita--Kato theory reaches the critical fluid regularity $H^{1/2}$ and yields optimal time-decay rates under additional integrability and localization assumptions~\cite{Danchin-VNS-3D}.  For the VNS system, weak uniqueness in dimension two was established in~\cite{HanKwan-Miot-Moussa-Moyano-2d}, followed more recently by weak--strong uniqueness in a three-dimensional Cannone--Meyer--Planchon class~\cite{HanKwan-Miot-Moussa-Moyano-3d}. Alongside these well-posedness results, the long-time monokinetic regime on the torus was studied in~\cite{HanKwan-Moussa-Moyano-large-time}, while related questions of large-time behavior and alignment were addressed in~\cite{choi2019asymptotic,choi2022temporal}.

In this paper, we extend the existence theory to a general class of non-Gaussian equilibria by replacing linear friction with the logarithmic gradient of a prescribed positive probability density $F$. This formulation includes anisotropic confinement, stretched-exponential profiles, and algebraic tails within a common framework. We investigate how the entropy structure controls the resulting force and nonlinear coupling, and use this control to establish weak existence without bounded kinetic data and strong well-posedness at low spatial regularity. We also study the large-time behavior of the weak solutions constructed here and identify their possible limiting equilibria.

To formulate this extension, let $F$ be a prescribed positive probability density on $\mathbb R^d$ and consider the generalized Vlasov--Fokker--Planck--Navier--Stokes (VFP--NS) system
\begin{equation}\label{VFPNS}
\left\{  
\begin{array}{rcl}
\partial_t f + v\cdot\nabla_x f +\nabla_v\cdot\left[\left(u+\nabla_v\log F\right)f-\nabla_v f\right]
&=&0,\\[2mm]
\partial_t u +(u\cdot\nabla_x)u-\Delta_xu+\nabla_x p +\displaystyle\int_{\mathbb R^d}\left(u+\nabla_v\log F\right)f\,\ud v &=&0,\\[2mm]
\nabla_x\cdot u&=&0,
\end{array}
\right.
\end{equation}
for $t>0$, $x\in\mathbb T^d$, and $v\in\mathbb R^d$, supplemented with the initial conditions
$$
f(0,x,v)=f_0(x,v), \qquad u(0,x)=u_0(x).
$$
The particle force $u+\nabla_v\log F$ combines the contribution of the fluid velocity with a velocity-confining force determined by $F$. Together with the velocity diffusion, the latter gives the operator
$$
\nabla_v\cdot\left(f\nabla_v\log F-\nabla_v f\right) =-\nabla_v\cdot\left(F\nabla_v\left(\frac fF\right)\right).
$$
This divergence form identifies $F$ as a stationary density of the diffusion--confinement operator and underlies the relative entropy structure used below. The corresponding reaction force on the fluid is
$$
-\int_{\mathbb R^d}\bigl(u+\nabla_v\log F\bigr)f\,\ud v.
$$
Moving this force to the left-hand side gives the coupling term in~\eqref{VFPNS}, so the generalized system preserves the action--reaction structure of the classical model.
The classical VFP--NS system \eqref{VFPNS-classical} corresponds to the choice of the normalized Maxwellian equilibrium
\begin{equation}\label{F=Maxwellian}
F(v)=\mu(v):= \frac{1}{(2\pi)^{d/2}} \, \ue^{-|v|^2/2}.
\end{equation}
Indeed, $\nabla_v\log F=-v$, so the particle force becomes the Stokes drag $u-v$, and~\eqref{VFPNS} reduces to the classical incompressible VFP--NS system \eqref{VFPNS-classical} studied in~\cite{GHMZ,Chae-Kang}.

Throughout this work, $F$ denotes a strictly positive probability density on $\mathbb R^d$, subject to the structural assumptions stated in Subsection~\ref{Subsection: assumptions}. The pair
$$
(f,u)=(F,0)  
$$
is then an equilibrium of~\eqref{VFPNS}. The admissible class covers a range of decay and confinement regimes, including exponential-type profiles
\begin{equation}\label{F=expo}
	F(v)=Z^{-1}\exp\bigl(-a\langle Bv\rangle^\alpha\bigr), \qquad a>0,\quad 0<\alpha\leqslant2,
\end{equation}
as well as algebraically decaying profiles
\begin{equation}\label{F=heavy tail}
F(v)=Z^{-1}\langle Bv\rangle^{-\gamma}, \qquad \gamma>d.
\end{equation}
Here, $B$ is any invertible matrix, $\langle w\rangle=(1+|w|^2)^{1/2}$, and $Z$ is the corresponding normalization constant. 
These examples allow anisotropy and include both rapidly decaying and heavy-tailed equilibria. Such non-Gaussian profiles appear in the literature on kinetic equations, notably in the study of local equilibria; see~\cite{Bouin-Dolbeault-Lafleche-Schmeiser-2021}. Related velocity distributions are also encountered in biology, for instance in the study of spontaneous cell motility; see~\cite{Takagi-et-al-2008}.
The perturbative global theory requires, in addition, the macroscopic coercivity condition introduced below; the weak theory and the two-dimensional large-data theory do not.

\subsection*{Formal conservation and dissipation laws}

The analysis rests on the conservation laws and dissipation structure of~\eqref{VFPNS}. These laws reflect the physical structure of the model and provide the fundamental \emph{a priori} estimates needed for global existence, compactness, and the analysis of
weak solutions at large times. We record below the formal identities for sufficiently regular solutions with adequate velocity integrability and decay; see Subsection~\ref{Subsection a priori estimates} for their derivation and justification at the regularity levels considered here.

\begin{itemize}
\item Mass conservation:
\begin{equation}\label{conservation mass}
\frac{\ud}{\ud t} \int_{\TT^d\times\RR^d}f\,\ud x\ud v=0.
\end{equation}

\item Conservation of total momentum, provided the first velocity moment is finite:
\begin{equation}\label{conservation moment}
\frac{\ud}{\ud t}\left( \int_{\TT^d}u\,\ud x +\int_{\TT^d\times\RR^d}vf\,\ud x\ud v \right)=0.
\end{equation}

\item Entropy--energy--dissipation: The system dissipates the sum of the fluid kinetic energy and the particle relative entropy. Define
\begin{equation}\label{def E}
\mathcal E(f,u) :=\int_{\TT^d}\left( \frac{|u|^2}{2} +\int_{\RR^d} \left[f\log\left(\frac fF\right)-f+F\right] \ud v\right)\ud x,
\end{equation}
with the kinetic integrand understood by continuity at $f=0$. This integrand equals $F\Phi(f/F)$, where $\Phi(z):=z\log z-z+1$ is nonnegative, convex, and vanishes only at $z=1$. Thus $\mathcal E$ is nonnegative and vanishes precisely at $(F,0)$. The dissipation identity reads
\begin{equation}\label{energy-entropy-dissipation}
\frac{\ud}{\ud t}\mathcal E(f,u)+\mathcal D(f,u)=0,
\end{equation}
where
\begin{equation}\label{def D}
\mathcal D(f,u) :=\int_{\TT^d}|\na_xu|^2\,\ud x +\int_{\TT^d\times\RR^d} \left|u-\na_v\log\left(\frac fF\right)\right|^2 f\,\ud x\ud v.
\end{equation}
This expression exhibits the coupled nature of the kinetic dissipation: it controls the difference between the fluid velocity and the relative logarithmic gradient of $f$.
\end{itemize}
For weak solutions, the entropy--energy identity is replaced by an inequality that provides the basic global estimates. This inequality also plays a central role in the large-time analysis of the constructed weak solutions and in the proof of global strong well-posedness for arbitrary data in dimension two. The conserved mass and total momentum enter both the selection of the limiting equilibrium and the coercivity argument for small perturbations of equilibrium.

Passing from a Maxwellian to a general equilibrium introduces several analytical difficulties. Unlike the Maxwellian case, where $\na_v\log F=-v$, the force associated with a general equilibrium need not depend linearly on velocity. Gaussian moment identities and coercivity estimates must therefore be replaced by estimates derived from the structural assumptions on $F$. Moreover, for a general equilibrium, the entropy--energy--dissipation inequality alone does not provide all the bounds needed to handle the nonlinear terms of the generalized system~\eqref{VFPNS}.

The aim of this paper is to develop a framework of weak and strong solutions for the generalized VFP--NS system~\eqref{VFPNS} for a broad class of prescribed equilibria. In every dimension $d\geqslant2$, we construct global weak solutions and show that their distance in $L^1_{x,v}\times L^2_x$ to the family of spatially homogeneous equilibria tends to zero as $t\to\infty$. We also give a sufficient condition for the whole solution to converge to a single equilibrium. This condition holds automatically for the standard Maxwellian and, more generally, for the profiles~\eqref{F=expo} with $1<\alpha\leqslant2$. In these cases, the conserved particle mass and total momentum determine the limiting equilibrium. For the algebraic profiles~\eqref{F=heavy tail} and the profiles~\eqref{F=expo} with $0<\alpha<1$, the whole solution converges without this condition, since zero is the only admissible equilibrium velocity.

For strong solutions, we establish local well-posedness in every dimension $d\geqslant2$. Under an additional macroscopic coercivity condition, we also prove global well-posedness for sufficiently small perturbations of equilibrium. However, in dimension two, we obtain global strong well-posedness for arbitrary data without the additional macroscopic coercivity condition. In the same dimension, we establish a weak uniqueness criterion based on logarithmic integrability of a velocity-weighted density, without assuming bounded kinetic densities or bounded fluid velocities.

Our results apply, in particular, to the Maxwellian equilibrium and improve upon earlier work by extending both weak existence and strong well-posedness to higher dimensions, weakening the initial integrability assumptions for weak solutions, and lowering the spatial regularity required for strong solutions. To the best of our knowledge, this provides the first global weak existence result for the classical Maxwellian incompressible VFP--NS system \eqref{VFPNS-classical} in dimensions $d\geqslant4$, and the first convergence-to-equilibrium result for entropy--energy weak solutions on $\TT^d$, $d\geqslant 2$, under the existence assumptions alone and without a smallness assumption. 

To state our results precisely and compare them with earlier work in the Maxwellian case, we first introduce the notation, specify the assumptions on the equilibrium, and define the notions of solution. We then present the main theorems and the principal ideas of their proofs. Comments on the results and comparisons with earlier work are given after each corresponding theorem, with further discussion of the Maxwellian case in Section~\ref{Maxwellian equilibrium case}.

The present work concerns the periodic spatial domain. Extending the analysis to $\RR^d_x$ requires separate arguments: global spatial compactness is lost, the Poincar\'e--Wirtinger inequality used on the torus is no longer available, and a spatially homogeneous kinetic equilibrium has infinite total mass. These questions are addressed in the companion work~\cite{Dechicha-whole}.

\paragraph{Notation.}
We denote by $\mathbb T^d:=(\mathbb R/(2\pi\mathbb Z))^d$ the $d$-dimensional torus of side length $2\pi$. All Lebesgue and Sobolev norms are the standard ones; see Subsection~\ref{appendix:functional-tools} for more details.
Throughout the paper, $C$ denotes a harmless positive constant that may change from line to line, and $A \lesssim B$ means $A \leqslant C B$. For functions $g$ depending on $(x,v)\in\TT^d\times\RR^d$, we use the shorthand notation 
$$ \|g\|_{L^p_vL^q_x} := \|g\|_{L^p_v(\RR^d;L^q_x(\TT^d))} \qquad \mbox{ and } \qquad \|g\|_{L^p_vH^\nu_x} := \|g\|_{L^p_v(\RR^d;H^\nu_x(\TT^d))} .$$
For $s\geqslant0$, we shall use the notation
\begin{equation}\label{eq:solenoidal-spaces}
H^s_\sigma(\TT^d) :=\bigl\{u\in H^s(\TT^d;\RR^d):\mathrm{div}_xu=0\bigr\}, \qquad L^2_\sigma(\TT^d):=H^0_\sigma(\TT^d).
\end{equation}
Finally, on a measure space $(X,\mu)$, we use the notation
$$
L\log L(X) := \left\{h\geqslant0,\quad \int_X h|\log h|\,\ud\mu<\infty\right\} .
$$
For nonnegative time-dependent functions, the notation $f\in L^\infty(0,T;L\log L(X))$ means that
$$ 
\operatorname*{ess\,sup}_{t \in [0,T]} \int_X f(t) |\log f(t)|\,\ud\mu<\infty.
$$ 
If $\mu(X)<\infty$, every nonnegative function in $L^p(X)$ belongs to $L\log L(X)$ for any $p>1$, since
\begin{equation}\label{L^p embedded in LlogL}
	z|\log z|\leqslant C_p(1+z^p), \qquad z\geqslant0.
\end{equation}

\subsection{Structural assumptions and main results}\label{Subsection: assumptions}

We first specify the class of equilibria. The two assumptions below are the only structural hypotheses used in the weak theory and in the two-dimensional large-data theory.

\paragraph{Assumptions on the equilibrium $F$.}
We impose the following two structural assumptions.

\begin{assumptions}
\item \label{A1} Positivity and normalization:
$$
F(v) > 0, \qquad \forall v \in \RR^d, \qquad \text{and} \qquad \int_{\RR^d} F(v)\, \ud v = 1.
$$
\item \label{A2} Regularity assumption:
$$
\log F\in L^1_{\mathrm{loc}}(\RR^d), \qquad \Delta_v\log F\in L^\infty(\RR^d) ,
$$
\end{assumptions}
The next two properties are consequences of Assumptions~\ref{A1}--\ref{A2}, rather than additional hypotheses. We record them separately as they are repeatedly used in the proofs.

\begin{properties}
\item \label{A3} Growth of the equilibrium force:
$$
|\nabla_v\log F(v)| \lesssim\langle v\rangle, \qquad \forall v\in\RR^d, \qquad \langle v\rangle:=\sqrt{1+|v|^2}.
$$
\item \label{A4} Compatibility between the force and the potential:
$$
|\nabla_v\log F(v)|^2 \lesssim1+|\log F(v)|, \qquad \forall v\in\RR^d.
$$
\end{properties}

Lemma~\ref{lem:consequences-equilibrium-assumptions} proves Properties~\ref{A3}--\ref{A4}. 

\begin{remark}
Assumptions~\ref{A1}--\ref{A2} imply that $F\in L^\infty(\RR^d)$, by the positivity of $F$ in Assumption~\ref{A1} and the upper bound \eqref{eq:log-F-upper-bound}. Together with $F\in L^1(\RR^d)$, this yields $F\in L^p(\RR^d)$ for every $p\in[1,\infty]$.
\end{remark}

\begin{remark}
The assumptions \ref{A1}--\ref{A2} do not require $F$ to be radial or symmetric. They include the stretched-exponential and algebraic families displayed above. 
\end{remark}

\begin{remark}
Properties~\ref{A3}--\ref{A4} are saturated in the Maxwellian case, in the sense that both sides have comparable growth at infinity. 
\end{remark}


\paragraph{Global weak solutions.} Our first theorem establishes global existence of entropy--energy weak solutions and records the integrability, moment, and Fisher-information bounds used in the compactness argument.
We first specify the notion of weak solution used below.

\begin{definition}\textbf{(Weak solution).}\label{def weak solution}
A pair $(f,u)$ is called a weak solution to the VFP--NS system~\eqref{VFPNS} if the following properties hold.
\begin{enumerate}
	\item  The kinetic density $f$ satisfies
$$
f\geqslant0 \quad \mbox{a.e.}, \qquad f\bigl(1+|\log f|+|\log F|\bigr) \in L^\infty_{\mathrm{loc}}\bigl(\RR_+;L^1(\TT^d\times\RR^d)\bigr).
$$
\item The velocity field $u$ satisfies the regularity assumption
$$
u \in L^\infty\bigl(\RR_+;L^2_\sigma(\TT^d)\bigr) \cap L^2\bigl(\RR_+;\dot H^1_\sigma(\TT^d)\bigr) .
$$
\item For every scalar test function $\varphi\in C^\infty_c\left(\RR_+\times\TT^d\times\RR^d\right)$, one has
$$
\int_{\TT^d\times\RR^d} f_0 \varphi(0,\cdot) \, \ud x\ud v  + \int_0^\infty \!\!\int_{\TT^d\times\RR^d} f \bigl[\pa_t \varphi + v\cdot \na_x \varphi + (u +\na_v \log F) \cdot \na_v \varphi  + \Delta_v \varphi \bigr] \,\ud x\ud v  \ud t = 0 .
$$
\item For every $\phi\in C^\infty_c\left(\RR_+\times\TT^d;\RR^d\right)$ satisfying $\na_x\cdot\phi=0$, one has
\begin{gather*}
	-\int_0^\infty\!\!\int_{\TT^d} u\cdot\pa_t\phi\,\ud x\ud t -\int_0^\infty\!\!\int_{\TT^d} (u\otimes u):\na_x\phi\,\ud x\ud t +\int_0^\infty\!\!\int_{\TT^d} \na_xu:\na_x\phi\,\ud x\ud t \nonumber \\
+\int_0^\infty\!\!\int_{\TT^d\times\RR^d} \bigl(u+\na_v\log F\bigr)f\cdot\phi \,\ud x \ud v\ud t = \int_{\TT^d}u_0(x)\cdot\phi(0,x)\,\ud x.
\end{gather*}
\item The total entropy--energy dissipation inequality
\begin{equation}\label{entropy-energy-dissipation}
 \mathcal E(f(t),u(t)) +\int_0^t\mathcal D(f(\tau),u(\tau))\,\ud\tau \leqslant \mathcal E(f_0,u_0)
\end{equation}
holds for almost every $t\in \RR_+$, where $\mathcal E$ and $\mathcal D$ are defined in \eqref{def E} and \eqref{def D}, respectively.
\end{enumerate}
\end{definition}
We are now in a position to state our first main result, which concerns the existence of global weak solutions in every space dimension $d\geqslant2$. 

\begin{theorem}[Global existence of weak solutions]\label{global weak solutions}
Let $d \geqslant 2$. Take $r \in (0,1)$ and $p \in \bigl(1,1+\frac{r}{d}\bigr)$. Let the equilibrium $F$ satisfy Assumptions~\ref{A1}--\ref{A2}. Assume that the initial data $(f_0,u_0)$ satisfy $f_0 \geqslant 0$,  $\mathrm{div}_x u_0 = 0$ and
\begin{equation}\label{initial data}
\int_{\TT^d\times\RR^d} f_0\bigl(1+|\log F|\bigr)\,\ud x\ud v<\infty, \qquad \mathcal E(f_0,u_0)<\infty,
\end{equation}
 together with
\begin{equation}\label{L^p and moment}
f_0 \in L^{2p-1}(\TT^d\times\RR^d) \qquad \mbox{ and } \qquad \langle v \rangle^r f_0^p \in L^1(\TT^d\times\RR^d) .
\end{equation}
Then, the system~\eqref{VFPNS} admits a global weak solution $(f,u)$ in the sense of Definition~\ref{def weak solution}. Moreover, for every $T>0$ and $q\in[1,2p-1]$,
\begin{equation}\label{f in L^infty L^p}
f \in L^\infty\big(0,T;L^{q}(\TT^d\times\RR^d)\big) \quad \mbox{ and } \quad \na_v \bigl(f^{\frac q2}\bigr) \in L^2\big(0,T;L^2(\TT^d\times\RR^d)\big).
\end{equation}
Furthermore,
\begin{equation}
\langle v \rangle^r f^p \in L^\infty\big(0,T;L^1(\TT^d\times\RR^d)\big) \quad \mbox{ and } \quad \langle v \rangle^{\frac r2} \big|\na_v f^{\frac p2}\big| \in L^2\big(0,T;L^2(\TT^d\times\RR^d)\big) .
\end{equation}
Finally, the spatial density $ \ds \rho(t,x):=\int_{\RR^d}f(t,x,v)\,\ud v$ satisfies
\begin{equation}\label{rho theorem Lp}
\rho\in L^\infty\bigl(0,T;L^p(\TT^d)\bigr).
\end{equation}
\end{theorem}

Before giving the idea of the proof, a few remarks are in order to clarify the assumptions and the scope of the theorem.

\begin{remark}\label{remark assumptions}
Condition~\eqref{initial data} provides the basic bounds on the total mass, the entropy--energy, and the associated dissipation terms. The assumption $|\log F|f_0\in L^1$, together with Property~\ref{A4}, allows us to propagate
$$
\int_{\TT^d\times\RR^d}|\log F|f\,\ud x\ud v
$$
and to control the nonnegative quantities $f|\log f|$ and $|\na_v\log F|^2f$. In particular, the solution constructed in Theorem~\ref{global weak solutions} satisfies, for every $T>0$,
$$
\sup_{t\in[0,T]} \int_{\TT^d\times\RR^d} f |\log f| \, \ud x\ud v + \int_0^T \!\!\int_{\TT^d\times\RR^d} \left( |u|^2 + \left|\nabla_v \log\left(\frac{f}{F}\right)\right|^2 \right) f \, \ud x\ud v \ud t \leqslant C_T,
$$
where $C_T>0$ depends only on $T$, the equilibrium $F$, and the initial data $(f_0,u_0)$. The Fisher-information bounds control the velocity-diffusion term and the kinetic force in the weak formulations. Property~\ref{A3} is used to control the velocity cutoffs and the equilibrium force in the construction of approximate kinetic solutions.
\end{remark}

\begin{remark}\label{remark f0 not L^infty} 
$\bullet$ In Theorem~\ref{global weak solutions}, boundedness of the initial kinetic density is replaced by the finite integrability and weighted conditions~\eqref{L^p and moment}. For every $d\geqslant2$ and $0<\eps<1/d$, one may choose
\begin{equation}\label{eq:Maxwellian-explicit-exponents}
r=d\eps, \qquad p=1+\frac\eps2, \qquad 2p-1=1+\eps.
\end{equation}
These exponents satisfy $r\in(0,1)$ and $p\in(1,1+r/d)$. Thus, under the remaining hypotheses of the theorem, the integrability conditions become
$$
\begin{gathered}
f_0\in L^1(\TT^d\times\RR^d) \cap L^{1+\eps}(\TT^d\times\RR^d),\qquad
\la v\ra^{d\eps}f_0^{1+\eps/2} \in L^1(\TT^d\times\RR^d).
\end{gathered}
$$
The required unweighted integrability can therefore be chosen arbitrarily close to $L^1$ in every dimension, without imposing an $L^\infty$ bound on the initial kinetic density.

\noindent $\bullet$ The preceding integrability conditions are used to control the nonlinear couplings $\rho u$ and $u\cdot\na_vf$. The entropy--energy bounds provide weak compactness of $f$ in $L^1$, but do not by themselves identify its products with a fluid velocity controlled only in the Navier--Stokes energy space. The weighted $L^p$ estimates supply the additional integrability of the spatial density and the kinetic velocity averages needed to handle these products.

\noindent $\bullet$ The kinetic constructions in~\cite{Me-Va--GWS,Chae-Kang} rely on the theory developed in~\cite{Carrillo} for the linear Vlasov--Fokker--Planck equation with a prescribed vector field and initial data $f_0\in L^1\cap L^\infty$. The $L^\infty$ bound enters the velocity-moment estimates and the derivation of the spatial $L^p$ bounds on $\rho$. Here, the required density bounds follow from weighted $L^p$ estimates for $f$, obtained under finite unweighted integrability assumptions and the initial weighted condition, using the entropy--energy--dissipation bound.
\end{remark}

\begin{remark} {\bf (The Maxwellian case and comparison with earlier weak existence results).} \label{remark d=2,3 F=Maxwellian}

\noindent $\bullet$ In the Maxwellian case, the assumptions simplify in every dimension $d\geqslant2$. In particular, the weighted condition in~\eqref{L^p and moment} follows from finite kinetic energy and the unweighted $L^1\cap L^{1+\eps}$ assumption, with $\eps>0$ arbitrarily small, by H\"older's inequality and interpolation; see~\eqref{eq:Maxwellian-weight-from-energy}. It is therefore not an additional initial-data assumption in this case. Further consequences are given in Section~\ref{Maxwellian equilibrium case}.

\noindent $\bullet$ For the classical Maxwellian VFP--NS system, global weak solutions were constructed in~\cite{Chae-Kang} on $\RR^2$ and $\RR^3$, with initial kinetic data $f_0\in L^1\cap L^\infty$. Theorem~\ref{global weak solutions} treats the periodic problem in every dimension $d\geqslant2$, with fluid initial data in the energy space and the weaker kinetic integrability conditions described above. To the best of our knowledge, this provides the first global weak existence result for the classical Maxwellian incompressible VFP--NS system in dimensions $d\geqslant4$. 
\end{remark}

\paragraph{Idea of the weak existence proof.} \label{par:weak-existence-proof}
The proof has three main steps: constructing a decoupled approximation and coupling it by Banach's fixed-point theorem, establishing uniform estimates, and passing to the limit in the coupled weak formulation.

The construction of the coupled approximation itself has three steps. First, we prescribe a vector field $\tilde u$, independently of the fluid equation, and solve a linear VFP equation with a bounded Lipschitz truncation of this field. The kinetic approximation must preserve positivity and control the velocity diffusion and tails on an unbounded domain. For this linear problem, we approximate the datum and use Lions' theorem on abstract parabolic equations in a weighted energy space before passing to the limit; see Subsection~\ref{Section: VFP}. The linear theory applies to nonnegative data in $L^1\cap L^p\cap L\log L$ with the required weights, with $p>1$ for the subsequent coupling. Boundedness of the truncated drift allows propagation of higher moments of the approximate datum, placing the forcing in $L^2$. Using the prescribed field and the resulting kinetic density $f_n$, we then solve a Friedrichs approximation of the Navier--Stokes equations and obtain a fluid velocity $u_n$.
Second, we show that the map $\mathcal T_n:\tilde u\mapsto u_n$ is a contraction in an exponentially time-weighted norm on each finite time interval; see Proposition~\ref{prop:fixed-point-Tn}. The exponential weight makes the contraction factor small without restricting the length of the interval. Banach's theorem gives a unique fixed point, and uniqueness ensures compatibility on overlapping intervals, yielding a single global coupled approximation.
Third, we combine the two equations at the fixed point. It is only at this stage that the cancellation between the equations yields the approximate entropy--energy inequality and energy bounds uniform in $n$. Matching the truncations in the two equations preserves this structure. The resulting fluid energy bound, combined with the spectral bound at level $n$, allows us to choose the truncation threshold so that the cutoff is inactive.

\begin{center}
\begin{tikzpicture}[>=stealth]
\node[align=center] at (5,0.9)
{Step 1: decoupled kinetic and fluid equations};

\node (input) at (0,0) {$\tilde u$};
\node (kinetic) at (5.4,0) {$f_n$};
\node (fluid) at (11,0) {$u_n$};

\draw[->] (input) --
node[above,align=center] {linear VFP}
(kinetic);

\draw[->] (kinetic) -- node[above,align=center] {Friedrichs approximation of NS} (fluid);

\draw[->] (input.south) to[out=-40,in=-140]
node[below,align=center]
{Step 2: Banach fixed point for $\mathcal T_n$}
(fluid.south);

\node[align=center] at (5,-3.1)
{Step 3: entropy--energy estimate for the coupled system} (fluid.south);
\end{tikzpicture}
\end{center}
At the coupled level, the approximation of the initial data, the Friedrichs approximation, and the drift truncation are indexed by a single parameter $n$, rather than by three independent parameters as in~\cite{Me-Va--GWS}. The bounds used to construct the fixed-point map may depend on $n$. The final compactness argument therefore involves only the limit $n\to\infty$.

The second main step establishes further estimates uniform in $n$. Logarithmic and weighted-power tests are justified through amplitude truncations and velocity cutoffs. The bounded Laplacian of $\log F$, the propagated quantity $\int|\log F|f_n\,\ud x\ud v$, and Properties~\ref{A3}--\ref{A4} allow the coupled dissipation to control the drift and Fisher information separately. These bounds also yield propagation of velocity moments of $f_n^p$. For the range $r\in(0,1)$ used in the existence theorem, H\"older's and Young's inequalities control the weighted terms through the dissipation and an unweighted $L^{2p-1}$ estimate. Choosing $1<p<1+r/d$ then gives the uniform spatial $L^p$ bound on $\rho_n$ needed in the compactness argument. The higher moments used to construct the fixed-point map need not be uniform in $n$.

Finally, relative entropy gives uniform integrability, while the weighted moments control the velocity tails. Strong compactness of the fluid velocities gives almost-everywhere convergence of $u_n$. The main difficulty is to identify the limits of the nonlinear products $\rho_nu_n$ and $u_nf_n$. The dissipative estimates give uniform bounds for these products in $L^2_tL^{2p/(p+1)}_x$ and $L^2_tL^{2p/(p+1)}_{x,v}$, respectively. Since $p>1$, the Lebesgue exponents are strictly larger than one. We identify the products through the bounded continuous renormalizations
$$
z\longmapsto\frac1{1+|z|}, \qquad z\longmapsto\frac{z}{1+|z|}.
$$
Their strong convergence, combined with the weak convergence of the densities and products, allows us to pass to the limit in the renormalized identities and identify both nonlinear couplings; see Lemma~\ref{lem:density-velocity-product}. For the kinetic coupling, the argument is applied on bounded velocity sets. This identification works for every $p>1$ and every dimension $d\geqslant2$. It removes the dimension restriction arising from a direct weak--strong argument based on the fluid Sobolev embeddings. Lower semicontinuity of the dissipation then gives the entropy--energy inequality for the limit and completes the construction of global weak solutions.


\paragraph{Large-time behavior of weak solutions.}
We next describe the large-time behavior of the weak solutions constructed in Theorem~\ref{global weak solutions}. Let $M_0:=|\TT^d|^{-1}\|f_0\|_{L^1(\TT^d\times\RR^d)}>0$. For $a\in\RR^d$, set
$$
Z_a:=\int_{\RR^d}\ue^{a\cdot v}F(v)\,\ud v, \qquad \mathcal S:= \left\{a\in\RR^d:Z_a<\infty \right\}.
$$
The set $\mathcal S$ consists of the admissible equilibrium velocities. Since $F$ is normalized, $Z_0=1$, so $0\in\mathcal S$. For each $a\in\mathcal S$, define
$$
F_a(v):=\frac{M_0}{Z_a}\,\ue^{a\cdot v}F(v).
$$

\begin{theorem}\label{thm:weak-relaxation}
Let $d\geqslant2$ and let $(f,u)$ be a weak solution constructed in Theorem~\ref{global weak solutions}, with $M_0>0$. For every sequence of times $t_n\to\infty$, there exist a subsequence $(t_{n_j})_{j\geqslant1}$ and a vector $u_\infty\in\mathcal S$ such that
$$
 \bigl\|f(t_{n_j})-F_{u_\infty}\bigr\|_{L^1_{x,v}}+ \bigl\|u(t_{n_j})-u_\infty\bigr\|_{L^2_x} \longrightarrow 0 \qquad \text{ as } \ j \to\infty.
$$
Moreover, the following conclusions hold. \smallskip

\noindent $\bullet$ If $\mathcal S=\{0\}$, then
$$
\lim_{t\to\infty} \left( \bigl\|f(t)-M_0 F\bigr\|_{L^1_{x,v}} +\|u(t)\|_{L^2_x} \right)=0.
$$
$\bullet$ If
\begin{equation}\label{eq:wr-tail}
\lim_{R\to\infty}\sup_{t\geqslant0} \int_{\TT^d\times\{|v|>R\}}|v|f(t,x,v)\,\ud x\ud v=0,
\end{equation}
then there exists a unique $u_\infty\in\mathcal S$ with $\ds \int_{\RR^d}|v|F_{u_\infty}(v)\,\ud v<\infty$ satisfying
\begin{equation}\label{condition: selection of equilibrium}
u_\infty + \int_{\RR^d}vF_{u_\infty}(v)\,\ud v=P_0, \qquad P_0:=\frac{1}{|\TT^d|} \left(\int_{\TT^d}u_0\,\ud x +\int_{\TT^d\times\RR^d}vf_0\,\ud x\ud v \right).
\end{equation}
The whole solution converges to this equilibrium:
$$
\lim_{t\to\infty} \left( \bigl\|f(t)-F_{u_\infty}\bigr\|_{L^1_{x,v}} + \bigl\|u(t)-u_\infty\bigr\|_{L^2_x} \right)=0.
$$ 
\end{theorem}

\begin{remark}{\bf (Momentum defect).}
Assume that $f_0$ has a finite first velocity moment. This moment remains finite at every finite time, and the total momentum $P_0$ is conserved. Along any subsequence in Theorem~\ref{thm:weak-relaxation} for which $|v|F_{u_\infty}\in L^1(\RR^d)$, one has
$$
\lim_{j\to\infty} \frac{1}{|\TT^d|}\int_{\TT^d\times\RR^d}vf(t_{n_j},x,v)\,\ud x\ud v = \int_{\RR^d}vF_{u_\infty}(v)\,\ud v+D,
$$
where
$$
D=P_0- u_\infty- \int_{\RR^d}vF_{u_\infty}(v)\,\ud v =\lim_{R\to\infty}\lim_{j\to\infty} \frac{1}{|\TT^d|}\int_{\TT^d\times\{|v|>R\}}vf(t_{n_j},x,v)\,\ud x\ud v.
$$
In particular, $D=0$ under~\eqref{eq:wr-tail} or more generally if
$$
\lim_{R\to\infty}\limsup_{j\to\infty} \left| \int_{\TT^d\times\{|v|>R\}}vf(t_{n_j},x,v)\,\ud x\ud v \right|=0. 
$$
If $\mathcal S=\{0\}$ and $|v|F\in L^1(\RR^d)$, the defect is independent of the sequence of times and is given by
$$
D=P_0-M_0\int_{\RR^d}vF(v)\,\ud v. 
$$
Thus $D$ vanishes if and only if the initial total momentum equals that of the limiting equilibrium. Otherwise, a nonzero momentum defect persists even though the whole trajectory converges.
\end{remark}
 
For the profiles considered in the following corollary, Theorem~\ref{thm:weak-relaxation} yields convergence of the full solution to a single equilibrium.

\begin{corollary}\label{cor:weak-relaxation-examples}
Under the assumptions of Theorem~\ref{thm:weak-relaxation}, one has
$$
\lim_{t\to\infty} \left( \bigl\|f(t)-F_{u_\infty}\bigr\|_{L^1_{x,v}} +\bigl\|u(t)-u_\infty\bigr\|_{L^2_x} \right)=0
$$
in each of the following cases.
\begin{enumerate}
\item For the standard Maxwellian $F=\mu$, the limiting equilibrium is given explicitly by
$$
u_\infty=\frac{P_0}{1+M_0}, \qquad F_{u_\infty}(v)=M_0 \, \mu(v-u_\infty).
$$
\item More generally, if $F$ is given by~\eqref{F=expo} with $1<\alpha\leqslant2$, then condition~\eqref{eq:wr-tail} holds, and $u_\infty$ is uniquely determined by the total momentum through~\eqref{condition: selection of equilibrium}.
\item If $F$ is given by~\eqref{F=heavy tail}, or by~\eqref{F=expo} with $0<\alpha<1$, then
$$
u_\infty=0, \qquad F_{u_\infty}=M_0 F.
$$
In this case, no assumption on the tails of the first velocity moment is required.
\end{enumerate}
\end{corollary}

\begin{remark}
For the classical Maxwellian system~\eqref{VFPNS-classical}, convergence to equilibrium was previously studied for smooth solutions in dimension two~\cite{He-2010} and for small perturbations of equilibrium in~\cite{GHMZ,Tan-Fan-2023}. To the best of our knowledge, Corollary~\ref{cor:weak-relaxation-examples} provides the first convergence-to-equilibrium result for entropy--energy weak solutions of System~\eqref{VFPNS-classical} on $\TT^d$, $d\geqslant2$, under the existence assumptions alone and without a smallness assumption. The result applies to the weak solutions constructed in Theorem~\ref{global weak solutions}.
\end{remark}

\paragraph{Idea of the proof of convergence to equilibrium.}
Fix any sequence of times $t_n\to\infty$. Since the total dissipation is integrable in time,
$$
\int_{t_n-1}^{t_n}\mathcal D(f(s),u(s))\,\ud s \leqslant \int_{t_n-1}^\infty\mathcal D(f(s),u(s))\,\ud s \longrightarrow 0 \qquad \text{as } \ n \to \infty .
$$
We translate each interval $(t_n-1,t_n)$ to $(0,1)$, so that its right endpoint corresponds to the prescribed time $t_n$. On these intervals, the fluid dissipation and the Poincar\'e--Wirtinger inequality show that the velocity approaches its spatial mean. Integrating the fluid equation in space shows that the variation of this mean is controlled by the $L^1$ norm of the kinetic flux, which also tends to zero. Thus, after extraction, the translated velocities converge strongly in $L^2(0,1;H^1_x)$ to a constant vector $u_\infty$.
For the kinetic density, we first apply velocity averaging to a bounded renormalization of the translated densities. This gives strong convergence after smoothing in velocity. The Fisher-information bound controls the error uniformly as the smoothing radius tends to zero, and the relative entropy bound then yields strong $L^1$ convergence of the densities themselves. It remains to identify their limit $f_*$. Since the kinetic flux tends to zero, the limiting kinetic equation reduces to free transport, while the flux relation gives
$$
\na_v f_*=(u_\infty+\na_v\log F)f_*.
$$
Hence $f_*$ is a multiple of $\ue^{u_\infty\cdot v}F(v)$, with a factor that may initially depend on time and space. Free transport forces this factor to be constant, and conservation of particle mass fixes its value. Thus $f_*=F_{u_\infty}$.

We finally pass from convergence on $(t_n-1,t_n)$ to convergence at $t_n$ along the same subsequence. For the kinetic density, convergence on the translated interval makes the time average of a convex functional measuring the deviation from $F_{u_\infty}$ tend to zero. The chain rule controls the variation of this functional on the interval, so its value at $t_n$ also tends to zero. For the fluid velocity, we use the energy identity for the Friedrichs approximations to bound the increase of $\|u-u_\infty\|_{L^2_x}^2$ over an interval of length $\eta$ by $C_{u_\infty}\eta$. After averaging in time and passing to the weak solution, weak continuity gives, for every $0<\eta<1$,
$$
\limsup_{n\to\infty} \|u(t_n)-u_\infty\|_{L^2_x}^2 \leqslant  C_{u_\infty}\eta .
$$
Letting $\eta\to0$ gives strong convergence at the prescribed times. Under condition~\eqref{eq:wr-tail}, the first velocity moments also pass to the limit. Conservation of total momentum then determines $u_\infty$ uniquely, so the whole trajectory converges to the same equilibrium.

\paragraph{Strong solutions near the equilibrium.}
We now turn to global-in-time well-posedness for strong solutions near the equilibrium $(F,0)$. We write the kinetic density in terms of the perturbation $g$ as
\begin{equation}\label{f= F + sqrt F g}
	f = F + \sqrt{F} g .
\end{equation}
Plugging this expansion into \eqref{VFPNS}, we obtain the following system
\begin{equation}\label{VFPNS-perturbe}
\left\{\begin{array}{rcl}
\partial_t g + v\cdot\nabla_x g + u\cdot \frac{\na_v F}{\sqrt{F}} + u\cdot \frac{\na_v (\sqrt{F} g)}{\sqrt{F}} - \frac{1}{\sqrt{F}}\nabla_v\cdot\left(F\na_v \left(\frac{g}{\sqrt{F}}\right)\right) &=& 0 , \\
\partial_t u + (u\cdot\nabla_x)u - \Delta_x u + \nabla_x p + u + u \ds \int_{\RR^d}\sqrt{F} g \ \ud v  + \ds \int_{\RR^d} \na_v F\frac{g}{\sqrt{F}} \ \ud v &=& 0  ,  \\
\nabla_x\cdot u &=& 0 ,
\end{array}\right.
\end{equation}
supplemented with the initial data $g(0,\cdot)=g_0$ and $u(0,\cdot)=u_0$.

\noindent For the global perturbative theory, we shall use the following macroscopic coercivity property. We set
\begin{equation}\label{definition mF}
m_F:=\int_{\RR^d}vF(v)\,\ud v
\end{equation}
and assume that there exists $C_F>0$ such that
\begin{equation}\label{assumption MC}
\int_{\RR^d} |v|^2 F \, \ud v <\infty \qquad \text{and} \qquad  \left| \int_{\RR^d}(v-m_F)\varphi(v)F(v)\,\ud v \right|^2 \leqslant C_F\int_{\RR^d}|\na_v\varphi(v)|^2F(v)\,\ud v
\end{equation}
for every smooth function $\varphi$ such that $\ds\int_{\RR^d}\varphi F\,\ud v=0$. We refer to \eqref{assumption MC} as the \emph{macroscopic coercivity condition}. 
\begin{remark}\label{remark:examples-satisfy-MC}
Condition~\eqref{assumption MC} neither requires radial symmetry nor a full weighted Poincar\'e inequality. It is satisfied by the Maxwellian and by all the stretched-exponential equilibria displayed above for $0<\alpha\leqslant2$. It is also satisfied by the algebraic family $F(v)=Z^{-1}\langle Bv\rangle^{-\gamma}$ whenever $\gamma>d+4$. The verification is given in Remark~\ref{remark:verification-MC-examples}. If only the weak theory or the two-dimensional large-data theory is considered, the algebraic range can be enlarged to $\gamma>d$. 
\end{remark}
In the statements of our results on strong solutions, we use the following notation:
\begin{equation}\label{def K(g)}
K(g):=\nabla_v\!\left(\frac{g}{\sqrt F}\right)\sqrt F, \qquad \Lambda^s:=(-\Delta_x)^{s/2}.
\end{equation}
We refer to Subsection~\ref{appendix:functional-tools} of the appendix for the Fourier definition of $\Lambda^s$ and the Sobolev spaces on the torus, together with their norms.

\begin{theorem}[Global existence of strong solutions]\label{global existence-strong}
Let $d \geqslant 2$. Let $s > \frac{d}{2}-1$ and set $s' :=\max\{0,s-1\}$. Assume that the equilibrium $F$ satisfies Assumptions~\ref{A1}--\ref{A2} and the macroscopic coercivity condition~\eqref{assumption MC}. Let $(g_0,u_0)$ be the initial data of \eqref{VFPNS-perturbe} with $\mathrm{div}_x u_0=0$, and assume that $f_0:=F+\sqrt{F}\,g_0\geqslant 0$ on $\TT^d\times\RR^d$, together with the compatibility condition 
\begin{equation}\label{strong zero invariants}
\int_{\TT^d\times\RR^d}\sqrt F\,g_0\,\ud x\ud v=0, \qquad \int_{\TT^d}u_0\,\ud x +\int_{\TT^d\times\RR^d}v\sqrt F\,g_0\,\ud x\ud v=0.
\end{equation}
Then there exists a sufficiently small constant $\eps>0$ such that if
\begin{equation}\label{petitesse u,g}
	\|u_0\|_{H^s} + \|g_0\|_{L^2_vH^{s'}_x} \leqslant \eps
\end{equation}
then, the system \eqref{VFPNS-perturbe} admits a unique global solution $(f,u)$ with $f = F + \sqrt{F}\, g \geqslant 0$ and
$$
g\in C\bigl(\RR_+;L^2_vH^{s'}_x\bigr),  \qquad K(g) \in L^2\bigl(\RR_+;L^2_vH^{s'}_x\bigr), \qquad u\in C\bigl(\RR_+;H^s_\sigma\bigr) \cap L^2\bigl(\RR_+;H^{s+1}_\sigma\bigr),
$$
and satisfying the estimate 
\begin{equation}\label{estimate solutions}
	\sup_{t\geqslant0}\left(\|u(t)\|_{H^s}^2 + \|g(t)\|_{L^2_vH^{s'}_x}^2\right) + \int_0^\infty \left(\|u\|_{H^{s+1}}^2+\|K(g)\|_{L^2_vH^{s'}_x}^2\right) \ud t \leqslant C \eps^2.
\end{equation}
Moreover, $\na_v g \, $ and $\, (\na_v \log F)\, g$ belong to $\, L^2\bigl(0,T;L^2_v H^{s'}_x\bigr)\, $ for every $\ T>0$.
\end{theorem}

The following remarks clarify the initial-data assumptions and the role of the invariant constraints, and compare the regularity and scope of the theorem with earlier results.

\begin{remark}
For the Maxwellian and the profiles~\eqref{F=expo} and~\eqref{F=heavy tail}, the initial-data assumptions of Theorem~\ref{global weak solutions} follow from $g_0\in L^2_{x,v}$, $u_0\in L^2_\sigma$, and $f_0=F+\sqrt F\,g_0\geqslant0$. Indeed, these equilibria belong to $L^1_v\cap L^\infty_v$ and satisfy $\la v\ra^\kappa F\in L^1_v$ for some $\kappa>0$. For $1<p<2$, H\"older's inequality gives
$$
\int_{\TT^d\times\RR^d}\la v\ra^r f_0^p\,\ud x\ud v \lesssim_{p,\TT^d} \int_{\RR^d}\la v\ra^r F^p\,\ud v + \|g_0\|_{L^2_{x,v}}^p \left( \int_{\RR^d} \la v\ra^{\frac{2r}{2-p}} F^{\frac p{2-p}}\,\ud v \right)^{\frac{2-p}{2}} . 
$$
The right-hand side is finite whenever $2r/(2-p)\leqslant\kappa$. The same argument without the velocity weight gives $f_0\in L^1\cap L^q$ for every $1<q\leqslant2$. Choosing
$$
0<r<\min\left\{1,\frac{\kappa}{4}\right\}, \qquad p=1+\frac{r}{2d},
$$
therefore yields all the integrability conditions in~\eqref{L^p and moment}. Moreover, the inequality $z\log z-z+1\leqslant(z-1)^2$ gives
$$
\mathcal E(f_0,u_0) \leqslant\|g_0\|_{L^2_{x,v}}^2+\frac12\|u_0\|_{L^2_x}^2,
$$
while
$$
\int_{\TT^d\times\RR^d}|\log F|f_0\,\ud x\ud v \leqslant |\TT^d|\int_{\RR^d}|\log F|F\,\ud v +|\TT^d|^{1/2}\|g_0\|_{L^2_{x,v}} \left(\int_{\RR^d}|\log F|^2F\,\ud v\right)^{1/2}<\infty.
$$
The last two velocity integrals are finite for all the profiles considered above. Thus no additional initial-data integrability assumption is needed to satisfy the hypotheses of the weak existence theorem.
\end{remark}

\begin{remark} {\bf (Role of the invariant constraints and the Maxwellian case).} \label{rem:invariant-constraints}

\noindent $\bullet$ Condition~\eqref{strong zero invariants} is propagated in time by conservation of mass and total momentum; see Lemma~\ref{lem:propagation-strong-constraints}.

\noindent $\bullet$ These constraints fix the mass and total momentum at the values of the reference equilibrium $(F,0)$ and eliminate the neutral modes at zero spatial frequency. Together with Assumption~\eqref{assumption MC}, they yield the coupled coercivity estimate of Lemma~\ref{lem:coupled-coercivity}, which controls the spatial mean of $u$, although viscosity does not dissipate the zero spatial Fourier mode; see also Remark~\ref{rem:neutral-mode}. The zero-momentum condition also appears in~\cite[Theorem~2.1]{GHMZ}.

\noindent $\bullet$ In the classical Maxwellian case, the constraints in~\eqref{strong zero invariants} can be incorporated into the choice of the reference equilibrium and the moving frame. For initial particle mass $M>0$ and total momentum $P_0$, the matching equilibrium is $(F_c,c)$, where, as in Corollary~\ref{cor:weak-relaxation-examples},
$$
c=\frac{P_0}{1+M_0}, \qquad F_c(v)=M_0 \, \mu(v-c).
$$
The linear drag $u-v$ is invariant under a simultaneous shift of the particle and fluid velocities. Passing to the frame moving with velocity $c$ therefore preserves the classical system and gives the constraints~\eqref{strong zero invariants} relative to the centered reference Maxwellian; see~\cite[Remark~2.2]{GHMZ}. The smallness assumption is then measured relative to this reference state.

\noindent $\bullet$ For a general prescribed profile $F$, the constraints~\eqref{strong zero invariants} express compatibility with the fixed reference state $(F,0)$: the change of frame available in the Maxwellian case does not in general preserve the prescribed force. Moreover, a nonzero equilibrium velocity is available only if $\mathcal S$ contains a nonzero vector. For the algebraically decaying profiles and the profiles~\eqref{F=expo} with $0<\alpha<1$, one has $\mathcal S=\{0\}$.
\end{remark}

\begin{remark}{\bf (Spatial regularity and dimension).}
In Theorem~\ref{global existence-strong}, the fluid regularity is almost critical as it can be chosen arbitrarily close to the Fujita--Kato critical Sobolev index $d/2-1$. In the Maxwellian case, our result applies in every dimension $d\geqslant2$ and improves the earlier Sobolev theory by lowering the spatial regularity requirements and extending the dimensional range. In dimension three, for every $s>1/2$, it requires only $u_0\in H^s_x$, with
$$
g_0\in L^2_{x,v} \quad \text{ if } \ \tfrac12 <s \leqslant 1, \qquad g_0 \in L^2_vH^{s-1}_x \quad \text{ if } \ s>1.
$$
By comparison, the Sobolev theory in~\cite[Theorem~2.1]{GHMZ} is developed on $\TT^3$ at integer regularity $s\geqslant2$, with spatial derivatives of the kinetic perturbation up to order $s$. Our result therefore lowers the fluid regularity threshold and, at each common integer level $s\geqslant2$, requires one fewer spatial derivative of the initial kinetic perturbation. \end{remark}

\begin{remark}{\bf (Related results and relaxation).}
In the Maxwellian setting, global mild solutions at low regularity are constructed in~\cite{Tan-Fan-2023}, in a different functional framework. Our result provides a Sobolev theory with different spatial regularities for the fluid and kinetic components, applicable to general equilibria under~\eqref{assumption MC}. For the standard Maxwellian $\mu$, under the constraints \eqref{strong zero invariants}, the kinetic relaxation argument from the proof of Theorem~\ref{thm:weak-relaxation}, combined with the strong fluid estimates, yields
$$
\lim_{t\to\infty} \left(\left\|f(t)-\mu \right\|_{L^1_{x,v}}+\left\|u(t)\right\|_{H^s_x}\right)=0
$$
for the strong solutions of Theorem~\ref{global existence-strong}. Both~\cite{GHMZ} and~\cite{Tan-Fan-2023} establish exponential decay for perturbations of a Maxwellian. No convergence rate is asserted here.
\end{remark}

\paragraph{Idea of the strong existence proof.}
We first construct a unique local solution by combining a linear kinetic problem with a Stokes problem in a contraction argument; see Theorem~\ref{theorem local strong solutions}. We solve the kinetic equation for a prescribed fluid field, using a regularization that preserves the quadratic form associated with $K$. A kinetic trace and energy lemma justifies the energy identities and strong continuity in time. The resulting kinetic moments determine the forcing in a Stokes problem, with the nonlinear terms evaluated at the prescribed field. Stability estimates for the two solution maps give a contraction on a sufficiently short time interval. Banach's theorem then yields local well-posedness and a continuation criterion.

The velocity coupling determines the spatial regularity used in this construction. In the perturbation equation, the term originating from $u\cdot\na_vf$ produces a contribution of the form $\langle ug,K(g)\rangle$. At the basic kinetic energy level,
$$
\int_0^t|\langle ug,K(g)\rangle|\,\ud\tau \leqslant \int_0^t \|u\|_{L^\infty_x} \|g\|_{L^2_{x,v}} \|K(g)\|_{L^2_{x,v}} \ud\tau \leqslant \|u\|_{L^2_tL^\infty_x} \|g\|_{L^\infty_tL^2_{x,v}} \|K(g)\|_{L^2_tL^2_{x,v}}.
$$
We control the $L^2_tL^\infty_x$ norm of $u$ through the viscous regularity $L^2_tH^{s+1}_x$. The embedding $H^{s+1}_x\hookrightarrow L^\infty_x$ requires $s>d/2-1$, which explains the strict threshold in our construction. Sobolev product estimates at level $s'=\max\{0,s-1\}$ control the higher-order kinetic terms. Thus the kinetic perturbation requires one fewer spatial derivative than the fluid when $s>1$, and only $L^2_{x,v}$ regularity when $s\leqslant1$. 
The strict inequality $s>d/2-1$ also gives a positive power of the time interval in the difference estimates, which makes the fixed-point map argument valid for sufficiently short times.

Global continuation requires an additional estimate at the lowest spatial frequency. As explained in Remark~\ref{rem:invariant-constraints}, the fluid dissipation does not control the spatial mean of $u$, and the coupled energy identity contains the square $\|u\sqrt F-K(g)\|_{L^2}^2$, rather than separate control of its two components. To control $u$ and $K(g)$ separately, we use the macroscopic condition~\eqref{assumption MC} and the propagated constraints~\eqref{strong zero invariants}. Lemma~\ref{lem:coupled-coercivity} gives
$$
\|u\|_{L^2_x}^2+\|K(g)\|_{L^2_{x,v}}^2 \lesssim \|\na_xu\|_{L^2_x}^2 +\|u\sqrt F-K(g)\|_{L^2_{x,v}}^2.
$$
This coupled coercivity estimate is a central new ingredient of the general-equilibrium theory: it controls the fluid mean using only moment coercivity, without a full weighted Poincar\'e inequality for $F$. Combined with the higher-order estimates, it bounds the nonlinear terms by the strong norm times the dissipation. Under the smallness assumption of Theorem~\ref{global existence-strong}, these terms are absorbed, and the resulting bounds give global continuation.

\paragraph{The two-dimensional theory.}
In dimension two, the entropy--energy bound and logarithmic Sobolev estimates allow global continuation without smallness or macroscopic coercivity. The resulting strong theory applies for every $s>0$. At the weak level, we compare the kinetic components through a nonnegative entropy functional and the fluid components in $L^2_x$. The logarithmic integrability condition below makes this comparison possible even when $\na_v\log F$ is unbounded.

\begin{theorem}[VFP--NS in the two-dimensional case]\label{theorem 2d}
Let $d=2$. Assume that the equilibrium distribution $F$ satisfies Assumptions~\ref{A1}--\ref{A2}. Let $(f_0,u_0)$ be initial data for \eqref{VFPNS}. Then,
\begin{enumerate}
\item The global weak solution constructed in Theorem~\ref{global weak solutions} is unique within any class of weak solutions satisfying,
\begin{equation}\label{assumption uniqueness}
q_{f}:=\int_{\RR^2}|\nabla_v\log F|^2f \,\ud v \in L^\infty_{\mathrm{loc}}\bigl(\RR_+;L\log L(\TT^2)\bigr) .
\end{equation}
\item Assume that $ f_0=F+\sqrt{F}\,g_0 \geqslant 0$, where $(g_0,u_0)$ is the initial datum for \eqref{VFPNS-perturbe}, satisfying for $s > 0$ and $s' :=\max\{0,s-1\}$
$$
(g_0,u_0) \in L^2_v H^{s'}_x \times H^s_\sigma .
$$
Then system~\eqref{VFPNS} admits a unique global strong solution $(f,u)$ with $f=F+\sqrt{F}\,g\geqslant 0$, such that
$$
g\in C\bigl(\RR_+;L^2_vH^{s'}_x\bigr), \qquad K(g) \in L^2_{\mathrm{loc}}\bigl(\RR_+;L^2_vH^{s'}_x\bigr), \qquad u \in C\bigl(\RR_+;H^s_\sigma\bigr) \cap L^2_{\mathrm{loc}}\bigl(\RR_+;H^{s+1}_\sigma\bigr) .
$$
Moreover, for every $T>0$, there exists $C_{T,s}>0$ such that
\begin{equation}\label{estimate solutions 2d}
\begin{aligned}
&\sup_{t\in[0,T]} \left( \|u(t)\|_{H^s_x}^2 +\|g(t)\|_{L^2_vH^{s'}_x}^2 \right) \\
& \qquad +\int_0^T \left( \bigl\|K(g)(t)\bigr\|_{L^2_vH^{s'}_x}^2 +\bigl\|\nabla_v g(t)\bigr\|_{L^2_vH^{s'}_x}^2 +\bigl\|(\nabla_v\log F)g(t)\bigr\|_{L^2_vH^{s'}_x}^2 \right) \ud t \leqslant C_{T,s}.
\end{aligned}
\end{equation}
\end{enumerate}
\end{theorem}

\begin{remark}
The decomposition ``$f=F+\sqrt{F}\,g$'' is convenient for describing the strong solutions. No smallness assumption is imposed on $g$. Since $F$ depends only on $v$ and belongs to $L^1(\RR^2)$, this formulation avoids introducing weighted Sobolev spaces explicitly. More precisely, for every $s'\geqslant0$,
$$
g\in L^2_vH^{s'}_x \quad \Longleftrightarrow \quad f \in L^2\bigl(\RR^2;H^{s'}(\TT^2);F^{-1}\,\ud x\ud v\bigr) .
$$
\end{remark}

\begin{remark}
The dependence on $T$ of the constant $C_{T,s}$ in \eqref{estimate solutions 2d} is explicit in \eqref{eq:2d-double-exponential-bound} when $s \in (0,2)$; for $s\geqslant2$, it is determined by the propagation argument in the proof of Lemma~\ref{lem:2d-tame-propagation}.
\end{remark}
 
\begin{remark} 
Global smooth well-posedness for large two-dimensional data on $\RR^2$ is established in \cite{Chae-Kang}. On $\TT^2$, Theorem~\ref{theorem 2d} gives global strong well-posedness for
$$
u_0\in H^s_x,\qquad g_0\in L^2_vH^{\max\{0,s-1\}}_x,\qquad s>0,
$$
without assuming initial velocity derivatives or smallness of the data. In the Maxwellian case, this lowers the spatial regularity within the weighted perturbation class $f_0=\mu+\sqrt\mu\,g_0$. The theorem also applies to general equilibria, without the macroscopic coercivity condition~\eqref{assumption MC}.
\end{remark}

\begin{remark}

\item $\bullet$ Theorem~\ref{theorem 2d} applies to general equilibria, without the macroscopic coercivity condition~\eqref{assumption MC} or the invariant constraints~\eqref{strong zero invariants}.

\noindent $\bullet$ Global strong solutions on $\RR^2$ are constructed in~\cite[Theorem~2]{Chae-Kang} for nonnegative initial data $f_0\in L^1\cap L^\infty$ with finite absolute entropy and second moments in position and velocity. Besides $u_0\in L^2_\sigma(\RR^2)$, the assumptions include
$$
\begin{gathered}
\na_xu_0\in L^q(\RR^2), \qquad \la v\ra^k f_0,\;\la v\ra^k\na_xf_0 \in L^q\bigl(\RR^2\times\RR^2\bigr),\\
\text{with}\qquad  2<q<\infty ,\qquad k>3-\frac2q.
\end{gathered}
$$
On $\TT^2$, Theorem~\ref{theorem 2d} gives global strong well-posedness for
$$
u_0\in H^s_x,\qquad g_0\in L^2_vH^{\max\{0,s-1\}}_x,\qquad s>0,
$$
without assuming initial velocity derivatives or smallness of the data. In the Maxwellian case, this lowers the spatial regularity and allows unbounded initial kinetic densities within the weighted perturbation class $f_0=\mu+\sqrt\mu\,g_0$. 
\end{remark}

\begin{remark} {\bf (Weak uniqueness in the two-dimensional case)} \label{remark weak uniqueness}

\noindent $\bullet$ For the classical Maxwellian system on $\TT^2$, uniqueness is established in \cite[Theorem~4.1]{Flandoli-Leocata-Ricci-2021} for bounded kinetic densities and bounded fluid velocities, assuming a finite initial velocity moment of order $4+\eta$ for some $\eta>0$. Our criterion allows unbounded kinetic densities and uses the fluid energy regularity. A detailed comparison is given in Section~\ref{Maxwellian equilibrium case}.

\noindent $\bullet$ Within the density class specified in Theorem~\ref{theorem 2d}, the additional condition is
$$
q_f:=\int_{\RR^2}|\na_v\log F|^2f\,\ud v \in L^\infty\bigl(0,T;L\log L(\TT^2)\bigr).
$$
For equilibria with bounded logarithmic gradient, including the polynomial profiles considered here, the estimate
$$
q_f\leqslant\|\na_v\log F\|_{L^\infty_v}^2\rho
$$
and the propagated spatial $L^p$ bound on $\rho$, with $p>1$, give this condition directly from the existence estimates; see Remark~\ref{remark: condition q_f}. In the Maxwellian case, $q_f$ is the local kinetic energy density, and a sufficient initial-data condition ensuring the required logarithmic integrability is given in Corollary~\ref{cor:Maxwellian-2d}.
\end{remark}

\begin{remark}
Weak uniqueness for the Vlasov--Navier--Stokes system without velocity diffusion is established on $\TT^2$ and $\RR^2$ in~\cite{HanKwan-Miot-Moussa-Moyano-2d}. We compare this result with our criterion for the diffusive system in Section~\ref{Maxwellian equilibrium case}.
\end{remark}


\paragraph{Idea of the two-dimensional strong proof.}
Starting from the local theory, we show that the strong norms remain bounded on every finite time interval for arbitrary initial data. The nonlinear terms can no longer be absorbed by smallness, but the entropy--energy inequality still controls the fluid $L^2$ norm and the time integral of $\|\na_xu\|_{L^2}^2$. For $0<s<2$, the main difficulty is the spatial $L^\infty$ norm in the kinetic coupling. The Brezis--Gallou\"et inequality bounds this norm with only logarithmic dependence on the higher fluid norm. A logarithmic Young inequality then allows us to absorb the terms involving higher derivatives into the dissipation. The remaining coefficients are controlled by the initial entropy--energy $\mathcal E(f_0,u_0)$, which is finite for $(g_0,u_0)\in L^2_{x,v}\times L^2_x$, and by the fluid dissipation $\|\na_xu(t)\|_{L^2_x}^2$, which is integrable in time. This gives the explicit bound~\eqref{eq:2d-double-exponential-bound} and yields global continuation at these regularity levels.
For $s\geqslant2$, we propagate regularity from a lower level already controlled. The product estimates of Lemma~\ref{lem:2d-tame-propagation} separate the highest derivatives from coefficients bounded at lower regularity. Repeating this argument gives global continuation at every higher order. On finite time intervals, the basic entropy--energy $\mathcal E(f_0,u_0)$ also controls the fluid mean, so this proof requires neither smallness nor condition~\eqref{assumption MC}.

\paragraph{Idea of the weak uniqueness proof.}
Neither the kinetic densities nor the fluid velocities are assumed to be bounded. Consequently, a direct difference estimate does not produce a Gr\"onwall type estimate from pointwise bounds on the solutions. We compare the fluid components in $L^2$ and the kinetic components through the nonnegative entropy functional $\mathcal G(f_1,f_2)$ defined in~\eqref{eq:def-entropy-semimetric}. It satisfies
$$
\int_{\TT^2\times\RR^2} |\sqrt{f_1}-\sqrt{f_2}|^2\,\ud x\ud v \lesssim \mathcal G(f_1,f_2) \lesssim \int_{\TT^2\times\RR^2}(f_1+f_2)\,\ud x\ud v.
$$
Thus $\mathcal G$ controls the Hellinger distance and is itself bounded by the conserved masses. Writing $w=u_2-u_1$, the equilibrium-force contribution satisfies
$$
\left| \int_{\TT^2\times\RR^2} (\na_v\log F)\cdot w(f_1-f_2)\,\ud x\ud v \right| \lesssim \mathcal G(f_1,f_2)^{1/2} \left( \int_{\TT^2}|w|^2(q_{f_1}+q_{f_2})\,\ud x \right)^{1/2}.
$$
This explains the logarithmic integrability assumption on $q_{f_i}$. The bound $q_{f_i}\in L^\infty_tL\log L$, together with the Trudinger--Moser inequality, control the weighted quadratic factor by the $H^1$ norm of $w$. Young's inequality absorbs the gradient contribution into the fluid dissipation. The remaining coupling terms require weighted quartic estimates. Lemma~\ref{lem:rho-u4-2d}, another consequence of Trudinger--Moser, controls these terms using the propagated spatial $L^p$ bounds on $\rho_i$. The resulting coefficients are integrable in time, which allows us to apply Gr\"onwall's lemma.

We first derive the comparison estimate for smooth solutions and then justify it for every weak solution under consideration. In dimension two, the entropy--energy inequality and Trudinger--Moser give the drift and Fisher-information bounds needed to justify the chain rule in Proposition~\ref{prop:finite-action-chain-rule}. Applying this chain rule to truncated powers and velocity weights justifies moment propagation for every weak solution with the prescribed initial data. Both densities therefore satisfy the required spatial $L^p$ bounds, independently of how the solutions were constructed.

The same chain rule, applied to truncated entropy functions for $f_1$, $f_2$, and their average, gives the kinetic comparison inequality. The density bounds also place the fluid force in $L^2_tH^{-1}_x$, which justifies testing the fluid difference equation with $w$. Finally, weak continuity and the entropy--energy inequality, together with Lemma~\ref{lem:strong-L1-from-relative-entropy}, give strong convergence to the common initial data in $L^1$ for the kinetic densities and in $L^2$ for the fluid velocities. Both comparison terms therefore vanish at the initial time, and Gr\"onwall's lemma yields uniqueness.

\paragraph{Organization of the paper.}
The paper is organized as follows. Section~\ref{Section global weak sol} proves global existence of weak solutions in every dimension $d\geqslant2$. Section~\ref{sec:weak-relaxation} establishes convergence of the constructed weak solutions to the equilibrium family and gives conditions for convergence to a single equilibrium. Section~\ref{section:strong-solutions} develops the local strong theory, followed by the coupled coercivity estimates, global continuation for small data, and uniqueness and continuous dependence. Section~\ref{section:two-dimensional-case} establishes global strong well-posedness for arbitrary two-dimensional data and proves weak uniqueness under the stated logarithmic integrability condition. Section~\ref{Maxwellian equilibrium case} gives the consequences for the classical Maxwellian and compares them with earlier results. Finally, Appendix~\ref{Section tools} collects consequences of the equilibrium assumptions, the Sobolev and logarithmic inequalities, the lemma identifying weak limits of products, and the abstract parabolic existence theorem used in the proofs.

 
\section{Existence of global weak solutions for the VFP--NS system} \label{Section global weak sol}

The aim of this section is to prove Theorem~\ref{global weak solutions}. Our strategy is related to that of~\cite{Me-Va--GWS,Chae-Kang}, but its implementation requires several new ingredients, since we work with a general equilibrium $F$, without relying on an explicit formula, and under weaker integrability assumptions on $f_0$. The approximation of the coupled system is indexed by a single
parameter and follows the three steps outlined in the
{\hypersetup{linkcolor=black}%
\hyperref[par:weak-existence-proof]{proof strategy
in the Introduction}}. 

Before carrying out this construction, we establish the a priori estimates for the coupled system in Subsection~\ref{Subsection a priori estimates}. We then develop the linear VFP theory for a prescribed bounded vector field, including stability with respect to that field, in Subsection~\ref{Section: VFP}. These results are used in Subsection~\ref{Section:approx-VFPNS} to construct the coupled approximation through a fixed-point argument. Finally, Subsection~\ref{Section:weak-limit} establishes compactness and passes to the limit, completing the proof of Theorem~\ref{global weak solutions}.

\subsection{A priori estimates}\label{Subsection a priori estimates}

We establish the a priori estimates for $f$, $u$, and $\rho$ that will be used in the compactness argument. The calculations are first performed for sufficiently regular solutions. The kinetic tests are justified by the regularization and truncation arguments of Subsection~\ref{Section: VFP}; the entropy--energy inequality for the approximate coupled system is obtained at the fixed point in Subsection~\ref{Section:approx-VFPNS}.

\paragraph{Conservation and dissipation laws.}
As discussed in the Introduction, the conservation and dissipation properties of~\eqref{VFPNS} reflect the structure of the coupling and provide the basic global bounds. Here we present the calculations for smooth solutions with sufficient decay in velocity, so that integration by parts is justified and the cancellations between the kinetic and fluid coupling terms are explicit.

For the weak solutions constructed below, mass conservation and an entropy--energy--dissipation inequality will be justified using velocity cutoffs and convex approximations. The mass argument is given in Lemma~\ref{lem:L1-linear-VFP}, while the entropy and Fisher-information estimates are established through truncated logarithmic tests in Proposition~\ref{prop: uniform bounds}. At the coupled level, the inequality will first be obtained for an approximation preserving these cancellations, as in Proposition~\ref{prop: solutions of VFPNS reg}, and then recovered for the limiting solution by lower semicontinuity.

\begin{proposition}
Let $(f,u)$ be a sufficiently smooth solution to \eqref{VFPNS}. Then the mass and total momentum conservation laws \eqref{conservation mass} and \eqref{conservation moment}, together with the entropy--energy identity \eqref{energy-entropy-dissipation}, hold.
\end{proposition}
\bp $\bullet$ The conservation of mass follows by integrating the VFP equation over the phase space $\TT^d\times\RR^d$. \smallskip

\noindent $\bullet$ Next, integrating the Navier--Stokes equation over $\TT^d$, testing the VFP equation against $v$, and adding the resulting identities yields \eqref{conservation moment}. Here we use periodicity, the incompressibility condition $\na_x\cdot u=0$, and the identity
$$
\int_{\RR^d} v\,\na_v\cdot\bigl[(u+\na_v\log F)f-\na_v f\bigr]\,\ud v = -\int_{\RR^d}(u+\na_v\log F)f\,\ud v,
$$
which follows by integration by parts in $v$, together with $\int_{\RR^d}\na_v f\,\ud v=0$. \smallskip

\noindent $\bullet$ To derive the entropy--energy identity \eqref{energy-entropy-dissipation}, we multiply the VFP equation by $\log(f/F)$ and integrate over $\TT^d\times\RR^d$. Using the identity
$$
(u+\na_v\log F)f-\na_vf = \left(u-\na_v\log\left(\frac fF\right)\right)f
$$
and integrating by parts in $x$ and $v$, we obtain$$
\frac{\ud}{\ud t} \int_{\TT^d\times\RR^d} \left[f\log\left(\frac fF\right)-f+F\right]\,\ud v\ud x = \int_{\TT^d\times\RR^d} \left(u-\na_v\log\left(\frac fF\right)\right) \cdot\na_v\log\left(\frac fF\right) f\,\ud v\ud x.
$$
On the other hand, multiplying the Navier--Stokes equation by $u$ and integrating over $\TT^d$ gives
\begin{align*}
\frac12\frac{\ud}{\ud t}\int_{\TT^d}|u|^2\,\ud x +\int_{\TT^d}|\na_xu|^2\,\ud x &= -\int_{\TT^d\times\RR^d} u\cdot\left(u-\na_v\log\left(\frac fF\right)\right) f\,\ud v\ud x.
\end{align*}
Here we have used
$$
\int_{\TT^d\times\RR^d}u\cdot\na_vf\,\ud v\ud x=0,
$$
since $u=u(t,x)$ is independent of $v$. Adding the two identities yields
\begin{equation}\label{entropy-energy-dissipation-proof}
\frac{\ud}{\ud t}\mathcal E(f,u) +\int_{\TT^d}|\na_xu|^2\,\ud x +\int_{\TT^d\times\RR^d} \left|u-\na_v\log\left(\frac fF\right)\right|^2 f\,\ud v\ud x =0.
\end{equation}
This is precisely \eqref{energy-entropy-dissipation}. 
\ep

These identities immediately yield the following bounds.

\begin{corollary}\label{corollary conservation laws}
Let $(f,u)$ be a smooth solution to \eqref{VFPNS} associated with initial data satisfying \eqref{initial data}. Then the following properties hold:
\begin{enumerate}
\item $f$ is bounded in $L^\infty(\RR_+;L^1(\TT^d\times\RR^d))$.
\item $u$ is bounded in $L^\infty(\RR_+;L^2(\TT^d)) \cap L^2(\RR_+;\dot{H}^1(\TT^d))$ and in $L^2(0,T;H^1(\TT^d))$ for every $T>0$.
\item $\left(u - \na_v \log\left(f/F\right)\right) \sqrt{f}$ is bounded in $L^2(\RR_+\times\TT^d\times\RR^d)$.
\end{enumerate}
\end{corollary}

\noindent \bp \textbf{1.} By the conservation of mass,
$$
\int_{\TT^d\times\RR^d}f(t)\,\ud x \ud v = \int_{\TT^d\times\RR^d}f_0\,\ud x \ud v ,
$$
we directly obtain
$$
f\in L^\infty\bigl(\RR_+;L^1(\TT^d\times\RR^d)\bigr).
$$

\noindent \textbf{2.} Integrating the entropy--energy dissipation identity \eqref{entropy-energy-dissipation-proof} over the interval $[0,t]$ gives 
$$
\|u(t)\|_{L^2(\TT^d)}^2 + 2\int_0^t \bigl\|\nabla_x u(\tau)\bigr\|_{L^2(\TT^d)}^2\,\ud \tau \leqslant 2\,\mathcal E(f_0,u_0).
$$
Since $t>0$ is arbitrary, the conclusion follows. \medskip

\noindent \textbf{3.} The quantity
$$
\left( u-\nabla_v\log\left(\tfrac fF\right) \right)\sqrt f
$$
corresponds to the kinetic part of the entropy dissipation \eqref{def D}. Hence, integrating \eqref{entropy-energy-dissipation-proof} over $(0,t)$ for arbitrary $t>0$,  we obtain
$$
\int_0^t \int_{\TT^d\times\RR^d} \left| u-\nabla_v\log\left(\tfrac fF\right) \right|^2 f \, \ud x \ud v \ud \tau \leqslant \mathcal E(f_0,u_0), \qquad \forall t \geqslant  0.
$$
This completes the proof. \ep

\begin{proposition}\label{prop: a priori estimates}
Assume that $F$ satisfies Assumptions~\ref{A1}--\ref{A2}. Let $(f, u)$ be a smooth solution of \eqref{VFPNS} with initial data satisfying \eqref{initial data}. Then the following assertions hold:
  \begin{enumerate}
	 \item $f \, \bigl|\log (\tfrac{f}{F})\bigr|$ is bounded in $L^\infty(\RR_+;L^1(\TT^d\times\RR^d))$, and for every $t \geqslant 0$,
$$ \int_{\TT^d\times\RR^d} f(t) \, \left|\log \left(\tfrac{f(t)}{F}\right)\right| \ud x \ud v  \leqslant \mathcal E(f_0,u_0)+\int_{\TT^d\times\RR^d}(f_0-F)\,\ud x \ud v+2\ue^{-1} \int_{\TT^d\times\RR^d}  F \, \ud x \ud v .   $$
	\item In addition, since the equilibrium $F$ satisfies Property~\ref{A4}, then $f\bigl(|\log f|+|\log F|\bigr)$ is bounded in $L^\infty_{\mathrm{loc}}(\RR_+;L^1(\TT^d\times\RR^d))$. More precisely, for every $t \geqslant 0$,
$$ \int_{\TT^d\times\RR^d}  |\log F| \, f(t) \, \ud x \ud v  \leqslant \ue^{Ct} \left(\int_{\TT^d\times\RR^d} |\log F| \, f_0 \, \ud x \ud v + t\|f_0\|_{L^1}+\mathcal E(f_0,u_0) \right) , $$
where the constant $C>0$ depends only on the implicit constant in Property~\ref{A4}.
  \end{enumerate}
 \end{proposition}

\begin{remark} 
 The estimates in the above proposition are classical in the Maxwellian setting and can be found, for instance, in \cite{GJV-2d,GJV-RN}. We nevertheless provide a proof, since several modifications are required in the present framework. Indeed, the equilibrium $F$ is not explicit and may even exhibit slow decay at infinity, which makes, for instance, the argument used in \cite{GJV-2d} for the proof of the second point invalid. For example, one cannot estimate $f\log f$ directly. Instead, one must first derive estimates on $f\log(f/F)$ and $f\,|\log(f/F)|$ before recovering the desired control on $f\log f$.
\end{remark}

 \noindent \bp \textbf{1.} Using the inequality 
\begin{equation}\label{ineq: s log s}
	 -s \log s \leqslant 1/\ue , \qquad s>0,
\end{equation}
with $s=f_0/F$ together with the triangular inequality, we obtain
 $$ - \ue^{-1} \int_{\TT^d\times\RR^d} F \, \ud x \ud v \leqslant \int_{\TT^d\times\RR^d} f_0 \, \log \left(\tfrac{f_0}{F}\right) \ud x \ud v = \mathcal E(f_0,u_0)-\frac12\|u_0\|_{L^2}^2 + \int_{\TT^d\times\RR^d} \bigl[f_0-F\bigr]\, \ud x \ud v < \infty .
 $$
 Hence, by the entropy--energy dissipation inequality \eqref{entropy-energy-dissipation} together with the mass \mbox{conservation \eqref{conservation mass},} we obtain
 $$
 \int_{\TT^d\times\RR^d} f(t) \log \left(\tfrac{f(t)}{F}\right) \ud x \ud v \leqslant \mathcal E(f_0,u_0) + \int_{\TT^d\times\RR^d} \bigl[f_0-F\bigr]\, \ud x \ud v, \qquad \forall t\geqslant 0. 
 $$
 Using once again inequality \eqref{ineq: s log s}  together with the identity
\begin{equation}\label{identity: s|log s|}
	s|\log s| =s\log s-2(s\log s)\mathbf{1}_{\{0<s\leqslant1\}},
\end{equation}
we deduce that
$$
s|\log s|\leqslant s\log s+2\ue^{-1}, \qquad s>0.
$$
Applying this inequality with $s=f/F$ and multiplying by $F>0$, we obtain
$$
f\left|\log\left(\tfrac{f}{F}\right)\right| \leqslant f\log\left(\tfrac{f}{F}\right)+2\ue^{-1} F.
$$
Integrating over $\TT^d\times\RR^d$ and using the fact that $F$  belongs to $L^1(\TT^d\times \RR^d)$, we infer that
\begin{align*}
\int_{\TT^d\times\RR^d} f\left|\log\left(\tfrac{f}{F}\right)\right| \,\ud x \ud v &\leqslant \int_{\TT^d\times\RR^d} f\log\left(\tfrac{f}{F}\right) \,\ud x \ud v +2\ue^{-1} \int_{\TT^d\times\RR^d} F\,\ud x \ud v \\
&\leqslant \mathcal E(f_0,u_0) + \int_{\TT^d\times\RR^d} f_0 \,\ud x \ud v +(2\ue^{-1}-1) \int_{\TT^d\times\RR^d} F\,\ud x \ud v, \qquad \forall\, t\geqslant 0.
\end{align*}
\textbf{2.} Integrating the first equation in \eqref{VFPNS} against $|\log F|$ and performing an integration by parts with respect to $v$, we obtain
$$ \frac{\ud}{\ud t} \int_{\TT^d\times\RR^d} |\log F| \, f \, \ud x \ud v - \int_{\TT^d\times\RR^d} \na_v |\log F| \cdot [u-\na_v \log (f/F)] \, f \, \ud x \ud v = 0 .$$
This calculation is first performed with a smooth bounded approximation of $|\log F|$ and a compactly supported velocity cutoff. Property~\ref{A4}, the mass bound, and monotone convergence justify the removal of both regularizations. Now, using the Cauchy--Schwarz and Young inequalities, together with the estimate
$$|\na_v |\log F|| \leqslant |\na_v \log F| \lesssim \sqrt{1+|\log F|} ,$$
which follows from Property~\ref{A4}, we infer that
$$ \frac{\ud}{\ud t} \int_{\TT^d\times\RR^d} |\log F| f \, \ud x \ud v  \lesssim \int_{\TT^d\times\RR^d} (1+|\log F|) f \, \ud x \ud v + \int_{\TT^d\times\RR^d} \bigl|u-\na_v \log (f/F)\bigr|^2 f \, \ud x \ud v .$$
An application of Gr\"onwall's lemma yields for every $T>0$,
\begin{align*} 
\int |\log F|\, f(t) \, \ud x \ud v  \leqslant \ue^{C t} \left(\int |\log F| \, f_0 \, \ud x \ud v +\|f_0\|_{L^1}+ \int_0^t \!\!\int |u-\na_v \log (f/F)|^2 f \, \ud x \ud v \ud t\right).
\end{align*}
Then, we use the energy-entropy inequality. Next, we write
$$ f \, |\log f| \leqslant f \, \bigl|\log \left(f/F\right)\bigr| + f\, |\log F|\,, $$
which implies that  $f|\log f|$ is bounded in $L^\infty_{\mathrm{loc}}(\RR_+;L^1(\TT^d\times\RR^d))$.
 \ep

 The entropy inequality established in Proposition~\ref{prop: a priori estimates} yields several useful integrability properties that will play a key role in the compactness analysis. In particular, it provides uniform control of the density, a weighted velocity moment, and the associated dissipation quantities. More precisely, we have the following result. \bigskip

\begin{corollary}\label{corollaire estimation}
Assume that $F$ satisfies Assumptions~\ref{A1}--\ref{A2}, and let $(f,u)$ be as in Proposition~\ref{prop: a priori estimates}. Then the following assertions hold.
\begin{enumerate}
	\item The function $\rho (1+|\log \rho|)$ is bounded in $L^\infty(\RR_+; L^1(\TT^d))$, where $\rho(x)=\int_{\RR^d}f(x,v) \ud v$. Moreover,
	    $$ \sup_{t \geqslant 0}\int_{\TT^d} \rho (1+|\log \rho|) \, \ud x \leqslant \|f_0\|_{L^1}+\mathcal E(f_0,u_0)+\int_{\TT^d\times\RR^d}(f_0-F)\,\ud x \ud v+2 \ue^{-1}|\TT^d| . $$
	\item The partial integral $\int_{\RR^d} (u+\na_v\log F) f \,\ud v$ is bounded in $L^2(\RR_+;L^1(\TT^d))$, and one has
    $$ \int_0^\infty \left(\int_{\TT^d} \left|\int_{\RR^d} (u+\na_v\log F) f \,\ud v\right| \ud x \right)^2 \ud t \leqslant \|f_0\|_{L^1(\TT^d\times\RR^d)} \mathcal{E} (f_0,u_0) .$$
	\item We have the weighted estimate
	$$
	\int_0^T\!\!\int_{\TT^d\times\RR^d} 	\Big(|u+\nabla_v\log F|^2 f + |\na_v\log f|^2 f +|\na_v\log F|^2f +|u|^2 f \Big)
	\,\ud x \ud v\ud t \leqslant C_T ,
	$$
where $C_T>0$ depends only on $T$, the initial data $(f_0,u_0)$, and the equilibrium $F$.
\end{enumerate}
\end{corollary}
\noindent \bp  For the Maxwellian equilibrium, the first two statements were proved in \cite[Lemma 3.2]{GJV-2d}. We now treat the general case.\medskip

\noindent {\bf 1.} By Corollary~\ref{corollary conservation laws}\,--1, the density $\rho$ is bounded in $L^\infty(\RR_+; L^1(\TT^d))$. The estimate on $\rho \log \rho$ follows from Jensen's inequality applied with  the convex function $\phi:s \mapsto s \log s$ and the probability measure $F\,\ud v$. Indeed,
$$ \rho \log \rho = \phi\left(\int_{\RR^d}\frac{f}{F}F \, \ud v \right)  \leqslant \int_{\RR^d} \phi\left(\frac{f}{F}\right)  F \,\ud v = \int_{\RR^d} f \log\left(f/F\right)  \ud v . $$
Hence, $\int \rho \log \rho \, \ud x$ is bounded from above using Proposition~\ref{prop: a priori estimates}\,--1.
Using identity \eqref{identity: s|log s|}, we write
$$ \int_{\TT^d} \rho |\log \rho| \, \ud x = \int_{\TT^d} \rho \log \rho \, \ud x - 2 \int_{\TT^d} (\rho \log \rho) \mathbf{1}_{\{\rho \leqslant 1\}}\, \ud x \leqslant \int_{\TT^d} \rho \log \rho \, \ud x +2\ue^{-1} \int_{\TT^d}  \mathbf{1}_{\{\rho \leqslant 1\}}\, \ud x.$$
It suffices to combine this inequality with the estimate on $\rho\log\rho$ established above.\medskip

\noindent {\bf 2.} Since $u$ does not depend on $v$, we write
$$
	\int_{\RR^d} (u+\na_v\log F) f \, \ud v = \int_{\RR^d} \bigl[(u+\na_v\log F) f - \na_v f\bigr] \ud v = \int_{\RR^d} \bigl( u - \na_v \log (f/F) \bigr) f \, \ud v .
$$
The conclusion then follows by applying the Cauchy--Schwarz inequality and using the first and last items of Corollary~\ref{corollary conservation laws}. \medskip

\noindent {\bf 3.} Using the identity $\na_v f = 2 \sqrt{f}\, \na_v \sqrt{f}$, we write
\begin{align*}
	\int_{\RR^d} \left|u+\na_v\log F \right|^2 f \, \ud v &= \int_{\RR^d} \left(u+\na_v\log F \right) \sqrt{f} \cdot \left( (u+\na_v\log F)\sqrt{f} - 2 \na_v \sqrt{f} \right) \, \ud v \\
	& \ \ + \int_{\RR^d} \left(u+\na_v\log F \right) \cdot \na_v f \, \ud v .
\end{align*}
Then, by the Cauchy--Schwarz and Young inequalities, and since $\na_v \cdot u = 0$, we obtain
\begin{equation}\label{eq:force-from-dissipation}
 \int_{\RR^d} \left|u+\na_v\log F \right|^2 f \, \ud v \leqslant 2 \int_{\RR^d} \left|(u+\na_v\log F)\sqrt{f} -2\na_v \sqrt{f} \right|^2 \ud v + 2 \left\|\Delta_v \log F \right\|_{L^\infty} \int_{\RR^d} f \, \ud v  .	
\end{equation}
The two terms on the right-hand side belong to $L^1((0,T)\times \TT^d)$ for every $T>0$, by mass conservation and the entropy dissipation, using the identity
$$  \left|(u+\na_v\log F)\sqrt{f} -2\na_v \sqrt{f} \right|^2  =  \bigl|u -\na_v \log \left(f/F\right) \bigr|^2 f \, ,$$
together with item~3 of Corollary~\ref{corollary conservation laws}. For the Fisher information $\int f |\na_v \log f|^2 \ud x \ud v$, one has
$$\int_{\RR^d} f |\na_v \log f|^2 \ud v  \leqslant 2 \int_{\RR^d} \left|u+\na_v\log F \right|^2 f \, \ud v + 2 \int_{\RR^d} \bigl|u -\na_v \log \left(f/F\right) \bigr|^2 f \, \ud v.$$
Finally, by Property~\ref{A4}, we obtain
\begin{equation}\label{int |na_v log F|^2 f lesssim int (1+|log F|) f}
	\int_{\TT^d\times\RR^d} |\nabla_v \log F|^2 f \,\ud x \ud v \lesssim \int_{\TT^d\times\RR^d} (1+|\log F|) f \, \ud x \ud v .
\end{equation}
It follows from item~2 of Proposition~\ref{prop: a priori estimates} that $|\nabla_v \log F|^2 f \in L^1\bigl((0,T)\times \TT^d\times\RR^d\bigr)$ for every $T>0$. The triangle inequality then gives $|u|^2 f \in L^1\bigl((0,T)\times \TT^d\times\RR^d\bigr)$.
\ep

\begin{remark}{\bf (A two-dimensional estimate for the coupling terms)} \label{rem:2d-independent-coupling-estimates}
In dimension two, the integrability of $|u|^2f$ and $|\na_v\log F|^2f$ in the third assertion of Corollary~\ref{corollaire estimation} admits an alternative proof that does not use Property~\ref{A4}. Indeed, the first assertion of that corollary gives
\begin{equation}\label{eq:2d-rho-LlogL-energy}
\sup_{t\in[0,T]} \int_{\TT^2}\rho(t,x)\bigl|\log\rho(t,x)\bigr| \,\ud x<\infty.
\end{equation} 
The Trudinger--Moser inequality yields, for every nonnegative $\rho\in L\log L(\TT^2)$ and every $z\in H^1(\TT^2)$, 
\begin{equation}\label{eq:2d-rho-z2-Trudinger}
\int_{\TT^2}\rho|z|^2\,\ud x \leqslant C\left( 1+\|\rho\|_{L^1}+  \int_{\{\rho\geqslant1\}} \rho \log \rho\,\ud x \right)  \left( \|z\|_{L^2}^2+\|\na z\|_{L^2}^2 \right).
\end{equation}
This estimate follows by the same decomposition as in the proof of Lemma~\ref{lem:rho-u4-2d}, with $\rho|z|^2$ and $\rho\log \rho$ in place of $\rho|z|^4$ and $\rho\log^2\rho$, respectively.
Applying this inequality with $z=u(t)$ and using \eqref{eq:2d-rho-LlogL-energy}, we obtain
$$
\int_0^T\!\!\int_{\TT^2\times\RR^2}|u|^2f\,\ud x \ud v\ud t = \int_0^T\!\!\int_{\TT^2}\rho|u|^2\,\ud x\ud t \leqslant C_T\int_0^T \left( \|u\|_{L^2}^2+\|\na u\|_{L^2}^2 \right) \ud t <\infty.
$$
Integrating~\eqref{eq:force-from-dissipation} in $x$ and time gives a bound on
$$
\int_0^T\!\!\int_{\TT^2\times\RR^2} |u+\na_v\log F|^2f\,\ud x\ud v\ud t,
$$
by the entropy--energy inequality, mass conservation, and Assumption~\ref{A2}. Finally,
$$
|\na_v\log F|^2 \leqslant 2|u+\na_v\log F|^2+2|u|^2.
$$
Combining this inequality with the preceding bounds, we conclude that
$$
|u|^2f,\; |\na_v\log F|^2f \in L^1\bigl((0,T)\times\TT^2\times\RR^2\bigr).
$$
Thus, in dimension two, the integrability of these two coupling terms follows independently of the compatibility Property~\ref{A4}.
\end{remark}

The next lemma shows that the $L^p$-integrability of the kinetic density is propagated by the flow. Due to the drift $\nabla_v \log F$, the $L^p$-norm is not exactly conserved, but satisfies an exponential growth in time.

\begin{lemma}[Propagation of $L^p$ norms]\label{propagation L^p norm}
Let $p \in [1,\infty]$. Suppose that $f_0 \in L^p(\TT^d\times\RR^d)$ and that $\Delta_v \log F \in L^\infty(\RR^d)$. Let $f$ be a smooth solution to
\eqref{VFPNS}. Then
\begin{equation}
\|f(t)\|_{L^p} \leqslant \ue^{\|\Delta_v \log F\|_{L^\infty} t/p'} \|f_0\|_{L^p}, \qquad \forall t \geqslant 0 ,
\end{equation}
where $1/p + 1/p' = 1$; when $p=1$, the exponential factor is understood
to be one.
\end{lemma}
\noindent \bp Let $p \in [1,\infty)$. For a smooth solution $f$, multiplying the first equation of \eqref{VFPNS} by $p f^{p-1}$ and  integrating by parts in $v$ over $\TT^d\times\RR^d$ gives
$$
\frac{\ud}{\ud t}
\int_{\TT^d\times\RR^d} f^p \, \ud x \ud v + (p-1) \int_{\TT^d\times\RR^d} (\Delta_v \log F) \, f^p \, \ud x \ud v + 4\frac{(p-1)}{p} \int_{\TT^d\times\RR^d} \left|\na_v f^{p/2}\right|^2 \, \ud x \ud v = 0\,,
$$
where the transport term vanishes by periodicity in $x$, while the drift term vanishes by integration by parts in $v$, since $u$ is independent of $v$:
$$
\int_{\TT^d\times\RR^d} v\cdot\nabla_x f\,f^{p-1}\,\ud x\ud v=0, \qquad \int_{\TT^d\times\RR^d} u\cdot\nabla_v f\,f^{p-1}\,\ud x\ud v=0.
$$
Using the bound
$$
\left| \int (\Delta_v \log F) f^p \, \ud x \ud v \right| \leqslant \|\Delta_v \log F\|_{L^\infty} \int f^p \, \ud x \ud v ,
$$
we obtain
$$
\frac{\ud}{\ud t} \int f^p \, \ud x \ud v \leqslant (p-1)\|\Delta_v \log F\|_{L^\infty} \int f^p \, \ud x \ud v .
$$
Gr\"onwall's inequality then yields
$$
\|f(t)\|_{L^p} \leqslant \ue^{\|\Delta_v \log F\|_{L^\infty} t/p'} \|f_0\|_{L^p}.
$$
The case $p=\infty$ follows by letting $p\to\infty$ in the preceding estimate. \ep

The previous lemma ensures the propagation of the unweighted $L^p$-norms of the kinetic density. For the analysis of the macroscopic quantities, however, it is crucial to control the behavior of $f$ at large velocities. We therefore propagate weighted $L^p$-moments together with the corresponding dissipation in velocity. As a consequence, one obtains improved integrability properties of the spatial density $\rho$, which play an essential role in the compactness arguments developed later.

\begin{lemma}[Propagation of moments in $L^p$]\label{propagation moments}
Let $p>1$ and $r\in[0,2]$. Set
\begin{equation}\label{definition p_r}
p_r:= \begin{cases}
2p-1, & \mbox{if } \ 0\leqslant r\leqslant1,\\[1mm]
\dfrac{2p-r}{2-r}, & \mbox{if } \ 1<r<2,\\[2mm]
\infty, & \mbox{if } \ r=2.
\end{cases}
\end{equation}
Assume that $F$ satisfies Assumptions~\ref{A1}--\ref{A2}, that $(f,u)$ is a sufficiently smooth solution, and that
\begin{equation}\label{assumption f_0 moment}
\mathcal E(f_0,u_0) < \infty , \qquad	f_0 \in L^1(\TT^d \times \RR^d) \cap L^{p_r}(\TT^d \times \RR^d)  \qquad \text{and} \qquad \langle v \rangle^r f_0^{p} \in L^1(\TT^d \times \RR^d).
\end{equation}
Then, the solution $f$ satisfies
\begin{equation}\label{moments L^p}
\langle v \rangle^r f^p \in L^\infty_{\mathrm{loc}}\big(\RR_+; L^1(\TT^d \times \RR^d)\big) \qquad \mbox{ and } \qquad \langle v \rangle^{\frac{r}{2}} \big|\na_v f^{\frac{p}{2}}\big| \in L^2_{\mathrm{loc}}\big(\RR_+; L^2(\TT^d \times \RR^d)\big).
\end{equation}
Moreover, if $r>d(p-1)$, equivalently $p<1+r/d$, one has
\begin{equation}\label{rho L^p}
\rho \in L^\infty_{\mathrm{loc}}\bigl(\RR_+; L^p(\TT^d)\bigr) .
\end{equation}
The corresponding bounds depend only on $t$, $d$, $p$, $r$, and the quantities appearing in~\eqref{assumption f_0 moment}.
\end{lemma}

\begin{remark}
The exponent $r=2$ is an endpoint of the moment estimate used here: its treatment uses the assumption $f_0\in L^\infty$, whereas every $0<r<2$ is covered by finite $L^{p_r}$ integrability and a finite initial weighted moment. In dimensions $d\geqslant4$, the standard moment interpolation argument for $r>2$ requires additional integrability of $u$ beyond the fluid energy bounds, even for bounded kinetic data.
\end{remark}

\noindent \bp Let $p>1$ and $r\in[0,2]$.
Integrating the first equation of \eqref{VFPNS} against $p \langle v \rangle^r f^{p-1}$ and performing several integrations by parts with respect to $v$, we obtain
\begin{align*}
\frac{\ud}{\ud t} \int \langle v \rangle^r f^{p} \, \ud x \ud v
&-  \int \na_v \langle v \rangle^r \cdot (u+\na_v \log F) f^p \, \ud x \ud v
+ (p-1) \int \left(\Delta_v \log F\right) \langle v \rangle^r f^{p} \, \ud x \ud v \\
& - \int \Delta_v \langle v \rangle^r \, f^{p} \, \ud x \ud v
+ \frac{4(p-1)}{p}\int \langle v \rangle^r \left|\na_v f^{p/2}\right|^2 \, \ud x \ud v
= 0 .
\end{align*}
Next, since $\Delta_v \log F \in L^\infty$, $|\na_v \langle v \rangle^r| \lesssim \langle v \rangle^{r-1}$ and $|\Delta_v \langle v \rangle^r| \lesssim \langle v \rangle^{r-2} \leqslant \langle v \rangle^r$ then,
\begin{align}\label{estimation of d/dt int v^r f^p dvdx}
\frac{\ud}{\ud t} &\int \langle v \rangle^r f^{p} \, \ud x \ud v + \frac{4(p-1)}{p}\int \langle v \rangle^r \left|\na_v f^{p/2}\right|^2 \, \ud x \ud v  \nonumber \\
&\lesssim  \int \langle v \rangle^{r-1} |u+\na_v \log F| \, f^p \, \ud x \ud v + \left(1+\|\Delta_v \log F\|_{L^\infty}\right) \int  \langle v \rangle^r f^{p} \, \ud x \ud v .
\end{align}
\textbf{Case $r\in[0,1]$.} Since $\langle v\rangle^{r-1}\leqslant1$, the Cauchy--Schwarz and Young inequalities give
\begin{align*}
\int \langle v \rangle^{r-1}|u+\na_v\log F|f^p\,\ud x \ud v &\leqslant \left(\int |u+\na_v\log F|^2f\,\ud x \ud v\right)^{\frac12} \left(\int f^{2p-1}\,\ud x \ud v\right)^{\frac12}\\
&\leqslant \frac12\int |u+\na_v\log F|^2f\,\ud x \ud v +\frac12\int f^{2p-1}\,\ud x \ud v.
\end{align*}
By definition, $p_r=2p-1$ in this range. \medskip

\noindent \textbf{Case $r \in (1,2)$.} Applying H\"older's inequality with exponents $2$, $r/(r-1)$, and $2r/(2-r)$, we obtain
\begin{align*}
 &\int \langle v \rangle^{r-1} |u+\na_v \log F| \, f^p \, \ud x \ud v  \\
 &\leqslant \left(\int |u+\na_v \log F|^2  f \, \ud x \ud v\right)^{\frac{1}{2}} \left(\int \langle v \rangle^{r} f^p \, \ud x \ud v\right)^{\frac{r-1}{r}} \left(\int f^{\frac{2p-r}{2-r}} \, \ud x \ud v\right)^{\frac{2-r}{2r}} \\
&\lesssim \int |u+\na_v \log F|^2  f \, \ud x \ud v +  \int \langle v \rangle^{r} f^p \, \ud x \ud v  + \int f^{\frac{2p-r}{2-r}} \, \ud x \ud v.
\end{align*}
Therefore, for all $r \in [0,2)$,
\begin{align} \label{moment r in [0,2)}
\frac{\ud}{\ud t} &\int \langle v \rangle^r f^{p} \, \ud x \ud v + \frac{4(p-1)}{p}\int \langle v \rangle^r \left|\na_v f^{p/2}\right|^2 \, \ud x \ud v  \nonumber \\
&\lesssim \int \langle v \rangle^{r} f^p \, \ud x \ud v  + \int |u+\na_v \log F|^2  f \, \ud x \ud v +  \int f^{p_r} \, \ud x \ud v ,
\end{align}
where the implicit constant depends only on $r$ and $\|\Delta_v \log F\|_{L^\infty}$. \medskip

\noindent \textbf{Case $r=2$.} By Cauchy--Schwarz, 
$$ \int \langle v \rangle |u+\na_v \log F| \, f^p \, \ud x \ud v \leqslant  \|f\|_{L^\infty}^{\frac{p-1}{2}}\left(\int |u+\na_v \log F|^2  f \, \ud x \ud v\right)^{\frac{1}{2}} \left(\int \langle v \rangle^{2} f^p \, \ud x \ud v\right)^{\frac{1}{2}} .$$
Hence,
\begin{align} \label{moment r=2}
\frac{\ud}{\ud t} &\int \langle v \rangle^2 f^{p} \, \ud x \ud v + \frac{4(p-1)}{p}\int \langle v \rangle^2 \left|\na_v f^{p/2}\right|^2 \, \ud x \ud v  \nonumber \\
&\lesssim \int \langle v \rangle^{2} f^p \, \ud x \ud v  + \|f\|_{L^\infty}^{p-1}\int |u+\na_v \log F|^2  f \, \ud x \ud v  .
\end{align}
By Lemma~\ref{propagation L^p norm}, we have
$$
f\in L^\infty_{\mathrm{loc}} \bigl(\RR_+;L^{p_r}(\TT^d\times\RR^d)\bigr),
$$
since $f_0\in L^{p_r}(\TT^d\times\RR^d)$. Moreover, by item~3 of Corollary~\ref{corollaire estimation}, for every $T>0$,
$$
|u+\nabla_v\log F|^2f \in L^1\bigl((0,T)\times\TT^d\times\RR^d\bigr),
$$
with a bound depending only on the initial energy $\mathcal E (f_0,u_0)$ and the constants appearing in the assumptions. Thus, applying Gr\"onwall's lemma to \eqref{moment r in [0,2)} and \eqref{moment r=2}, we obtain
$$
\int \langle v \rangle^r f^{p}(t) \, \ud x \ud v + \int_0^t \!\!\int \langle v \rangle^r \left|\na_v f^{p/2}(s)\right|^2 \, \ud x \ud v \ud s \, \lesssim \, A(t)\, \ue^{C t} , \qquad \forall t \geqslant 0 ,
$$
where
$$ A(t) := \begin{cases}
\ds \int \langle v \rangle^r f^{p}_0 \, \ud x \ud v + \int_0^t \!\! \int |u+\na_v \log F|^2  f \, \ud x \ud v \ud s + \int_0^t \!\!\int f^{p_r} \,\ud x \ud v \ud s  &\mbox{ if } \ r \in [0,2) , \\
\ds \int \langle v \rangle^r f^{p}_0 \, \ud x \ud v + \|f\|_{L^\infty((0,T)\times\TT^d\times\RR^d)}^{p-1} \int_0^t \!\!\int |u+\na_v \log F|^2  f \, \ud x \ud v \ud s   &\mbox{ if } \ r = 2.
\end{cases}
$$
For the spatial density $\rho$, assume in addition that $r>d(p-1)$, or equivalently $p<(d+r)/d$. We write
$$
\rho = \int_{\RR^d} \langle v\rangle^{r/p}f\, \langle v\rangle^{-r/p}\,\ud v.
$$
By H\"older's inequality in the velocity variable, with conjugate exponents $p$ and $p'=p/(p-1)$, we obtain
$$
\rho \leqslant \left( \int_{\RR^d} \langle v\rangle^r f^p\,\ud v \right)^{1/p} \left( \int_{\RR^d} \langle v\rangle^{-rp'/p}\,\ud v \right)^{1/p'}.
$$
The second integral is finite provided $r>d(p-1)$. Hence,
$$
\rho^p \lesssim \int_{\RR^d} \langle v\rangle^r f^p\,\ud v.
$$
Integrating with respect to $x$ and using~\eqref{moments L^p}, we conclude that $\rho\in L^\infty_{\mathrm{loc}}\bigl(\RR_+;L^p\bigr)$ whenever $p<1+r/d$.
\ep

\begin{remark}
For every $d\geqslant2$ and $r\in(0,1)$, the interval $\left(1,1+\frac rd\right)$ is nonempty. Thus, for any $p \in \left(1,1+\frac rd\right)$ with the corresponding initial assumptions $f_0\in L^{2p-1}$ and $\la v\ra^r f_0^p\in L^1$,
the preceding lemma gives
$$
\rho\in L^\infty\bigl(0,T;L^p(\TT^d)\bigr).
$$
For the approximate solutions constructed below, this density bound and the entropy--energy estimate yield a uniform bound on $\rho_nu_n$ in
$$
L^2\bigl(0,T;L^{2p/(p+1)}(\TT^d)\bigr).
$$
Together with the weak-$^*$ convergence of $\rho_n$ and the almost-everywhere convergence of $u_n$, this bound allows us to identify the limit of the product in every dimension $d\geqslant2$; see Lemma~\ref{lem:density-velocity-product}.
\end{remark}

\subsection{The Vlasov--Fokker--Planck equation with a given vector field}\label{Section: VFP}

We solve the kinetic equation for a prescribed bounded vector field $U$, without using the fluid equation:
\begin{equation}\label{VFP linear}
\partial_t f + v \cdot \na_x f + U \cdot \na_v f + \na_v \cdot \left[(\na_v \log F) f - \na_v f\right] = 0, \qquad f(0,\cdot)=f_0.
\end{equation}
Here $U\in L^\infty_{\mathrm{loc}}(\RR_+;L^\infty(\TT^d))$, and $f_0\geqslant0$ satisfies
\begin{equation}\label{assumption f_0 VFP}
\int_{\TT^d\times\RR^d}f_0\log\left(\frac{f_0}{F}\right)\ud x\ud v<\infty, \qquad f_0\bigl(1+f_0^{p-1}+|\log F|\bigr)\in L^1(\TT^d\times\RR^d), \qquad p>1.
\end{equation}
The precise statement is Theorem~\ref{thm: existence for VFPL}. We first regularize the transport and add a spatial diffusion, so that the resulting equation falls within the framework of Theorem~\ref{thm:lions-parabolic}. Uniform mass, $L^p$, and entropy estimates then allow us to remove this regularization. We finally prove the weighted estimates and stability with respect to $U$ that will be needed for the coupling.

\subsubsection{Regularization and application of Lions' theorem} \label{subsection reg eq}

Choose $\chi\in C_c^\infty(\RR^d)$ radial and nonincreasing in $|v|$, with $0\leqslant\chi\leqslant1$, $\chi\equiv1$ on $B_1$, and $\operatorname{supp}\chi\subset B_2$, where $B_R:=\{v\in\RR^d:|v|\leqslant R\}$. For $\eps\in[0,1]$, set $\chi_\eps(v):=\chi(\eps v)$, so that $\chi_0\equiv1$. 
We first establish $L^1$ estimates and a mass balance valid both for the regularized equation and for $\eps=0$. These results will be used repeatedly in the linear theory and in the fixed-point construction for the coupled system.

\begin{lemma}[$L^1$ estimates and mass balance] \label{lem:L1-linear-VFP}
Assume that $F$ satisfies Assumptions~\ref{A1}--\ref{A2}. Let $T>0$, $\eps\in[0,1]$,
$U\in L^\infty\left((0,T)\times\TT^d\right)$, and $g_\eps\in L^1\left((0,T)\times\TT^d\times\RR^d\right)$. Suppose that $f_\eps$ solves
\begin{equation}\label{reg-VFP-0}
\partial_tf_\eps+(v\chi_\eps)\cdot\na_xf_\eps +\na_v\cdot\left[ Uf_\eps-F\na_v\left(\frac{f_\eps}{F}\right) \right] -\eps\Delta_xf_\eps=g_\eps,
\end{equation}
with initial datum $f_{\eps,0}\in L^1(\TT^d\times\RR^d)$, and satisfies
$$
f_\eps\in C_w\bigl([0,T];L^1\bigr), \qquad \na_vf_\eps\in L^1\bigl(0,T;L^1_{\mathrm{loc}}(\TT^d\times\RR^d)\bigr).
$$
No sign condition is imposed on $f_{\eps,0}$ or $g_\eps$.
\begin{enumerate}
\item For every $t\in[0,T]$,
$$
\|f_\eps(t)\|_{L^1} \leqslant \|f_{\eps,0}\|_{L^1} +\int_0^t\|g_\eps(\tau)\|_{L^1}\,\ud\tau,
$$
and
$$
\int f_\eps(t)\,\ud x\ud v = \int f_{\eps,0}\,\ud x\ud v +\int_0^t\!\!\int g_\eps\,\ud x\ud v\ud\tau.
$$
In particular, nonnegative initial data and nonnegative sources give nonnegative solutions.
\item If, in addition,
$$
\la v\ra f_{\eps,0}\in L^1(\TT^d\times\RR^d), \qquad \la v\ra f_\eps,\ \la v\ra g_\eps \in L^1\bigl((0,T)\times\TT^d\times\RR^d\bigr),
$$
then, for every $t\in[0,T]$,
\begin{align}\label{eq:weighted-L1-linear-VFP}
\int\la v\ra|f_\eps(t)|\,\ud x\ud v \leqslant \ue^{Ct}\int\la v\ra|f_{\eps,0}|\,\ud x\ud v + \int_0^t\ue^{C(t-\tau)} \int\la v\ra|g_\eps(\tau)|\,\ud x\ud v\ud\tau,
\end{align}
where $C$ depends only on $d$, $F$, and $\|U\|_{L^\infty((0,T)\times\TT^d)}$, and is independent of $\eps$.
\end{enumerate}
\end{lemma} 

\noindent\bp 1. We use the convex approximation
$$
\phi_\kappa(s):=\sqrt{s^2+\kappa^2}-\kappa,
$$
which satisfies
$$
|\phi_\kappa'|\leqslant1, \qquad \phi_\kappa''\geqslant0, \qquad 0\leqslant s\phi_\kappa'(s)-\phi_\kappa(s)\leqslant\kappa.
$$
To retain the initial value, we first extend $f_\eps$, $g_\eps$, and $U$ by zero to negative times. The extended equation contains the additional source $f_{\eps,0}\delta_{t=0}$. Let $f_{\eps,\eta}$ denote a smooth local regularization of the extended function $f_\eps$. For $R\geqslant1$, we test the regularized equation against $\phi_\kappa'(f_{\eps,\eta})\chi_{1/R}$. Integration by parts produces the nonnegative diffusion terms
$$
\int\phi_\kappa''(f_{\eps,\eta}) |\na_vf_{\eps,\eta}|^2\chi_{1/R}\,\ud x\ud v + \eps\int\phi_\kappa''(f_{\eps,\eta}) |\na_xf_{\eps,\eta}|^2\chi_{1/R}\,\ud x\ud v.
$$
We discard these terms before letting $\eta\to0$, with $\kappa$ and $R$ fixed. The velocity drift can be written as
$$
\na_v\cdot\bigl[(U+\na_v\log F)f_\eps\bigr] = (U+\na_v\log F)\cdot\na_vf_\eps +(\Delta_v\log F)f_\eps.
$$
The local integrability of $\na_vf_\eps$ and the local boundedness of the coefficients allow the product commutators to vanish. The transport commutator also tends to zero, since $(x,v)\mapsto(v\chi_\eps(v),0)$ is locally Lipschitz. The bound $|\phi_\kappa'|\leqslant1$ controls the source and retains the initial contribution $\int|f_{\eps,0}|\chi_{1/R}\,\ud x\ud v$ when passing to the limit in the regularization.
For fixed $R$, the remaining divergence term satisfies
$$
\left| \int \bigl[\phi_\kappa(f_\eps) -f_\eps\phi_\kappa'(f_\eps)\bigr] (\Delta_v\log F)\chi_{1/R}\,\ud x\ud v \right| \leqslant \kappa\|\Delta_v\log F\|_{L^\infty} \int\chi_{1/R}\,\ud x\ud v.
$$
It therefore vanishes as $\kappa\to0$. Letting $\kappa\to0$, integrating in time, and using Property~\ref{A3}, we obtain
\begin{align*}
\int|f_\eps(t)|\chi_{1/R}\,\ud x\ud v &\leqslant \int|f_{\eps,0}|\chi_{1/R}\,\ud x\ud v +\int_0^t\!\!\int |g_\eps|\chi_{1/R}\,\ud x\ud v\ud\tau \\
&\quad+ C\left(1+\|U\|_{L^\infty((0,T)\times\TT^d)}\right) \int_0^t\!\!\int_{\TT^d\times\{R\leqslant|v|\leqslant2R\}} |f_\eps|\,\ud x\ud v\ud\tau.
\end{align*}
The last term tends to zero as $R\to\infty$ by dominated convergence, giving the $L^1$ estimate. This gives the $L^1$ estimate. Testing the equation directly against $\chi_{1/R}$ and using the same cutoff estimates gives the mass balance. Weak continuity extends both conclusions to every $t\in[0,T]$. 

If $f_{\eps,0}\geqslant0$ and $g_\eps\geqslant0$, the two conclusions imply $\|f_\eps(t)\|_{L^1}\leqslant\int f_\eps(t)\,\ud x\ud v$, and hence $f_\eps(t)\geqslant0$. \smallskip

\noindent 2. We now prove the weighted estimate. We repeat the preceding regularization argument with the test function $\phi_\kappa'(f_{\eps,\eta})\la v\ra\chi_{1/R}$. The diffusion terms are the same as above with the additional factor $\la v\ra$ and are again nonnegative. We discard them before letting $\eta\to0$. For fixed $\kappa$ and $R$, the commutator terms vanish by the argument given above, and we obtain
\begin{align*}
\frac{\ud}{\ud t} \int\phi_\kappa(f_\eps)\la v\ra\chi_{1/R}\,\ud x\ud v &\leqslant \int\phi_\kappa(f_\eps) \left[ (U+\na_v\log F)\cdot\na_v(\la v\ra\chi_{1/R}) +\Delta_v(\la v\ra\chi_{1/R}) \right] \ud x\ud v\\
&\quad+ \int \bigl[\phi_\kappa(f_\eps) -f_\eps\phi_\kappa'(f_\eps)\bigr] (\Delta_v\log F) \la v\ra\chi_{1/R}\,\ud x\ud v + \int\phi_\kappa'(f_\eps)g_\eps \la v\ra\chi_{1/R}\,\ud x\ud v.
\end{align*}
For fixed $R$, the term containing $\Delta_v\log F$ tends to zero as $\kappa\to0$, since its absolute value is bounded by
$$
\kappa\|\Delta_v\log F\|_{L^\infty} \int\la v\ra\chi_{1/R}\,\ud x\ud v.
$$
Using $|\phi_\kappa'|\leqslant1$ to bound the source, we may therefore let $\kappa\to0$ and obtain
\begin{align*}
\frac{\ud}{\ud t} \int|f_\eps|\la v\ra\chi_{1/R}\,\ud x\ud v &\leqslant \int|f_\eps| \left[ (U+\na_v\log F)\cdot\na_v(\la v\ra\chi_{1/R}) +\Delta_v(\la v\ra\chi_{1/R}) \right]\ud x\ud v\\
&\quad+ \int\la v\ra\chi_{1/R}|g_\eps|\,\ud x\ud v.
\end{align*}
Expanding the derivatives gives
\begin{align*}
&(U+\na_v\log F)\cdot\na_v(\la v\ra\chi_{1/R}) +\Delta_v(\la v\ra\chi_{1/R})\\
&=\chi_{1/R} \left[ (U+\na_v\log F)\cdot\na_v\la v\ra +\Delta_v\la v\ra \right] \\
&\quad+ \la v\ra(U+\na_v\log F)\cdot\na_v\chi_{1/R} +2\na_v\la v\ra\cdot\na_v\chi_{1/R} +\la v\ra\Delta_v\chi_{1/R}.
\end{align*}
Since
$$
\na_v\la v\ra=\frac{v}{\la v\ra}, \qquad \Delta_v\la v\ra =\frac{d}{\la v\ra}-\frac{|v|^2}{\la v\ra^3},
$$
Property~\ref{A3} gives
$$
\left| (U+\na_v\log F)\cdot\na_v\la v\ra +\Delta_v\la v\ra \right| \leqslant C\la v\ra,
$$
where $C$ has the dependence stated in the lemma. The terms containing derivatives of $\chi_{1/R}$ are bounded, after integration in time, by
$$
C\int_0^T\!\!\int_{\TT^d\times\{R\leqslant|v|\leqslant2R\}} \la v\ra|f_\eps|\,\ud x\ud v\ud t,
$$
which tends to zero as $R\to\infty$ by the assumed weighted integrability. Integrating from $0$ to $t$ and letting $R\to\infty$, we obtain
$$
\int\la v\ra|f_\eps(t)|\,\ud x\ud v \leqslant \int\la v\ra|f_{\eps,0}|\,\ud x\ud v+ C\int_0^t\!\!\int \la v\ra|f_\eps|\,\ud x\ud v\ud\tau +\int_0^t\!\!\int \la v\ra|g_\eps|\,\ud x\ud v\ud\tau.
$$
Gr\"onwall's lemma gives~\eqref{eq:weighted-L1-linear-VFP}. Weak continuity in $L^1$, together with weak lower semicontinuity of the weighted integral, extends this estimate to every $t\in[0,T]$.
\ep

For $\eps\in(0,1)$, we now consider the homogeneous equation. We truncate the transport velocity and add a diffusion in $x$, while retaining the equilibrium form of the velocity operator:
\begin{equation}\label{reg-VFP}
\partial_t f_\eps+(v\chi_\eps)\cdot\na_xf_\eps +\na_v\cdot\left[Uf_\eps-F\na_v\left(\frac{f_\eps}{F}\right)\right] -\eps\Delta_xf_\eps=0.
\end{equation}
For fixed $\eps$, the transport velocity is bounded. This regularization preserves the equilibrium structure of the velocity diffusion operator and permits the relative-entropy calculation.

\noindent For $a\geqslant0$ and $b>0$, write
$$ 
\mathbf h(a\mid b):=a\log\left(\frac ab\right)-a+b, \qquad \mathbf h(0\mid b):=b.
$$
We now construct approximate initial data $f_{\eps,0}$ satisfying  
$$
\begin{gathered}
f_{\eps,0} \longrightarrow f_0\quad\text{in } L^1(\TT^d\times\RR^d) \cap L^p(\TT^d\times\RR^d), \qquad  f_{\eps,0}^2/F \in L^1(\TT^d\times\RR^d),\\
\int \mathbf h(f_{\eps,0}\mid F)\,\ud x\ud v \longrightarrow \int \mathbf h(f_0\mid F)\,\ud x\ud v \qquad \text{and} \qquad \int|\log F|f_{\eps,0}\,\ud x\ud v \longrightarrow \int|\log F|f_0\,\ud x\ud v.
\end{gathered}
$$ 
For $\eps \in (0,1)$, set
\begin{equation}\label{f^eps_0}
z_0:=\frac{f_0}{F}, \qquad z_{\eps,0}:=\chi_\eps(v) \min\{z_0,\eps^{-1}\}, \qquad f_{\eps,0}:=Fz_{\eps,0}.
\end{equation}
These quantities are well defined since $F>0$. The function $z_{\eps,0}$ is nonnegative, supported in $\TT^d\times B_{2/\eps}$, and bounded by $\min\{z_0,\eps^{-1}\}$. In particular,
$$
\int_{\TT^d\times\RR^d}\frac{f_{\eps,0}^2}{F}\,\ud v\ud x = \int_{\TT^d\times\RR^d}Fz_{\eps,0}^2\,\ud v\ud x \leqslant \eps^{-1}\int_{\TT^d\times\RR^d}f_0\,\ud v\ud x <\infty.
$$
Moreover, $0\leqslant f_{\eps,0}\leqslant f_0$ and $f_{\eps,0}\to f_0$ almost everywhere as $\eps\to 0$. Since
$$
f_0 - f_{\eps,0} = |f_{\eps,0}-f_0|\leqslant f_0, \qquad |f_{\eps,0}-f_0|^p\leqslant f_0^p,
$$
dominated convergence yields
$$
f_{\eps,0} \longrightarrow f_0 \quad\text{strongly in } L^1(\TT^d\times\RR^d) \cap L^p(\TT^d\times\RR^d).
$$
Likewise,
$$
|\log F|\,|f_{\eps,0}-f_0| \leqslant |\log F|f_0\in L^1(\TT^d\times\RR^d),
$$
so dominated convergence gives
$$
\int_{\TT^d\times\RR^d} |\log F|\,|f_{\eps,0}-f_0|\,\ud v\ud x \longrightarrow 0.
$$
In particular,
$$
\int_{\TT^d\times\RR^d}|\log F|f_{\eps,0}\,\ud v\ud x \longrightarrow \int_{\TT^d\times\RR^d}|\log F|f_0\,\ud v\ud x.
$$
Finally, let $\Phi(z):=z\log z-z+1$. Since $0\leqslant z_{\eps,0}\leqslant z_0$, convexity of $\Phi$ gives
$$
0\leqslant F\Phi(z_{\eps,0}) \leqslant F\bigl(1+\Phi(z_0)\bigr).
$$
The right-hand side is integrable by the assumptions on $F$ and $f_0$. Since $\Phi$ is continuous on $[0,\infty)$, dominated convergence therefore yields
$$
\int_{\TT^d\times\RR^d} \mathbf h(f_{\eps,0}\mid F)\,\ud x\ud v = \int_{\TT^d\times\RR^d} F\Phi(z_{\eps,0})\,\ud v\ud x \longrightarrow \int_{\TT^d\times\RR^d} F\Phi(z_0)\,\ud v\ud x = \int_{\TT^d\times\RR^d} \mathbf h(f_0\mid F)\,\ud x\ud v .
$$

Define
$$
H_F:=L^2\bigl(\TT^d\times\RR^d;F\,\ud x\ud v\bigr), \qquad V_{F,\eps}:=\bigl\{h\in H_F:\na_vh\in H_F,\ \na_xh\in H_F \bigr\},
$$
with
$$
\|h\|_{V_{F,\eps}}^2 :=\|h\|_{H_F}^2+\|\na_vh\|_{H_F}^2+\eps\|\na_xh\|_{H_F}^2.
$$
For each fixed $\eps>0$, these are Hilbert spaces, and $V_{F,\eps}$ is continuously and densely embedded in $H_F$.

\begin{theorem}\label{thm VFP reg}
Assume that $F$ satisfies Assumptions~\ref{A1}--\ref{A2}, and let $U\in L^\infty_{\mathrm{loc}}(\RR_+;L^\infty(\TT^d))$. Equation~\eqref{reg-VFP}, with initial datum~\eqref{f^eps_0}, admits a unique nonnegative solution $f_\eps=Fh_\eps$ such that
$$
h_\eps\in C(\RR_+;H_F)\cap L^2_{\mathrm{loc}}(\RR_+;V_{F,\eps}), \qquad \partial_th_\eps\in L^2_{\mathrm{loc}}(\RR_+;V_{F,\eps}').
$$
Moreover, for almost every $t>0$,
\begin{align}\label{eq f^eps L^2 H^-1} 
\frac12\frac{\ud}{\ud t}\|h_\eps\|_{H_F}^2 +\|\na_vh_\eps\|_{H_F}^2+\eps\|\na_xh_\eps\|_{H_F}^2 =\int_{\TT^d\times\RR^d} FU h_\eps\cdot\na_vh_\eps\,\ud x\ud v.
\end{align}
\end{theorem}

\noindent\bp Fix $T>0$. Writing $f_\eps=Fh_\eps$, we obtain
$$
\partial_th_\eps+(v\chi_\eps)\cdot\na_xh_\eps +\frac1F\na_v\cdot\bigl[F(Uh_\eps-\na_vh_\eps)\bigr] -\eps\Delta_xh_\eps=0.
$$
For $h,k\in V_{F,\eps}$, introduce
\begin{align*}
\mathfrak a_\eps(t;h,k):={}&  \int_{\TT^d\times\RR^d} F(v\chi_\eps)\cdot\na_xh\,k\,\ud x\ud v +\int_{\TT^d\times\RR^d} F\na_vh\cdot\na_vk\,\ud x\ud v\\
&-\int_{\TT^d\times\RR^d} FUh\cdot\na_vk\,\ud x\ud v +\eps\int_{\TT^d\times\RR^d} F\na_xh\cdot\na_xk\,\ud x\ud v.
\end{align*}
For almost every $t$ and every $h\in V_{F,\eps}$, the boundedness of $\mathfrak a_\eps$ implies that $k\mapsto\mathfrak a_\eps(t;h,k)$ belongs to $V_{F,\eps}'$. Thus $\mathfrak a_\eps$ defines a unique bounded linear operator $A_\eps(t):V_{F,\eps}\to V_{F,\eps}'$ through
$$
\langle A_\eps(t)h,k\rangle_{V_{F,\eps}',V_{F,\eps}} :=\mathfrak a_\eps(t;h,k).
$$
Indeed,
$$
|\mathfrak a_\eps(t;h,k)| \leqslant C_{\eps,T}\|h\|_{V_{F,\eps}}\|k\|_{V_{F,\eps}},
$$
where $C_{\eps,T}$ depends on $\eps$ and $\|U\|_{L^\infty((0,T)\times\TT^d)}$. The scalar pairings are measurable in time. The transport term is skew-symmetric, since its coefficients are independent of $x$. Moreover,
$$
\left|\int_{\TT^d\times\RR^d} FUh\cdot\nabla_vh\right| \leqslant \frac12\|\nabla_vh\|_{H_F}^2 +\frac12\|U\|_{L^\infty}^2\|h\|_{H_F}^2.
$$
Consequently, Young's inequality gives
$$
\mathfrak a_\eps(t;h,h) +\left(1+\frac12\|U\|_{L^\infty((0,T)\times\TT^d)}^2\right)\|h\|_{H_F}^2 \geqslant\frac12\|h\|_{V_{F,\eps}}^2.
$$
Thus $A_\eps$ satisfies all the hypotheses of Theorem~\ref{thm:lions-parabolic}. Applying that theorem to $\partial_th_\eps+A_\eps(t)h_\eps=0$ gives existence, uniqueness, and the stated time regularity. Testing with $h_\eps$ yields~\eqref{eq f^eps L^2 H^-1}.

\noindent Since $f_\eps=Fh_\eps$ and $F\in L^1$, Cauchy--Schwarz and $h_\eps\in C\left([0,T];H_F\right)$ give $f_\eps\in C\left([0,T];L^1\right)$. Moreover,
$$
\na_vf_\eps=F\na_vh_\eps+(\na_v\log F)f_\eps
$$
belongs to $L^1\left((0,T)\times\TT^d\times B_R\right)$ for every $R>0$, by the weighted energy regularity and the local boundedness of $\na_v\log F$. Lemma~\ref{lem:L1-linear-VFP}, applied with $g_\eps=0$, therefore gives mass conservation and positivity, since $f_{\eps,0}\geqslant0$. Uniqueness makes the solutions on different finite intervals compatible, and hence gives the global solution. 
\ep

\subsubsection{Uniform estimates and convergence}

We now derive a priori estimates for solutions of the regularized equation $\eqref{reg-VFP}$, uniformly in $\eps$. These estimates allow us to pass to the limit as $\eps\to 0$ and establish the existence of a weak solution to $\eqref{VFP linear}$.

\begin{proposition}[Uniform estimates] \label{prop: uniform bounds}
Assume that $F$ satisfies Assumptions~\ref{A1}--\ref{A2}. Let $f_\eps$ be the solution to equation~\eqref{reg-VFP} given by Theorem~\ref{thm VFP reg}, with initial datum $f_{\eps,0}$ defined by~\eqref{f^eps_0}. Assume that $f_0$ satisfies~\eqref{assumption f_0 VFP}. Then, for every $T>0$, the following estimates for the mass, $L^p$ norms, and entropy hold uniformly with respect to $\eps$:
\begin{align}\label{f^eps uniformly bounded}
\sup_{t \in [0,T]} \|f_\eps(t)&\|_{L^1 \cap L^p} +\sup_{t\in[0,T]}\int_{\TT^d\times\RR^d}  \bigl( |\log f_\eps(t)| +|\log F|\bigr) f_\eps(t) \, \ud x \ud v \nonumber \\
&+ \int_0^T \!\!\int_{\TT^d\times\RR^d} f_\eps \left|\nabla_v \log \left(\frac{f_\eps}{F}\right)\right|^2 \ud x \ud v \ud t \leqslant C,
\end{align}
where $C>0$ depends on $f_0$, $F$, $\|U\|_{L^\infty}$ and $T$. As a consequence,
\begin{equation}\label{f^eps uniformly bounded 2}
	\int_0^T \!\! \int_{\TT^d\times\RR^d} \left(|\nabla_v \log F|^2 f_\eps + |\nabla_v \log f_\eps|^2 f_\eps + |\nabla_v f_\eps| \right)  \ud x \ud v \ud t \leqslant C .
\end{equation}
\end{proposition}

\noindent \bp Mass conservation has already been established through Lemma~\ref{lem:L1-linear-VFP}:
$$
\|f_\eps(t)\|_{L^1} =\|f_{\eps,0}\|_{L^1} \leqslant\|f_0\|_{L^1}.
$$
We first derive uniform $L^p$ estimates, then control the relative Fisher information through the relative entropy. We next propagate $|\log F|f_\eps$. The $L\log L$ bound, the absolute Fisher-information bound, and the estimate for $\na_vf_\eps$ follow from these estimates.
\\
For each fixed $\eps$, Theorem~\ref{thm VFP reg} gives $f_\eps/F\in C\left([0,T];H_F\right)$. The inequality $s\log s-s+1\leqslant1+s^2$ implies
$$
\int_{\TT^d\times\RR^d} \mathbf h(f_\eps(t)\mid F)\,\ud x\ud v \leqslant \int_{\TT^d\times\RR^d}F\,\ud x\ud v +\int_{\TT^d\times\RR^d} \frac{f_\eps(t)^2}{F}\,\ud x\ud v < \infty.
$$
Thus the relative entropy is bounded on $[0,T]$ for fixed $\eps$. We now establish bounds independent of $\eps$, using bounded renormalizations and velocity cutoffs. Particular attention is given to the localization procedure to ensure that all constants are independent of the regularization parameter.
For $\delta\in(0,1)$, set
\begin{equation}\label{eq:exponential-velocity-cutoff}
\vartheta_\delta(v):=\exp\bigl(-\delta\langle v\rangle\bigr).
\end{equation}
Then $0<\vartheta_\delta\leqslant1$, $\vartheta_\delta\to 1$ as $\delta\to 0$, and
\begin{equation}\label{eq:derivatives-exponential-cutoff}
|\na_v\vartheta_\delta| \leqslant\delta\,\vartheta_\delta, \qquad |\Delta_v\vartheta_\delta| \leqslant C\,\delta\,\vartheta_\delta.
\end{equation}
For the $L^p$ estimate, we first use convex truncations of $s^p$ with bounded derivative and the cutoff $\vartheta_\delta$. For each fixed truncation, the cutoff errors are integrable by the mass and weighted energy bounds. We then remove the velocity cutoff and finally the truncation of the power.  The terms containing derivatives of $\vartheta_\delta$ are controlled by \eqref{eq:derivatives-exponential-cutoff}, Property~\ref{A3}, and Young's inequality.  The resulting constants are independent of $\eps$, since the only $\eps$-dependent cutoff appears in the skew spatial transport $(v\chi_\eps)\cdot\na_xf_\eps$.  Using
$$
F\nabla_v\left(\frac{f_\eps}{F}\right) =\nabla_vf_\eps-(\nabla_v\log F)f_\eps
$$
and lower semicontinuity, we obtain
\begin{align*}
\frac{\ud}{\ud t}\|f_\eps\|_{L^p}^p
&+\frac{4(p-1)}p \bigl\|\nabla_v(f_\eps)^{p/2}\bigr\|_{L^2}^2 +\frac{4\eps(p-1)}p \bigl\|\nabla_x(f_\eps)^{p/2}\bigr\|_{L^2}^2 \leqslant-(p-1)\int(\Delta_v\log F)(f_\eps)^p\,\ud x \ud v.
\end{align*}
Assumption~\ref{A2} and Gr\"onwall's lemma therefore give
\begin{equation}\label{eq:regularized-Lp-clean}
\sup_{t\in[0,T]}\|f_\eps(t)\|_{L^p}^p +\int_0^T \bigl\|\nabla_v(f_\eps)^{p/2}\bigr\|_{L^2}^2\,\ud t \leqslant C_T\|f_{\eps,0}\|_{L^p}^p.
\end{equation}
We now establish the relative-entropy estimate. For $R>0$, define
$$
\ell_R(s):=
\begin{cases}
-R, & 0\leqslant s\leqslant \ue^{-R},\\
\log s, & \ue^{-R}<s<\ue^R,\\
R, & s\geqslant \ue^R,
\end{cases}
\qquad \Phi_R(s):=\int_1^s\ell_R(y)\,\ud y.
$$
Then $\Phi_R$ is nonnegative, convex, and $\Phi_R(s)\to\Phi(s):=s\log s-s+1$ monotonically as $R\to\infty$.\\
We test~\eqref{reg-VFP} against $\ell_R(f_\eps/F)\vartheta_\delta$. The test is justified by regularization in time. Using periodicity in $x$ and integrating by parts, we obtain
$$
\begin{gathered}
\frac{\ud}{\ud t} \int_{\TT^d\times\RR^d} F\Phi_R\left(\frac{f_\eps}{F}\right) \vartheta_\delta\,\ud x\ud v + 
\int_{A_R} f_\eps\left|\na_v\log\left(\frac{f_\eps}{F}\right)\right|^2 \vartheta_\delta\,\ud x\ud v + \eps\int_{A_R} f_\eps \bigl|\na_x \log f_\eps\bigr|^2 \vartheta_\delta\,\ud x\ud v \\
=\int_{A_R} Uf_\eps\cdot\na_v\log\left(\frac{f_\eps}{F}\right) \vartheta_\delta\,\ud x\ud v +
\int_{\TT^d\times\RR^d} f_\eps\left(U-\na_v\log\left(\frac{f_\eps}{F}\right)\right) \cdot\na_v\vartheta_\delta\, \ell_R\left(\frac{f_\eps}{F}\right)\,\ud x\ud v.	
\end{gathered}
$$
where $A_R := \left\{\ue^{-R}<f_\eps/F<\ue^R\right\} = \supp \ell_R'$. Young's inequality gives
\begin{align*}
& \left|\int_{A_R} Uf_\eps\cdot\na_v\log\left(\frac{f_\eps}{F}\right)
\vartheta_\delta\,\ud x\ud v \right|  \leqslant \frac12\int_{A_R} f_\eps\left|\na_v\log\left(\frac{f_\eps}{F}\right)\right|^2 \vartheta_\delta\,\ud x\ud v +\frac12\|U\|_{L^\infty}^2 \|f_{\eps,0}\|_{L^1},
\end{align*}
where we used mass conservation. We absorb the first term on the right into the velocity dissipation.
\\
To control the boundary term, namely the term containing $\na_v\vartheta_\delta$, we use the estimate \eqref{eq f^eps L^2 H^-1} provided by Theorem~\ref{thm VFP reg}. Cauchy--Schwarz and Young's inequality yield
$$
\left| \int_{\TT^d\times\RR^d} Uf_\eps\cdot\na_v\left(\frac{f_\eps}{F}\right) \ud x\ud v \right|  \leqslant \frac12 \int_{\TT^d\times\RR^d} F\left|\na_v\left(\frac{f_\eps}{F}\right)\right|^2 \ud x\ud v +\frac12 \|U\|_{L^\infty}^2 \int_{\TT^d\times\RR^d}\frac{f_\eps^2}{F}\,\ud x\ud v.
$$
Together with \eqref{eq f^eps L^2 H^-1} and Gr\"onwall's lemma, this gives, for each fixed $\eps$,
$$
\int_0^T\!\!\int_{\TT^d\times\RR^d} F\left|\na_v\left(\frac{f_\eps}{F}\right)\right|^2 \ud x\ud v\ud t<\infty.
$$
Since $|\ell_R(f_\eps/F)|\leqslant R$ and $|\na_v\vartheta_\delta|\leqslant\delta\vartheta_\delta$, we obtain
\begin{align*}
&\left| \int_{\TT^d\times\RR^d} f_\eps\left(U-\na_v\log\left(\frac{f_\eps}{F}\right)\right) \cdot\na_v\vartheta_\delta\, \ell_R\left(\frac{f_\eps}{F}\right) \ud x\ud v \right|\\
&\quad =
\left| \int_{\TT^d\times\RR^d}\left(Uf_\eps-F\na_v\left(\frac{f_\eps}{F}\right)\right) \cdot\na_v\vartheta_\delta\, \ell_R\left(\frac{f_\eps}{F}\right) \ud x\ud v \right|\\
&\quad\leqslant R\delta\left[ \|U\|_{L^\infty}\|f_{\eps,0}\|_{L^1} +\left(\int_{\TT^d\times\RR^d} F\,\ud x\ud v\right)^{1/2} \left(\int_{\TT^d\times\RR^d} F\left|\na_v\left(\frac{f_\eps}{F}\right)\right|^2 \ud x\ud v\right)^{1/2} \right].
\end{align*}
For fixed $\eps$ and $R$, the quantity in brackets belongs to $L^1(0,T)$. The boundary term therefore tends to zero in $L^1(0,T)$ as $\delta\to0$.
Letting $\delta\to0$ in the resulting relative-entropy inequality gives
\begin{align*}
&\frac{\ud}{\ud t} \int_{\TT^d\times\RR^d} F\Phi_R\left(\frac{f_\eps}{F}\right) \ud x\ud v + \frac12\int_{A_R}\! f_\eps\left|\na_v\log\left(\frac{f_\eps}{F}\right)\right|^2 \ud x\ud v + \eps\int_{A_R} \!\frac{|\na_xf_\eps|^2}{f_\eps}\,\ud x\ud v  \leqslant \frac12\|U\|_{L^\infty_x}^2 \|f_{\eps,0}\|_{L^1}.
\end{align*}
We integrate from $0$ to $t$ and then let $R\to\infty$. Monotone convergence theorem in the entropy and dissipation terms yields, for every $0\leqslant t\leqslant T$,
\begin{align}\label{uniform regularized entropy}
\int_{\TT^d\times\RR^d} \mathbf h(f_\eps(t)\mid F)\,\ud x\ud v& +\frac12\int_0^t\!\!\int_{\TT^d\times\RR^d} f_\eps\left|\na_v\log\left(\frac{f_\eps}{F}\right)\right|^2 \ud x\ud v\ud\tau + \eps\int_0^t\!\!\int_{\TT^d\times\RR^d} \frac{|\na_xf_\eps|^2}{f_\eps}\,\ud x\ud v\ud\tau
\nonumber\\
&\leqslant \int_{\TT^d\times\RR^d} \mathbf h(f_{\eps,0}\mid F)\,\ud x\ud v +\frac t2\|U\|_{L^\infty((0,T)\times\TT^d)}^2 \|f_{\eps,0}\|_{L^1}.
\end{align}
In particular, for every $T>0$,
\begin{align}\label{eq:regularized-relative-entropy-clean}
&\sup_{t\in[0,T]} \left[ \int_{\TT^d\times\RR^d} \mathbf h(f_\eps(t)\mid F)\,\ud x\ud v +\frac12\int_0^t\!\!\int_{\TT^d\times\RR^d} f_\eps\left|\na_v\log\left(\frac{f_\eps}{F}\right)\right|^2 \ud x\ud v\ud\tau \right]
\nonumber\\
&\qquad\leqslant \int_{\TT^d\times\RR^d} \mathbf h(f_{\eps,0}\mid F)\,\ud x\ud v +\frac T2\|U\|_{L^\infty((0,T)\times\TT^d)}^2 \|f_{\eps,0}\|_{L^1}.
\end{align}
It remains to propagate the $|\log F|$ weight. For $R\geqslant1$, choose
$$
\psi_R(s):=\frac{Rs}{R+s},\qquad s\geqslant0.
$$
Then $0\leqslant\psi_R(s)\leqslant\min\{s,R\}$, $\psi_R(s)\to s$ monotonically as $R\to\infty$, and
$$
0\leqslant\psi_R'(s)=\frac{R^2}{(R+s)^2}\leqslant1, \qquad (1+s)\psi_R'(s)\leqslant1+\psi_R(s).
$$
We test~\eqref{reg-VFP} against $\psi_R(|\log F|)\vartheta_\delta$. The spatial terms vanish by periodicity, and integration by parts in $v$ gives
\begin{align*}
\frac{\ud}{\ud t} \int_{\TT^d\times\RR^d}\psi_R(|\log F|)\vartheta_\delta f_\eps\,\ud x\ud v &= \int_{\TT^d\times\RR^d}\psi_R'(|\log F|)\vartheta_\delta\, \na_v|\log F|\cdot \left[U-\na_v\log\left(\frac{f_\eps}{F}\right)\right] f_\eps\,\ud x\ud v\\
&\quad+ \int_{\TT^d\times\RR^d}\psi_R(|\log F|)\na_v\vartheta_\delta\cdot \left[U-\na_v\log\left(\frac{f_\eps}{F}\right)\right] f_\eps\,\ud x\ud v.
\end{align*}
For fixed $R$, the last term satisfies
\begin{align*}
&\left| \int_{\TT^d\times\RR^d}\psi_R(|\log F|)\na_v\vartheta_\delta\cdot \left[U-\na_v\log\left(\frac{f_\eps}{F}\right)\right] f_\eps\,\ud x\ud v \right|\\
&\quad\leqslant \delta R \left( \int_{\TT^d\times\RR^d} f_\eps \left|U-\na_v\log\left(\frac{f_\eps}{F}\right)\right|^2 \vartheta_\delta\,\ud x\ud v \right)^{1/2} \left(\int_{\TT^d\times\RR^d} f_\eps\vartheta_\delta\,\ud x\ud v\right)^{1/2}.
\end{align*}
It therefore tends to zero in $L^1(0,T)$ as $\delta\to0$, by mass conservation and \eqref{eq:regularized-relative-entropy-clean}.
\\
After letting $\delta\to0$, Property~\ref{A4}, Young's inequality, and the properties of $\psi_R$ yield
\begin{align*}
\frac{\ud}{\ud t} \int\psi_R(|\log F|)f_\eps\,\ud x\ud v
&\leqslant C\left(1+\|U\|_{L^\infty_x}^2\right) \int\bigl(1+\psi_R(|\log F|)\bigr)f_\eps\,\ud x\ud v + \frac14\int f_\eps \left|\na_v\log\left(\frac{f_\eps}{F}\right)\right|^2 \ud x\ud v,
\end{align*}
where $C$ is independent of $\eps$ and $R$. Since
$$
\int_{\TT^d\times\RR^d}\psi_R(|\log F|)f_{\eps,0}\,\ud x\ud v \leqslant \int_{\TT^d\times\RR^d}|\log F|f_{\eps,0}\,\ud x\ud v,
$$
Gr\"onwall's lemma and \eqref{eq:regularized-relative-entropy-clean} give a bound independent of $\eps$ and $R$. Letting $R\to\infty$ by monotone convergence, we obtain
$$
\sup_{t\in[0,T]} \int_{\TT^d\times\RR^d}|\log F|f_\eps(t)\,\ud x\ud v\leqslant C_T.
$$
The estimate for $f_\eps|\log f_\eps|$ follows from
\begin{equation}\label{ineq: f |log f| leq h(f|F)..}
	f_\eps|\log f_\eps| \leqslant \mathbf h(f_\eps\mid F)+f_\eps+F+f_\eps|\log F|.
\end{equation}
Together with the relative-entropy and $L^p$ estimates, this proves~\eqref{f^eps uniformly bounded}.  
Finally, writing
$$
\nabla_v\log f_\eps = \nabla_v\log\left(\frac{f_\eps}{F}\right)+\nabla_v\log F,
$$
and using property~\ref{A4}, the propagated $|\log F|$ weight, and the relative Fisher information therefore, we infer
$$
\int_0^T\!\!\int_{\TT^d\times\RR^d} f_\eps|\nabla_v\log f_\eps|^2\,\ud x \ud v\ud t\leqslant C_T.
$$
Since
$$
\nabla_v f_\eps =2\sqrt{f_\eps}\,\nabla_v\sqrt{f_\eps},
$$
the mass bound and Cauchy--Schwarz also give
$$
\nabla_vf_\eps \quad\text{ bounded in }\quad L^2_{\mathrm{loc}}\bigl(\RR_+;L^1(\TT^d\times\RR^d)\bigr).
$$
This proves~\eqref{f^eps uniformly bounded 2} and concludes the proof of  the desired results.
\ep
\begin{remark}
The same bounded tests and velocity cutoffs justify the kinetic calculations in Subsection~\ref{Subsection a priori estimates}. For the coupled approximation, the entropy--energy bound used there will be supplied by Proposition~\ref{prop: solutions of VFPNS reg}, after the fixed point has been obtained.
\end{remark}

\begin{theorem}[Existence of a solution to the linear VFP equation]\label{thm: existence for VFPL}
Assume that $F$ satisfies Assumptions~\ref{A1}--\ref{A2}. Let $U\in L^\infty_{\mathrm{loc}}(\RR_+;L^\infty(\TT^d))$ and let $f_0\geqslant0$ satisfy~\eqref{assumption f_0 VFP}. Equation~\eqref{VFP linear} admits a unique global weak solution $f\geqslant0$ such that
$$
f\in C\bigl(\RR_+;L^1\bigr) \cap   L^\infty_{\mathrm{loc}}\bigl(\RR_+;L^1\cap L^p\cap L\log L\bigr).
$$
Moreover, the solution $f$ conserves mass:
$$
\|f(t)\|_{L^1(\TT^d\times\RR^d)} = \|f_0\|_{L^1(\TT^d\times\RR^d)}, \qquad \forall \, t\geqslant0.
$$
Furthermore, the estimates of Proposition~\ref{prop: uniform bounds}, without the artificial spatial diffusion, hold for $f$.
\end{theorem}

\noindent\bp Fix $T>0$ and set $\Omega_T:=(0,T)\times\TT^d\times\RR^d$. Since $p>1$, the uniform $L^p$ bound gives, after extraction,
$$
f_\eps\rightharpoonup^*f \quad\text{in }L^\infty(0,T;L^p(\TT^d\times\RR^d)).
$$
The relative-entropy bound and mass conservation also give weak compactness in $L^1(\Omega_T)$, by uniform integrability and velocity tightness relative to the integrable equilibrium $F$. The weak $L^p$ convergence already suffices to pass to the limit in the linear weak formulation. Indeed, the test functions have compact velocity support, $\na_v\log F$ is locally bounded, the truncated transport converges locally to $v$, and the artificial spatial diffusion contributes $\eps\int f_\eps\Delta_x\varphi$, which tends to zero. Testing against functions whose support may intersect $t=0$ and using the strong convergence of $f_{\eps,0}$, we recover the initial datum $f_0$ in the limit. Moreover, nonnegativity is preserved under the limiting procedure.

For completeness, we show that the Fisher-information bound is preserved in the limit under the sole assumption of weak convergence of $f_\eps$. To this end, we use the following classical variational characterization, see for instance \cite[Lemma 3.5]{Hauray-Mischler-2014}
$$
\int_{\Omega_T} f|\na_v \log f|^2\, \ud t\ud x\ud v = 4\int_{\Omega_T}|\na_v\sqrt f|^2\, \ud t\ud x\ud v  = \sup_{\psi\in C_c^\infty(\Omega_T;\RR^d)} \int_{\Omega_T}f\bigl(-2\na_v\cdot\psi-|\psi|^2\bigr) \, \ud t\ud x\ud v.
$$
For smooth positive functions, this formula follows by integration by parts and completion of the square,
$$
\int_{\Omega_T} \left(2\na_vf\cdot\psi-f|\psi|^2\right) \ud t\ud x\ud v = \int_{\Omega_T} \left(\frac{|\na_vf|^2}{f} -f\left|\psi-\frac{\na_vf}{f}\right|^2 \right)\ud t\ud x\ud v.
$$
The variational characterization extends to nonnegative functions by approximation, and finiteness of the supremum ensures that $\nabla_v\sqrt{f}\in L^2(\Omega_T)$. For any fixed $\psi\in C_c^\infty(\Omega_T;\mathbb R^d)$, the weak convergence of $f_\eps$ yields
\begin{align*}
\int_{\Omega_T}f\bigl(-2\na_v\cdot\psi-|\psi|^2\bigr)\,\ud t\ud x\ud v &= \lim_{\eps\to0} \int_{\Omega_T}f_\eps \bigl(-2\na_v\cdot\psi-|\psi|^2\bigr)\,\ud t\ud x\ud v \\
&\leqslant \liminf_{\eps\to0} 4\int_{\Omega_T}|\na_v\sqrt{f_\eps}|^2 \,\ud t\ud x\ud v .	
\end{align*}
Taking the supremum over $\psi$ therefore yields
$$
4\int_{\Omega_T}|\na_v\sqrt f|^2 \leqslant \liminf_{\eps\to0} 4\int_{\Omega_T}|\na_v\sqrt{f_\eps}|^2.
$$
The relative Fisher information has the analogous characterization 
$$
\int_{\Omega_T}f \left|\na_v\log\left(\frac fF\right)\right|^2 \ud t\ud x\ud v = \sup_{\psi\in C_c^\infty(\Omega_T;\RR^d)} \int_{\Omega_T}f \bigl(-2\na_v\cdot\psi -2\na_v\log F\cdot\psi-|\psi|^2\bigr)\,\ud t\ud x\ud v.
$$
Since $\na_v\log F$ is locally bounded, the expression on the right is again continuous under the weak convergence of $f_\eps$ for each fixed $\psi$. The same argument gives
$$
\int_{\Omega_T}f \left|\na_v\log\left(\frac fF\right)\right|^2 \ud t\ud x\ud v \leqslant \liminf_{\eps\to0} \int_{\Omega_T}f_\eps \left|\na_v\log\left(\frac{f_\eps}{F}\right)\right|^2 \ud t\ud x\ud v.
$$
The relative-entropy and $L^p$ estimates pass to the limit by convex lower semicontinuity. The $|\log F|$-weighted estimate is retained by truncating the nonnegative weight and then using monotone convergence. The estimate for $f|\log f|$ follows from the inequality used above, namely \eqref{ineq: f |log f| leq h(f|F)..}. 

The weak formulation, the uniform $L^p$ bound, and velocity tightness give a representative $f\in C_w([0,T];L^1)$. The mass and Fisher-information bounds also imply $\na_vf \in L^1(\Omega_T)$. Lemma~\ref{lem:L1-linear-VFP}, applied with $\eps=0$ and zero source, therefore gives mass conservation.

For two solutions $f_1,f_2$ associated with the same field $U$, their difference satisfies the same linear equation with zero source and initial datum $f_1(0)-f_2(0)$. Applying Lemma~\ref{lem:L1-linear-VFP} gives
\begin{equation}\label{eq:L1-contraction-linear-VFP}
\|f_1(t)-f_2(t)\|_{L^1} \leqslant \|f_1(0)-f_2(0)\|_{L^1}, \qquad t\in[0,T].
\end{equation}
This proves uniqueness and continuous dependence on the initial datum. Uniqueness makes the solutions obtained on different finite intervals compatible, and hence gives a global solution. Strong time continuity follows from the approximation argument given in the remark below.
\ep

\begin{remark}
For data $f_0=Fh_0$ with $h_0 \in H_F$, strong time continuity follows from the weighted energy bound obtained from \eqref{eq f^eps L^2 H^-1} by Young's inequality, Gr\"onwall's lemma, and passage to the limit, and the kinetic trace argument. Approximation of a general datum by such data, together with \eqref{eq:L1-contraction-linear-VFP}, then gives $f\in C\left(\RR_+;L^1\right)$.
\end{remark}

\begin{remark}
Property~\ref{A4} is used to propagate the $|\log F|$ weight and hence to control $f|\log f|$ and $|\na_v\log F|^2f$. Although the weak $L^p$ bound alone suffices for the distributional limit in the linear equation. They are nevertheless retained here because they are essential for the entropy--energy construction of the coupled system. Recall that Property~\ref{A4} is itself a consequence of Assumptions~\ref{A1}--\ref{A2}.
\end{remark}

\subsubsection{Weighted moments and stability with respect to the prescribed field}

For bounded $U$, velocity moments can be propagated without using the fluid equation or a coupled entropy--energy inequality. We record this fact before proving stability.

\begin{lemma}[Propagation of moments for bounded drifts]
\label{propagation moments reg}
Let $p \in [1,\infty)$ and $r_0 \geqslant 0$. Assume that
$$
U \in L^1_{\mathrm{loc}}\bigl(\RR_+;L^\infty(\TT^d)\bigr) \qquad \text{and} \qquad \langle v\rangle^{r_0} f_0^p
\in L^1(\TT^d\times\RR^d).
$$
Assume that $F$ satisfies Assumptions \ref{A1}--\ref{A2}. Then the solution $f$ of~\eqref{VFP linear} satisfies
\begin{equation}\label{moments L^p reg}
\langle v \rangle^{r_0} f^p \in L^\infty_{\mathrm{loc}}\big(\RR_+; L^1(\TT^d \times \RR^d)\big) \qquad \mbox{ and } \qquad \langle v \rangle^{r_0/2} \big|\na_v (f^{p/2})\big| \in L^2_{\mathrm{loc}}\big(\RR_+; L^2(\TT^d \times \RR^d)\big).
\end{equation}
Moreover, if $p<(d+r_0)/d$, the spatial density $\rho$ satisfies
\begin{equation}\label{rho L^p reg}
\rho \in L^\infty_{\mathrm{loc}}\bigl(\RR_+; L^p(\TT^d)\bigr) .
\end{equation}
More generally, for every $k\in\bigl[0,(r_0-d(p-1))/p\bigr)$, equivalently $p<(d+r_0)/(d+k)$, the spatial moment
$$
m_k(x) := \int_{\RR^d} \langle v\rangle^k f(x,v)\,\ud v
$$
satisfies
\begin{equation}\label{m^k L^p reg}
m_k \in L^\infty_{\mathrm{loc}} \bigl(\RR_+;L^p(\TT^d)\bigr).
\end{equation}
The corresponding bounds depend only on $t$, $p$, $r_0$, $d$, $U$, the equilibrium $F$ and $\ds \int \langle v \rangle^{r_0} f_0^p \, \ud x \ud v$.
\end{lemma}

\noindent \bp The proof is identical to that of Lemma~\ref{propagation moments}. Indeed, since
$$
U\in L^1_{\mathrm{loc}}\bigl(\RR_+;L^\infty(\TT^d)\bigr),
$$
we may repeat the argument of Lemma~\ref{propagation moments} up to estimate~\eqref{estimation of d/dt int v^r f^p dvdx}. Using in addition Property \ref{A3}, we obtain
\begin{align}\label{ineq: moment r_0 in L^p}
\frac{\ud}{\ud t} &\int \langle v \rangle^{r_0} f^{p} \, \ud x \ud v + \frac{4(p-1)}{p}\int \langle v \rangle^{r_0} \left|\na_v f^{\frac p2}\right|^2 \ud x \ud v \nonumber \\
& \qquad\lesssim   \bigl( 1+\|U\|_{L^\infty_x} + \|\Delta_v \log F\|_{L^\infty}\bigr) \int  \langle v \rangle^{r_0} f^{p} \, \ud x \ud v .
\end{align}
Hence, Gr\"onwall's lemma yields the estimates in~\eqref{moments L^p reg}. The estimate~\eqref{rho L^p reg} then follows from the same argument as in Lemma~\ref{propagation moments}. It remains to derive the estimates on the spatial moments.  The case $p=1$ is covered by the preceding item. Let $p >1$ and $k\in \bigl[0,\frac{r_0-d(p-1)}{p}\bigr)$. By H\"older's inequality in the velocity variable,
$$ m_k^p(x) := \left( \int_{\RR^d} \langle v \rangle^k f \, \ud v \right)^p \leqslant  \left(\int_{\RR^d} \langle v \rangle^{r_0} f^p \, \ud v \right) \left(\int_{\RR^d} \langle v \rangle^{-p'(r_0/p-k)} \, \ud v \right)^{p-1},$$
where $p'=p/(p-1)$.
Since $p<(d+r_0)/(d+k)$, we have $ \bigl(k-\tfrac {r_0}p \bigr)p'<-d$, and therefore
$$
\int_{\RR^d} \langle v\rangle^{(k-{r_0}/p)p'}\,\ud v<\infty.
$$
Consequently,
$$
m_k(x)^p \lesssim \int_{\RR^d} \langle v\rangle^{r_0} f^p\,\ud v.
$$
The case $k=0$ gives the estimate for $\rho$.
\ep 

\begin{remark}
At the endpoint $p=1$, the differential inequality \eqref{ineq: moment r_0 in L^p} in the proof only yields the propagation of the weighted mass
$$
\langle v\rangle^{r_0} f \in L^\infty_{\mathrm{loc}}\bigl(\RR_+;L^1(\TT^d\times\RR^d)\bigr),
$$
since the coefficient $4(p-1)/p$ of the weighted velocity-dissipation term vanishes. Nevertheless, for the entropy--energy solutions considered in this paper, the Fisher-information estimate gives
$$
\int_0^T\!\!\int_{\TT^d\times\RR^d} |\na_v\sqrt f|^2\,\ud x \ud v\ud t = \frac14 \int_0^T\!\!\int_{\TT^d\times\RR^d} f|\na_v\log f|^2\,\ud x \ud v\ud t <\infty.
$$
Thus, the unweighted endpoint estimate
$$
\na_v f^{1/2} \in L^2_{\mathrm{loc}}\bigl(\RR_+;L^2(\TT^d\times\RR^d)\bigr)
$$
remains valid. For ${r_0}>0$, however, the corresponding weighted estimate
$\langle v\rangle^{{r_0}/2}\na_v\sqrt f\in L^2$ would require an additional
weighted entropy or weighted Fisher-information assumption.
\end{remark}

\begin{proposition}[Stability and continuous dependence with respect to $U$] \label{prop: stability of f wrt U}
\leavevmode\smallskip

\noindent Assume that the equilibrium $F$ satisfies Assumptions~\ref{A1}--\ref{A2} and  the external vector field $U$ belongs to $L^\infty_{\mathrm{loc}}(\RR_+;L^\infty)$. Let $f$ be the solution to equation~\eqref{VFP linear} with a nonnegative initial datum $f_0$ satisfying  \eqref{assumption f_0 VFP} and \eqref{L^p and moment} with 
$$
r_0 >0 \quad \hbox{and} \quad p\in\bigl(1,1+\tfrac{r_0}{d}\bigr) \cap\bigl(1,2\bigr].
$$
 Then,  the map $(f_0, U)\mapsto f$ is continuous in the following sense. If  $f_1$ and $f_2$ solve~\eqref{VFP linear} with vector fields $U_1$ and $U_2$, respectively. Then, for each $T>0$, there exists a constant $C_T>0$, depending on the initial weighted bounds on $f_1$ and $f_2$, such that
\begin{equation}\label{stability of f wrt U}
\|f_1 - f_2 \|_{L^\infty(0,T;L^1)} \leqslant C_T \|U_1- U_2\|_{L^2(0,T;L^{p'})} + \|f_1(0) - f_2(0) \|_{L^1}.
\end{equation}
\end{proposition}

\noindent\bp Fix $T>0$. Set $\widetilde f:=f_1-f_2$ and $\widetilde U:=U_1-U_2$. The difference satisfies
$$
(\partial_t+v\cdot\na_x)\widetilde f +\na_v\cdot\bigl[(U_2+\na_v\log F)\widetilde f\bigr] -\Delta_v\widetilde f = - \widetilde U\cdot\na_vf_1.
$$
The source term belongs to $L^1$, since $\widetilde U$ is bounded and $\na_vf_1\in L^1\left((0,T)\times\TT^d\times\RR^d\right)$. Lemma~\ref{lem:L1-linear-VFP}, applied with $\eps=0$ and prescribed field $U_2$, gives
$$
\bigl\|\widetilde f(t)\bigr\|_{L^1} \leqslant \bigl\|\widetilde f(0)\bigr\|_{L^1} +\int_0^t\!\!\int_{\TT^d\times\RR^d} \bigl|\widetilde U\bigr|\,|\na_vf_1|\,\ud x\ud v\ud\tau.
$$
The weighted bounds needed below follow from Lemma~\ref{propagation moments reg}, applied to $f_1$ with the prescribed bounded drift $U_1$. H\"older's inequality on $\TT^d\times\RR^d$ gives
\begin{align}\label{int |U| |nabla f|}
\int|\widetilde U|\,|\na_vf_1|\,\ud x\ud v
&\leqslant \left( \int|\widetilde U|^{p'} \langle v\rangle^{-\frac{r_0}{p-1}}\,\ud x\ud v \right)^{1/p'} \left( \int\langle v\rangle^{r_0}|\na_vf_1|^p\,\ud x\ud v \right)^{1/p} \nonumber\\
&\lesssim \bigl\|\widetilde U\bigr\|_{L^{p'}_x} \left( \int\langle v\rangle^{r_0}|\na_vf_1|^p\,\ud x\ud v \right)^{1/p},
\end{align}
where $p'=p/(p-1)$. Here we used the independence of $\widetilde U$ from $v$ and the integrability of $\langle v\rangle^{-r_0/(p-1)}$, which follows from $r_0>d(p-1)$. 

\noindent We claim that
\begin{equation}\label{moment nabla f}
	\int_0^T \! \left(\int \langle v \rangle^{r_0} \bigl|\na_v f \bigr|^p \, \ud x \ud v \right)^{\frac{2}{p}} \ud t \lesssim \sup_{[0,T]} \left(\int \langle v \rangle^{r_0} f^p \, \ud x \ud v \right)^{\frac{2-p}{p}}\int_0^T \!\! \int \langle v \rangle^{r_0} \bigl|\na_v f^{\frac{p}{2}} \bigr|^2  \ud x \ud v \ud t .
\end{equation}
Proof of \eqref{moment nabla f}. We have
\begin{align*}
\int \langle v \rangle^{r_0} \bigl|\na_v f \bigr|^p \, \ud x \ud v &= \left(\frac{2}{p}\right)^p \int \langle v \rangle^{\frac{r_0p}{2}} \bigl|\na_v f^{\frac{p}{2}} \bigr|^p \langle v \rangle^{r_0(1-\frac{p}{2})} f^{\frac{2-p}{2}p} \, \ud x \ud v \\
&\leqslant \left(\frac{2}{p}\right)^p \left(\int \langle v \rangle^{r_0}  f^{p} \, \ud x \ud v	\right)^{\frac{2-p}{2}}  \left(\int \langle v \rangle^{r_0} \bigl|\na_v f^{\frac{p}{2}} \bigr|^2 \, \ud x \ud v	\right)^{\frac{p}{2}}  .
\end{align*}
Therefore,
$$ \int_0^T \! \left(\int \langle v \rangle^{r_0} \bigl|\na_v f \bigr|^p \, \ud x \ud v \right)^{\frac{2}{p}} \ud t \leqslant \left(\frac{2}{p}\right)^2 \, \sup_{[0,T]} \left(\int \langle v \rangle^{r_0} f^p \, \ud x \ud v \right)^{\frac{2-p}{p}}\int_0^T \!\! \int \langle v \rangle^{r_0} \bigl|\na_v f^{\frac{p}{2}} \bigr|^2  \ud x \ud v \ud t .
$$
Combining the preceding renormalized inequality with
\eqref{int |U| |nabla f|} and~\eqref{moment nabla f}, and then integrating 
in time, gives
$$ \bigl\|\widetilde f (t) \bigr\|_{L^1} \leqslant \bigl\|\widetilde f (0) \bigr\|_{L^1} + C \int_0^T \bigl\| \widetilde U \bigr\|_{L^{p'}} \left(\int \langle v \rangle^{r_0} \bigl|\na_v f_1 \bigr|^p \, \ud x \ud v \right)^{\frac{1}{p}} \ud t .$$
The conclusion follows from the Cauchy--Schwarz inequality applied to the last term. This completes the proof.
\ep

\subsection{Approximation of the VFP--NS system}\label{Section:approx-VFPNS}

We now carry out the construction announced at the beginning of this section. The linear kinetic theory is already available. For the fluid equation, we use a Friedrichs scheme as in~\cite[Chapter~2]{CDGG}. We first define the Fourier projections and the approximate initial data. For a prescribed vector field, we solve the kinetic equation, then the fluid equation using the resulting kinetic density and the same prescribed field. We show that the resulting map is a contraction in an exponentially weighted norm on each finite time interval. Banach's theorem then gives a unique fixed point coupling the two equations. Finally, we derive the entropy--energy estimate for the resulting coupled system and show that the truncation is inactive.

\paragraph{The Friedrichs operators.}
For $n\geqslant1$ and any periodic function $u$ on $\TT^d$, define the Fourier truncation operator $J_n$ by
$$
\widehat{J_nu}(k):=\widehat u(k)\mathbf1_{\{|k|\leqslant n\}},\qquad k\in\mathbb Z^d,\qquad \widehat u(k):=\frac1{(2\pi)^d}\int_{\TT^d}u(x)\ue^{-ik\cdot x}\,\ud x.
$$
This definition applies to scalar functions and extends componentwise to vector fields. The operator $J_n$ is a self-adjoint orthogonal projection on $L^2(\TT^d)$ that commutes with spatial derivatives and has a finite-dimensional range consisting of smooth functions. Moreover, it satisfies
\begin{equation}\label{J_n property 1}
J_nJ_{n'}=J_{\min\{n,n'\}}, \qquad J_nu \longrightarrow u\quad\text{in }L^2.
\end{equation}
For every $m\in\RR$ and $u\in H^m$,
$$
\|J_nu\|_{H^m}\leqslant\|u\|_{H^m}, \qquad J_nu \longrightarrow  u\quad\text{in } H^m.
$$
Moreover, for $m\geqslant0$ and $u \in L^2$,
\begin{equation}\label{ineq: J_n L^2 to H^m}
	\|J_nu\|_{H^m}\leqslant\langle n\rangle^m\|u\|_{L^2}.
\end{equation}
Let $\mathbb P$ denote the Leray projector. It is self-adjoint on $L^2$ and commutes with $J_n$. Cauchy--Schwarz and Parseval's identity give
\begin{equation}\label{ineq: Fourier estimates}
	\|J_nu\|_{L^\infty}\leqslant C_n\|u\|_{L^2}, \qquad \|J_n\mathbb Pu\|_{L^2}\leqslant C_n\|u\|_{L^1}, \qquad C_n:=C_d n^{d/2},
\end{equation}
where $C_d$ depends only on the dimension. These estimates also give
\begin{align}\label{L2-estim}
\bigl\|J_n[(J_nu\cdot\na)J_nu]\bigr\|_{L^2} \leqslant \|J_nu\|_{L^\infty}\|\na J_nu\|_{L^2} \leqslant nC_n\|u\|_{L^2}^2.
\end{align}

\paragraph{Approximation of the initial data.}
Let $(f_0,u_0)$ satisfy the assumptions of Theorem~\ref{global weak solutions}. Using the cutoff introduced in Subsection~\ref{subsection reg eq}, set
$$
f_{n,0}(x,v):=\chi(v/n)\min\{f_0(x,v),n\}, \qquad u_{n,0}:=J_nu_0.
$$
Then $f_{n,0}$ is nonnegative, bounded by $n$, and supported in $\TT^d\times B_{2n}$. Moreover, $0\leqslant f_{n,0}\leqslant f_0$ and $f_{n,0}\to f_0$ almost everywhere.
By the same dominated convergence arguments as at the beginning of Subsection~\ref{subsection reg eq}, we obtain 
\begin{equation}\label{eqs: approximation of id}
\begin{gathered}
f_{n,0} \longrightarrow f_0 \quad \text{ strongly in } L^1\cap L^{p_r},\\
\int \mathbf h(f_{n,0}\mid F)\,\ud x\ud v \longrightarrow \int \mathbf h(f_0\mid F)\,\ud x\ud v, \qquad \int|\log F|f_{n,0}\,\ud x\ud v \longrightarrow \int|\log F|f_0\,\ud x\ud v,\\
\int\langle v\rangle^r f_{n,0}^p\,\ud x\ud v \longrightarrow \int\langle v\rangle^r f_0^p\,\ud x\ud v.
\end{gathered}	
\end{equation}
Together with the strong convergence $J_n u_0\to u_0$ in $L^2$, this implies
$$
\mathcal E(f_{n,0},u_{n,0}) \longrightarrow \mathcal E(f_0,u_0).
$$
Finally, boundedness and compact velocity support ensure that $\langle v\rangle^{r_0} f_{n,0}^2\in L^1$ for every ${r_0}>0$, with a bound that may depend on $n$ and ${r_0}$.

\paragraph{Truncation of the prescribed field.}
For $\lambda>0$ and $z\in\RR^d$, set
$$
\mathcal R_\lambda(z):=
\begin{cases}
z,&|z|\leqslant\lambda,\\
\lambda z/|z|,&|z|>\lambda,
\end{cases}
\qquad
\alpha_\lambda(z):=
\begin{cases}
1,&|z|\leqslant\lambda,\\
\lambda/|z|,&|z|>\lambda.
\end{cases}
$$
Thus $\mathcal R_\lambda(z)=\alpha_\lambda(z)z$, $|\mathcal R_\lambda(z)|\leqslant\lambda$, and $0<\alpha_\lambda\leqslant1$. Both maps are globally Lipschitz, and
\begin{equation}\label{R_lambda lipschitz}
	|\mathcal R_\lambda(z)-\mathcal R_\lambda(z')|\leqslant|z-z'|.
\end{equation}
For an arbitrary field \begin{align}\label{tildeu}
 \tilde u\in C\bigl(\RR_+;L^2_\sigma(\TT^d)\bigr),
 \end{align}
we  set
$$
\tilde u_n:=\mathcal R_{\lambda_n}(\tilde u).
$$
where $\lambda_n>0$ is a free parameter depending only on $n$, to be chosen later so that the truncation is inactive at the fixed point. 

\noindent Let $f_n$ be the solution  to ~\eqref{VFP linear} with the prescribed field $U=\tilde u_n$ and initial datum $f_{n,0}$, and define
$$
\rho_n:=\int_{\RR^d}f_n\,\ud v, \qquad j_{F,n}:=-\int_{\RR^d}(\na_v\log F)f_n\,\ud v,
$$
$$
\mathcal S_n:=\alpha_{\lambda_n}(\tilde u) \bigl(j_{F,n}-\rho_n\tilde u_n\bigr).
$$
The resulting system for a prescribed $\tilde u$ is
\begin{subequations}\label{VFPNS_lambda,n}
\begin{align}
\partial_tf_n+v\cdot\na_xf_n +\na_v\cdot\bigl[(\tilde u_n+\na_v\log F)f_n-\na_vf_n\bigr] &=0,\label{VFPNS_n1}\\
\partial_tu_n+J_n\mathbb P[(J_nu_n\cdot\na)J_nu_n]-J_n\Delta u_n &=J_n\mathbb P\mathcal S_n,\label{VFPNS_n2}\\
\na\cdot u_n&=0,\label{VFPNS_n3}
\end{align}
\end{subequations}
with $f_n(0,\cdot)=f_{n,0}$ and $u_n(0,\cdot)=u_{n,0}$.

\begin{remark}
The prescribed field $\tilde u$ and the fluid velocity $u_n$ are independent at this stage. They coincide only after the fixed-point argument. The relation $\mathcal R_{\lambda_n}(z)=\alpha_{\lambda_n}(z)z$ then gives the cancellation needed for the coupled entropy--energy estimate.
\end{remark}

We first study the decoupled system~\eqref{VFPNS_lambda,n} and derive the estimates needed for the fixed-point argument. Throughout the remainder of this subsection, we fix an arbitrary $T>0$ and work on $[0,T]$. By uniqueness of the prescribed-field kinetic and fluid solutions, their restrictions to $[0,T]$ depend only on the restriction of $\tilde u$ to this interval. We then prove the existence of a unique fixed point on $[0,T]$. Uniqueness ensures that the fixed points constructed on different finite intervals agree on their intersections, and hence define a unique global solution to the nonlinear coupled approximation. 

\subsubsection*{Step 1: study of the decoupled VFP--NS system}

\paragraph{The kinetic equation and the force.}
Theorem~\ref{thm: existence for VFPL} gives for the bounded field $\tilde u_n$ a global  unique kinetic solution to \eqref{VFPNS_n1}. Since $|\tilde u_n|\leqslant\lambda_n$, Lemma~\ref{propagation moments reg} applies with $p=2$ and any ${r_0}>0$. In particular, for every $T\geqslant 0$ and  ${r_0}>d+2$,
$$
\sup_{t\in[0,T]}\int_{\TT^d\times\RR^d}\langle v\rangle^{r_0} f_n(t)^2\,\ud x\ud v \leqslant C_{n,T,{r_0}},
$$
where the constant is independent of the input $\tilde u$ defined in \eqref{tildeu}. Property~\ref{A3} and the definition of $\mathcal S_n$  give
\begin{equation}\label{S in L2}
|\mathcal S_n|^2 \lesssim \lambda_n^2 \rho_n^2 + \left( \int_{\RR^d} |\na_v \log F| f_n \, \ud v\right)^2 \lesssim \lambda_n^2\rho_n^2 + \left(\int_{\RR^d} \langle v \rangle f_n \, \ud v \right)^2.
\end{equation}
The spatial-moment estimate~\eqref{m^k L^p reg}, with $p=2$, $k=0,1$, and ${r_0}>d+2$, therefore yields 
$$
\|\mathcal S_n\|_{L^\infty(0,T;L^2)} \lesssim \sup_{t\in[0,T]}\int_{\TT^d\times\RR^d}\langle v\rangle^{r_0} f_n(t)^2\,\ud x\ud v \leqslant C_{n,T,r_0}, \qquad \forall T\geqslant 0.
$$
This bound is independent of $\tilde u$, although it is not uniform in $n$.

\paragraph{The fluid equation.}
For the force constructed above, we solve~\eqref{VFPNS_n2} in the finite-dimensional space $\operatorname{Ran}(J_n\mathbb P)$. The equation can be recast as
$$
\frac{\ud u_n}{\ud t}=F_n(t,u_n),
$$
where
$$
F_n(t,u):=-J_n\mathbb P\big[(J_nu\cdot\nabla)J_nu\big]+J_n\Delta u+J_n\mathbb P\mathcal S_n(t).
$$
Using estimates analogous to~\eqref{L2-estim}, one readily checks that $F_n$ is locally Lipschitz with respect to $u$ in the space $C\left([0,T];L^2(\mathbb{T}^d)\right)$. The Cauchy--Lipschitz theorem therefore yields a unique maximal solution $u_n\in C\left([0,T_{n,\star});L^2(\mathbb T^d)\right)$ taking values in $\operatorname{Ran}(J_n\mathbb P)$, where $T_{n,\star}\in(0,\infty]$ denotes its maximal lifespan. Moreover, since $J_n^2=J_n$ and $J_n$ commutes with $\mathbb P$ and spatial derivatives, applying $J_n$ to~\eqref{VFPNS_n2} shows that $J_nu_n$ satisfies the same Cauchy problem as $u_n$. By uniqueness, we conclude that
$$
J_nu_n=u_n.
$$
Finally, since $u_n \in\operatorname{Ran}(J_n\mathbb P)$, it follows that
$$
\nabla\cdot u_n=0.
$$
We next show that $T_{n,\star}=\infty$. To this end, we test~\eqref{VFPNS_n2} against $u_n$ and use the self-adjointness of $J_n$ and $\mathbb P$, together with the identities $J_nu_n=u_n$ and $\nabla\cdot u_n=0$. The nonlinear transport term vanishes, and~\eqref{S in L2} yields
\begin{align}\label{L2 energy u_n}
\nonumber \frac12\frac{\ud}{\ud t}\|u_n(t)\|_{L^2}^2+\|\nabla u_n(t)\|_{L^2}^2
&\leqslant\|\mathcal S_n(t)\|_{L^2}\|u_n(t)\|_{L^2}\\
&\leqslant C_{n,t}\|u_n(t)\|_{L^2}.
\end{align}
As $C_{n,t}$ is locally integrable in time, Gronwall's type inequality implies that $\|u_n(t)\|_{L^2}$ remains bounded on every finite time interval. The continuation criterion for finite-dimensional ODEs therefore ensures that the maximal lifespan is infinite, namely,
$$
T_{n,\star}=\infty.
$$
Moreover, integrating~\eqref{L2 energy u_n} in time gives
$$
u_n\in L^\infty_{\mathrm{loc}}\left(\mathbb R_+;L^2_\sigma\right)\cap L^2_{\mathrm{loc}}\left(\mathbb R_+;H^1_\sigma\right).
$$
In particular, for every $T>0$, the corresponding bounds on $[0,T]$ are independent of $\tilde u$ introduced in \eqref{tildeu}.
 Furthermore, since $J_nu_n=u_n$, the fluid equation gives
$$
\partial_tu_n = \Delta u_n-J_n\mathbb P[(u_n\cdot\na)u_n] +J_n\mathbb P\mathcal S_n.
$$
For fixed $n$, the Fourier estimates and the energy bound imply, for every $m\geqslant0$,
$$
\Delta u_n,\ J_n\mathbb P[(u_n\cdot\na)u_n] \in  C\bigl([0,T];H^m(\TT^d)\bigr) , \qquad J_n\mathbb P\mathcal S_n\in C\bigl([0,T];H^m(\TT^d)\bigr).
$$
Thus $\partial_tu_n\in C\bigl([0,T];H^m(\TT^d)\bigr)$, and consequently
$$
u_n\in C^1\bigl([0,T];H^m(\TT^d)\bigr) .
$$
For fixed $n$ and $T>0$, the corresponding bounds are independent of $\tilde u$.

\subsubsection*{Step 2: the fixed point.}
Fix $n\geqslant1$ and $T>0$. We work in
$$
X_T:=C\bigl([0,T];L^2_\sigma(\TT^d)\bigr),
$$
endowed, for $\alpha>0$, with the norm
$$
\|\tilde u\|_{\alpha,T} := \sup_{t\in[0,T]} \ue^{-\alpha t}\|\tilde u(t)\|_{L^2}.
$$
Since
$$
\ue^{-\alpha T}\|\tilde u\|_{C([0,T];L^2)} \leqslant \|\tilde u\|_{\alpha,T} \leqslant \|\tilde u\|_{C([0,T];L^2)},
$$
this is a complete norm on $X_T$. The construction in Step 1 defines
$$
\mathcal T_n:X_T\longrightarrow X_T, \qquad \mathcal T_n(\tilde u):=u_n.
$$

\begin{proposition}[Fixed point of $\mathcal T_n$] \label{prop:fixed-point-Tn}
For $\alpha>0$ sufficiently large, depending on $n$, $T$, the equilibrium, and the approximate initial data, $\mathcal T_n$ is a strict contraction on $X_T$. Consequently, $\mathcal T_n$ admits a unique fixed point $u_n = \mathcal T_n (u_n)$.
\end{proposition}

\noindent\bp Let $\tilde u_1,\tilde u_2\in X_T$. Denote by $f_{n,1},f_{n,2}$ the corresponding kinetic solutions, and by
$$
u_{n,1}:=\mathcal T_n(\tilde u_1), \qquad u_{n,2}:=\mathcal T_n(\tilde u_2)
$$
the fluid solutions. Their initial data are identical. We begin with the fluid difference. Set $w:=u_{n,1}-u_{n,2}$. Then $w(0)=0$, $J_n\mathbb Pw=w$, and
$$
\partial_tw-\Delta w +J_n\mathbb P\bigl[ (u_{n,1}\cdot\na)u_{n,1} -(u_{n,2}\cdot\na)u_{n,2} \bigr] = J_n\mathbb P(\mathcal S_{n,1}-\mathcal S_{n,2}).
$$
We test this equation against $w$. Using the self-adjointness of $J_n\mathbb P$, the identity $J_n\mathbb Pw=w$, and
$$
(u_{n,1}\cdot\na)u_{n,1} -(u_{n,2}\cdot\na)u_{n,2} = (w\cdot\na)u_{n,1}+(u_{n,2}\cdot\na)w,
$$
we obtain
$$
\frac12\frac{\ud}{\ud t}\|w\|_{L^2}^2 +\|\na w\|_{L^2}^2 = -\int_{\TT^d}(w\cdot\na)u_{n,1}\cdot w\,\ud x + \int_{\TT^d} J_n\mathbb P(\mathcal S_{n,1}-\mathcal S_{n,2}) \cdot w\,\ud x.
$$
Here the term involving $(u_{n,2}\cdot\na)w$ vanishes by periodicity and incompressibility. The Fourier estimates \eqref{ineq: J_n L^2 to H^m}, \eqref{ineq: Fourier estimates}, and \eqref{L2-estim} give
$$
\left| \int_{\TT^d}(w\cdot\na)u_{n,1}\cdot w\,\ud x \right| \leqslant \|w\|_{L^\infty}\|\na u_{n,1}\|_{L^2}\|w\|_{L^2} \leqslant nC_n\|u_{n,1}\|_{L^2}\|w\|_{L^2}^2,
$$
and
$$
\left| \int_{\TT^d} J_n\mathbb P(\mathcal S_{n,1}-\mathcal S_{n,2}) \cdot w\,\ud x \right| \leqslant C_n\|\mathcal S_{n,1}-\mathcal S_{n,2}\|_{L^1_x} \|w\|_{L^2}.
$$
The energy bounds from Step 1, namely \eqref{L2 energy u_n}, uniform with respect to the prescribed fields, therefore imply
$$
\frac12\frac{\ud}{\ud t}\|w\|_{L^2}^2 +\|\na w\|_{L^2}^2 \leqslant C_{n,T}\|w\|_{L^2}^2 +C_n\|\mathcal S_{n,1}-\mathcal S_{n,2}\|_{L^1_x} \|w\|_{L^2}.
$$
It follows that
$$
\frac{\ud}{\ud t} \|w\|_{L^2} \leqslant C_{n,T}\|w\|_{L^2} +C_n\|\mathcal S_{n,1}-\mathcal S_{n,2}\|_{L^1_x}.
$$
Therefore,
$$
\|w(t)\|_{L^2} \leqslant C_{n,T}\int_0^t\|w(s)\|_{L^2}\,\ud s +C_n\int_0^t \|\mathcal S_{n,1}(s)-\mathcal S_{n,2}(s)\|_{L^1_x}\,\ud s.
$$
Gr\"onwall's lemma yields
$$
\|w(t)\|_{L^2} \leqslant C_n\int_0^t \ue^{C_{n,T}(t-s)} \|\mathcal S_{n,1}(s)-\mathcal S_{n,2}(s)\|_{L^1_x}\,\ud s.
$$
All constants $C_{n,T}$, here and below, are independent of the prescribed fields $\tilde u_i$ and of $\alpha$. Multiplying by $\ue^{-\alpha t}$ and taking the supremum, we obtain, for $\alpha>C_{n,T}$,
\begin{equation}\label{eq:weighted-fluid-difference-fixed-point}
\|w\|_{\alpha,T} \leqslant \frac{C_n}{\alpha-C_{n,T}} \sup_{s\in[0,T]} \ue^{-\alpha s} \|\mathcal S_{n,1}(s)-\mathcal S_{n,2}(s)\|_{L^1_x},
\end{equation}
where we used
$$
\int_0^t \ue^{-(\alpha-C_{n,T})(t-s)}\,\ud s \leqslant \frac1{\alpha-C_{n,T}}.
$$
It remains to estimate the difference of the forces. Set
$$
\widetilde f:=f_{n,1}-f_{n,2}, \qquad \widetilde U:= \mathcal R_{\lambda_n}(\tilde u_1) -\mathcal R_{\lambda_n}(\tilde u_2).
$$
The Lipschitz property~\eqref{R_lambda lipschitz} gives
\begin{equation}\label{ineq tilde U in L^2}
\|\widetilde U(t)\|_{L^2} \leqslant \|\tilde u_1(t)-\tilde u_2(t)\|_{L^2} \leqslant \ue^{\alpha t}\|\tilde u_1-\tilde u_2\|_{\alpha,T}.
\end{equation}
By the definition of the forces,
\begin{align*}
\mathcal S_{n,1}-\mathcal S_{n,2} &= \alpha_{\lambda_n}(\tilde u_1) (j_{F,n,1}-j_{F,n,2}) - \alpha_{\lambda_n}(\tilde u_1) \mathcal R_{\lambda_n}(\tilde u_1) (\rho_{n,1}-\rho_{n,2})\\
&\quad- \alpha_{\lambda_n}(\tilde u_1)\rho_{n,2}\widetilde U + \bigl[ \alpha_{\lambda_n}(\tilde u_1) -\alpha_{\lambda_n}(\tilde u_2) \bigr] \bigl[ j_{F,n,2}-\rho_{n,2}\mathcal R_{\lambda_n}(\tilde u_2) \bigr].
\end{align*}
Using the pointwise estimates
$$
|\alpha_{\lambda_n}(\tilde u_1)| \leqslant 1, \qquad |\alpha_{\lambda_n}(\tilde u_1) -\alpha_{\lambda_n}(\tilde u_2)| \leqslant \lambda_n^{-1}|\tilde u_1-\tilde u_2|, \qquad |\mathcal R_{\lambda_n}(\tilde u_2)| \leqslant \lambda_n,
$$
and Cauchy--Schwarz in $x$ for the last two terms, we obtain
\begin{align}\label{ineq: S_1-S_2 first}
\|\mathcal S_{n,1}-\mathcal S_{n,2}\|_{L^1_x}
&\leqslant \|j_{F,n,1}-j_{F,n,2}\|_{L^1_x} +\lambda_n\|\rho_{n,1}-\rho_{n,2}\|_{L^1_x} + \|\rho_{n,2}\|_{L^2_x}\|\widetilde U\|_{L^2_x} \nonumber \\
&\quad+ \lambda_n^{-1}\|\tilde u_1-\tilde u_2\|_{L^2_x} \left( \|j_{F,n,2}\|_{L^2_x} +\lambda_n\|\rho_{n,2}\|_{L^2_x} \right) \nonumber \\
&\lesssim \left( 1+\lambda_n \right) \int\la v\ra|\widetilde f|\,\ud x\ud v  + \|\tilde u_1-\tilde u_2\|_{L^2_x} \left( \|\rho_{n,2}\|_{L^2_x} + \lambda_n^{-1} \|j_{F,n,2}\|_{L^2_x} \right) ,
\end{align}
where we also used Property~\ref{A3} to estimate $j_{F,n,1}-j_{F,n,2}$. \\
Fix $r_0>d+2$. Since the prescribed drifts $\mathcal R_{\lambda_n}(\tilde u_i)$ are bounded by $\lambda_n$, Lemma~\ref{propagation moments reg}, with $p=2$, gives
$$
\sup_{t\in[0,T]} \int\la v\ra^{r_0}(f_{n,1}^2+f_{n,2}^2)\,\ud x\ud v + \int_0^T\!\!\int \la v\ra^{r_0} \bigl(|\na_vf_{n,1}|^2+\bigl|\na_vf_{n,1}\bigr|^2\bigr) \,\ud x\ud v\ud t \leqslant C_{n,T}.
$$
The spatial-moment estimate~\eqref{m^k L^p reg}, with $p=2$ and $k=0,1$, together with Property~\ref{A3}, then yields
$$
\sum_{i=1}^2 \Bigl( \|\rho_{n,i}\|_{L^\infty(0,T;L^2_x)} +\|j_{F,n,i}\|_{L^\infty(0,T;L^2_x)} \Bigr) \leqslant C_{n,T}.
$$
The density estimate only requires $r_0>d$, whereas the current estimate uses $r_0>d+2$. Therefore, \eqref{ineq: S_1-S_2 first} yields
\begin{equation}\label{ineq: S_1-S_2 second}
	\|\mathcal S_{n,1}-\mathcal S_{n,2}\|_{L^1_x} \leqslant C_{n,T}\left[ \int\la v\ra|\widetilde f|\,\ud x\ud v +\|\tilde u_1-\tilde u_2\|_{L^2_x} \right],
\end{equation}
Thus, it remains to estimate the kinetic difference $\widetilde f$ with the weight $\la v\ra$. Its equation is
$$
(\partial_t+v\cdot\na_x)\widetilde f +\na_v\cdot\left[ \bigl(\mathcal R_{\lambda_n}(\tilde u_2)+\na_v\log F\bigr) \widetilde f \right] -\Delta_v\widetilde f = -\widetilde U\cdot\na_vf_{n,1}.
$$
We shall apply the weighted estimate \eqref{eq:weighted-L1-linear-VFP} of Lemma~\ref{lem:L1-linear-VFP} to this equation, with $\eps=0$, $U=\mathcal R_{\lambda_n}(\tilde u_2)$, initial datum $\widetilde f(0)=0$, and source $-\widetilde U\cdot\na_vf_{n,1}$. We first verify its assumptions. 
The continuity and local gradient assumptions follow from the regularity of the two kinetic solutions. For fixed $n$, the moment estimates established above give
$$
\la v\ra|\widetilde f| \leqslant \la v\ra(f_{n,1}+f_{n,2}) \in L^\infty\bigl(0,T;L^1(\TT^d\times\RR^d)\bigr).
$$
Moreover, the prescribed drift is bounded since
$$
|\mathcal R_{\lambda_n}(\tilde u_2)|\leqslant\lambda_n.
$$
Finally, using the same H\"older argument as in~\eqref{int |U| |nabla f|}, we obtain
$$
\int\la v\ra|\widetilde U|\,|\na_vf_{n,1}|\,\ud x\ud v \leqslant \left(\int_{\RR^d}\la v\ra^{2-r_0}\,\ud v\right)^{1/2} \|\widetilde U\|_{L^2_x} \left( \int\la v\ra^{r_0} \bigl|\na_vf_{n,1}\bigr|^2\,\ud x\ud v \right)^{1/2}.
$$
Since $r_0>d+2$, Cauchy--Schwarz in time and the weighted gradient estimate show that the source is integrable with the weight $\la v\ra$ in space and time.
All the assumptions of the lemma are therefore satisfied, and~\eqref{eq:weighted-L1-linear-VFP} gives
$$
\int\la v\ra|\widetilde f(t)|\,\ud x\ud v \leqslant C_{r_0}\int_0^t \ue^{C_{n,T}(t-s)} \|\widetilde U(s)\|_{L^2_x} \left( \int\la v\ra^{r_0}|\na_vf_{n,1}(s)|^2\,\ud x\ud v \right)^{1/2}\ud s.
$$
Multiplying by $\ue^{-\alpha t}$ and using~\eqref{ineq tilde U in L^2}, we obtain
$$
\ue^{-\alpha t} \int\la v\ra|\widetilde f(t)|\,\ud x\ud v \leqslant C_{r_0}\|\tilde u_1-\tilde u_2\|_{\alpha,T} \int_0^t \ue^{-(\alpha-C_{n,T})(t-s)} \left( \int\la v\ra^{r_0}|\na_vf_{n,1}(s)|^2\,\ud x\ud v \right)^{1/2}\ud s.
$$ 
For $\alpha>C_{n,T}$, Cauchy--Schwarz and the weighted gradient estimate imply
\begin{equation}\label{eq:weighted-kinetic-difference-fixed-point}
\sup_{t\in[0,T]} \ue^{-\alpha t} \int\la v\ra|\widetilde f(t)|\,\ud x\ud v \leqslant \frac{C_{n,T}}{\sqrt{2(\alpha-C_{n,T})}} \|\tilde u_1-\tilde u_2\|_{\alpha,T},
\end{equation}
where we used
$$
\int_0^t \ue^{-2(\alpha-C_{n,T})(t-s)}\,\ud s \leqslant \frac1{2(\alpha-C_{n,T})}.
$$
Returning to the estimate \eqref{ineq: S_1-S_2 second} of the forces, we deduce
\begin{equation}\label{eq:weighted-force-difference-fixed-point}
\sup_{t\in[0,T]} \ue^{-\alpha t} \|\mathcal S_{n,1}(t)-\mathcal S_{n,2}(t)\|_{L^1_x} \leqslant C_{n,T} \left( 1+\frac{C_{n,T}}{\sqrt{2(\alpha-C_{n,T})}} \right) \|\tilde u_1-\tilde u_2\|_{\alpha,T}.
\end{equation}
Combining this estimate with \eqref{eq:weighted-fluid-difference-fixed-point} yields
$$
\|\mathcal T_n(\tilde u_1) -\mathcal T_n(\tilde u_2)\|_{\alpha,T} \leqslant \frac{C_nC_{n,T}}{\alpha-C_{n,T}} \left( 1+\frac{C_{n,T}}{\sqrt{2(\alpha-C_{n,T})}} \right) \|\tilde u_1-\tilde u_2\|_{\alpha,T}.
$$
The coefficient on the right tends to zero as $\alpha\to\infty$. Choosing $\alpha$ sufficiently large makes $\mathcal T_n$ a strict contraction on the complete space $X_T$. Banach's fixed-point theorem therefore gives a unique $u_n\in X_T$ such that
$$
u_n=\mathcal T_n(u_n).
$$
This completes the proof of Proposition~\ref{prop:fixed-point-Tn}.
\ep

\subsubsection*{Step 3: study of the approximate coupled VFP--NS system}

Proposition~\ref{prop:fixed-point-Tn} provides a unique solution of system~\eqref{VFPNS_lambda,n} with $\tilde u=u_n$ on every finite time interval $[0,T]$. More precisely, the pair $(f_n,u_n)$ solves the truncated coupled system
$$
\left\{
\begin{aligned}
&\partial_tf_n+v\cdot\na_xf_n +\na_v\cdot\bigl[(\mathcal R_{\lambda_n}(u_n)+\na_v\log F)f_n-\na_vf_n\bigr]=0,\\
&\partial_tu_n+J_n\mathbb P[(u_n\cdot\na)u_n]-\Delta u_n +J_n\mathbb P\left( \alpha_{\lambda_n}(u_n)\int_{\RR^d}(\mathcal R_{\lambda_n}(u_n)+\na_v\log F)f_n\,\ud v \right)=0,\\
&\na\cdot u_n=0.
\end{aligned}
\right.
$$
The parameter $\lambda_n>0$ has been left arbitrary up to this point. We will first use uniqueness to obtain a global solution of the truncated coupled system. We will then establish its entropy--energy estimate and use it to choose $\lambda_n$ so that the truncation is inactive. This will show that $(f_n,u_n)$ solves the nonlinear coupled approximation
\begin{subequations}\label{eq:VFPNS-reg}
\begin{align}
\partial_tf_n+v\cdot\na_xf_n +\na_v\cdot\bigl[(u_n+\na_v\log F)f_n-\na_vf_n\bigr]&=0, \label{VFPNS_n1-fixed point} \\
\partial_tu_n+J_n\mathbb P[(u_n\cdot\na)u_n]-\Delta u_n +J_n\mathbb P\left( \int_{\RR^d}(u_n+\na_v\log F)f_n\,\ud v \right)&=0, \label{VFPNS_n2-fixed point} \\
\na\cdot u_n&=0.
\end{align}
\end{subequations}

These properties are summarized in the following proposition.

\begin{proposition}\label{prop: solutions of VFPNS reg}
Suppose that $F$ satisfies Assumptions~\ref{A1}--\ref{A2}, and let $(f_{n,0},u_{n,0})$ be the approximate initial data constructed above. For every $n\geqslant1$, the system~\eqref{eq:VFPNS-reg} admits a unique global solution $(f_n,u_n)$. Moreover, for every $t\geqslant0$, this solution satisfies the approximate entropy--energy inequality
\begin{align}\label{energy-entropy ineq_lambda,n}
\mathcal E(f_n(t),u_n(t)) &+\int_0^t\!\!\int_{\TT^d}|\na u_n|^2\,\ud x\ud\tau \nonumber\\
&+\int_0^t\!\!\int_{\TT^d\times\RR^d} \left|u_n-\na_v\log\left(\frac{f_n}{F}\right)\right|^2 f_n\,\ud x\ud v\ud\tau \leqslant\mathcal E(f_{n,0},u_{n,0}).
\end{align}
Consequently, the entropy--energy bound is uniform in $n$.
\end{proposition}

\noindent\bp We first show that the fixed points obtained on different finite intervals are compatible. Let $0<T_1<T_2$. By uniqueness of the prescribed-field kinetic and fluid equations, the restriction to $[0,T_1]$ of the fixed point constructed on $[0,T_2]$ is a fixed point of the same construction on $[0,T_1]$. Uniqueness in Proposition~\ref{prop:fixed-point-Tn} therefore implies that the two fluid solutions coincide on $[0,T_1]$. The corresponding kinetic solutions coincide as well. Thus the construction defines a unique global coupled pair $(f_n,u_n)$ solving~\eqref{VFPNS_lambda,n} with
$$
\tilde u=u_n=J_nu_n, \qquad \tilde u_n=\mathcal R_{\lambda_n}(u_n).
$$
Moreover, the time continuity and finite Fourier support of the fluid solution give
$$
u_n\in C\bigl(\RR_+;H^m(\TT^d)\bigr) \qquad\text{for every }m\geqslant0.
$$
We next test the kinetic equation against $\log(f_n/F)$ and the fluid equation against $u_n$. The logarithmic test is justified as in the proof of Proposition~\ref{prop: uniform bounds} and gives
$$
\frac{\ud}{\ud t} \int_{\TT^d\times\RR^d} \mathbf h(f_n\mid F)\,\ud x\ud v +\int_{\TT^d\times\RR^d} f_n\left|\na_v\log\left(\frac{f_n}{F}\right)\right|^2 \ud x\ud v \leqslant \int_{\TT^d\times\RR^d} \mathcal R_{\lambda_n}(u_n)\cdot \na_v\log\left(\frac{f_n}{F}\right) f_n\,\ud x\ud v.
$$
For the fluid equation, we use the self-adjointness of $J_n\mathbb P$ and the identities
$$
J_n\mathbb Pu_n=u_n, \qquad \alpha_{\lambda_n}(u_n)u_n =\mathcal R_{\lambda_n}(u_n).
$$
The convection term vanishes by periodicity and incompressibility. Consequently,
$$
\frac12\frac{\ud}{\ud t}\int_{\TT^d}|u_n|^2\,\ud x +\int_{\TT^d}|\na u_n|^2\,\ud x = \int_{\TT^d}u_n\cdot J_n\mathbb P\mathcal S_n\,\ud x = \int_{\TT^d} \mathcal R_{\lambda_n}(u_n)\cdot \bigl(j_{F,n}-\rho_n\mathcal R_{\lambda_n}(u_n)\bigr) \,\ud x.
$$
Since $\mathcal R_{\lambda_n}(u_n)$ is independent of $v$, integration by parts gives
$$
\int_{\TT^d\times\RR^d} \mathcal R_{\lambda_n}(u_n)\cdot\na_vf_n\,\ud x\ud v=0.
$$
By the definition of $j_{F,n}$, we therefore have
$$
\int_{\TT^d} \mathcal R_{\lambda_n}(u_n)\cdot j_{F,n}\,\ud x = -\int_{\TT^d\times\RR^d} \mathcal R_{\lambda_n}(u_n)\cdot\na_v\log F\, f_n\,\ud x\ud v = \int_{\TT^d\times\RR^d} \mathcal R_{\lambda_n}(u_n)\cdot \na_v\log\left(\frac{f_n}{F}\right) f_n\,\ud x\ud v.
$$
Thus the fluid energy identity becomes
$$
\frac12\frac{\ud}{\ud t}\int_{\TT^d}|u_n|^2\,\ud x +\int_{\TT^d}|\na u_n|^2\,\ud x = \int_{\TT^d\times\RR^d} \mathcal R_{\lambda_n}(u_n)\cdot \left[ \na_v\log\left(\frac{f_n}{F}\right)-\mathcal R_{\lambda_n}(u_n)\right] f_n\,\ud x\ud v .
$$
Adding the kinetic entropy inequality and the fluid energy identity yields
\begin{equation}\label{ineq:entropy-energy with R_lambda}
\frac{\ud}{\ud t}\mathcal E(f_n,u_n) +\int_{\TT^d}|\na u_n|^2\,\ud x +\int_{\TT^d\times\RR^d} \left| \mathcal R_{\lambda_n}(u_n) -\na_v\log\left(\frac{f_n}{F}\right) \right|^2f_n\,\ud x\ud v \leqslant0.
\end{equation}
Integration in time gives, in particular,
$$
\frac12\|u_n(t)\|_{L^2}^2 \leqslant\mathcal E(f_n(t),u_n(t)) \leqslant\mathcal E(f_{n,0},u_{n,0}) .
$$
The right-hand side is independent of $\lambda_n$, so we may now specify the truncation threshold. Choose $C_0>0$ such that
$$
2\sup_n\mathcal E(f_{n,0},u_{n,0})\leqslant C_0^2,
$$
and fix
$$
\lambda_n:= C_n C_0.
$$
Since $J_nu_n=u_n$, the Fourier bound \eqref{ineq: Fourier estimates} gives, 
$$
\|u_n\|_{L^\infty((0,T)\times\TT^d)} \leqslant C_n \|u_n\|_{L^\infty(0,T;L^2(\TT^d))} \leqslant C_nC_0=\lambda_n.
$$
Consequently,
$$
\mathcal R_{\lambda_n}(u_n)=u_n, \qquad \alpha_{\lambda_n}(u_n)=1, \qquad \mathcal S_n=j_{F,n}-\rho_nu_n.
$$
Thus $(f_n,u_n)$ solves~\eqref{eq:VFPNS-reg}. Substituting these identities into the preceding differential inequality \eqref{ineq:entropy-energy with R_lambda} and integrating in time yields \eqref{energy-entropy ineq_lambda,n}, first for almost every time and then for every time by the time representatives of the kinetic and fluid solutions. The entropy--energy bound is uniform in $n$. Continuing the construction on successive finite intervals, with the propagated bounds at each endpoint and the same $\lambda_n$, gives a global approximate solution.
Finally, any other solution in the same class satisfies the same entropy--energy estimate and has its fluid velocity in $\operatorname{Ran}(J_n\mathbb P)$. The same Fourier bound therefore makes its truncation inactive. It is consequently a fixed point of the truncated construction and coincides with $(f_n,u_n)$ by Proposition~\ref{prop:fixed-point-Tn}.
\ep

\subsection{Compactness and proof of Theorem~\ref{global weak solutions}}\label{Section:weak-limit}

The approximate solutions are now coupled, the truncation is inactive, and the entropy--energy estimate is uniform in $n$. We fix $T>0$, establish compactness on $[0,T]$, and pass to the limit in both equations.

\begin{remark}{\bf (Diagonal extraction in time)} \label{rem:global-time-diagonal}
Since weak uniqueness is not available in the general setting, solutions constructed independently on different intervals need not be compatible on their intersections.  We therefore perform the approximation on the whole half-line and establish uniform estimates on every interval $[0,k]$, $k\in\mathbb N$.  A diagonal extraction then yields a single subsequence converging on every compact time interval.  The corresponding limits are compatible and define one global weak solution on $\mathbb R_+$.
\end{remark}

\noindent \emph{Proof of Theorem~\ref{global weak solutions}.} We now use the results of the previous subsections to construct one global weak solution to \eqref{VFPNS}. Throughout this subsection, $(f_0,u_0)$ satisfies the assumptions of Theorem~\ref{global weak solutions}. For every $n$, let $(f_n,u_n)$ denote the solution to the approximate system~\eqref{eq:VFPNS-reg} given by Proposition~\ref{prop: solutions of VFPNS reg}, with the initial data chosen in the previous subsection, more precisely in \eqref{eqs: approximation of id}:
$$
f_n(0)=f_{n,0},\qquad u_n(0)=u_{n,0}=J_nu_0.
$$
By the choice of $\lambda_n$, the truncation is inactive at the fixed point. All estimates below are understood on $[0,T]$. We use the diagonal extraction of Remark~\ref{rem:global-time-diagonal} at the end of the proof.

\subsubsection*{A uniform priori estimates}

The approximate entropy--energy inequality \eqref{energy-entropy ineq_lambda,n} and the uniform bounds on the initial data imply that $(u_n)$ is uniformly bounded in $n$ in $L^\infty(0,T;L^2(\TT^d))\cap L^2(0,T;H^1(\TT^d))$. Moreover, using the initial bounds in~\eqref{eqs: approximation of id} and the coupled kinetic dissipation, we argue as in the proof of Proposition~\ref{prop: uniform bounds} to obtain
\begin{equation}\label{entropy f^m}
\sup_{t\in[0,T]} \int_{\TT^d\times\RR^d} f_n(t)\bigl(1+|\log F|+|\log f_n(t)|\bigr)\, \ud x\ud v \leqslant C_T,
\end{equation}
where $C_T$ is independent of $n$.
Combining these bounds with Lemmas~\ref{propagation L^p norm} and~\ref{propagation moments} yields estimates~\eqref{f in L^infty L^p}--\eqref{rho theorem Lp} of Theorem \ref{global weak solutions}, uniformly in $n$. Thus, all the a priori estimates established in Subsection~\ref{Subsection a priori estimates} hold for the approximate solutions $(f_n,u_n)$ with constants independent of $n$.

\subsubsection*{Limits}

We now let $n\to\infty$. All estimates below are uniform in $n$, and all convergences are understood after extraction of a subsequence. 

\paragraph{Passage to the limit in the linear terms.}
The a priori estimates provided by Lemmas~\ref{propagation L^p norm} and~\ref{propagation moments} yield the existence of a function $f$ such that
$$
f_n\rightharpoonup^* f \quad\text{in}\quad L^\infty\bigl(0,T;L^{p_r}(\TT^d\times\RR^d)\bigr).
$$
The entropy bound gives uniform integrability. In addition, since $r>d(p-1)$, the weighted $L^p$ estimate gives uniform tightness in velocity. Indeed,
$$
\int_{|v|>R}f_n \, \ud v \leqslant \left(\int\langle v\rangle^r(f_n)^p\, \ud v\right)^{1/p} \left(\int_{|v|>R}\langle v\rangle^{-r/(p-1)}\,\ud v\right)^{1/p'},
$$
and the last factor tends to zero as $R\to\infty$, uniformly in $n$. The Dunford--Pettis theorem therefore yields
$$
f_n\rightharpoonup f \qquad\text{weakly in } \ L^1\bigl((0,T) \times\TT^d\times\RR^d\bigr).
$$
Using the same velocity truncation and the uniform tail estimate, we identify the weak-$^*$ limit of the spatial densities:
\begin{equation}\label{eq:rho-n-weak-star}
\rho_n\rightharpoonup^*\rho:=\int_{\RR^d}f\,\ud v \quad\text{in }L^\infty\bigl(0,T;L^p(\TT^d)\bigr).
\end{equation}
These convergences are sufficient to pass to the limit in every linear term of the weak formulation of equation~\eqref{VFPNS_n1-fixed point}. The term involving $u_nf_n$ is treated by the same weak--strong argument as the product $\rho_n u_n$ below. 

We now turn to the limit passage in the most delicate terms of system~\eqref{eq:VFPNS-reg}.  To pass to the limit in the first forcing term
$$
j_{F,n}:=-\int_{\RR^d}\na_v\log F\,f_n\,\ud v,
$$
we introduce the truncations
$$
j_{F,R,n}:=-\int_{\RR^d}\na_v\log F\, \mathbf1_{\{|\na_v\log F|\leqslant R\}}f_n\,\ud v, \qquad j_{F,R}:=-\int_{\RR^d}\na_v\log F\, \mathbf1_{\{|\na_v\log F|\leqslant R\}}f\,\ud v,
$$
and set
$$
j_F:=-\int_{\RR^d}\na_v\log F\,f\,\ud v.
$$
The uniform bound on $|\na_v\log F|^2f_n$ in $L^1\left((0,T)\times\TT^d\right)$ also holds for $f$ by weak lower semicontinuity.
Let $\phi\in C_c(\RR_+\times\TT^d;\RR^d)$, and choose $T>0$ such that $\phi(t,\cdot)=0$ for $t\geqslant T$. We decompose
$$
\begin{aligned}
\left|\int_0^T\!\!\int_{\TT^d}(j_{F,n}-j_F)\cdot\phi\,\ud x\ud t\right| &\leqslant \left|\int_0^T\!\!\int_{\TT^d}(j_{F,n}-j_{F,R,n})\cdot\phi\,\ud x\ud t\right|\\
&\quad+ \left|\int_0^T\!\!\int_{\TT^d}(j_{F,R,n}-j_{F,R})\cdot\phi\,\ud x\ud t\right| + \left|\int_0^T\!\!\int_{\TT^d}(j_{F,R}-j_F)\cdot\phi\,\ud x\ud t\right|.
\end{aligned}
$$
For fixed $R$, the truncated coefficient $\na_v\log F\, \mathbf1_{\{|\na_v\log F|\leqslant R\}}$ is bounded. The weak convergence of $f_n$ therefore gives
$$
\int_0^T\!\!\int_{\TT^d}j_{F,R,n}\cdot\phi\,\ud x\ud t \longrightarrow \int_0^T\!\!\int_{\TT^d}j_{F,R}\cdot\phi\,\ud x\ud t.
$$
Moreover,
$$
\begin{aligned}
\|j_{F,n}-j_{F,R,n}\|_{L^1((0,T)\times\TT^d)} &\leqslant \int_0^T\!\!\int_{\TT^d\times\{|\na_v\log F|>R\}} |\na_v\log F|f_n\,\ud x\ud v\ud t\\
&\leqslant \frac1R\int_0^T\!\!\int_{\TT^d\times\RR^d} |\na_v\log F|^2f_n\,\ud x\ud v\ud t \leqslant\frac{C_T}{R},
\end{aligned}
$$
uniformly in $n$. The same estimate holds for $\|j_F-j_{F,R}\|_{L^1((0,T)\times\TT^d)}$. Taking the limit superior as $n\to\infty$ in the preceding decomposition thus yields
$$
\limsup_{n\to\infty} \left|\int_0^T\!\!\int_{\TT^d}(j_{F,n}-j_F)\cdot\phi\,\ud x\ud t\right| \leqslant \frac{2C_T}{R}\|\phi\|_{L^\infty}.
$$
Letting $R\to\infty$, we conclude that
$$
j_{F,n}\longrightarrow j_F \qquad \text{ in } \ \mathcal D\bigl([0,\infty)\times\TT^d\bigr) .
$$

\paragraph{Passage to the limit in the nonlinear terms.}
Set $p_\star:=2p/(p+1)$. We first establish the strong compactness of the fluid velocity.  The Cauchy--Schwarz inequality in velocity, followed by H\"older's inequality in space and integration in time, shows that the force term
$$
\mathcal S_n:=j_{F,n}-\rho_nu_n = -\int_{\RR^d}(u_n+\na_v\log F)f_n\,\ud v
$$
is uniformly bounded with respect to $n$ in $L^2\left(0,T;L^{p_\star}(\TT^d)\right)$. More precisely,
$$
\int_0^T\|\mathcal S_n\|_{L^{p_\star}}^2\,\ud t \leqslant \|\rho_n\|_{L^\infty(0,T;L^p)}\int_0^T\!\!\int_{\TT^d\times\RR^d} |u_n+\na_v\log F|^2f_n\,\ud x\ud v\ud t \leqslant C_T.
$$
Fix $N>d/2$. The embedding $H^N(\TT^d)\hookrightarrow L^\infty(\TT^d)$ and the uniform boundedness of $J_n$ and $\mathbb P$ on Sobolev spaces imply
$$
\|J_n\mathbb P[(u_n\cdot\na)u_n]\|_{H^{-N}} \leqslant C\|u_n\|_{L^2}\|\na u_n\|_{L^2}.
$$
Also, $L^{p_\star}(\TT^d)\hookrightarrow H^{-N}(\TT^d)$. Equation~\eqref{VFPNS_n2-fixed point} and the fluid energy bounds therefore give
$$
\|\partial_tu_n\|_{L^2(0,T;H^{-N})} \leqslant C\Bigl( \|u_n\|_{L^\infty(0,T;L^2)} \|\na u_n\|_{L^2(0,T;L^2)} + \|\na u_n\|_{L^2(0,T;L^2)} +\|\mathcal S_n\|_{L^2(0,T;L^{p_\star})} \Bigr) \leqslant C_T.
$$
Consequently,
$$
u_n\rightharpoonup^*u \quad\text{in }L^\infty\bigl(0,T;L^2(\TT^d)\bigr) \qquad \text{ and } \qquad  \na u_n\rightharpoonup\na u \quad\text{in }L^2\bigl(0,T;L^2(\TT^d)\bigr).
$$
The Aubin--Lions--Simon compactness theorem \cite{Simon-compactness} yields
$$
u_n\longrightarrow u \quad\text{strongly in }L^2\bigl((0,T)\times\TT^d\bigr), \qquad u_n\longrightarrow u \quad\text{almost everywhere in } (0,T)\times\TT^d.
$$
By interpolation with the uniform $L^2(0,T;H^1)$ bound, we also obtain
\begin{equation}\label{u_n to u in L^2 L^q}
u_n\longrightarrow u \quad\text{in }L^2\bigl(0,T;L^q(\TT^d)\bigr),
\end{equation}
for every $q\in[2,\infty)$ if $d=2$, and every $q\in[2,2d/(d-2))$ if $d\geqslant3$.

We now identify the two nonlinear coupling terms. The estimates established above give
$$
\begin{aligned}
\int_0^T\!\!\int_{\TT^d}\rho_n|u_n|^2\,\ud x\ud t &= \int_0^T\!\!\int_{\TT^d\times\RR^d}|u_n|^2f_n\,\ud x\ud v\ud t\\
&\leqslant 2\int_0^T\!\!\int_{\TT^d\times\RR^d} \left( |u_n+\na_v\log F|^2+|\na_v\log F|^2 \right)f_n\,\ud x\ud v\ud t \leqslant C_T.
\end{aligned}
$$
The same H\"older inequality used to estimate $\mathcal S_n$ applies to the identities
$$
|\rho_nu_n|^{p_\star} =(\rho_n|u_n|^2)^{p/(p+1)}\rho_n^{p/(p+1)}, \qquad |u_nf_n|^{p_\star} =(|u_n|^2f_n)^{p/(p+1)}f_n^{p/(p+1)}.
$$
Since $\rho_n$ and $f_n$ are uniformly bounded in $L^\infty\left(0,T;L^p(\TT^d)\right)$ and $L^\infty\left(0,T;L^p(\TT^d\times\RR^d)\right)$ respectively, we obtain
$$
\begin{aligned}
\int_0^T\|\rho_nu_n\|_{L^{p_\star}(\TT^d)}^2\,\ud t &\leqslant \|\rho_n\|_{L^\infty(0,T;L^p)} \int_0^T\!\!\int_{\TT^d}\rho_n|u_n|^2\,\ud x\ud t \leqslant C_T,\\
\int_0^T\|u_nf_n\|_{L^{p_\star}(\TT^d\times\RR^d)}^2\,\ud t &\leqslant \|f_n\|_{L^\infty(0,T;L^p)} \int_0^T\!\!\int_{\TT^d\times\RR^d}|u_n|^2f_n\,\ud x\ud v\ud t \leqslant C_T.
\end{aligned}
$$
By reflexivity, both product sequences have weak limits in the corresponding mixed Lebesgue spaces. We identify these limits using Lemma~\ref{lem:density-velocity-product}, with $p_1=p$ and $p_2=p_\star$. For $\rho_nu_n$, we apply the lemma on $(0,T)\times\TT^d$, using~\eqref{eq:rho-n-weak-star} and the almost-everywhere convergence of $u_n$. For $u_nf_n$, we regard $u_n$ as a function of $(t,x,v)$ independent of $v$ and apply the lemma on $(0,T)\times\TT^d\times B_R$, for every $R>0$. The required weak $L^p$ convergence of $f_n$ on these sets follows from the preceding bounds and its weak $L^1$ convergence. Thus,
$$
\rho_nu_n\rightharpoonup\rho u \quad\text{in }L^2\bigl(0,T;L^{p_\star}(\TT^d)\bigr),
$$
and
\begin{equation}\label{eq:un-fn-weak-convergence}
u_nf_n\rightharpoonup uf \quad\text{in }L^2\bigl(0,T;L^{p_\star}(\TT^d\times\RR^d)\bigr).
\end{equation}
In particular, both products converge in the sense of distributions.

\begin{remark}
One may also identify $\rho_nu_n$ directly by combining the weak-$^*$ convergence of $\rho_n$ in $L^\infty(0,T;L^p(\TT^d))$ with the strong convergence~\eqref{u_n to u in L^2 L^q}. This requires choosing $q>p'$ below the Sobolev exponent. Together with the condition $r>d(p-1)$ used to control $\rho_n$, this leads to
$$
\frac{2d}{d+2}<p<1+\frac rd.
$$
Within the range $r\leqslant2$ covered by Lemma~\ref{propagation moments}, this interval is nonempty precisely when
$$
r\in\left(\frac{d(d-2)}{d+2},2\right],
$$
which is possible only for $d\in\{2,3,4\}$.
The restriction $r\leqslant2$ corresponds to the range in which that lemma closes the weighted estimates using the entropy--energy dissipation and the fluid energy regularity
$$
u\in L^\infty\bigl(0,T;L^2(\TT^d)\bigr) \cap L^2\bigl(0,T;H^1(\TT^d)\bigr).
$$
For $d\geqslant5$, the direct argument would require $r>d(d-2)/(d+2)>2$. Even when $f$ is bounded, the standard interpolation estimate for such moments involves the norm of $u$ in $L^1(0,T;L^{r+d}(\TT^d))$, whose spatial exponent exceeds $2d/(d-2)$. Closing the estimates in this way would therefore impose additional integrability on the fluid velocity, beyond that supplied by the energy bounds.
The bounded continuous functions $z\mapsto1/(1+|z|)$ and $z\mapsto z/(1+|z|)$ used in Lemma~\ref{lem:density-velocity-product} allow us instead to identify the product by weak--strong duality for every $p>1$ and every dimension $d\geqslant2$, using only the energy regularity of the fluid velocity.
\end{remark}

\begin{remark}
Additional compactness of the spatial density can also be obtained by velocity averaging. Indeed, the kinetic equation reads
$$
\partial_tf_n+v\cdot\na_xf_n=-\na_v\cdot G_n, \qquad G_n:=(u_n+\na_v\log F)f_n-\na_vf_n.
$$
The uniform $L^p$ and dissipation estimates imply
$$
\int_0^T \|G_n\|_{L^{p_\star}(\TT^d\times\RR^d)}^2\,\ud t \leqslant C_T.
$$
Since $1<p_\star<2$, both $f_n$ and $G_n$ are uniformly bounded in $L^{p_\star}$ on bounded velocity sets. The velocity averaging lemma therefore gives local strong compactness of the averages
$$
\rho_n^\psi:=\int_{\RR^d}\psi(v)f_n\,\ud v, \qquad \psi\in C_c^\infty(\RR^d).
$$
Together with their uniform bound in $L^\infty\bigl(0,T;L^p(\TT^d)\bigr)$, this yields, after extraction,
$$
\rho_n^\psi\longrightarrow \rho^\psi:=\int_{\RR^d}\psi(v)f\,\ud v \quad\text{strongly in }L^s\bigl((0,T)\times\TT^d\bigr),
$$
for some $s\in(1,p_\star)$. Moreover, the weighted $L^p$ estimate gives
$$
\left\| \rho_n-\int_{\RR^d}\chi_{1/R}(v)f_n\,\ud v \right\|_{L^\infty(0,T;L^p)} \leqslant C_T\left( \int_{|v|>R}\la v\ra^{-r/(p-1)}\,\ud v \right)^{1/p'}.
$$
Since $r>d(p-1)$, the right-hand side tends to zero as $R\to\infty$, uniformly in $n$. Applying the preceding compactness result with $\psi=\chi_{1/R}$ and then letting $R\to\infty$ therefore gives
$$
\rho_n\longrightarrow\rho \quad \text{ strongly in } \, L^s\bigl((0,T)\times\TT^d\bigr).
$$
This additional use of velocity averaging is not needed in Lemma~\ref{lem:density-velocity-product}.
\end{remark}

\begin{remark}
The passage to the limit in the coupling terms differs from that in~\cite{Me-Va--GWS,Chae-Kang}. Here, the uniform dissipative estimates and the almost-everywhere convergence of $u_n$ allow us to apply Lemma~\ref{lem:density-velocity-product} directly. No compensated compactness result, such as~\cite[Lemma~5.1]{Lions}, is required.
\end{remark}

The convergence in the nonlinear convection term $u_n \cdot \na u_n$ is standard, as it follows directly from the strong convergence of $u_n$ in $L^2\left(0,T;L^q(\TT^d)\right)$, for some $q \geqslant 2$, together with the weak convergence of $\na u_n$. 
The Fourier projections are removed by self-adjointness and~\eqref{J_n property 1}. More precisely, $J_n\varphi\to\varphi$ in every Sobolev norm for a smooth test function $\varphi$. For divergence-free fluid tests, $\mathbb P\varphi=\varphi$, so the Leray projector disappears as well. 
Finally, for a smooth test function $\varphi$ compactly supported in velocity, convergence~\eqref{eq:un-fn-weak-convergence} gives
$$
\int_0^T\!\!\int_{\TT^d} u_n\cdot\left(\int_{\RR^d}f_n\na_v\varphi\,\ud v\right)\ud x\ud t \longrightarrow \int_0^T\!\!\int_{\TT^d} u\cdot\left(\int_{\RR^d}f\na_v\varphi\,\ud v\right)\ud x\ud t.
$$
This identifies the nonlinear kinetic term in the weak formulation of~\eqref{VFPNS_n1-fixed point}. 

We finish the proof by passing to the limit in the entropy--energy inequality and recovering the initial data. \smallskip

\noindent\emph{Identification and lower semicontinuity of the kinetic dissipation.}
Set $\Omega_T:=(0,T)\times\TT^d\times\RR^d$. The uniform bound on
$$
G_n:=\bigl(u_n+\na_v\log F\bigr)f_n-\na_vf_n
$$
gives, after extraction,
$$
G_n\rightharpoonup G \quad\text{in }L^2\bigl(0,T;L^{p_\star}(\TT^d\times\RR^d)\bigr).
$$
The convergence of the kinetic coupling established above, the weak convergence of $f_n$, and the local boundedness of $\na_v\log F$ identify
\begin{equation}\label{eq:identification-limit-flux}
G=\bigl(u+\na_v\log F\bigr)f-\na_vf
\end{equation}
in the sense of distributions. Convex lower semicontinuity of the integral associated with $(z,\xi)\mapsto|\xi|^2/z$ therefore gives, for every nonnegative $\zeta\in C_c((0,T))$,
\begin{equation}\label{eq:lsc-kinetic-dissipation-detailed}
\int_{\Omega_T}\zeta(t)\frac{|G|^2}{f}\,\ud t\ud x\ud v \leqslant \liminf_{n\to\infty} \int_{\Omega_T}\zeta(t)\frac{|G_n|^2}{f_n}\,\ud t\ud x\ud v.
\end{equation}
Applying the same argument to the pairs $(f_n,\na_vf_n)$ gives
\begin{equation}\label{eq:absolute-Fisher-limit}
\int_{\Omega_T}\frac{|\na_vf|^2}{f}\,\ud t\ud x\ud v \leqslant \liminf_{n\to\infty} \int_{\Omega_T}\frac{|\na_vf_n|^2}{f_n}\,\ud t\ud x\ud v <\infty.
\end{equation}
The relative entropy is lower semicontinuous under weak $L^1$ convergence, since its density 
$$  z\longmapsto \mathbf h(z \mid F) = z\log(z/F)-z+F $$
 is nonnegative and convex. The fluid energy and dissipation are lower semicontinuous under the corresponding weak $L^2$ convergences. Multiplying the integrated inequality~\eqref{energy-entropy ineq_lambda,n} by a nonnegative test function of time, integrating in time, and passing to the limit therefore gives~\eqref{entropy-energy-dissipation} for almost every time.  \\

\noindent\emph{Time representatives and initial traces.}
The equations, together with the uniform bounds, uniform integrability, and velocity tightness established above, yield representatives satisfying
$$
f\in C_w\bigl([0,T];L^1(\TT^d\times\RR^d)\bigr), \qquad u\in C_w\bigl([0,T];L^2(\TT^d)\bigr).
$$
Passing to the limit in the integrated weak formulations and using the strong convergence of the approximate initial data give
$$
f(0)=f_0,\qquad u(0)=u_0.
$$
Weak continuity and lower semicontinuity then extend the entropy--energy inequality to every $t\in[0,T]$. Finally, the diagonal extraction described in Remark~\ref{rem:global-time-diagonal} yields these properties on every compact time interval of $\RR_+$. This completes the proof of Theorem~\ref{global weak solutions}.
\ep  


\section{Large-time behavior of weak solutions} \label{sec:weak-relaxation}

The aim of this section is to prove Theorem~\ref{thm:weak-relaxation} for the weak solutions constructed in Section~\ref{Section global weak sol}. Fix an arbitrary sequence of times $t_n\to\infty$. The entropy--energy inequality controls the time integral of the dissipation, but does not imply that the dissipation tends to zero at the prescribed times $t_n$. We therefore first study the solution on the intervals $(t_n-1,t_n)$, on which the total dissipation tends to zero. We use the interval preceding $t_n$ because the fluid energy estimate used below controls the energy at $t_n$ in terms of its values at earlier times. \medskip

\noindent \bpt {\it\ref{thm:weak-relaxation}.} The proof has three steps. First, after extraction, we identify an equilibrium $(F_a,a)$ and prove convergence to it on the translated intervals. Second, we pass from this convergence in time average to strong convergence at the prescribed times $t_n$, along the same subsequence. Third, under condition~\eqref{eq:wr-tail}, we use conservation of total momentum to show that all subsequences have the same limiting equilibrium.

\paragraph{Time translates and dissipation.}
Let $(f,u)$ be the weak solution under consideration, with conserved particle mass $|\TT^d|M_0$. We may assume that $t_n>1$ for all $n$. On $\Omega:=(0,1)\times\TT^d\times\RR^d$, set
$$
f_n(\tau,x,v):=f(t_n-1+\tau,x,v),\qquad u_n(\tau,x):=u(t_n-1+\tau,x).
$$
Thus $n$ indexes time translates of a single weak solution, and $\tau=1$ corresponds to the original time $t_n$. Our first goal is to show that, after extraction, there exists $a\in\RR^d$ with $Z_a<\infty$ such that
$$
\begin{aligned}
\int_{t_n-1}^{t_n}\|f(s)-F_a\|_{L^1_{x,v}}\,\ud s &=\int_0^1\|f_n(\tau)-F_a\|_{L^1_{x,v}}\,\ud\tau \longrightarrow 0,\\
\int_{t_n-1}^{t_n}\|u(s)-a\|_{H^1_x}^2\,\ud s &=\int_0^1\|u_n(\tau)-a\|_{H^1_x}^2\,\ud\tau \longrightarrow 0.
\end{aligned}
$$
Throughout the proof, extracted subsequences are denoted by the same index.

\noindent The starting point is the entropy--energy inequality. Since the dissipation is nonnegative and integrable on $\RR_+$, we have
$$
0\leqslant \delta_n:=\int_{t_n-1}^{t_n}\mathcal D(f(s),u(s))\,\ud s \leqslant\int_{t_n-1}^{\infty}\mathcal D(f(s),u(s))\,\ud s \longrightarrow 0.
$$
Writing $G_n:=(u_n+\na_v\log F)f_n-\na_v f_n$, the definition of the dissipation gives
$$
\int_0^1\bigl\|\na_xu_n(\tau)\bigr\|_{L^2_x}^2\,\ud\tau +\int_\Omega\frac{|G_n|^2}{f_n}\,\ud x\ud v\ud\tau =\delta_n.
$$
We first prove strong convergence of the fluid velocity on the translated interval. 

\paragraph{Convergence of the fluid velocity on the translated interval.}
Denote the spatial mean by
$$
\overline u_n(\tau):=\frac1{|\TT^d|}\int_{\TT^d}u_n(\tau,x)\,\ud x.
$$
Since the torus has side length $2\pi$, the Poincar\'e--Wirtinger inequality gives
$$
\int_0^1\|u_n(\tau)-\overline u_n(\tau)\|_{H^1_x}^2\,\ud\tau \leqslant 2\int_0^1\bigl\|\na_xu_n(\tau)\bigr\|_{L^2_x}^2\,\ud\tau \leqslant 2 \delta_n \longrightarrow 0 .
$$
It remains to show that $\overline u_n$ converges to a vector independent of time. Testing the fluid equation against spatially constant vectors gives
$$
|\TT^d|\frac{\ud}{\ud\tau}\overline u_n(\tau) = -\int_{\TT^d\times\RR^d}G_n(\tau,x,v)\,\ud x\ud v
$$
in the sense of distributions in $\tau$. Indeed, the convection, pressure and viscosity terms vanish by periodicity and incompressibility. Moreover, $\int_{\RR^d}\na_v f_n(\tau,x,v)\,\ud v=0$ for almost every $(\tau,x)$, by velocity cutoffs and the finite-time bounds of Corollary~\ref{corollaire estimation}.
By conservation of mass and Cauchy--Schwarz in $(x,v)$ at almost every fixed $\tau$,
$$
\left|\int_{\TT^d\times\RR^d}G_n(\tau,x,v)\,\ud x\ud v\right|^2 \leqslant |\TT^d|M_0 \int_{\TT^d\times\RR^d}\frac{|G_n(\tau,x,v)|^2}{f_n(\tau,x,v)}\,\ud x\ud v.
$$
Integration in $\tau$ yields
$$
\int_0^1|\overline u_n'(\tau)|^2\,\ud\tau \leqslant\frac{M_0}{|\TT^d|}\int_\Omega \frac{|G_n|^2}{f_n}\,\ud x\ud v\ud\tau \leqslant\frac{M_0}{|\TT^d|} \, \delta_n.
$$
Thus $\overline u_n$ has an absolutely continuous representative, and
$$
\sup_{0\leqslant\tau\leqslant1} \left|\overline u_n(\tau)-\int_0^1\overline u_n(s)\,\ud s\right| \leqslant\int_0^1|\overline u_n'(s)|\,\ud s \leqslant \sqrt{\frac{M_0 \delta_n}{|\TT^d|}} \longrightarrow 0 .
$$
The fluid energy bound gives $|\overline u_n(\tau)|\leqslant |\TT^d|^{-1/2}\sqrt{2\mathcal E(f_0,u_0)}$. Consequently, after extraction, the vectors $\int_0^1\overline u_n(s)\,\ud s$ converge to some $a\in\RR^d$. The preceding estimate gives $\,\overline u_n\to a$ uniformly on $[0,1]$. Combining this with the Poincar\'e--Wirtinger estimate, we obtain
$$
\|u_n-a\|_{L^2(0,1;H^1_x)} \leqslant \|u_n-\overline u_n\|_{L^2(0,1;H^1_x)} +|\TT^d|^{1/2}\sup_{0\leqslant\tau\leqslant1}|\overline u_n(\tau)-a| \longrightarrow 0 .
$$
This proves convergence on the interval after extraction; the estimate does not yet give convergence at its right endpoint.

\paragraph{Strong compactness of the kinetic densities on the translated interval.}
We next prove that, after further extraction, $f_n\to f_*$ strongly in $L^1(\Omega)$. We combine compactness of the velocity averages in $(\tau,x)$ with an estimate on velocity translations. \smallskip

\noindent\emph{1. Control of velocity translations.}
To obtain a bound on the velocity gradients uniform in $n$, expand the kinetic dissipation and integrate the cross term by parts in $v$:
$$
\begin{aligned}
\int_\Omega\bigl(|u_n+\na_v\log F|^2f_n+4|\na_v\sqrt{f_n}|^2\bigr)\,\ud x\ud v\ud\tau &=\int_\Omega\frac{|G_n|^2}{f_n}\,\ud x\ud v\ud\tau -2\int_\Omega(\Delta_v\log F)f_n\,\ud x\ud v\ud\tau\\
&\leqslant\delta_n+2|\TT^d|M_0\|\Delta_v\log F\|_{L^\infty}.
\end{aligned}
$$
Here $\ds \int_\Omega f_n\,\ud x\ud v\ud\tau=|\TT^d|M_0$, since the time interval has length one. The identity above now gives 
$$ \int_\Omega \bigl|\na_v\sqrt{f_n}\bigr|^2\,\ud x\ud v\ud\tau \leqslant C $$ 
uniformly in $n$. Therefore, since $\na_v f_n=2\sqrt{f_n}\na_v\sqrt{f_n}$, it follows that 
$$
\|\na_v f_n\|_{L^1(\Omega)}\leqslant2\sqrt{|\TT^d|M_0C} .   
$$

\noindent\emph{2. Compactness of the velocity averages.}
Set $h_n=\beta(f_n)$, with $\beta(z)=z/(1+z)$. Since $0\leqslant\beta\leqslant1$, $\beta(z)^2\leqslant z$ and $|\beta'|\leqslant1$ on $[0,\infty)$,
$$
0\leqslant h_n\leqslant1,\qquad \|h_n\|_{L^2(\Omega)}^2\leqslant |\TT^d|M_0,\qquad \|\na_v h_n\|_{L^1(\Omega)}\leqslant2\sqrt{|\TT^d|M_0C}.
$$
After extraction, $h_n\rightharpoonup h$ in $L^2(\Omega)$, with $0\leqslant h\leqslant1$. Proposition~\ref{prop:finite-action-chain-rule} yields
$$
(\partial_\tau+v\cdot\na_x)h_n = - \na_v\cdot\bigl(\beta'(f_n)G_n\bigr) +\beta''(f_n)\na_v f_n\cdot G_n .
$$
For the flux under the divergence, $|\beta'|\leqslant1$ and Cauchy--Schwarz give
$$
\|\beta'(f_n)G_n\|_{L^1(\Omega)}\leqslant\|G_n\|_{L^1(\Omega)} \leqslant\left(\int_\Omega f_n\,\ud x\ud v\ud\tau\right)^{1/2} \left(\int_\Omega\frac{|G_n|^2}{f_n}\,\ud x\ud v\ud\tau\right)^{1/2} \leqslant\sqrt{|\TT^d|M_0\delta_n} \longrightarrow 0 .
$$
For the other term,
$$
\begin{aligned}
\|\beta''(f_n)\na_v f_n\cdot G_n\|_{L^1(\Omega)} &\leqslant \sup_{z\geqslant0} z|\beta''(z)| \left(\int_\Omega \frac{|\na_v f_n|^2}{f_n}\,\ud x\ud v\ud\tau\right)^{1/2} \left(\int_\Omega \frac{|G_n|^2}{f_n}\,\ud x\ud v\ud\tau\right)^{1/2}\\
&\leqslant 2\sup_{z\geqslant0}z|\beta''(z)|\sqrt{C\delta_n}.
\end{aligned}
$$
Here both quotients are set equal to zero on $\{f_n=0\}$, where $\na_v f_n=2\sqrt{f_n}\,\na_v\sqrt{f_n}=0$ and hence $G_n=0$ almost everywhere.

\noindent Fix an interval $J\Subset(0,1)$ and $\psi\in C_c^\infty(\RR^d)$. To apply the whole-space averaging lemma, we extend the equation periodically in $x$ and choose a smooth cutoff $\chi$, compactly supported in $(0,1)\times\RR^d\times\RR^d$ and equal to one on $\overline J\times[0,2\pi]^d\times\operatorname{supp}\psi$. Thus $\chi h_n$ can be extended by zero in time and is bounded in $L^2(\RR\times\RR^d\times\RR^d)$ uniformly in $n$. The product rule gives
$$
(\partial_\tau+v\cdot\na_x)(\chi h_n)=r_n+\na_v\cdot A_n,
$$
where
$$
\begin{aligned}
A_n&=-\chi\beta'(f_n)G_n,\\
r_n&=(\partial_\tau\chi+v\cdot\na_x\chi)h_n +\beta'(f_n)G_n\cdot\na_v\chi +\chi\beta''(f_n)\na_v f_n\cdot G_n .
\end{aligned}
$$
Since $v$ is bounded on the support of $\chi$ and this support meets only finitely many spatial periods, the preceding estimates give
$$
\|r_n\|_{L^1_{\tau,x,v}}+\|A_n\|_{L^1_{\tau,x,v}} \leqslant C_\chi\left( \|h_n\|_{L^1(\Omega)}+\|\beta'(f_n)G_n\|_{L^1(\Omega)} +\|\beta''(f_n)\na_v f_n\cdot G_n\|_{L^1(\Omega)}\right) \leqslant C_\chi,
$$
where we also used $0\leqslant h_n\leqslant f_n$. To put the source in the form required by the averaging lemma, set $H_n=(1-\Delta_v)^{-1}(r_n+\na_v\cdot A_n)$. The convolution kernel of $(1-\Delta_v)^{-1}$ and its first derivatives belong to $L^1_v$. Indeed, writing the resolvent as $(1-\Delta_v)^{-1}=\int_0^\infty\ue^{-s}\ue^{s\Delta_v}\,\ud s$, the heat kernel has $L^1_v$ norm one and its gradient has $L^1_v$ norm $C_ds^{-1/2}$. Young's convolution inequality therefore gives
$$
\|H_n\|_{L^1_{\tau,x,v}} \leqslant\int_0^\infty\ue^{-s} \left(\|r_n\|_{L^1_{\tau,x,v}} +C_ds^{-1/2}\|A_n\|_{L^1_{\tau,x,v}}\right)\,\ud s \leqslant C_\chi .
$$
We may now apply~\cite[Section~III, Theorem~6]{DiPerna-Lions-Meyer-1991} to 
$$(\partial_\tau+v\cdot\na_x)(\chi h_n)=(1-\Delta_v)H_n,$$ 
with $\chi h_n$ bounded in $L^2$ and $H_n$ bounded in $L^1$. Since $\chi=1$ on $\overline J\times[0,2\pi]^d\times\operatorname{supp}\psi$, the lemma gives relative compactness of $\int_{\RR^d}h_n(\tau,x,w)\psi(w)\,\ud w$ in $L^1(J\times\TT^d)$.
It remains to identify the limit. For every $\zeta\in C_c^\infty(J\times\TT^d)$, weak convergence of $h_n$ to $h$ in $L^2(\Omega)$ gives
$$
\int_{J\times\TT^d} \zeta(\tau,x)\left(\int_{\RR^d} (h_n-h)(\tau,x,w)\psi(w)\,\ud w\right)\ud x\ud\tau =\int_\Omega(h_n-h)\zeta\psi\,\ud x\ud w\ud\tau \longrightarrow 0,
$$
where $\zeta$ is extended by zero outside $J$. Thus every strong $L^1$ cluster point equals $\int_{\RR^d}h(\tau,x,w)\psi(w)\,\ud w$. Relative compactness and uniqueness of this limit yield, without further extraction,
$$
\int_{\RR^d}h_n(\tau,x,w)\psi(w)\,\ud w \longrightarrow \int_{\RR^d}h(\tau,x,w)\psi(w)\,\ud w \qquad \text{ strongly in } \ L^1(J\times\TT^d). 
$$
\noindent\emph{3. Removing the velocity mollification.} We recover compactness of $h_n$ from that of its velocity averages by mollifying in $v$ and using the uniform bound on $\na_v h_n$ to remove the mollification. For related arguments, see \cite[Section~4, Step~3, p.~60]{Alexandre-Villani-2002} and, in the kinetic Fokker--Planck setting, \cite[proof of Lemma~2.3]{Choi-Song-2025}.
Let $\varphi\in C_c^\infty(B_1)$ be nonnegative with $\int_{\RR^d}\varphi(w)\,\ud w=1$, and set $\varphi_\eta(w):=\eta^{-d}\varphi(w/\eta)$ for $\eta>0$. We first keep the velocity mollification radius $\eta$ fixed and let $n\to\infty$; we shall then let $\eta\to0$. For each fixed $v\in\RR^d$, the function $w\mapsto\varphi_\eta(v-w)$ belongs to $C_c^\infty(\RR^d)$ and is independent of $n$. Applying the strong convergence of the velocity averages from Step~2 with $\psi(w)=\varphi_\eta(v-w)$ gives
$$
\left\|
\int_{\RR^d}(h_n-h)(\cdot,\cdot,w)\varphi_\eta(v-w)\,\ud w \right\|_{L^1(J\times\TT^d)} \longrightarrow 0 \qquad\text{ as } \ n\to\infty.
$$
Since $|h_n-h|\leqslant1$ and $\varphi_\eta$ is nonnegative with integral one, we have, for each fixed $v\in\RR^d$ and almost every $(\tau,x)\in J\times\TT^d$,
$$
\left|\bigl((h_n-h)*_v\varphi_\eta\bigr)(\tau,x,v)\right| \leqslant \int_{\RR^d}\varphi_\eta(v-w)\,\ud w=1.
$$
Hence
$$
\left\|\bigl((h_n-h)*_v\varphi_\eta\bigr)(\cdot,\cdot,v) \right\|_{L^1(J\times\TT^d)} \leqslant |J|\,|\TT^d|.
$$
For each fixed $\eta>0$ and $v\in\RR^d$, the left-hand side tends to zero as $n\to\infty$ by the strong convergence of the velocity averages established in Step~2. Since the right-hand side is integrable in $v$ on every ball $B_R$, dominated convergence gives, for fixed $\eta,R>0$,
$$
\bigl\|(h_n-h)*_v\varphi_\eta\bigr\|_{L^1(J\times\TT^d\times B_R)} =\int_{B_R} \left\|\bigl((h_n-h)*_v\varphi_\eta\bigr)(\cdot,\cdot,v) \right\|_{L^1(J\times\TT^d)}\,\ud v \longrightarrow 0 \qquad\text{ as } n\to\infty.
$$
It remains to estimate the error made by replacing $h_n$ with $h_n*_v\varphi_\eta$. For this, we use the translation estimate 
$$
\bigl\|h_n(\tau,x,v)-h_n(\tau,x,v-w)\bigr\|_{L^1_{\tau,x,v}(\Omega)} \leqslant |w|\,\|\na_v h_n\|_{L^1(\Omega)}, \qquad w\in\RR^d.
$$
Since $\varphi_\eta$ has integral one, we may write
$$
h_n(\tau,x,v)-(h_n*_v\varphi_\eta)(\tau,x,v) =\int_{\RR^d}\varphi_\eta(w) \bigl[h_n(\tau,x,v)-h_n(\tau,x,v-w)\bigr]\,\ud w.
$$
Taking the $L^1(\Omega)$ norm and using the translation estimate above, we obtain
$$
\begin{aligned}
\|h_n-h_n*_v\varphi_\eta\|_{L^1(\Omega)} &\leqslant\int_{\RR^d}\varphi_\eta(w) \left(\int_\Omega|h_n(\tau,x,v)-h_n(\tau,x,v-w)| \,\ud x\ud v\ud\tau\right) \ud w\\ 
&\leqslant\|\na_v h_n\|_{L^1(\Omega)} \int_{\RR^d}|w|\varphi_\eta(w)\,\ud w \leqslant 2\sqrt{|\TT^d|M_0C}\,\eta ,
\end{aligned}
$$
where the last inequality follows from $\|\na_v h_n\|_{L^1(\Omega)}\leqslant2\sqrt{|\TT^d|M_0 C}$ and $\operatorname{supp}\varphi_\eta\subset B_\eta$. To compare $h_n$ and $h_m$, write
$$
h_n-h_m =(h_n-h_n*_v\varphi_\eta) +(h_n-h_m)*_v\varphi_\eta +(h_m*_v\varphi_\eta-h_m).
$$
The first and third terms are each bounded by $2\sqrt{|\TT^d|M_0C}\,\eta$ in $L^1(\Omega)$, uniformly in $n$ and $m$. Since $J\times\TT^d\times B_R\subset \Omega$, it follows that
$$
\|h_n-h_m\|_{L^1(J\times\TT^d\times B_R)} \leqslant 4\sqrt{|\TT^d|M_0C}\,\eta +\|(h_n-h_m)*_v\varphi_\eta\|_{L^1(J\times\TT^d\times B_R)}.
$$
For fixed $J$, $R$ and $\eta$, the strong convergence of the mollified functions proved above gives
$$
\|(h_n-h_m)*_v\varphi_\eta\|_{L^1(J\times\TT^d\times B_R)} \leqslant \|(h_n-h)*_v\varphi_\eta\|_{L^1(J\times\TT^d\times B_R)} + \|(h_m-h)*_v\varphi_\eta\|_{L^1(J\times\TT^d\times B_R)} \longrightarrow 0
$$
as $n, m \to\infty$. Consequently,
$$
\limsup_{n,m\to\infty}\|h_n-h_m\|_{L^1(J\times\TT^d\times B_R)} \leqslant 4\sqrt{|\TT^d|M_0C}\,\eta \qquad\text{ for every } \eta>0.
$$
The left-hand side is independent of $\eta$. Letting $\eta\to0$, with $J$ and $R$ fixed, shows that $(h_n)_n$ is Cauchy in $L^1(J\times\TT^d\times B_R)$. By completeness, it converges strongly in this space. Its limit is $h$: indeed, both this strong $L^1$ convergence and the weak convergence $h_n\rightharpoonup h$ in $L^2(\Omega)$ imply convergence in distributions on $J\times\TT^d\times B_R$. Thus
$$
h_n \longrightarrow h \qquad \text{ strongly in } L^1(J\times\TT^d\times B_R)
$$
for every interval $J\Subset(0,1)$ and every $R>0$. To obtain almost-everywhere convergence on $\Omega$, consider the increasing cylinders
$$
\Omega_k:=(1/k,1-1/k)\times\TT^d\times B_k,\qquad k\geqslant3,
$$
whose union is $\Omega$. By the strong convergence on each $\Omega_k$, we may choose $n_k>n_{k-1}$ successively so that
$$
\int_{\Omega_k}|h_{n_k}-h|\,\ud x\ud v\ud\tau\leqslant 2^{-k}.
$$
For every fixed $j\geqslant3$, the inclusion $\Omega_j\subset \Omega_k$ for $k\geqslant j$ and Tonelli's theorem give
$$
\int_{\Omega_j}\sum_{k=j}^\infty |h_{n_k}-h|\,\ud x\ud v\ud\tau \leqslant\sum_{k=j}^\infty 2^{-k}<\infty.
$$
Hence $h_{n_k}\to h$ almost everywhere on $\Omega_j$. Since $\Omega=\bigcup_{j\geqslant3} \Omega_j$, the same subsequence converges almost everywhere on $\Omega$. We retain the notation $h_n$ for this subsequence.

\smallskip\noindent\emph{4. Inverting the renormalization and recovering global $L^1$ convergence.}
At every point of almost-everywhere convergence where $h=1$, we would have $f_n=h_n/(1-h_n)\to\infty$. Fatou's lemma and $\int_\Omega f_n\,\ud x\ud v\ud\tau=M$ imply that this set has measure zero. Thus $h<1$ almost everywhere and
$$
f_n \longrightarrow f_*:=\frac{h}{1-h}\qquad\hbox{almost everywhere on }Q .
$$
To pass to strong convergence we use the relative entropy. For every measurable $A\subset \Omega$ and $L>0$, apply $zy\leqslant z\log z-z+1+\ue^y-1$ with $z=f_n/F$ and $y=L\mathbf1_A$.  Multiplying by $F$ and integrating over $\Omega$, we use the bound $\mathcal E(f_n(\tau),u_n(\tau))\leqslant \mathcal E(f_0,u_0)$ and the fact that the time interval $(0,1)$ has length one to obtain
$$
\int_A f_n\,\ud x\ud v\ud\tau \leqslant\frac{\mathcal E(f_0,u_0)}{L} +\frac{\ue^L-1}{L}\int_A F(v)\,\ud x\ud v\ud\tau .
$$
First fix $R>0$. Choose $L$ large, and then $|A|$ small. Since $F$ is integrable on $\Omega$, the right-hand side can be made arbitrarily small uniformly in $n$. Vitali's theorem now gives
$$
\int_0^1\!\!\int_{\TT^d\times B_R}|f_n-f_*|\,\ud x\ud v\ud\tau \longrightarrow 0 .
$$
This holds on the whole time interval $(0,1)$, even though the averaging lemma was applied only on compact subintervals. Next take $A=(0,1)\times\TT^d\times\{|v|>R\}$. For each fixed $L>0$,
$$
\sup_n\int_0^1\!\!\int_{\TT^d\times\{|v|>R\}} f_n\,\ud x\ud v\ud\tau \leqslant\frac{\mathcal E(f_0,u_0)}{L} +\frac{\ue^L-1}{L}|\TT^d|\int_{|v|>R}F(v)\,\ud v .
$$
Let $R\to\infty$ first and then $L\to\infty$. The velocity tails therefore vanish uniformly in $n$, and Fatou's lemma gives the same tail control for $f_*$. Splitting the integral of $|f_n-f_*|$ into $B_R$ and its complement yields
$$
\lim_{n\to\infty}\int_\Omega |f_n(\tau,x,v)-f_*(\tau,x,v)|\,\ud x\ud v\ud\tau=0 .
$$

\paragraph{Identification of the kinetic limit.}
We first pass to the limit in the kinetic equation. For every $\phi\in C_c^\infty(\Omega)$, its weak formulation reads
$$
\int_\Omega f_n(\partial_\tau\phi+v\cdot\na_x\phi)\,\ud x\ud v\ud\tau =-\int_\Omega G_n\cdot\na_v\phi\,\ud x\ud v\ud\tau.
$$
Since $\phi$ has compact velocity support, $\partial_\tau\phi+v\cdot\na_x\phi$ is bounded. Thus $f_n\to f_*$ and $G_n\to0$ strongly in $L^1(\Omega)$ yield
$$
\int_\Omega f_*(\partial_\tau\phi+v\cdot\na_x\phi)\,\ud x\ud v\ud\tau=0.
$$
Hence $(\partial_\tau+v\cdot\na_x)f_*=0$ in distributions on $\Omega$. We next identify the velocity dependence of $f_*$. Since $u_n$ is independent of $v$, the definition of $G_n$ gives
$$
\na_v\left(\frac{f_n}{1+|u_n|}\right) =\frac{u_n+\na_v\log F}{1+|u_n|}f_n -\frac{G_n}{1+|u_n|}.
$$
After further extraction, the strong convergence of $u_n$ in $L^2(0,1;H^1_x)$ gives $u_n(\tau,x)\to a$ for almost every $(\tau,x)$. Consequently,
$$
\left\|\frac{f_n}{1+|u_n|}-\frac{f_*}{1+|a|}\right\|_{L^1(\Omega)} \leqslant \|f_n-f_*\|_{L^1(\Omega)} +\int_\Omega f_* \left|\frac1{1+|u_n|}-\frac1{1+|a|}\right|\,\ud x\ud v\ud\tau \longrightarrow 0
$$
by dominated convergence. For the drift term, fix $R>0$. On $B_R$,
$$
\left|\frac{u_n+\na_v\log F}{1+|u_n|}\right| \leqslant 1+\|\na_v\log F\|_{L^\infty(B_R)}.
$$
Therefore,
$$
\begin{aligned}
&\int_{\Omega\cap\{|v|<R\}} \left| \frac{u_n+\na_v\log F}{1+|u_n|}f_n -\frac{a+\na_v\log F}{1+|a|}f_* \right| \ud x\ud v\ud\tau \\
& \qquad \leqslant \bigl(1+\|\na_v\log F\|_{L^\infty(B_R)}\bigr)\|f_n-f_*\|_{L^1(\Omega)}\\
& \qquad \qquad + \int_{\Omega\cap\{|v|<R\}} f_* \left| \frac{u_n+\na_v\log F}{1+|u_n|} -\frac{a+\na_v\log F}{1+|a|} \right| \ud x\ud v\ud\tau \longrightarrow 0.
\end{aligned}
$$
Indeed, the integrand in the last term tends to zero almost everywhere and is bounded by $2(1+\|\na_v\log F\|_{L^\infty(B_R)})f_*$. Moreover, $\|G_n/(1+|u_n|)\|_{L^1(\Omega)}\leqslant\|G_n\|_{L^1(\Omega)}\to 0$. Passing to the limit in the velocity-gradient identity and multiplying by the constant $1+|a|$, we obtain
$$
\na_v f_*=(a+\na_v\log F)f_* \qquad\text{ in } \ \mathcal D'(\Omega).
$$
Since $F$ is positive and $C^1_{\rm loc}$, the preceding identity gives
$$
\na_v\left(\frac{f_*}{\ue^{a\cdot v}F(v)}\right) =\frac{\na_v f_*-(a+\na_v\log F)f_*}{\ue^{a\cdot v}F(v)} =0.
$$
Here the quotient and its velocity derivatives are locally integrable. Since its velocity gradient vanishes and $\RR^d$ is connected, the quotient is independent of $v$. Thus there exists a nonnegative function $A\in L^1_{\rm loc}((0,1)\times\TT^d)$ such that
$$
f_*(\tau,x,v)=A(\tau,x)\ue^{a\cdot v}F(v) \qquad\text{ for almost every } \ (\tau,x,v)\in \Omega.
$$
It remains to show that $A$ is constant. Since $\ue^{a\cdot v}F(v)>0$ depends only on $v$, the free transport equation gives, for almost every $v\in\RR^d$,
$$
\pa_\tau A+v\cdot\na_x A=0 \qquad\text{in }\mathcal D'\bigl((0,1)\times\TT^d\bigr).
$$
The left-hand side is affine in $v$ and vanishes for almost every $v$, so all its coefficients vanish: $\pa_\tau A=0$ and $\na_x A=0$ in distributions. Thus $A$ is constant. Finally, strong convergence in $L^1(\Omega)$ and conservation of mass give
$$
\int_\Omega f_*\,\ud x\ud v\ud\tau =\lim_{n\to\infty}\int_\Omega f_n\,\ud x\ud v\ud\tau = |\TT^d|M_0 >0.
$$
Hence $A>0$, $Z_a<\infty$, and $M_0= A Z_a$. It follows that $f_*=F_a$.

\noindent We have thus proved convergence to $(F_a,a)$ on the translated intervals. It remains to prove convergence at their right endpoints, that is, at the prescribed times $t_n$, along the same subsequence. We treat the kinetic and fluid traces separately. We now prove convergence at the prescribed times $t_n$, along this same subsequence.

\paragraph{Kinetic trace at the right endpoint.}
Convergence in $L^1(\Omega)$ only gives smallness on average in time. To recover convergence at the right endpoint, we introduce a nonnegative functional measuring the deviation from $F_a$ and show that its variation over the interval tends to zero. A quadratic functional would require an $L^2$ bound on $f_n$, which is not available. We instead use the strictly convex function
$$
\gamma(z):=\frac{z^2}{1+z}=z-1+\frac1{1+z}, \qquad z\geqslant0.
$$
This choice is compatible with both the mass bound and the Fisher-information estimate, since
$$
0\leqslant\gamma(z)\leqslant z, \qquad \gamma'(z)=1-\frac1{(1+z)^2}, \qquad \gamma''(z)=\frac2{(1+z)^3}>0.
$$
In particular, $\gamma'$ is bounded, so the functional is continuous under strong $L^1$ convergence. Moreover,
$$
\sup_{z\geqslant0}z|\gamma''(z)|<\infty,
$$
which allows us to estimate the term $\gamma''(f_n)\na_vf_n\cdot G_n$ by Cauchy--Schwarz using the Fisher-information bound and the vanishing kinetic dissipation. Let $0\leqslant\chi_R\leqslant1$ be smooth, compactly supported in velocity, and equal to one on $B_R$. We subtract the tangent line to $\gamma$ at $F_a(v)$ and define
$$
B_n(\tau):=\int_{\TT^d\times\RR^d}\chi_R \bigl[\gamma(f_n)-\gamma(F_a)-\gamma'(F_a)(f_n-F_a)\bigr] \,\ud x\ud v.
$$
The gap is nonnegative by convexity and satisfies the exact identity
$$
\gamma(f_n)-\gamma(F_a)-\gamma'(F_a)(f_n-F_a) =\frac{(f_n-F_a)^2}{(1+f_n)(1+F_a)^2}.
$$
Thus $B_n$ detects the deviation from $F_a$ on $B_R$ without requiring square integrability of $f_n$. Since $0\leqslant\gamma'\leqslant1$, we also have
$$
0\leqslant\int_0^1 B_n(\tau)\,\ud\tau \leqslant2\|f_n-F_a\|_{L^1(\Omega)}\longrightarrow 0 \qquad \text{as } \ n \to \infty .
$$ 
It remains to control the variation of $B_n$ on $(0,1)$. Applying the chain rule to $\gamma(f_n)$ and testing with $\chi_R$ gives, in $\mathcal D'(0,1)$,
$$
\frac{\ud}{\ud\tau}\int_{\TT^d\times\RR^d} \chi_R\gamma(f_n)\,\ud x\ud v = \int_{\TT^d\times\RR^d}G_n\cdot \bigl[\gamma'(f_n)\na_v\chi_R +\chi_R\gamma''(f_n)\na_v f_n\bigr]\,\ud x\ud v.
$$
Testing the kinetic equation for $f_n$ with $\chi_R\gamma'(F_a)$ similarly gives
$$
\frac{\ud}{\ud\tau}\int_{\TT^d\times\RR^d} \chi_R\gamma'(F_a)f_n\,\ud x\ud v = \int_{\TT^d\times\RR^d}G_n\cdot \na_v\bigl(\chi_R\gamma'(F_a)\bigr)\,\ud x\ud v.
$$
Subtracting the second identity from the first and recalling that $F_a$ is independent of $\tau$, we obtain
$$
 B_n'=\int_{\TT^d\times\RR^d} G_n\cdot \bigl[\chi_R\gamma''(f_n)\na_v f_n+ (\gamma'(f_n)-\gamma'(F_a))\na_v\chi_R-  \chi_R\na_v\gamma'(F_a)\bigr]\,\ud x \ud v .
$$
Since $\sup_{z\geqslant0}z\gamma''(z)<\infty$, Cauchy--Schwarz gives
\begin{align*}
\int_0^1 |B_n'(\tau)|\,\ud\tau &\leqslant C \left(\int_\Omega\frac{|\na_v f_n|^2}{f_n}\,\ud x \ud v \ud\tau\right)^{\frac12} \!\left(\int_\Omega\frac{|G_n|^2}{f_n}\,\ud x \ud v \ud\tau\right)^{\frac12}\! + C_{R,a}\int_\Omega|G_n|\,\ud x \ud v\ud\tau \leqslant C_{R,a}\sqrt{\delta_n}.
\end{align*}
For the absolutely continuous representative, for almost every $s,\tau\in(0,1)$, 
$$ B_n(\tau)\leqslant B_n(s)+\int_0^1|B_n'(r)|\,\ud r. $$
Integrate in $s$ and take the essential supremum in $\tau$. For each fixed $n$ choose good times $\tau_j\to1$ from the left. Since $f_n(\tau_j)\rightharpoonup f(t_n)$ in $L^1$, weak lower semicontinuity of the convex integral gives
$$
 0\leqslant B_n(1)\leqslant\liminf_{j\to\infty}B_n(\tau_j) \leqslant 2\int_{t_n-1}^{t_n}\|f(s)-F_a\|_{L^1_{x,v}}\,\ud s + C_{R,a}\sqrt{\delta_n}\longrightarrow 0.
$$
In particular, using the exact expression for the convex gap,
\begin{align*} 
\int_{\TT^d\times\{|v|\leqslant R\}}|f(t_n)-F_a|\, \ud x \ud v &\leqslant B_n(1)^{1/2} \left(\int_{\TT^d\times\{|v|\leqslant R\}}(1+f(t_n))(1+F_a)^2\,\ud x \ud v \right)^{1/2}\\
 &\leqslant \sqrt{B_n(1)}\bigl(1+\|F_a\|_{L^\infty(B_R)}\bigr) \sqrt{|\TT^d|\bigl(|B_R|+M_0\bigr)} \longrightarrow 0 .
\end{align*}
Since both densities have mass $|\TT^d|\, M_0$, for $R$ fixed,
$$\int_{\TT^d\times\{|v|> R\}}f(t_n)\,\ud x \ud v  =|\TT^d|\,M_0-\int_{\TT^d\times\{|v|\leqslant R\}}f(t_n)\,\ud x \ud v \longrightarrow \int_{\TT^d\times\{|v|> R\}}F_a\,\ud x \ud v \qquad \text{as } \ n \to \infty . $$ 
Thus
$$
\limsup_{n\to\infty} \,\bigl\|f(t_n)-F_a\bigr\|_{L^1_{x,v}} \leqslant 2\int_{\TT^d\times\{|v|> R\}}F_a\,\ud x \ud v  \qquad \text{for every } \ R>0.
$$
Letting $R\to\infty$ proves convergence at $t_n$.

\paragraph{Fluid trace at the right endpoint.}
We have proved that
$$
\int_{t_n-1}^{t_n}\|u(s)-a\|_{L^2_x}^2\,\ud s \to 0.
$$
To obtain convergence at the prescribed time $t_n$, we estimate $\|u(t)-a\|_{L^2_x}^2$ for almost every $t>\eta$ by its average over $(t-\eta,t)$ plus an error of order $\eta$. Weak continuity then allows us to pass from such times $t$ to $t_n$. The following calculation is formal for the weak solution and can be justified rigorously at the level of the Friedrichs approximations used in its construction. Testing the fluid equation against $u-a$, the convective term pairs to zero with $u$ by incompressibility and with $a$ by periodicity. Hence
$$
\frac12\frac{\ud}{\ud t}\|u-a\|_{L^2_x}^2 +\|\na_xu\|_{L^2_x}^2 =-\int_{\TT^d\times\RR^d} (u-a)\cdot(u+\na_v\log F)f\,\ud x\ud v.
$$
Completing the square gives
$$
-(u-a)\cdot(u+\na_v\log F) =-\left|u-a+\frac12(a+\na_v\log F)\right|^2 +\frac14|a+\na_v\log F|^2.
$$
Since $f\geqslant 0$, it follows that
$$
\frac12\frac{\ud}{\ud t}\|u-a\|_{L^2_x}^2 +\|\na_xu\|_{L^2_x}^2 \leqslant \frac14\int_{\TT^d\times\RR^d} |a+\na_v\log F|^2 f\,\ud x\ud v.
$$
We now bound the right-hand side uniformly in $t$. The particle masses are uniformly bounded, so it remains to control the contribution of $|\na_v\log F|^2$. Let $\kappa>0$ be given by Lemma~\ref{lem:wr-score}. Applying Young's entropy inequality
\begin{equation}\label{young entropy ineq}
	zy\leqslant z\log z-z+1+\ue^y-1, \qquad z\geqslant0,\ y\in\RR,
\end{equation}
with $z=f/F$ and $y=\kappa|\na_v\log F|^2$, and multiplying by $F$, we obtain
$$
\kappa|\na_v\log F|^2f \leqslant f\log(f/F)-f+F +F\bigl(\ue^{\kappa|\na_v\log F|^2}-1\bigr).
$$
Thus the entropy--energy inequality gives
$$
\kappa\int_{\TT^d\times\RR^d} |\na_v\log F|^2 f(t)\,\ud x\ud v \leqslant \mathcal E(f(t),u(t)) +|\TT^d|\int_{\RR^d} F\bigl(\ue^{\kappa|\na_v\log F|^2}-1\bigr)\,\ud v \leqslant C,
$$
where $C$ is independent of $t$. Consequently,
$$
\frac14\int_{\TT^d\times\RR^d}|a+\na_v\log F|^2 f(t)\,\ud x\ud v \leqslant \frac{|a|^2}{2}\int_{\TT^d\times\RR^d}f(t)\,\ud x\ud v +\frac12\int_{\TT^d\times\RR^d}|\na_v\log F|^2f(t)\,\ud x\ud v \leqslant C_a.
$$
The Friedrichs approximations satisfy the same bound with a constant $C_a$ independent of time and of the approximation, by their uniform mass and entropy--energy bounds. At the approximation level, we drop the nonnegative viscous term, integrate from $s$ to $t$, and average over $s\in(t-\eta,t)$. The error is $C_a\eta^{-1}\int_{t-\eta}^t(t-s)\,\ud s=C_a\eta/2$.
Fix $T>0$ and $0<\eta<T$. Strong convergence of the approximate velocities in $L^2(0,T;L^2_x)$ gives convergence of their squared distances to $a$ in $L^1(0,T)$ and, after extraction, almost everywhere in time. We may therefore pass to the limit in the averaged inequality and obtain
\begin{equation}\label{eq:wr-fluid-average}
\frac12\|u(t)-a\|_{L^2_x}^2 \leqslant \frac1{2\eta}\int_{t-\eta}^t \|u(s)-a\|_{L^2_x}^2\,\ud s+\frac{C_a\eta}{2}
\end{equation}
for almost every $t\in(\eta,T)$. The right-hand side is continuous in $t$, while weak continuity of $u$ in $L^2_x$ makes the left-hand side lower semicontinuous. Thus the inequality holds for every $t\in(\eta,T)$. Since $T$ is arbitrary, it holds for every $t>\eta$.
Fix $0<\eta<1$. For all sufficiently large $n$, we have $t_n>1$ and $(t_n-\eta,t_n)\subset(t_n-1,t_n)$. Applying \eqref{eq:wr-fluid-average} at $t=t_n$ gives
$$
\left\|u(t_n)-a\right\|_{L^2_x}^2 \leqslant \frac1{\eta}\int_{t_n-1}^{t_n} \left\|u(s)-a\right\|_{L^2_x}^2\ud s+ C_a\eta .
$$
The integral tends to zero by the convergence established above. Hence
$$
\limsup_{n\to\infty} \bigl\|u(t_n)-a\bigr\|_{L^2_x}^2 \leqslant C_a\eta \qquad\text{for every }0<\eta<1.
$$
Letting $\eta\to0$ proves that $u(t_n)\to a$ strongly in $L^2_x$ along the same subsequence.

\begin{remark}
	In this argument, the fluid equation is tested only at the level of the Friedrichs approximations.
\end{remark}

\paragraph{Selection of the equilibrium.}
The subsequence conclusion implies that the distance to the family of equilibria tends to zero. Otherwise, there would be a sequence of times tending to infinity along which this distance stays bounded away from zero. 

\noindent $\bullet$ If $\mathcal S=\{0\}$, the family consists of a single equilibrium, so the whole trajectory converges to $(M_0F,0)$.

\noindent $\bullet$ Assume that $f_0$ has a finite first velocity moment. By Lemma~\ref{propagation moments}, this moment remains finite at every finite time. We now use the conservation of total momentum to identify the possible loss of momentum at large velocities. Let $G$ be the kinetic flux of the original solution, i.e. $ G=(u+\na_v\log F)f-\na_v f$, and set $\chi_R(v)=\chi(v/R)$, where $\chi$ is a smooth compactly supported cutoff equal to one near the origin. Testing the kinetic equation against $v_j\chi_R$ and the fluid equation against the constant vector $e_j$ gives
\begin{align*}
&\int_{\TT^d}u_j(t)\,\ud x +\int_{\TT^d\times\RR^d}v_j\chi_R f(t)\,\ud x\ud v\\
&\quad= \int_{\TT^d}u_{0,j}\,\ud x +\int_{\TT^d\times\RR^d}v_j\chi_R f_0\,\ud x\ud v +\int_0^t\!\!\int_{\TT^d\times\RR^d} G\cdot\bigl(\na_v(v_j\chi_R)-e_j\bigr)\,\ud x\ud v\ud s.
\end{align*}
As in the construction of the weak solutions, velocity cutoffs justify writing the spatially integrated fluid force as $-\int_{\TT^d\times\RR^d}G\,\ud x\ud v$. By mass conservation and the kinetic dissipation bound, $G$ is integrable on each finite time interval. Since $\na_v(v_j\chi_R)$ is uniformly bounded and converges pointwise to $e_j$, letting $R\to\infty$ yields
$$
\int_{\TT^d}u(t)\,\ud x +\int_{\TT^d\times\RR^d}vf(t)\,\ud x\ud v= |\TT^d| \, P_0 \qquad\text{ for every } \ t\geqslant 0.
$$
Consider a subsequence, still denoted by $(t_n)$, along which $(f(t_n),u(t_n))\longrightarrow (F_a,a)$ in $L^1_{x,v}\times L^2_x$. For each fixed $R>0$, the fluid mean and the kinetic moment on $\{|v|\leqslant R\}$ pass to the limit. Conservation of momentum therefore gives
$$
\lim_{n\to\infty}\frac{1}{|\TT^d|}\int_{\TT^d\times\{|v|>R\}} vf(t_n)\,\ud x\ud v = P_0- a- \int_{\{|v|\leqslant R\}} vF_a(v)\,\ud v.
$$
If $|v|F_a\in L^1(\RR^d)$, letting $R\to\infty$ gives the defect
$$
D=P_0- a- \int_{\RR^d}vF_a(v)\,\ud v.
$$
In particular, $D=0$ if the vector-valued tails tend to zero in this iterated limit. If $\mathcal S=\{0\}$ and $|v|F\in L^1(\RR^d)$, then $a=0$ and $F_a=M_0F$, so
$$
D=P_0-M_0\int_{\RR^d}vF(v)\,\ud v
$$
is independent of the sequence of times.

\noindent Under~\eqref{eq:wr-tail}, Fatou's lemma ensures that every limiting density has a finite first velocity moment. The same condition makes the defect vanish along every convergent subsequence. Thus every limiting equilibrium satisfies
$$
P_0= a+ \int_{\RR^d}vF_a(v)\,\ud v.
$$
Let $a,c\in\mathcal S$ have finite first velocity moments in the sense that $|v|F_a,|v|F_c\in L^1(\RR^d)$, and assume that both satisfy~\eqref{condition: selection of equilibrium}.  Subtracting their momentum identities, we obtain
$$
a-c+\int_{\RR^d}v(F_a-F_c)\,\ud v=0.
$$
Taking the scalar product with $a-c$ gives
\begin{equation}\label{momentum identity}
	|a-c|^2+(a-c)\cdot\int_{\RR^d}v(F_a-F_c)\,\ud v=0.
\end{equation}
To determine the sign of the second term, observe that
$$
\log\left(\frac{F_a}{F_c}\right) =(a-c)\cdot v+\log\left(\frac{Z_c}{Z_a}\right), \qquad \int_{\RR^d}F_a\,\ud v=\int_{\RR^d}F_c\,\ud v= M_0 .
$$
Multiplying the logarithmic identity by $F_a-F_c$ and integrating in $v$, the constant term vanishes by equality of the masses. Hence
$$
(a-c)\cdot\int_{\RR^d}v(F_a-F_c)\,\ud v =\int_{\RR^d}(F_a-F_c)\log\left(\frac{F_a}{F_c}\right)\,\ud v =\int_{\RR^d}F_c\left(\frac{F_a}{F_c}-1\right) \log\left(\frac{F_a}{F_c}\right)\,\ud v \geqslant0,
$$
since $(s-1)\log s\geqslant0$ for every $s>0$. The momentum identity \eqref{momentum identity} therefore gives $|a-c|^2\leqslant0$, so $a=c$.

\noindent Thus every sequence of times tending to infinity admits a subsequence converging to the same equilibrium $(F_a,a)$. It follows that
$$
\lim_{t\to\infty} \left(\bigl\|f(t)-F_a\bigr\|_{L^1_{x,v}}+\bigl\|u(t)-a\bigr\|_{L^2_x}\right)=0.
$$ 
This completes the proof of Theorem~\ref{thm:weak-relaxation}.
\ep

\noindent {\emph{Proof of Corollary~\ref{cor:weak-relaxation-examples}.}}
We consider the three cases in turn.\smallskip

\noindent\emph{1. The standard Maxwellian.}
Fix $0<\lambda<1/2$. Applying Young's entropy inequality \eqref{young entropy ineq} with $z=f/\mu$ and $y=\lambda|v|^2$, and using the entropy--energy inequality \eqref{entropy-energy-dissipation}, we obtain
$$
\lambda\sup_{t\geqslant0} \int_{\TT^d\times\RR^d}|v|^2f(t,x,v)\,\ud x\ud v \leqslant \mathcal E(f_0,u_0) +|\TT^d|\int_{\RR^d} \bigl(\ue^{\lambda|v|^2}-1\bigr)\mu(v)\,\ud v<\infty.
$$
Since $|v|\leqslant |v|^2/R$ on $\{|v|>R\}$, it follows that
$$
\sup_{t\geqslant0} \int_{\TT^d\times\{|v|>R\}}|v|f(t,x,v)\,\ud x\ud v \leqslant\frac1R\sup_{t\geqslant0} \int_{\TT^d\times\RR^d}|v|^2f(t,x,v)\,\ud x\ud v \longrightarrow 0 \qquad\text{as } \ R\to\infty.
$$
Thus~\eqref{eq:wr-tail} holds, and Theorem~\ref{thm:weak-relaxation} gives convergence to the equilibrium selected by~\eqref{condition: selection of equilibrium}. To identify it explicitly, completing the square gives
$$
\ue^{u_\infty\cdot v}\mu(v) =\ue^{|u_\infty|^2/2}\mu(v-u_\infty), \qquad F_{u_\infty}(v)= M_0 \, \mu(v-u_\infty).
$$
Since $\mu$ has unit mass and zero mean, the momentum identity becomes
$$
P_0= u_\infty + \int_{\RR^d}vF_{u_\infty}(v)\,\ud v =(1+M_0)\, u_\infty.
$$
This gives the stated value of $u_\infty$.\smallskip

\noindent\emph{2. Exponential profiles with $1<\alpha\leqslant2$.}
Let $F$ be given by~\eqref{F=expo} and fix $0<\lambda<a$. The same entropy estimate applies with $\lambda\langle Bv\rangle^\alpha$ in place of $\lambda|v|^2$, since
$$
\int_{\RR^d}\ue^{\lambda\langle Bv\rangle^\alpha}F(v)\,\ud v =Z^{-1}\int_{\RR^d} \ue^{-(a-\lambda)\langle Bv\rangle^\alpha}\,\ud v<\infty.
$$
As $B$ is invertible, $\langle v\rangle\lesssim\langle Bv\rangle$. We therefore obtain
$$
\sup_{t\geqslant0} \int_{\TT^d\times\RR^d}\langle v\rangle^\alpha f(t,x,v)\,\ud x\ud v<\infty.
$$
For $R\geqslant1$, this gives
$$
\sup_{t\geqslant0} \int_{\TT^d\times\{|v|>R\}}|v|f(t,x,v)\,\ud x\ud v \leqslant R^{1-\alpha}\sup_{t\geqslant0} \int_{\TT^d\times\RR^d}\langle v\rangle^\alpha f(t,x,v)\,\ud x\ud v \longrightarrow 0 \qquad\text{ as } \ R\to\infty,
$$
because $\alpha>1$. Hence~\eqref{eq:wr-tail} holds, and the second assertion follows from Theorem~\ref{thm:weak-relaxation}.\smallskip

\noindent\emph{3. Heavy-tailed profiles.}
For the algebraic profiles~\eqref{F=heavy tail} and the profiles \eqref{F=expo} with $0<\alpha<1$, we have
$$
\lim_{|v|\to\infty}\frac{|\log F(v)|}{|v|}=0.
$$
Indeed, $|\log F(v)|\lesssim1+\log\langle v\rangle$ in the algebraic case, while $|\log F(v)|\lesssim1+\langle v\rangle^\alpha$ in the stretched-exponential case. We show that no nonzero limiting velocity is admissible. Fix $c\in\RR^d\setminus\{0\}$. By the preceding limit, there exists $R>0$ such that $\log F(v)\geqslant-|c||v|/4$ whenever $|v|\geqslant R$. Thus, on the cone where $c\cdot v\geqslant |c||v|/2$,
$$
\ue^{c\cdot v}F(v) =\ue^{c\cdot v+\log F(v)} \geqslant\ue^{|c||v|/4}\geqslant1 \qquad\text{for }|v|\geqslant R.
$$
This cone has infinite measure outside $B_R$, so $Z_c=\infty$. Consequently, $u_\infty=0$ is the only admissible limiting velocity, and $Z_0=1$ gives $F_{u_\infty}= M_0 F$. By Theorem~\ref{thm:weak-relaxation}, every sequence of times tending to infinity therefore admits a subsequence converging to this same equilibrium. This proves convergence of the full solution: 
$$
\lim_{t\to\infty} \left( \bigl\|f(t)- M_0 F\bigr\|_{L^1_{x,v}} +\|u(t)\|_{L^2_x} \right)=0.
$$
This conclusion does not require condition~\eqref{eq:wr-tail} or a spectral-gap assumption.
\ep

\section{Strong solutions to the VFP--NS system} \label{section:strong-solutions}

The goal of this section is to prove Theorem~\ref{global existence-strong}. We first establish local well-posedness for arbitrary initial data in Subsection~\ref{subsection:local-strong-solutions}, by solving the kinetic equation with a prescribed vector field and coupling it to the fluid equation through a contraction argument. We then prove global well-posedness for small initial data in Subsection~\ref{subsection:global-strong-solutions}. The macroscopic coercivity estimate controls the low spatial frequencies of the fluid velocity and allows us to close the Sobolev estimates. Combined with the blow-up alternative, these estimates yield global continuation. We conclude with uniqueness and continuous dependence on every finite time interval.

\subsection{Local well-posedness} \label{subsection:local-strong-solutions}

The aim of this subsection is to construct a unique local strong solution for arbitrary initial data. The construction also yields a blow-up alternative, which will be used in Subsection~\ref{subsection:global-strong-solutions} to obtain global solutions for small initial data.

We first construct the kinetic solution and establish its stability with respect to a prescribed vector field in Subsection~\ref{Subsubsection: VFP fort}. This follows the decoupling used in the construction of weak solutions in Section~\ref{Section global weak sol}, with energy and stability estimates in the Sobolev spaces required for strong solutions. We then turn to the fluid equation in Subsection~\ref{Subsubsection: NS fort}. There, we introduce the fluid solution space, control the forcing using the preceding Sobolev estimates, and apply maximal regularity for the Stokes system to define the map $\mathcal T$. Finally, in Subsection~\ref{Subsubsection: point fixe fort}, we establish the small-time interpolation and product estimates and combine them with kinetic stability to prove that $\mathcal T$ is a contraction on a sufficiently short time interval. Banach's fixed-point theorem then yields the local strong solution of the coupled system.

\subsubsection{The linear Vlasov--Fokker--Planck equation}\label{Subsubsection: VFP fort}

Throughout the local and global analysis of strong solutions, we assume that 
\begin{equation}\label{assumption: d,s,s'}
d\geqslant2,\qquad  s>\tfrac{d}{2}-1, \qquad \text{and} \qquad s'=\max\{0,s-1\} .	
\end{equation}
We also choose once and for all an exponent $r$ satisfying
\begin{equation}\label{choice r local theory}
\max\left\{\tfrac d2,s'\right\}<r<s+1.
\end{equation}
Let $T>0$ and let $\widetilde u\in L^2\bigl(0,T;H^r_x(\TT^d)\bigr)$ be given.  We establish existence and uniqueness for the following linear kinetic problem, together with stability with respect to $\widetilde u$:
\begin{equation}\label{linear strong VFP}
\left\{ \begin{aligned}
&\partial_tg+v\cdot\na_xg+K^*K(g)  -K^*\bigl(\widetilde u(g+\sqrt F)\bigr)=0,\\
&g(0,\cdot)=g_0,
\end{aligned}
\right.
\end{equation}
where, for an $\RR^d$-valued function $u$,
$$
    K^*u=-\frac1{\sqrt F}\na_v\cdot\bigl(\sqrt F u\bigr).
$$
Equivalently, $f=F+\sqrt Fg$ solves
\begin{equation}\label{linear strong VFP f}
  \partial_tf+v\cdot\na_xf +\na_v\cdot\left[ (\widetilde u+\na_v\log F)f-\na_vf \right]=0.
\end{equation}
For $\nu \geqslant0$, we use the notation
$$
\mathcal H^\nu:=L^2_v\bigl(\RR^d;H^\nu_x(\TT^d)\bigr), \qquad \mathcal V^\nu :=\bigl\{h\in\mathcal H^\nu: K(h)\in\mathcal H^\nu\bigr\},
$$
with
$$
\|h\|_{\mathcal V^\nu}^2 :=\|h\|_{\mathcal H^\nu}^2 +\|K(h)\|_{\mathcal H^\nu}^2.
$$
We denote by $(\mathcal V^\nu)'$ its dual, with $\mathcal H^\nu$ as pivot space. \smallskip

The following transport version of the Lions trace lemma provides the time continuity and energy identities needed below.

\begin{lemma}[Kinetic trace and energy lemma] \label{lem:kinetic-trace-energy}
Let $\nu\geqslant0$ and set
$$
\mathsf T:=\partial_t+v\cdot\na_x.
$$
Assume that
\begin{equation}\label{eq:kinetic-trace-assumptions}
g\in L^2\bigl(0,T;\mathcal V^\nu\bigr), \qquad \mathsf Tg\in L^2\bigl(0,T;(\mathcal V^\nu)'\bigr).
\end{equation}
Then $g$ has a unique representative in $C\bigl([0,T];\mathcal H^\nu\bigr)$ and, for every $0\leqslant t_0\leqslant t_1\leqslant T$,
\begin{equation}\label{eq:kinetic-trace-energy-identity}
\frac12\|g(t_1)\|_{\mathcal H^\nu}^2 -\frac12\|g(t_0)\|_{\mathcal H^\nu}^2 = \int_{t_0}^{t_1} \langle \mathsf Tg,g\rangle_{(\mathcal V^\nu)',\mathcal V^\nu} \,\ud t.
\end{equation}
More generally, if $g_1$ and $g_2$ satisfy \eqref{eq:kinetic-trace-assumptions}, then
\begin{align}\label{eq:kinetic-trace-polarized}
\langle g_1(t_1),g_2(t_1)\rangle_{\mathcal H^\nu} -\langle g_1(t_0),g_2(t_0)\rangle_{\mathcal H^\nu} = \int_{t_0}^{t_1} \bigl( \langle \mathsf Tg_1,g_2\rangle + \langle g_1,\mathsf Tg_2\rangle \bigr)\,\ud t .
\end{align}
\end{lemma}

\noindent \bp
For $\nu=0$, this is the weighted version of the standard kinetic continuity lemma; see, for instance, \cite[Lemma~6.12]{Albritton-Armstrong-Mourrat-Novack}. Indeed, set
$$
h:=\frac{g}{\sqrt F}, \qquad H_F:=L^2\bigl(\TT^d\times\RR^d;F \ud x \ud v\bigr) \qquad \text{and} \qquad V_F:= L^2\bigl(\TT^d;H^1(\RR^d;F\ud v)\bigr).
$$
Since $F$ is independent of $t$ and $x$, one has
$$
\mathsf Tg=\sqrt F\,\mathsf Th, \qquad K(g)=\sqrt F\,\na_vh.
$$
Consequently, the change of unknown $g=\sqrt F\,h$ is an isometry between the Hilbert triples associated with $\mathcal V^0\subset\mathcal H^0\subset(\mathcal V^0)'$ and $V_F\subset H_F\subset V_F'$. The proof of the kinetic continuity lemma therefore applies verbatim and gives
$$
h\in C\bigl([0,T];H_F\bigr)
$$
together with the corresponding energy identity. Returning to $g$ proves the result when $\nu=0$.

\noindent For $\nu>0$, apply the preceding argument to $(1-\Delta_x)^{\nu/2}g$. This operator commutes with $\mathsf T$ and $K$ since it acts only on the space variable, and identifies the corresponding Hilbert triples at levels $\nu$ and $0$. This yields the continuity in $\mathcal H^\nu$ and \eqref{eq:kinetic-trace-energy-identity}. Finally, \eqref{eq:kinetic-trace-polarized} follows by polarization.
\ep

\begin{proposition}[Linear kinetic equation] \label{proposition linear strong VFP}
Assume that $g_0\in\mathcal H^{s'}$ and $f_0:=F+\sqrt Fg_0\geqslant0$. Then, for every $\widetilde u\in L^2(0,T;H^r_x)$, equation \eqref{linear strong VFP} admits a unique solution satisfying
\begin{equation}\label{regularity linear strong VFP}
g\in C\bigl([0,T];\mathcal H^{s'}\bigr) \cap L^2\bigl(0,T;\mathcal V^{s'}\bigr), \qquad (\partial_t+v\cdot\na_x)g\in L^2\bigl(0,T;(\mathcal V^{s'})'\bigr).
\end{equation}
Moreover, $f=F+\sqrt Fg\geqslant0$, and
\begin{equation}\label{estimate linear strong VFP}
\sup_{t\in[0,T]}\|g(t)\|_{\mathcal H^{s'}}^2 +\int_0^T\|K(g)(t)\|_{\mathcal H^{s'}}^2\,\ud t \leqslant C\bigl(1+\|g_0\|_{\mathcal H^{s'}}^2\bigr) \,\exp\left(C\int_0^T\|\widetilde u(t)\|_{H^r_x}^2\,\ud t\right).	
\end{equation}
\end{proposition}

\noindent\bp We first construct a regularized solution by Theorem~\ref{thm:lions-parabolic}. We then derive the energy estimate and remove the regularization.

\noindent Choose a nonnegative function $\zeta\in C_c^\infty((0,1))$ with integral one, and set $\zeta_\eps(t):=\eps^{-1}\zeta(t/\eps)$ for $\eps\in(0,1)$. We regularize the prescribed field in time by
$$
\widetilde u_\eps(t,x):=\int_0^t\zeta_\eps(t-\tau)\widetilde u(\tau,x)\,\ud\tau.
$$
Young's inequality for convolutions and Cauchy--Schwarz give
\begin{equation}\label{ineq: bound tilde u_eps}
	\|\widetilde u_\eps\|_{L^2(0,T;H^r_x)} \leqslant\|\widetilde u\|_{L^2(0,T;H^r_x)}, \qquad \|\widetilde u_\eps\|_{L^\infty(0,T;H^r_x)} \leqslant\eps^{-1/2}\|\zeta\|_{L^2(0,1)}\|\widetilde u\|_{L^2(0,T;H^r_x)}.
\end{equation}
Since $(\zeta_\eps)$ is a one-sided approximation of the identity,
\begin{equation}\label{convergence regularized vector field local VFP}
\widetilde u_\eps\longrightarrow\widetilde u \quad\text{strongly in }L^2\bigl(0,T;H^r_x\bigr).
\end{equation}
This time approximation ensures that $\widetilde u_\eps\in L^\infty\bigl(0,T;L^\infty(\TT^d)\bigr)$ for each fixed $\eps$, since $r>d/2$, as needed for the application of Lions' theorem below.
For the initial datum, we set
\begin{equation}\label{regularized initial datum local VFP}
f_{0,\eps}:=\ue^{\eps\Delta_x}f_0, \qquad g_{0,\eps}:=\ue^{\eps\Delta_x}g_0.
\end{equation}
Since $F$ is independent of $x$,
$$
f_{0,\eps}=F+\sqrt Fg_{0,\eps}.
$$
The heat semigroup in the space variable preserves nonnegativity, and hence $f_{0,\eps}\geqslant0$. Moreover,
\begin{equation}\label{convergence regularized initial datum local VFP}
g_{0,\eps}\longrightarrow g_0\quad \text{ in } \ \mathcal H^{s'}, \qquad \|g_{0,\eps}\|_{\mathcal H^{s'}}\leqslant\|g_0\|_{\mathcal H^{s'}}.
\end{equation}
We use the cutoff $\chi_\eps(v)=\chi(\eps v)$ introduced in Subsection~\ref{subsection reg eq}. The same parameter $\eps$ truncates the transport velocity and introduces an artificial diffusion in $x$. We consider
\begin{equation}\label{regularized linear strong VFP}
\left\{
\begin{aligned}
&\partial_tg_\eps+(v\chi_\eps)\cdot\na_xg_\eps+K^*K(g_\eps) -K^*\bigl(\widetilde u_\eps(g_\eps+\sqrt F)\bigr) -\eps\Delta_xg_\eps=0,\\
&g_\eps(0,\cdot)=g_{0,\eps}.
\end{aligned}
\right.
\end{equation}
The velocity operator retains its equilibrium form, while the spatial diffusion provides the coercivity needed for Lions' theorem.

\noindent We equip the Hilbert space $\mathcal H^{s'}$ with the equivalent scalar product
$$
\langle h,k\rangle_{\mathcal H^{s'}} := \langle h,k\rangle_{L^2_{x,v}} +\langle\Lambda^{s'}h,\Lambda^{s'}k\rangle_{L^2_{x,v}},
$$
and use the corresponding norm. When $s'=0$, we use the usual $L^2_{x,v}$ scalar product. For fixed $\eps$, we take $\mathcal H^{s'}$ as pivot space and use the Hilbert space
$$
\mathcal W:=\bigl\{h\in\mathcal H^{s'}: \na_xh\in\mathcal H^{s'},\ K(h)\in\mathcal H^{s'}\bigr\},
$$
equipped with the norm
$$
\|h\|_{\mathcal W}^2:=\|h\|_{\mathcal H^{s'}}^2 +\|\na_xh\|_{\mathcal H^{s'}}^2+\|K(h)\|_{\mathcal H^{s'}}^2.
$$
The inclusion $\mathcal W\subset\mathcal H^{s'}$ is continuous and dense. We denote by $\mathcal W'$ its dual with this pivot space.

\noindent Since $r>d/2$ and $0\leqslant s'<r$, Lemma~\ref{lem:Sobolev-product}, applied with $(s_1,s_2,s_3)=(r,s',s')$, gives
\begin{equation}\label{multiplier H r H s prime}
\|ab\|_{H^{s'}_x}\leqslant C\|a\|_{H^r_x}\|b\|_{H^{s'}_x}.
\end{equation}
Applying this estimate for almost every $v$ and integrating in $v$ gives
$$
\|\widetilde u_\eps h\|_{\mathcal H^{s'}} \leqslant C\|\widetilde u_\eps\|_{H^r_x}\|h\|_{\mathcal H^{s'}}.
$$
For $h,k\in\mathcal W$, define
$$
\mathfrak a_\eps(t;h,k) :=\bigl\langle(v\chi_\eps)\cdot\na_xh,k\bigr\rangle_{\mathcal H^{s'}} +\bigl\langle K(h),K(k)\bigr\rangle_{\mathcal H^{s'}} +\eps\bigl\langle\na_xh,\na_xk\bigr\rangle_{\mathcal H^{s'}} -\bigl\langle\widetilde u_\eps h,K(k)\bigr\rangle_{\mathcal H^{s'}}.
$$
Since $v\chi_\eps$ is bounded for fixed $\eps$,
$$
|\mathfrak a_\eps(t;h,k)| \leqslant C\left(1+\eps^{-1} +\|\widetilde u_\eps\|_{L^\infty(0,T;H^r_x)}\right) \|h\|_{\mathcal W}\|k\|_{\mathcal W}.
$$
Thus the form defines a continuous linear operator $A_\eps(t):\mathcal W\to\mathcal W'$ by
$$
\langle A_\eps(t)h,k\rangle_{\mathcal W',\mathcal W} :=\mathfrak a_\eps(t;h,k).
$$
The scalar pairings are measurable in time. The transport term is skew-symmetric by periodicity, since $v\chi_\eps$ is independent of $x$. The product estimate and Young's inequality give
$$
\mathfrak a_\eps(t;h,h) +\left(1+C\|\widetilde u_\eps\|_{L^\infty(0,T;H^r_x)}^2\right) \|h\|_{\mathcal H^{s'}}^2 \geqslant\frac12\|K(h)\|_{\mathcal H^{s'}}^2 +\eps\|\na_xh\|_{\mathcal H^{s'}}^2+\|h\|_{\mathcal H^{s'}}^2.
$$
This is a G{\aa}rding inequality on $\mathcal W$, with coercivity constant $\min\{1/2,\eps\}$. The equilibrium term defines a continuous functional on $\mathcal W$, and, since $\int_{\RR^d}F\,\ud v=1$,
$$
\left|\left\langle K^*(\widetilde u_\eps\sqrt F),k\right\rangle_{\mathcal W',\mathcal W}\right| =\left|\left\langle\widetilde u_\eps\sqrt F,K(k)\right\rangle_{\mathcal H^{s'}}\right| \leqslant C\|\widetilde u_\eps\|_{H^r_x}\|k\|_{\mathcal W}.
$$
Hence $K^*(\widetilde u_\eps\sqrt F)\in L^2\bigl(0,T;\mathcal W'\bigr)$. All the hypotheses of Theorem~\ref{thm:lions-parabolic} are therefore satisfied. Applying it to
$$
\partial_tg_\eps+A_\eps(t)g_\eps=K^*(\widetilde u_\eps\sqrt F), \qquad g_\eps(0)=g_{0,\eps},
$$
gives a unique solution of~\eqref{regularized linear strong VFP} satisfying
$$
g_\eps\in C\bigl([0,T];\mathcal H^{s'}\bigr) \cap L^2\bigl(0,T;\mathcal W\bigr), \qquad \partial_tg_\eps\in L^2\bigl(0,T;\mathcal W'\bigr).
$$
The regularity provided by Lions' theorem now justifies the energy tests. For $s'>0$, we apply $\Lambda^{s'}$ to~\eqref{regularized linear strong VFP} and test against $\Lambda^{s'}g_\eps$. Since $K$ acts only on $v$ and $v\chi_\eps$ is independent of $x$, both operators commute with $\Lambda^{s'}$. Using periodicity in $x$, we obtain
$$
\frac12\frac{\ud}{\ud t}\|\Lambda^{s'}g_\eps\|_{L^2_{x,v}}^2 +\|K(\Lambda^{s'}g_\eps)\|_{L^2_{x,v}}^2 +\eps\|\na_x\Lambda^{s'}g_\eps\|_{L^2_{x,v}}^2 = \left\langle \Lambda^{s'}\bigl(\widetilde u_\eps(g_\eps+\sqrt F)\bigr), K(\Lambda^{s'}g_\eps) \right\rangle_{L^2_{x,v}}.
$$
For $s'>0$, we add the identity obtained by testing the equation against $g_\eps$. The same computation without $\Lambda^{s'}$ is used when $s'=0$. In both cases, we obtain
$$
\frac12\frac{\ud}{\ud t}\|g_\eps\|_{\mathcal H^{s'}}^2 +\|K(g_\eps)\|_{\mathcal H^{s'}}^2 +\eps\|\na_xg_\eps\|_{\mathcal H^{s'}}^2 =\left\langle\widetilde u_\eps(g_\eps+\sqrt F),K(g_\eps)\right\rangle_{\mathcal H^{s'}}.
$$
By~\eqref{multiplier H r H s prime},
$$
\|\widetilde u_\eps(g_\eps+\sqrt F)\|_{\mathcal H^{s'}} \leqslant C\|\widetilde u_\eps\|_{H^r_x} \bigl(1+\|g_\eps\|_{\mathcal H^{s'}}\bigr).
$$
Cauchy--Schwarz and Young's inequality therefore imply
$$
\frac{\ud}{\ud t}\|g_\eps\|_{\mathcal H^{s'}}^2 +\|K(g_\eps)\|_{\mathcal H^{s'}}^2 +2\eps\|\na_xg_\eps\|_{\mathcal H^{s'}}^2 \leqslant C\|\widetilde u_\eps\|_{H^r_x}^2 \bigl(1+\|g_\eps\|_{\mathcal H^{s'}}^2\bigr).
$$
Gr\"onwall's lemma, together with the bound on $g_{0,\eps}$ in~\eqref{convergence regularized initial datum local VFP} and the first inequality in~\eqref{ineq: bound tilde u_eps}, yields
$$
\sup_{t\in[0,T]}\|g_\eps(t)\|_{\mathcal H^{s'}}^2 +\int_0^T\|K(g_\eps)\|_{\mathcal H^{s'}}^2\,\ud t +\eps\int_0^T\|\na_xg_\eps\|_{\mathcal H^{s'}}^2\,\ud t \leqslant C\bigl(1+\|g_0\|_{\mathcal H^{s'}}^2\bigr) \, \exp\left(C\|\widetilde u\|_{L^2(0,T;H^r_x)}^2\right),
$$
where $C$ is independent of $\eps$.

\noindent Positivity is preserved at the approximation level. Indeed, $f_\eps:=F+\sqrt Fg_\eps$ solves~\eqref{reg-VFP-0} with prescribed field $\widetilde u_\eps$, zero source, and nonnegative initial datum $f_{0,\eps}$. The regularity obtained above gives
$$
f_\eps\in C\bigl([0,T];L^1(\TT^d\times\RR^d)\bigr), \qquad \na_vf_\eps=\sqrt F K(g_\eps)+(\na_v\log F)f_\eps \in L^1\bigl(0,T;L^1_{\mathrm{loc}}(\TT^d\times\RR^d)\bigr).
$$
Lemma~\ref{lem:L1-linear-VFP} therefore gives $f_\eps\geqslant0$.

We now let $\eps\to0$. The uniform estimates give, after extraction,
$$
g_\eps\rightharpoonup^*g \quad \text{ in } \ L^\infty\bigl(0,T;\mathcal H^{s'}\bigr), \qquad K(g_\eps)\rightharpoonup K(g) \quad \text{ in } \ L^2\bigl(0,T;\mathcal H^{s'}\bigr).
$$
The second limit is identified by the closedness of $K$. For every $\phi\in C_c^\infty([0,T)\times\TT^d\times\RR^d)$, the transport coefficient $v\chi_\eps$ equals $v$ on the velocity support of $\phi$ when $\eps$ is sufficiently small. Moreover,
$$
\left|\eps\int_0^T\langle\na_xg_\eps,\na_x\phi\rangle_{\mathcal H^{s'}}\,\ud t\right| \leqslant\sqrt\eps \left(\eps\int_0^T\|\na_xg_\eps\|_{\mathcal H^{s'}}^2\,\ud t\right)^{1/2} \|\na_x\phi\|_{L^2(0,T;\mathcal H^{s'})} \longrightarrow 0.
$$
To pass to the limit in the product, write
$$
\widetilde u_\eps g_\eps-\widetilde ug =(\widetilde u_\eps-\widetilde u)g_\eps +\widetilde u(g_\eps-g).
$$
By~\eqref{multiplier H r H s prime}, \eqref{convergence regularized initial datum local VFP}, and~\eqref{convergence regularized vector field local VFP},
$$
\|(\widetilde u_\eps-\widetilde u)g_\eps\|_{L^2(0,T;\mathcal H^{s'})} \leqslant C\|\widetilde u_\eps-\widetilde u\|_{L^2(0,T;H^r_x)} \|g_\eps\|_{L^\infty(0,T;\mathcal H^{s'})} \longrightarrow 0.
$$
The second term converges weakly to zero in $L^2\bigl(0,T;\mathcal H^{s'}\bigr)$: after testing, the product estimate places the coefficient of $g_\eps-g$ in $L^1\bigl(0,T;\mathcal H^{s'}\bigr)$, where the weak-$^*$ convergence applies. The equilibrium term converges strongly by~\eqref{convergence regularized vector field local VFP}. We therefore obtain
\begin{equation}\label{eq:limit-equation-n-strong-VFP}
(\partial_t+v\cdot\na_x)g+K^*K(g) -K^*\bigl(\widetilde u(g+\sqrt F)\bigr)=0.
\end{equation}
We pass to the limit in the integrated weak formulation, including the initial term. By~\eqref{convergence regularized initial datum local VFP},
$$
\int_{\TT^d\times\RR^d}g_{0,\eps}\phi(0)\,\ud x\ud v \longrightarrow \int_{\TT^d\times\RR^d}g_0\phi(0)\,\ud x\ud v.
$$
Thus the limiting equation has initial datum $g_0$. Also, the limiting equation and the product estimate give
\begin{align*}
\|K^*K(g)\|_{(\mathcal V^{s'})'} &\leqslant\|K(g)\|_{\mathcal H^{s'}},\\
\left\|K^*\bigl(\widetilde u(g+\sqrt F)\bigr)\right\|_{(\mathcal V^{s'})'} &\leqslant C\|\widetilde u\|_{H^r_x} \bigl(1+\|g\|_{\mathcal H^{s'}}\bigr).
\end{align*}
Consequently,
$$
(\partial_t+v\cdot\na_x)g \in L^2\bigl(0,T;(\mathcal V^{s'})'\bigr).
$$
Lemma~\ref{lem:kinetic-trace-energy} yields $g\in C\bigl([0,T];\mathcal H^{s'}\bigr)$ and identifies its initial trace with $g_0$. Distributional convergence preserves nonnegativity, so $F+\sqrt Fg\geqslant0$; time continuity gives this property at every time.

\noindent We may now apply the energy identity of Lemma~\ref{lem:kinetic-trace-energy} to the limiting equation. Since $K$ acts only on $v$, it commutes with spatial derivatives. Using~\eqref{multiplier H r H s prime}, Cauchy--Schwarz, and Young's inequality gives
\begin{equation}\label{differential estimate linear strong VFP}
\frac{\ud}{\ud t}\|g\|_{\mathcal H^{s'}}^2 +\|K(g)\|_{\mathcal H^{s'}}^2 \leqslant C\|\widetilde u\|_{H^r_x}^2 \bigl(1+\|g\|_{\mathcal H^{s'}}^2\bigr).
\end{equation}
Gr\"onwall's lemma gives~\eqref{estimate linear strong VFP}.

\noindent Finally, if $g_1$ and $g_2$ are two solutions with the same initial datum, their difference $g$ satisfies
$$
(\partial_t+v\cdot\na_x)g+K^*K(g)-K^*(\widetilde ug)=0, \qquad g(0)=0.
$$
Repeating the energy calculation for this difference gives
$$
\frac{\ud}{\ud t}\|g\|_{\mathcal H^{s'}}^2 +\|K(g)\|_{\mathcal H^{s'}}^2 \leqslant C\|\widetilde u\|_{H^r_x}^2\|g\|_{\mathcal H^{s'}}^2.
$$
Gr\"onwall's lemma yields $g=0$. This proves existence, positivity, time continuity, and uniqueness, and completes the proof of Proposition \ref{proposition linear strong VFP}.
\ep

The next estimate is the essential ingredient in the fixed-point argument.

\begin{proposition}[Stability with respect to the vector field] \label{proposition stability strong VFP}
Let $\widetilde u_i\in L^2(0,T;H^r)$, and let $g_i$ be the solution of \eqref{linear strong VFP} associated with $(\widetilde u_i,g_{0,i})$, for $i=1,2$. Set
$$
    h:=g_1-g_2, \qquad  w:=\widetilde u_1-\widetilde u_2.
$$
Then
\begin{align}
&\sup_{t\in[0,T]}\|h(t)\|_{\mathcal H^{s'}}^2 +\int_0^T\|K(h)(t)\|_{\mathcal H^{s'}}^2\,\ud t \nonumber\\
&\quad\leqslant C\exp\left( C\|\widetilde u_1\|_{L^2(0,T;H^r_x)}^2 \right) \Bigg[
   \|g_{0,1}-g_{0,2}\|_{\mathcal H^{s'}}^2 +\int_0^T\|w(t)\|_{H^r_x}^2 \bigl(1+\|g_2(t)\|_{\mathcal H^{s'}}^2\bigr)\,\ud t \Bigg]. \label{stability estimate strong VFP}
\end{align}
In particular, on every bounded subset of $L^2(0,T;H^r)$, and for the same initial datum,
\begin{align}
&\|g_1-g_2\|_{L^\infty(0,T;\mathcal H^{s'})} +\|K(g_1-g_2)\|_{L^2(0,T;\mathcal H^{s'})} \leqslant  C_R\|\widetilde u_1-\widetilde u_2\|_{L^2(0,T;H^r_x)}. \label{Lipschitz estimate strong VFP}
\end{align}
\end{proposition}

\noindent \bp Subtracting the two kinetic equations gives
\begin{equation}\label{difference strong VFP}
    \partial_th+v\cdot\na_xh+K^*K(h)-K^*(\widetilde u_1h) =K^*\bigl(w(g_2+\sqrt F)\bigr).
\end{equation}
Taking the $\mathcal H^{s'}$ energy scalar product, as in the proof of Proposition~\ref{proposition linear strong VFP}, yields
\begin{align*}
\frac{\ud}{\ud t}\|h\|_{\mathcal H^{s'}}^2 +\|K(h)\|_{\mathcal H^{s'}}^2 \leqslant C\|\widetilde u_1\|_{H^r_x}^2 \|h\|_{\mathcal H^{s'}}^2  +C\|w\|_{H^r_x}^2 \bigl(1+\|g_2\|_{\mathcal H^{s'}}^2\bigr).
\end{align*}
Gr\"onwall's lemma proves \eqref{stability estimate strong VFP} and \eqref{Lipschitz estimate strong VFP}. 
\ep

\subsubsection{The Navier--Stokes equation with a given kinetic forcing} \label{Subsubsection: NS fort}

We now construct the fluid solution map $\mathcal T$ from the prescribed field and its associated kinetic solution. We introduce the fluid solution space, estimate the forcing in $L^2(0,T;H^{s-1}_x)$, and apply maximal regularity for the Stokes system.
We set
\begin{equation}\label{definition X_T strong}
    X_T^s :=C\bigl([0,T];H^s_\sigma(\TT^d)\bigr)  \cap L^2\bigl(0,T;H^{s+1}_\sigma(\TT^d)\bigr),
\end{equation}
with the norm
$$
    \|u\|_{X_T^s}  :=\|u\|_{L^\infty(0,T;H^s_x)} +\|u\|_{L^2(0,T;H^{s+1}_x)}.
$$
We introduce the following kinetic moments, which enter the fluid forcing in the system~\eqref{VFPNS-perturbe} written around equilibrium:
\begin{equation}\label{definition a g b g}
a_g(t,x):=\int_{\RR^d}\sqrt F\,g(t,x,v)\,\ud v, \qquad  b_g(t,x):=\int_{\RR^d}\sqrt F\,K(g)(t,x,v)\,\ud v.
\end{equation}
The normalization of $F$ and the Cauchy--Schwarz inequality imply
\begin{equation}\label{moments g K g}
\|a_g\|_{H^{s'}_x}\leqslant\|g\|_{\mathcal H^{s'}}, \qquad \|b_g\|_{H^{s'}_x}\leqslant\|K(g)\|_{\mathcal H^{s'}}.
\end{equation}
In particular,
$$
 a_g\in L^\infty\bigl(0,T;H^{s'}_x\bigr), \qquad  b_g\in L^2\bigl(0,T;H^{s'}_x\bigr).
$$
Given $\widetilde u\in X_T^s$, the assumptions $r>d/2$ and $0\leqslant s'<r$ ensure that $\widetilde u\in L^2(0,T;H_x^r)$. Consequently, Proposition~\ref{proposition linear strong VFP} guarantees the existence of a unique kinetic solution $g[\widetilde u]$ to~\eqref{linear strong VFP} with initial datum $g_0$. Denoting by $\mathbb P$ the Leray projector, we define $u=\mathcal T(\widetilde u)$ as the solution of
\begin{equation}\label{Stokes map local theory}
\left\{
\begin{aligned}
\partial_tu-\Delta_xu &=-\mathbb P\bigl((\widetilde u\cdot\na_x)\widetilde u\bigr) -\mathbb P\left[  \widetilde u\bigl(1+a_{g[\widetilde u]}\bigr) -b_{g[\widetilde u]}  \right],\\
\mathrm{div}_x u&=0,\\
u(0,\cdot)&=u_0.
\end{aligned}
\right.
\end{equation}
The right-hand side belongs to $L^2(0,T;H^{s-1}_x)$. Indeed,
\eqref{multiplier H r H s prime} and \eqref{moments g K g} give
\begin{align}
\|\widetilde u a_g\|_{L^2(0,T;H^{s-1}_x)} &\leqslant C\|\widetilde u\|_{L^2(0,T;H^r_x)}  \|a_g\|_{L^\infty(0,T;H^{s'}_x)}, \label{estimate u a g local theory}\\
\|b_g\|_{L^2(0,T;H^{s-1}_x)} &\leqslant C\|K(g)\|_{L^2(0,T;\mathcal H^{s'})}. \label{estimate b g local theory}
\end{align}
Here we used $s'\geqslant s-1$, with the usual interpretation when $s-1<0$. For the convection term, Lemma~\ref{lem:Sobolev-product}, applied with $(s_1,s_2,s_3)=(s,s,s-1)$, gives
$$
\|(\widetilde u\cdot\na)\widetilde u\|_{L^2(0,T;H^{s-1}_x)} \leqslant C\|\widetilde u\|_{L^\infty(0,T;H^s_x)} \|\widetilde u\|_{L^2(0,T;H^{s+1}_x)} \leqslant C\|\widetilde u\|_{X_T^s}^2.
$$
The standard maximal regularity estimate for the Stokes system gives
\begin{equation}\label{Stokes maximal regularity local theory}
\|u\|_{X_T^s}  +\|\partial_tu\|_{L^2(0,T;H^{s-1}_x)} \leqslant C\left( \|u_0\|_{H^s_x} +\|\mathrm{RHS}\|_{L^2(0,T;H^{s-1}_x)} \right).
\end{equation}
Thus, $\mathcal T$ is well defined from $X_T^s$ into itself.

\subsubsection{Fixed point and local solution of the coupled system}\label{Subsubsection: point fixe fort}

The aim is to prove the following local well-posedness theorem for the coupled system by applying Banach's fixed-point theorem to the map $\mathcal T$ constructed above.

\begin{theorem}[Local well-posedness] \label{theorem local strong solutions}
Assume \eqref{assumption: d,s,s'} and that $F$ satisfies Assumptions~\ref{A1}--\ref{A2}. Let
$$
   g_0\in\mathcal H^{s'}, \qquad u_0\in H^s_\sigma(\TT^d), \qquad  f_0:=F+\sqrt Fg_0\geqslant0.
$$
Then there exists
$$
    T=T\left(  \|g_0\|_{\mathcal H^{s'}},  \|u_0\|_{H^s_x}  \right)>0
$$
such that system~\eqref{VFPNS-perturbe} admits a unique strong solution on $[0,T]$. More precisely,
$$
g \in C\bigl([0,T];\mathcal H^{s'}\bigr) \cap L^2\bigl(0,T;\mathcal V^{s'}\bigr),\qquad u \in C\bigl([0,T];H^s_\sigma\bigr) \cap L^2\bigl(0,T;H^{s+1}_\sigma\bigr) .
$$
Furthermore, the distribution $f=F+\sqrt Fg$ is nonnegative, and the solution depends continuously on the initial data.
\end{theorem}

We first establish the small-time estimates needed in the fixed-point argument.

\begin{lemma}[Small-time estimates] \label{lem:local-preliminary-estimates}
Assume \eqref{assumption: d,s,s'}, and let $r$ satisfy~\eqref{choice r local theory}. Fix
$$
\max\left\{0,\tfrac{d/2-s}{2}\right\}<\theta<\frac12,
$$
and set  
$$
\alpha:=\frac12\min\{1,s+1-r\}>0, \qquad \beta:=\frac12-\theta>0.
$$
There exists a constant $C>0$, depending only on $d,s,r,\theta$ and the torus, and independent of $T\in(0,1]$, such that the following estimates hold.
\begin{enumerate}
\item For every $0<T\leqslant1$ and $u\in X_T^s$,
\begin{equation}\label{X T to L2 H r}
\|u\|_{L^2(0,T;H^r_x)} \leqslant CT^\alpha\|u\|_{X_T^s}.
\end{equation}
\item For every $0<T\leqslant1$ and $a,b\in X_T^s$,
\begin{equation}\label{small time NS product}
\|a\cdot\na b\|_{L^2(0,T;H^{s-1}_x)} \leqslant CT^\beta\|a\|_{X_T^s}\|b\|_{X_T^s}.
\end{equation}
\end{enumerate}
\end{lemma}   

\noindent\bp 1. We first prove~\eqref{X T to L2 H r}, distinguishing two cases. \smallskip
 
\noindent $\bullet$ If $r\leqslant s$, the continuous embedding  $H^s(\TT^d)\hookrightarrow H^r(\TT^d)$ gives
 \begin{align*}
 \|u\|_{L^2(0,T;H^r_x)}^2 = \int_0^T\|u(t)\|_{H^r_x}^2\,\ud t \leqslant C\int_0^T\|u(t)\|_{H^s_x}^2\,\ud t \leqslant CT\|u\|_{L^\infty(0,T;H^s_x)}^2.
 \end{align*}
 Therefore,
$$
 \|u\|_{L^2(0,T;H^r_x)} \leqslant CT^{1/2}\|u\|_{L^\infty(0,T;H^s_x)} \leqslant CT^{1/2}\|u\|_{X_T^s},
$$ 
 and hence one may take $\alpha=1/2$. 

\noindent $\bullet$ Suppose now that $s<r<s+1$, and set
$$\vartheta:=r-s\in(0,1). $$
 Since  
$$ r=(1-\vartheta)s+\vartheta(s+1), $$
the Sobolev interpolation inequality gives, for almost every $t\in(0,T)$,
$$ \|u(t)\|_{H^r_x} \leqslant C \|u(t)\|_{H^s_x}^{1-\vartheta}  \|u(t)\|_{H^{s+1}_x}^{\vartheta}.  
$$
Consequently,
$$
 \|u\|_{L^2(0,T;H^r_x)}^2 \leqslant C\int_0^T \|u(t)\|_{H^s_x}^{2(1-\vartheta)}  \|u(t)\|_{H^{s+1}_x}^{2\vartheta}\,\ud t \leqslant C  \|u\|_{L^\infty(0,T;H^s_x)}^{2(1-\vartheta)} \int_0^T \|u(t)\|_{H^{s+1}_x}^{2\vartheta}\,\ud t.
$$
 By H\"older's inequality in time,
$$
\int_0^T \|u(t)\|_{H^{s+1}_x}^{2\vartheta}\,\ud t \leqslant T^{1-\vartheta} \left( \int_0^T \|u(t)\|_{H^{s+1}_x}^2\,\ud t \right)^\vartheta.
$$
It follows that
$$
 \|u\|_{L^2(0,T;H^r_x)} \leqslant CT^{\frac{1-\vartheta}{2}} \|u\|_{L^\infty(0,T;H^s_x)}^{1-\vartheta} \|u\|_{L^2(0,T;H^{s+1}_x)}^\vartheta = CT^{\frac{s+1-r}{2}} \|u\|_{L^\infty(0,T;H^s_x)}^{s+1-r} \|u\|_{L^2(0,T;H^{s+1}_x)}^{r-s}.
$$
Since $ (s+1-r)+(r-s)=1$, Young's inequality gives
$$
 \|u\|_{L^\infty(0,T;H^s_x)}^{s+1-r} \|u\|_{L^2(0,T;H^{s+1}_x)}^{r-s} \leqslant C\|u\|_{X_T^s}.
$$
Thus,
$$ 
\|u\|_{L^2(0,T;H^r_x)} \leqslant  CT^{\frac{s+1-r}{2}}\|u\|_{X_T^s},
$$
and one may take
$$
 \alpha=\frac{s+1-r}{2}>0.
$$
2. We next prove~\eqref{small time NS product}. By the choice of $\theta$, we have $s+2\theta>d/2$. Applying Lemma~\ref{lem:Sobolev-product} with $(s_1,s_2,s_3)=(s+\theta,s+\theta-1,s-1)$ to $a$ and $\na b$, we obtain
$$
\|a\cdot\na b\|_{H^{s-1}_x} \leqslant C\|a\|_{H^{s+\theta}_x} \|\na b\|_{H^{s+\theta-1}_x} \leqslant C\|a\|_{H^{s+\theta}_x} \|b\|_{H^{s+\theta}_x}.
$$
Moreover, interpolation between $H^s_x$ and $H^{s+1}_x$ yields
$$ 
\|a(t)\|_{H^{s+\theta}_x} \leqslant C \|a(t)\|_{H^s_x}^{1-\theta} \|a(t)\|_{H^{s+1}_x}^{\theta}.
$$
Raising this inequality to the power $2/\theta$ and integrating in time, we obtain
$$
 \|a\|_{L^{2/\theta}(0,T;H^{s+\theta}_x)} \leqslant C \|a\|_{L^\infty(0,T;H^s_x)}^{1-\theta}
 \|a\|_{L^2(0,T;H^{s+1}_x)}^\theta \leqslant C\|a\|_{X_T^s}.
$$
The same estimate holds for $b$. Hence, by H\"older's inequality in time,
$$
 \|a\cdot\na b\|_{L^{1/\theta}(0,T;H^{s-1}_x)} \leqslant C \|a\|_{L^{2/\theta}(0,T;H^{s+\theta}_x)}  \|b\|_{L^{2/\theta}(0,T;H^{s+\theta}_x)} \leqslant  C\|a\|_{X_T^s}\|b\|_{X_T^s}.
$$
Since $\theta<1/2$, we have $1/\theta>2$, and therefore
$$
\|h\|_{L^2(0,T)} \leqslant  T^{\frac12-\theta} \|h\|_{L^{1/\theta}(0,T)}.
$$
We conclude that
$$
 \|a\cdot\na b\|_{L^2(0,T;H^{s-1}_x)} \leqslant CT^\beta \|a\|_{X_T^s}\|b\|_{X_T^s},
$$
where
$$
 \beta:=\frac12-\theta>0.
$$ 
The interval in which $\theta$ is chosen is nonempty precisely because $s>d/2-1$.
\ep 

\noindent \bpt \emph{\ref{theorem local strong solutions}}. Let $R>0$, to be fixed below, and denote by $B_R(T)$ the closed ball of radius $R$ in $X_T^s$. For $\widetilde u\in B_R(T)$, Proposition~\ref{proposition linear strong VFP}, together with
\eqref{X T to L2 H r}, gives, for $T\leqslant1$,
\begin{align}
&\|g[\widetilde u]\|_{L^\infty(0,T;\mathcal H^{s'})} +\|K(g[\widetilde u])\|_{L^2(0,T;\mathcal H^{s'})} \leqslant C\bigl(1+\|g_0\|_{\mathcal H^{s'}}\bigr) \exp\bigl(CT^{2\alpha}R^2\bigr). \label{uniform kinetic bound ball}
\end{align}
We first choose $T$ so that $T^{2\alpha}R^2\leqslant1$. Then the right-hand side of \eqref{uniform kinetic bound ball} is bounded by a constant $G_0$ depending only on $F$ and $\|g_0\|_{\mathcal H^{s'}}$.
Using \eqref{small time NS product}, \eqref{X T to L2 H r}, \eqref{estimate u a g local theory}, and \eqref{Stokes maximal regularity local theory}, we obtain
\begin{equation}\label{self map estimate local theory}
\|\mathcal T(\widetilde u)\|_{X_T^s}  \leqslant C\|u_0\|_{H^s_x} +CG_0 +C\left( T^\beta R^2+T^{1/2}R+T^\alpha RG_0 \right).
\end{equation}
Choose
$$
    R:=2C\bigl(1+\|u_0\|_{H^s_x}+G_0\bigr).
$$
By decreasing $T$, if necessary, estimate \eqref{self map estimate local theory} shows that $\mathcal T(B_R(T))\subset B_R(T)$.
We next prove that $\mathcal T$ is a contraction. Let $\widetilde u_i\in B_R(T)$, set
$$
g_i:=g[\widetilde u_i], \qquad u_i:=\mathcal T(\widetilde u_i), \qquad w:=\widetilde u_1-\widetilde u_2,
$$
and denote by $a_i,b_i$ the moments defined in \eqref{definition a g b g}. Proposition~\ref{proposition stability strong VFP}, combined with~\eqref{X T to L2 H r}, gives
\begin{equation}\label{small time stability strong VFP}
\|g_1-g_2\|_{L^\infty(0,T;\mathcal H^{s'})} +\|K(g_1-g_2)\|_{L^2(0,T;\mathcal H^{s'})} \leqslant C_RT^\alpha\|w\|_{X_T^s}.
\end{equation}
The moment estimates~\eqref{moments g K g} then yield
\begin{equation}\label{stability moments local theory}
\|a_1-a_2\|_{L^\infty(0,T;H^{s'}_x)} +\|b_1-b_2\|_{L^2(0,T;H^{s'}_x)} \leqslant C_RT^\alpha\|w\|_{X_T^s}.
\end{equation}
The difference of the two convection terms is written as
$$
(\widetilde u_1\cdot\na)\widetilde u_1 -(\widetilde u_2\cdot\na)\widetilde u_2  =(w\cdot\na)\widetilde u_1  +(\widetilde u_2\cdot\na)w.
$$
Hence, by \eqref{small time NS product},
\begin{equation}\label{difference convection local theory}
\left\| (\widetilde u_1\cdot\na)\widetilde u_1 -(\widetilde u_2\cdot\na)\widetilde u_2 \right\|_{L^2(0,T;H^{s-1}_x)} \leqslant C_RT^\beta\|w\|_{X_T^s}.
\end{equation}
For the coupling term, we use
$$
\widetilde u_1(1+a_1)-\widetilde u_2(1+a_2) =w(1+a_1)+\widetilde u_2(a_1-a_2).
$$
Equations \eqref{X T to L2 H r}, \eqref{uniform kinetic bound ball}, and \eqref{stability moments local theory} then imply
\begin{align}
&\left\| \widetilde u_1(1+a_1)-\widetilde u_2(1+a_2) \right\|_{L^2(0,T;H^{s-1}_x)} \leqslant C_R\bigl(T^{1/2}+T^\alpha\bigr)\|w\|_{X_T^s}. \label{difference coupling local theory}
\end{align}
Combining \eqref{stability moments local theory}--\eqref{difference coupling local theory} with the Stokes estimate gives
\begin{align}
 \|\mathcal T(\widetilde u_1) -\mathcal T(\widetilde u_2)\|_{X_T^s} \leqslant
    C_R\bigl(T^\alpha+T^\beta+T^{1/2}\bigr) \|\widetilde u_1-\widetilde u_2\|_{X_T^s}. \label{contraction local theory}
\end{align}
Choosing $T>0$ so that the coefficient on the right-hand side is less than one, Banach's fixed-point theorem provides a unique $u\in B_R(T)$ such that $\mathcal T(u)=u$. The corresponding $g=g[u]$ solves the kinetic equation, and the pair $(g,u)$ solves \eqref{VFPNS-perturbe}. Positivity follows from Proposition \ref{proposition linear strong VFP}. The same difference estimates, now allowing different initial data, give continuous dependence. This completes the proof.
\ep

\begin{remark}
The lifespan obtained above depends only on an upper bound for $\|g_0\|_{\mathcal H^{s'}}+\|u_0\|_{H^s_x}$. In particular, the local theory yields the following blow-up alternative: if $T_{\max}<\infty$ is the maximal existence time, then
\begin{equation}\label{blow up alternative strong solutions}
\limsup_{t\to  T_{\max}}  \left(  \|g(t)\|_{\mathcal H^{s'}} +\|u(t)\|_{H^s_x}  \right)=\infty.
\end{equation}
\end{remark}


\subsection{Global well-posedness} \label{subsection:global-strong-solutions}

We now prove global well-posedness for small initial data. We first establish the macroscopic coercivity and Sobolev estimates in Subsection~\ref{Sobolev estimates, inequalities}. We then combine these estimates with the local theory to exclude finite-time blow-up. Finally, we extend uniqueness and continuous dependence to every finite time interval using the local stability estimates.

\subsubsection{Macroscopic coercivity and Sobolev estimates} \label{Sobolev estimates, inequalities}

We first establish the coupled coercivity estimate needed to control the low spatial frequencies of the fluid velocity. The constraints on relative mass and total momentum allow us to control its spatial average through the coupled dissipation, without requiring this average to vanish. We then derive the Sobolev estimate used in the global continuation argument. We write
$$
\bar u:=\frac1{|\TT^d|}\int_{\TT^d}u\,\ud x,
$$
and recall the notation $m_F$ introduced in~\eqref{definition mF}.

\begin{remark}
\noindent {\bf (A sufficient condition for macroscopic coercivity).} \label{remark:Poincare-implies-MC}
Assume that $F$ satisfies the Poincar\'e inequality
\begin{equation}\label{weighted Poincare F}
\int_{\RR^d} \left|\varphi-\int_{\RR^d}\varphi F\,\ud v\right|^2F\,\ud v \leqslant C_P\int_{\RR^d}|\na_v\varphi|^2F\,\ud v , \qquad \forall \varphi \in C^1_c(\RR^d) ,
\end{equation}
and that
$$
M_2(F):=\int_{\RR^d}|v-m_F|^2F(v)\,\ud v<\infty.
$$
Then~\eqref{assumption MC} follows from the Cauchy--Schwarz inequality, with $C_F=C_PM_2(F)$.   The converse does not hold. For instance, the stretched-exponential equilibria with $0<\alpha<1$ and the algebraic equilibria with $\gamma>d+4$ satisfy~\eqref{assumption MC}, as verified in Remark~\ref{remark:verification-MC-examples}, but do not satisfy~\eqref{weighted Poincare F}. Thus, the macroscopic coercivity condition is strictly weaker than a spectral-gap assumption: it controls only the velocity moment which enters the conservation of total momentum.
\end{remark}

\begin{remark} {\bf (A sufficient condition for radial equilibria).}\label{remark:radial-implies-MC}
Assume that $F$ is radial, and set
$$
\Theta(v):=\int_{|v|}^\infty sF(s)\,\ud s ,
$$
where $F(s)$ denotes the radial profile. Then $\na_v\Theta=-vF$. If
$$
C_F:=\int_{\RR^d}\frac{\Theta^2}{F}\,\ud v<\infty 
$$
then, condition~\eqref{assumption MC} holds with this constant $C_F$. Indeed, the Cauchy--Schwarz inequality gives $\Theta\in L^1$, and Tonelli's theorem yields
$$
\int_{\RR^d}|v|^2F\,\ud v =d\int_{\RR^d}\Theta\,\ud v<\infty.
$$
Radial symmetry therefore gives $m_F=0$. Testing $\na_v\Theta=-vF$ against $\varphi$, integrating by parts, and applying the Cauchy--Schwarz inequality, we obtain
$$
\left|\int_{\RR^d}v\varphi F\,\ud v\right|^2 =\left|\int_{\RR^d}\Theta\na_v\varphi\,\ud v\right|^2 \leqslant \left(\int_{\RR^d}\frac{\Theta^2}{F}\,\ud v\right) \left(\int_{\RR^d}|\na_v\varphi|^2F\,\ud v\right),
$$
which proves the assertion.
\end{remark}

\begin{remark} {\bf (The examples in the Introduction).} \label{remark:verification-MC-examples}
We apply the radial criterion of Remark~\ref{remark:radial-implies-MC} to the two families used in the Introduction. Since \eqref{assumption MC} is preserved, up to a change of its constant, by an invertible linear change of velocity, it is enough to take $B=I_d$.

\noindent $\bullet$ First let
$$
F(v)=Z^{-1}\exp\bigl(-a\langle v\rangle^\alpha\bigr), \qquad \alpha>0,
$$
write $F_0(r):=Z^{-1}\exp(-a\langle r\rangle^\alpha)$, and set
$$
\Theta(r):=\int_r^\infty sF_0(s)\,\ud s.
$$
The estimate
$$
\Theta(r)\lesssim\langle r\rangle^{2-\alpha}F_0(r), \qquad r\geqslant1,
$$
gives
$$
\int_{\RR^d}\frac{\Theta(|v|)^2}{F(v)}\,\ud v<\infty.
$$
The radial criterion therefore proves~\eqref{assumption MC} for every $\alpha>0$.

\noindent $\bullet$ For $F(v)=C_\gamma\langle v\rangle^{-\gamma}$, with $\gamma>d$, the same construction gives
$$
\Theta(v)=\frac{C_\gamma}{\gamma-2} \langle v\rangle^{-(\gamma-2)}.
$$
Consequently,
$$
\int_{\RR^d}\frac{\Theta(v)^2}{F(v)}\,\ud v =\frac{C_\gamma}{(\gamma-2)^2} \int_{\RR^d}\langle v\rangle^{-(\gamma-4)}\,\ud v<\infty
$$
precisely when $\gamma>d+4$. The radial criterion therefore proves~\eqref{assumption MC} in this range. This also explains the algebraic threshold stated in Remark~\ref{remark:examples-satisfy-MC}.
\end{remark}

\begin{remark} {\bf (Weighted Poisson formulation).}
Condition~\eqref{assumption MC} is also naturally related to the weighted Poisson problems
\begin{equation}\label{weighted Poisson correctors}
-\na_v\cdot(F\na_v\phi_j)=(v_j-m_{F,j})F, \qquad j=1,\ldots,d.
\end{equation}
Indeed, if~\eqref{weighted Poisson correctors} has weak solutions satisfying $\na_v\phi_j\in L^2(F\,\ud v)$, then testing each equation against $\varphi$, integrating by parts, and applying the Cauchy--Schwarz inequality yield~\eqref{assumption MC}.  Conversely, \eqref{assumption MC} is the boundedness condition for the right-hand sides of~\eqref{weighted Poisson correctors} on the homogeneous weighted energy space.
\end{remark}

\begin{lemma}[Coupled coercivity] \label{lem:coupled-coercivity}
Assume that $F$ satisfies~\eqref{assumption MC}.  Let $g$ and $u$ satisfy
\begin{equation}\label{constraints coupled coercivity}
\int_{\TT^d\times\RR^d}\sqrt F\,g\,\ud x \ud v=0, \qquad \int_{\TT^d}u\,\ud x +\int_{\TT^d\times\RR^d}v\sqrt F\,g\,\ud x \ud v=0.
\end{equation}
Then
\begin{equation}\label{coupled coercivity inequality}
\|u\|_{L^2_x}^2+\|K(g)\|_{L^2_{x,v}}^2 \leqslant 3 \|\na_xu\|_{L^2_x}^2 +\bigl(2+3C_F\bigr) \|u\sqrt F-K(g)\|_{L^2_{x,v}}^2.
\end{equation}
\end{lemma}

\noindent \bp Set
$$
h:=\frac{g}{\sqrt F}, \qquad \mathbf R:=K(g)-u\sqrt F=\sqrt F(\na_vh-u), \qquad \bar h(v):=\frac1{|\TT^d|}\int_{\TT^d}h(x,v)\,\ud x.
$$
Averaging the identity defining $R$ in $x$ and using the Cauchy--Schwarz inequality, we obtain
\begin{equation}\label{average kinetic remainder}
\int_{\RR^d}|\na_v\bar h-\bar u|^2F\,\ud v \leqslant \frac1{|\TT^d|}\|\mathbf R\|_{L^2_{x,v}}^2.
\end{equation}
Define
$$
\varphi(v):=\bar h(v)-\bar u\cdot(v-m_F).
$$
The first constraint in~\eqref{constraints coupled coercivity} implies $\int\varphi F\,\ud v=0$.  The second one, together with the first, gives
$$
(I_d+\Sigma_F)\bar u =-\int_{\RR^d}(v-m_F)\varphi(v)F(v)\,\ud v,
$$
where
$$
\Sigma_F:=\int_{\RR^d}(v-m_F)\otimes(v-m_F)F(v)\,\ud v.
$$
Since $\Sigma_F$ is nonnegative, i.e., $\la z, \Sigma_F z\ra \geqslant 0$ then, $|(I_d+\Sigma_F)z|\geqslant|z|$. Consequently,~\eqref{assumption MC} and \eqref{average kinetic remainder} yield
\begin{equation}\label{control mean velocity by remainder}
|\TT^d||\bar u|^2\leqslant C_F\|\mathbf R\|_{L^2_{x,v}}^2.
\end{equation}
The Poincar\'e--Wirtinger inequality now gives
\begin{equation}\label{ineq: u leq na u + R}
\|u\|_{L^2_x}^2 \leqslant \|\na_xu\|_{L^2_x}^2 +C_F\|\mathbf R\|_{L^2_{x,v}}^2.
\end{equation}
Finally, $K(g)=\mathbf R+u\sqrt F$ and $\int F\,\ud v=1$, so that
$$
\|K(g)\|_{L^2_{x,v}}^2 \leqslant2\|\mathbf R\|_{L^2_{x,v}}^2+2\|u\|_{L^2_x}^2.
$$
Combining the last two inequalities proves \eqref{coupled coercivity inequality}.
\ep

\begin{remark} \label{rem:neutral-mode} {\bf (The neutral mode).}
The constraints in~\eqref{constraints coupled coercivity} remove precisely the kernel of the linearized dissipation.  Indeed, if $\na_xu=0$ and $u\sqrt F-K(g)=0$, then $u=c$ and, writing $h=g/\sqrt F$, one has $\na_vh=c$.  The zero-mass constraint gives $h=c\cdot(v-m_F)$, while the momentum constraint gives
$$
(I_d+\Sigma_F)c=0.
$$
Hence $c=0$, and then $K(g)=0$.  Without the invariant constraints, the dissipation has a nontrivial macroscopic kernel and an estimate such as \eqref{ineq: u leq na u + R} or \eqref{coupled coercivity inequality} cannot hold.
\end{remark}

\begin{lemma}[Propagation of the constraints] \label{lem:propagation-strong-constraints}
Let $(g,u)$ be a strong solution on $[0,T]$, and assume that $F$ has a finite second-order moment.  If~\eqref{strong zero invariants} holds at $t=0$, then~\eqref{constraints coupled coercivity} holds for every $t\in[0,T]$.
\end{lemma}

\noindent \bp The first relation follows by integrating the kinetic equation.  To obtain the second one, we test the kinetic equation for $f$ against $v$ and integrate the fluid equation in $x$.  The two force terms cancel and give
$$
\frac{\ud}{\ud t} \left( \int_{\TT^d}u\,\ud x +\int_{\TT^d\times\RR^d}v(f-F)\,\ud x \ud v \right)=0.
$$
Since $f-F=\sqrt Fg$, the conclusion follows.  The computation is justified by approximation; the first velocity moment is finite by the second-order moment of $F$ and the fact that $g\in L^2_{x,v}$.
\ep

For $\nu \geqslant0$, we introduce the coupled remainder
\begin{equation}\label{definition R sigma}
\mathbf R_\nu:=\Lambda^\nu u\sqrt F-K(\Lambda^\nu g).
\end{equation}
In particular, $\mathbf R_0=u\sqrt F-K(g)$.  If $s'=\max\{0,s-1\}$, set
\begin{align}
\mathbf E_s(g,u) :={}&\|g\|_{L^2}^2+\|u\|_{L^2}^2+\|\Lambda^su\|_{L^2}^2 +\mathbf 1_{\{s'>0\}} \left( \|\Lambda^{s'}g\|_{L^2}^2 +\|\Lambda^{s'}u\|_{L^2}^2 \right),
\label{definition strong energy}
\\
\mathbf D_s(g,u) :={}&\|\na_xu\|_{L^2}^2+\|\mathbf R_0\|_{L^2}^2 +\|\Lambda^{s+1}u\|_{L^2}^2  +\mathbf 1_{\{s'>0\}} \left( \|\Lambda^su\|_{L^2}^2+\|\mathbf R_{s'}\|_{L^2}^2 \right).
\label{definition strong dissipation}
\end{align}
The additional norm $\|\Lambda^{s'}u\|_{L^2}$ in \eqref{definition strong energy} is harmless and makes the coupled identity at level $s'$ explicit.  The energy $\mathbf E_s$ is equivalent to
$$
\|g\|_{L^2_vH^{s'}_x}^2+\|u\|_{H^s_x}^2.
$$

\begin{lemma}[Equivalence of the dissipation] \label{lem:equivalence-strong-dissipation}
Under the assumptions of Lemma~\ref{lem:coupled-coercivity}, there exist constants $c,C>0$ such that
\begin{align}
c\left( \|u\|_{H^{s+1}_x}^2 +\|K(g)\|_{L^2_vH^{s'}_x}^2 \right) \leqslant \mathbf D_s(g,u) \leqslant C\left( \|u\|_{H^{s+1}_x}^2 +\|K(g)\|_{L^2_vH^{s'}_x}^2 \right). \label{equivalence strong dissipation}
\end{align}
\end{lemma}

\noindent \bp
The upper bound is immediate.  Lemma~\ref{lem:coupled-coercivity} controls the zeroth-order terms.  If $s'>0$, then $\Lambda^{s'}u$ has zero spatial average; hence
$$
\|\Lambda^{s'}u\|_{L^2} \leqslant \|\Lambda^su\|_{L^2}
$$
and
$$
\|K(\Lambda^{s'}g)\|_{L^2} \leqslant \|\mathbf R_{s'}\|_{L^2}+\|\Lambda^{s'}u\|_{L^2}.
$$
The remaining Sobolev norms are controlled by Fourier interpolation on the torus.  This proves inequality~\eqref{equivalence strong dissipation}.
\ep

We next apply Lemma~\ref{lem:Sobolev-product} to estimate the nonlinear terms.

\begin{lemma}[Nonlinear Sobolev estimates] \label{lem:nonlinear-strong-estimates}
Let $d\geqslant2$, $s>d/2-1$, and $s'=\max\{0,s-1\}$.  Then
\begin{equation}\label{strong NS product estimate}
\left| \left\langle\Lambda^s(u\cdot\na u),\Lambda^su\right\rangle \right| \leqslant C\|u\|_{H^s_x}\|u\|_{H^{s+1}_x}^2.
\end{equation}
If $s'>0$, one also has
\begin{equation}\label{lower strong NS product estimate}
\left| \left\langle \Lambda^{s'}(u\cdot\na u),\Lambda^{s'}u \right\rangle \right| \leqslant C\|u\|_{H^s_x}\|u\|_{H^{s+1}_x}^2
\end{equation}
and
\begin{equation}\label{strong ug product estimate}
\|\Lambda^{s'}(ug)\|_{L^2_{x,v}} \leqslant C\|u\|_{H^{s+1}_x}\|g\|_{L^2_vH^{s'}_x}.
\end{equation}
\end{lemma}

\noindent\bp By Cauchy--Schwarz in Fourier variables, the pairing in~\eqref{strong NS product estimate} is bounded by $\|u\cdot\na u\|_{H^{s-1}_x}\|u\|_{H^{s+1}_x}$. We apply Lemma~\ref{lem:Sobolev-product} with $(s_1,s_2,s_3)=(s,s,s-1)$ to $u$ and $\na u$. Its assumptions follow from $s>0$ and $s+1>d/2$. Together with $\|\na u\|_{H^s_x}\leqslant\|u\|_{H^{s+1}_x}$, this proves~\eqref{strong NS product estimate}.

\noindent If $s'>0$, then $s'=s-1$. Applying Cauchy--Schwarz in $L^2$ to the pairing in~\eqref{lower strong NS product estimate}, we use the same product bound for $u\cdot\na u$ and the inequality $\|\Lambda^{s'}u\|_{L^2_x}\lesssim\|u\|_{H^{s+1}_x}$. This gives~\eqref{lower strong NS product estimate}.

\noindent Finally, we apply Lemma~\ref{lem:Sobolev-product} with $(s_1,s_2,s_3)=(s+1,s',s')$ to $u$ and $g(\cdot,v)$ for almost every $v$. The assumptions hold because $s+1>d/2$ and $0\leqslant s'\leqslant s+1$. Squaring the resulting estimate and integrating in $v$ proves~\eqref{strong ug product estimate}.
\ep

Combining the preceding nonlinear estimates with the coercivity estimate, we obtain the following perturbative energy estimate.

\begin{proposition}\label{proposition energy estimates}
Let $d\geqslant2$, $s>\frac d2-1$, and $s'=\max\{0,s-1\}$.  Assume that $F$ satisfies Assumptions~\ref{A1}--\ref{A2} and~\eqref{assumption MC}.  Let $(g,u)$ be a smooth solution satisfying~\eqref{constraints coupled coercivity}.  Then there exists a universal constant $C>0$, depending only on $d,s,F$ and the torus, such that
\begin{equation}\label{a priori estimates}
\frac{\ud}{\ud t}\mathbf E_s(g,u) + \mathbf D_s(g,u) \leqslant C\left( \|g\|_{L^2_vH^{s'}_x}+\|u\|_{H^s_x} \right)\mathbf D_s(g,u).
\end{equation}
\end{proposition}

\noindent \bp We first record the exact coupled identity.  Let $\nu\geqslant0$. Applying $\Lambda^\nu$ to the kinetic and fluid equations, testing them against $\Lambda^\nu g$ and $\Lambda^\nu u$, respectively, and adding the resulting equalities gives
\begin{align}
\frac12\frac{\ud}{\ud t} \left( \|\Lambda^\nu g\|_{L^2}^2 +\|\Lambda^\nu u\|_{L^2}^2 \right) &+\|\Lambda^{\nu+1}u\|_{L^2}^2 +\|\mathbf R_\nu\|_{L^2}^2 \nonumber\\
&+\left\langle \Lambda^\nu(u\cdot\na u),\Lambda^\nu u \right\rangle +\left\langle\Lambda^\nu(ug),\mathbf R_\nu\right\rangle=0. \label{coupled identity sigma}
\end{align}
For $\nu=0$, the convection term vanishes.  Notice that the two linear coupling terms form exactly the square $\|\mathbf R_\nu\|_{L^2}^2$. More precisely, 
$$
\|\Lambda^\nu u\|_{L^2}^2 - 2 \left\la (\Lambda^{\nu}u )\sqrt{F}, K(\Lambda^\nu g)\right\ra + \bigl\|K(\Lambda^\nu g)\bigr\|_{L^2}^2 = \bigl\|(\Lambda^{\nu}u) \sqrt{F} -K(\Lambda^\nu g)\bigr\|_{L^2}^2 = \|\mathbf R_\nu\|_{L^2}^2.
$$
We distinguish two cases.  Suppose first that $0<s\leqslant1$, which can occur only when $d\leqslant3$.  Testing the fluid equation against $\Lambda^{2s}u$ and adding the result to \eqref{coupled identity sigma} with $\nu=0$, we obtain
\begin{align}
\frac12\frac{\ud}{\ud t}\mathbf E_s &+\|\na u\|_{L^2}^2+\|\mathbf R_0\|_{L^2}^2 +\|\Lambda^{s+1}u\|_{L^2}^2 \nonumber\\
&+\left\langle\Lambda^{2s}u\sqrt F,\mathbf R_0\right\rangle +\left\langle\Lambda^s(u\cdot\na u),\Lambda^su\right\rangle +\left\langle\Lambda^{2s}u\sqrt F,ug\right\rangle +\left\langle ug,\mathbf R_0\right\rangle=0. \label{strong energy low s}
\end{align}
Since $2s\leqslant s+1$, we have
$$
\|\Lambda^{2s}u\|_{L^2} \leqslant  \|\Lambda^{s+1}u\|_{L^2}.
$$
Consequently, since $\int_{\RR^d}F\,\ud v=1$, Cauchy--Schwarz and Young's inequality give
$$
\left| \left\langle\Lambda^{2s}u\sqrt F,\mathbf R_0\right\rangle \right| \leqslant \frac12\|\Lambda^{s+1}u\|_{L^2}^2 + \frac12 \|\mathbf R_0\|_{L^2}^2.
$$
The convection term is controlled by \eqref{strong NS product estimate}. Moreover, Sobolev embedding, Lemma~\ref{lem:coupled-coercivity}, and
\eqref{equivalence strong dissipation} imply
\begin{align*}
\left| \left\langle\Lambda^{2s}u\sqrt F,ug\right\rangle \right| +\left|\left\langle ug,\mathbf R_0\right\rangle\right| \leqslant C\|g\|_{L^2}\mathbf D_s.
\end{align*}
This proves~\eqref{a priori estimates} when $s\leqslant1$.

\noindent Assume now that $s>1$, and put $s'=s-1$.  We add \eqref{coupled identity sigma} for $\nu=0$ and $\nu=s'$. In addition, apply $\Lambda^{s'}$ to the fluid equation and test it against $\Lambda^{s+1}u$.  Since
$$
\left\langle\Lambda^{s+1}u,\Lambda^{s'}u\right\rangle =\|\Lambda^su\|_{L^2}^2,
$$
the linear friction term cancels with the corresponding part of the force, and we obtain
\begin{align}
\frac12\frac{\ud}{\ud t}\mathbf E_s &+\|\na u\|_{L^2}^2+\|\mathbf R_0\|_{L^2}^2 +\|\Lambda^su\|_{L^2}^2+\|\mathbf R_{s'}\|_{L^2}^2 +\|\Lambda^{s+1}u\|_{L^2}^2 +\left\langle\Lambda^{s+1}u\sqrt F,\mathbf R_{s'}\right\rangle +\mathcal N_s=0, \label{strong energy high s}
\end{align}
where $\mathcal N_s$ is the sum of
\begin{align*}
&\left\langle u\cdot\na u,u\right\rangle, \qquad \left\langle\Lambda^{s'}(u\cdot\na u),\Lambda^{s'}u\right\rangle, \qquad \left\langle\Lambda^s(u\cdot\na u),\Lambda^su\right\rangle,\\
&\left\langle ug,\mathbf R_0\right\rangle, \qquad \left\langle\Lambda^{s'}(ug),\mathbf R_{s'}\right\rangle, \qquad \left\langle\Lambda^{s+1}u\sqrt F,\Lambda^{s'}(ug)\right\rangle.
\end{align*}
The first term vanishes.  The linear cross term in \eqref{strong energy high s} is absorbed by $\|R_{s'}\|_{L^2}^2$ and $\|\Lambda^{s+1}u\|_{L^2}^2$ as in the preceding case. More precisely, Cauchy--Schwarz and Young's inequality give
$$
\|\mathbf R_{s'}\|_{L^2}^2 +\|\Lambda^{s+1}u\|_{L^2}^2 +\left\langle\Lambda^{s+1}u\sqrt F,\mathbf R_{s'}\right\rangle \geqslant \frac12\|\Lambda^{s+1}u\|_{L^2}^2 + \frac12 \|\mathbf R_{s'}\|_{L^2}^2.
$$
Thus, 
$$
\frac12\frac{\ud}{\ud t}\mathbf E_s +\|\na u\|_{L^2}^2+\|\mathbf R_0\|_{L^2}^2 +\|\Lambda^su\|_{L^2}^2+ \frac12 \Bigl(\|\mathbf R_{s'}\|_{L^2}^2 +\|\Lambda^{s+1}u\|_{L^2}^2 \Bigr) \leqslant \bigl|\mathcal N_s \bigr| .
$$
The product estimates \eqref{strong NS product estimate}--\eqref{strong ug product estimate}, together with Lemma~\ref{lem:equivalence-strong-dissipation}, yield
$$
|\mathcal N_s| \leqslant C\left( \|g\|_{L^2_vH^{s'}_x}+\|u\|_{H^s_x} \right)\mathbf D_s.
$$
The last two inequalities yield~\eqref{a priori estimates}. This completes the proof.  
\ep

\begin{remark}
It is because of the term $\langle ug,K(g)\rangle$ that we work with $u\in H^s$, $s>\frac d2-1$.  Without this term, which comes from $u\cdot\na_vf$, the endpoint $H^{d/2-1}$ would be accessible.
\end{remark}


\subsubsection{Global continuation for small initial data} \label{subsection:global-continuation-strong}

We now combine the local theory with Proposition \ref{proposition energy estimates}.  Let $T_{\max}$ be the maximal existence time given by Theorem~\ref{theorem local strong solutions}. Lemma~\ref{lem:propagation-strong-constraints} shows that the two constraints in~\eqref{strong zero invariants} hold on $[0,T_{\max})$.  Therefore, Proposition~\ref{proposition energy estimates} applies throughout the lifespan of the solution and gives
\begin{equation}\label{energy bootstrap local to global}
\frac{\ud}{\ud t}\mathbf E_s (t) +\mathbf D_s(t) \leqslant C\sqrt{\mathbf E_s (t)}\,\mathbf D_s(t) .
\end{equation} 
Assume that
$$
\|u_0\|_{H^s_x}+\|g_0\|_{\mathcal H^{s'}}\leqslant\eps.
$$
Then
$$
\mathbf E_s(0):=\mathbf E_s(g_0,u_0) \leqslant3\|u_0\|_{H^s_x}^2 +2\|g_0\|_{\mathcal H^{s'}}^2 \leqslant3\eps^2.
$$
Define
$$
T_*:=\sup\left\{ 0<T<T_{\max}: \sup_{0\leqslant t\leqslant T}\mathbf E_s(t) \leqslant4\eps^2 \right\}.
$$
By time continuity, $T_*>0$. Choose $\eps>0$ sufficiently small that
$$
2C\eps\leqslant\frac12.
$$
For $0\leqslant t<T_*$, the bootstrap bound gives $\sqrt{\mathbf E_s(t)}\leqslant2\eps$. Hence \eqref{energy bootstrap local to global} yields
$$
\frac{\ud}{\ud t}\mathbf E_s (t) +\frac 12\mathbf D_s(t)\leqslant0.
$$
Consequently, for every $T<T_*$,
\begin{equation}\label{global strong bound from local theory}
\sup_{0\leqslant t\leqslant T}\mathbf E_s (t) +\frac 12\int_0^T\mathbf D_s(t)\,\ud t \leqslant \mathbf E_s (0) \leqslant 3\eps^2.
\end{equation}
In particular,
$$
\sup_{0\leqslant t\leqslant T}\mathbf E_s(t) \leqslant3\eps^2<4\eps^2.
$$
This is a strict improvement of the bootstrap assumption; hence $T_*=T_{\max}$.  If $T_{\max}<\infty$, inequality \eqref{global strong bound from local theory} contradicts the blow-up alternative~\eqref{blow up alternative strong solutions}.  Thus
$T_{\max}=\infty$.

\noindent By Lemma~\ref{lem:equivalence-strong-dissipation}, estimate \eqref{global strong bound from local theory} gives
$$
\sup_{t\geqslant0} \left( \|u(t)\|_{H^s_x}^2+\|g(t)\|_{\mathcal H^{s'}}^2 \right) +\int_0^\infty \left( \|u(t)\|_{H^{s+1}_x}^2 +\|K(g)(t)\|_{\mathcal H^{s'}}^2 \right)\ud t \leqslant C\eps^2,
$$
which is~\eqref{estimate solutions}. Finally, the identity
\begin{equation}\label{K coercivity identity}
\|K(g)\|_{L^2}^2 =\|\na_vg\|_{L^2}^2 +\frac14\|h\na_v\log F\|_{L^2}^2 +\frac12\left\langle(\Delta_v\log F)g,g\right\rangle
\end{equation}
and Assumption~\ref{A2} imply, on every finite time interval, that
$$
\na_vg,\;(\na_v\log F)g \in L^2\bigl(0,T;L^2_vH^{s'}_x\bigr).
$$
This proves the existence part of Theorem~\ref{global existence-strong}. The uniqueness argument is given below.

\subsubsection{Uniqueness and continuous dependence} \label{subsection: uniqueness}

The local stability estimates of Proposition~\ref{proposition stability strong VFP}, combined with the difference estimate for the Stokes equation used in \eqref{contraction local theory}, apply on every bounded subset of the strong solution space. Let $(g_i,u_i)$, $i=1,2$, be two strong solutions on $[0,T]$ with the same initial data. The local uniqueness argument shows that they coincide on an interval $[0,T_1]$, where $T_1$ depends only on an upper bound for their strong norms. Repeating the argument from time $T_1$ and using the bounds supplied by~\eqref{estimate solutions} covers every finite interval. Thus $(g_1,u_1)=(g_2,u_2)$ on $[0,T]$. The same iteration, with different initial data, gives continuous dependence in $\mathcal H^{s'}\times H^s$.

\section{The two-dimensional case}\label{section:two-dimensional-case} 

This section is devoted to the proof of Theorem~\ref{theorem 2d}. The proof is divided into two main parts. We first derive a priori estimates that yield global continuation of the local strong solution for arbitrary data in Subsection~\ref{subsection:2d-global-strong}. We then establish uniqueness in the weak class under a logarithmic integrability condition on the velocity-weighted density in Subsection~\ref{subsection:2d-weak-uniqueness}.

\subsection{Global a priori estimates for strong solutions}\label{subsection:2d-global-strong}

Let $s>0$ and set $s'=\max\{0,s-1\}$. We recall the energy
\begin{equation}\label{eq:2d-strong-energy}
\mathbf E(t) :=\|g(t)\|_{L^2}^2 +\|u(t)\|_{L^2}^2 +\|\Lambda^su(t)\|_{L^2}^2  +\mathbf 1_{\{s>1\}} \left( \|\Lambda^{s'}g(t)\|_{L^2}^2 + \|\Lambda^{s'}u(t)\|_{L^2}^2 \right) .
\end{equation}
We also recall the remainder notation
$$
\mathbf R := u\sqrt F-K(g), \qquad \mathbf R_{\nu}:= (\Lambda^\nu u) \sqrt F-K(\Lambda^\nu g) \quad \text{for } \ r > 0.
$$
The entropy--energy inequality yields, on every finite time interval,
\begin{equation}\label{eq:2d-low-order-control}
   \sup_{t\in[0,T]}\|u(t)\|_{L^2}^2 + 
    2 \int_0^T \| \na u(t)\|_{L^2}^2\,\ud t \leqslant  \mathcal E_0 :=2 \mathcal E(f_0,u_0) <\infty.
\end{equation}

\begin{proposition}[Basic two-dimensional estimate]\label{prop:2d-basic-strong}
Let $s \in (0,2)$, and let $(g,u)$ be a smooth solution on $[0,T]$. There exist a constant $C_s>0$ such that
\begin{equation}\label{eq:2d-basic-differential}
\frac{\ud}{\ud t}\mathbf E+ \frac 12 \mathbf D  \leqslant  C_s \mathcal E_0 \mathbf E
    +C_s \|\na u\|_{L^2}^2(1+\mathbf E)\log(1+\mathbf E),
\end{equation}
where
$$
\mathbf D :=  \|\na u\|_{L^2}^2+\|\Lambda^{s+1}u\|_{L^2}^2+ \|\mathbf R\|_{L^2}^2 + \mathbf{1}_{\{s>1\}} \left( \|\Lambda^su\|_{L^2}^2 +\|\mathbf R_{s-1}\|_{L^2}^2 \right) .
$$
Consequently, for every $t\leqslant T$,
\begin{equation}\label{eq:2d-double-exponential-bound}
 1+\log(1+\mathbf E(t)) \leqslant \bigl(1+\log(1+\mathbf E(0))+C_s\mathcal E_0t\bigr) \, \exp\!\left(C_s\int_0^t \|\na u(\tau)\|_{L^2}^2\,\ud\tau\right).
\end{equation}
In particular, $\mathbf E$ cannot blow up in finite time.
\end{proposition}

\noindent \bp We divide the proof into two cases. \medskip

\noindent\textbf{Case 1: $0<s\leqslant1$.}
Adding the $L^2$ estimate for the kinetic equation to the $L^2$ and $\dot H^s$ estimates for the fluid equation gives
\begin{align}
 \frac12\frac{\ud}{\ud t}\mathbf E  &+\|\na u\|_{L^2}^2+\|\Lambda^{s+1}u\|_{L^2}^2+\|\mathbf R\|_{L^2}^2 +\left\langle\Lambda^{2s}u\sqrt F,\mathbf R\right\rangle
      \nonumber\\
 &+\left\langle ug,\mathbf R\right\rangle  +\left\langle\Lambda^{2s}u\sqrt F,ug\right\rangle +\left\langle\Lambda^s(u\cdot\na u),\Lambda^su\right\rangle=0.
    \label{eq:2d-energy-low-s}
\end{align}
Since $2s\leqslant s+1$ and $\int_{\RR^2}F\,\ud v=1$,
$$
    \bigl\|\Lambda^{2s}u\sqrt F \bigr\|_{L^2}  \leqslant \|\Lambda^{s+1}u\|_{L^2}.
$$
It is important to keep the corresponding linear cross term together with the dissipation.  Indeed,
\begin{equation}\label{eq:2d-linear-coercivity-low-s}
\|\Lambda^{s+1}u\|_{L^2}^2+\|\mathbf R\|_{L^2}^2 +\left\langle\Lambda^{2s}u\sqrt F,\mathbf R\right\rangle \geqslant\frac12 \|\Lambda^{s+1}u\|_{L^2}^2+\frac12\|\mathbf R\|_{L^2}^2.
\end{equation}
Moreover, for every $\varepsilon>0$,
\begin{align}
\left|\left\langle ug,\mathbf R\right\rangle\right| +\left|\left\langle\Lambda^{2s}u\sqrt F,ug\right\rangle\right| \leqslant \varepsilon\bigl(\|\Lambda^{s+1}u\|_{L^2}^2+\|\mathbf R\|_{L^2}^2\bigr) +C_\varepsilon\|u\|_{L^\infty}^2\|g\|_{L^2}^2.
    \label{eq:2d-ug-low-s}
\end{align}
For $0<s<1$, the two-dimensional product estimate gives
$$
\left|\left\langle\Lambda^s(u\cdot\na u),\Lambda^su\right\rangle\right| \leqslant C_s\|u\|_{H^s} \|\na u\|_{L^2} \|\Lambda^{s+1}u\|_{L^2} \leqslant\varepsilon \|\Lambda^{s+1}u\|_{L^2}^2+C_{s,\varepsilon} \|\na u\|_{L^2}^2\mathbf E.
$$
At the endpoint $s=1$, one may instead use the two-dimensional enstrophy cancellation
$$
    \left\langle u\cdot\na u,-\Delta u\right\rangle=0.
$$
Choosing $\varepsilon$ sufficiently small in \eqref{eq:2d-ug-low-s} therefore yields
\begin{equation}\label{eq:2d-before-BG-low-s}
\frac{\ud}{\ud t}\mathbf E +\frac{1}{2}\bigl(\|\na u\|_{L^2}^2+\|\Lambda^{s+1}u\|_{L^2}^2+\|\mathbf R\|_{L^2}^2\bigr)  \leqslant C_s \bigl(\|\na u\|_{L^2}^2+\|u\|_{L^\infty}^2\bigr)\mathbf E.
\end{equation}
By the Brezis--Gallou\"et inequality \eqref{eq:BG},
\begin{equation}\label{eq:2d-BG-applied}
\|u\|_{L^\infty}^2  \leqslant C\|u\|_{L^2}^2 +C \|\na u\|_{L^2}^2\left(1+ \log\left(1+\frac{\|\Lambda^{s+1}u\|_{L^2}}{\|\na u\|_{L^2}}\right)\right),
\end{equation}
with the usual convention when $\|\na u\|_{L^2}=0$.  Since
$$
    \log(1+z)\leqslant 1+\log(1+z^2),\qquad z\geqslant0,
$$
the logarithmic Young inequality \eqref{eq:log-young}, applied with $x=\mathbf E$ and $y=\|\Lambda^{s+1}u\|_{L^2}^2/\|\na u\|_{L^2}^2$, gives, for every $\delta>0$,
\begin{equation}\label{eq:2d-log-young-applied}
\|\na u\|_{L^2}^2\mathbf E\log\left(1+\frac{\|\Lambda^{s+1}u\|_{L^2}}{\|\na u\|_{L^2}}\right)  \leqslant  \delta \|\Lambda^{s+1}u\|_{L^2}^2  +C_{\delta} \|\na u\|_{L^2}^2(1+\mathbf E)\log(1+\mathbf E).
\end{equation}
Combining \eqref{eq:2d-before-BG-low-s}--\eqref{eq:2d-log-young-applied} and using \eqref{eq:2d-low-order-control} proves \eqref{eq:2d-basic-differential} in this case. \medskip

\noindent\textbf{Case 2: $1<s<2$.} Set $s'=s-1\in(0,1)$.  We add the coupled identity \eqref{coupled identity sigma} at levels $0$ and $s'$, and then add the fluid equation after applying $\Lambda^{s'}$ and testing against $\Lambda^{s+1}u$.  The fluid friction in the last identity cancels with the part of the force containing $\Lambda^{s'}u$.  We obtain
\begin{align}
\frac12\frac{\ud}{\ud t}\mathbf E &+\|\na u\|_{L^2}^2+\|\Lambda^{s+1}u\|_{L^2}^2+\|\mathbf R\|_{L^2}^2 +\|\Lambda^s u\|_{L^2}^2+\|\mathbf R_{s-1}\|_{L^2}^2 \nonumber\\
&+\left\langle ug,\mathbf R\right\rangle +\left\langle \Lambda^{s-1}(ug),\mathbf R_{s-1}\right\rangle +\left\langle\Lambda^{s-1}(u\cdot\na u),\Lambda^{s-1}u\right\rangle
      +\left\langle\Lambda^s(u\cdot\na u),\Lambda^su\right\rangle \nonumber\\
&+\left\langle\Lambda^{s+1}u\sqrt F,\mathbf R_{s-1}\right\rangle  +\left\langle\Lambda^{s+1}u\sqrt F,\Lambda^{s-1}(ug)\right\rangle=0. \label{eq:2d-energy-high-s-correct}
\end{align}
The linear cross term is harmless, since
\begin{align}
   \|\Lambda^{s+1}u\|_{L^2}^2+\|\mathbf R_{s-1}\|_{L^2}^2 +\left\langle\Lambda^{s+1}u\sqrt F,\mathbf R_{s-1}\right\rangle \geqslant \frac12 \|\Lambda^{s+1}u\|_{L^2}^2+\frac12\|\mathbf R_{s-1}\|_{L^2}^2. \label{eq:2d-linear-coercivity-high-s}
\end{align}
The two terms containing $\Lambda^{s-1}(ug)$ can equivalently be written as
$$
\left\langle\Lambda^{s+1}u\sqrt F+\mathbf R_{s-1},\Lambda^{s-1}(ug)\right\rangle.
$$
We first estimate $\Lambda^{s'}(ug)$ in $L^2$, where $s'=s-1\in(0,1)$. The fractional Leibniz rule gives
$$
\|\Lambda^{s'}(ug)\|_{L^2} \leqslant C_{s'}\left( \|u\|_{L^\infty}\|\Lambda^{s'}g\|_{L^2} +\|\Lambda^{s'}u\|_{L^{2/s'}_x} \|g\|_{L_v^2L_x^{2/(1-s')}} \right).
$$
We use the two-dimensional Sobolev embeddings
$$
H^{1-s'}(\TT^2)\hookrightarrow L^{2/s'}(\TT^2), \qquad H^{s'}(\TT^2)\hookrightarrow L^{2/(1-s')}(\TT^2).
$$
Since $\Lambda^{s'}u$ has zero spatial mean, the first embedding and Poincar\'e's inequality give
$$
\|\Lambda^{s'}u\|_{L^{2/s'}_x} \leqslant C_{s'}\|\Lambda^{s'}u\|_{H^{1-s'}_x} \leqslant C_{s'}\|\na u\|_{L^2}.
$$
The second embedding, applied for almost every $v$ and integrated in $v$, gives
$$
\|g\|_{L_v^2L_x^{2/(1-s')}} \leqslant C_{s'}\|g\|_{L_v^2H_x^{s'}}.
$$
Consequently,
\begin{equation}\label{eq:2d-product-r-less-one}
\|\Lambda^{s'}(ug)\|_{L^2} \leqslant C_{s'}\bigl( \|u\|_{L^\infty}+\|\na u\|_{L^2} \bigr)\|g\|_{L_v^2H_x^{s'}}.
\end{equation}
Returning to the two terms containing $\Lambda^{s-1}(ug)$, Cauchy--Schwarz and Young's inequality therefore yield
\begin{align}
\left| \left\langle \Lambda^{s+1}u\sqrt F+\mathbf R_{s-1}, \Lambda^{s-1}(ug) \right\rangle \right| &\leqslant \varepsilon\left( \|\Lambda^{s+1}u\|_{L^2}^2 +\|\mathbf R_{s-1}\|_{L^2}^2 \right) \nonumber\\
&\qquad+ C_{s,\varepsilon}\bigl( \|u\|_{L^\infty}^2+\|\na u\|_{L^2}^2 \bigr)\|g\|_{L_v^2H_x^{s'}}^2. \label{eq:2d-Jr-estimate}
\end{align}
The standard two-dimensional convection estimate reads
\begin{align}\label{eq:2d-NS-sharp}
\left|\left\langle\Lambda^s(u\cdot\na u),\Lambda^su\right\rangle\right|
    &\leqslant C_s \|\na u\|_{L^2} \|\Lambda^su\|_{L^2} \|\Lambda^{s+1}u\|_{L^2} \nonumber\\
    &\leqslant \varepsilon \|\Lambda^{s+1}u\|_{L^2}^2+C_{s,\varepsilon} \|\na u\|_{L^2}^2\|\Lambda^su\|_{L^2}^2.
\end{align}
The lower-order convection term is estimated in the same way and is bounded by $C_s \|\na u\|_{L^2}^2\mathbf E+\varepsilon \|\Lambda^{s+1}u\|_{L^2}^2$.  Using \eqref{eq:2d-linear-coercivity-high-s}--\eqref{eq:2d-NS-sharp}, together with the estimate of $\langle ug,R\rangle$ used in Case~1, we recover
$$
 \frac{\ud}{\ud t}\mathbf E+\frac{1}{2} \mathbf D \leqslant C_s\bigl(\|\na u\|_{L^2}^2+\|u\|_{L^\infty}^2\bigr)\mathbf E.
$$
The Brezis--Gallou\"et and logarithmic Young inequalities then give \eqref{eq:2d-basic-differential} exactly as above.

\noindent To conclude, set $Y =\log(1+\mathbf E)$.  Dividing \eqref{eq:2d-basic-differential} by $1+\mathbf E$ gives
$$
    Y'\leqslant C_s \mathcal E_0+C_s \|\na u\|_{L^2}^2 Y.
$$ 
An application of Gr\"onwall's lemma proves \eqref{eq:2d-double-exponential-bound}.
\ep

\begin{remark}{\bf (The low frequencies of the fluid velocity)}\label{rem:2d-mean-u}
The $L^2$ term in \eqref{eq:2d-BG-applied} is controlled by the zeroth-order energy and produces the harmless factor $\mathcal E_0t$ in \eqref{eq:2d-double-exponential-bound}.  It is therefore unnecessary to add an equation for the mean velocity to the high-order estimate.  This finite-time argument is independent of the macroscopic coercivity condition~\eqref{assumption MC}, which is needed only for the global-in-time perturbative estimate in arbitrary dimension.
\end{remark}

\subsection*{Propagation of higher regularity}

The estimate above is the basic step.  For $s\geqslant 2$, the product $\Lambda^{s-1}(ug)$ must not be estimated directly by $\|u\|_{H^{s+1}}\|g\|_{H^{s-1}}$, since this would put a large multiple of the highest-order dissipation on the right-hand side.  Instead, we use a tame commutator argument and proceed by induction in regularity.

\begin{lemma}[Tame propagation of regularity]\label{lem:2d-tame-propagation}
Let $s\geqslant2$ and $\theta\in(0,1)$. Assume that the solution is bounded at level $s-\theta$, namely
$$
g\in L^\infty\bigl(0,T;L^2_vH^{s-1-\theta}_x\bigr), \qquad u\in L^\infty\bigl(0,T;H^{s-\theta}_\sigma\bigr) \cap L^2\bigl(0,T;H^{s+1-\theta}_\sigma\bigr).
$$
Then there exists a nonnegative function $G_{s,\theta}\in L^1(0,T)$, depending only on these lower-order norms, such that
\begin{equation}\label{eq:2d-tame-energy}
\frac{\ud}{\ud t}\mathbf E(t)+ \frac{1}{2}\mathbf D(t) \leqslant G_{s,\theta}(t)\bigl(1+\mathbf E(t)\bigr).
\end{equation}
\end{lemma}

\noindent \bp The only term that is not already covered by the estimates of Proposition~\ref{prop:2d-basic-strong} is $\Lambda^{s-1}(ug)$. Choose $p,q\in(2,\infty)$ such that
$$
\frac1p+\frac1q=\frac12, \qquad \frac2p<s-1-\theta.
$$
The fractional Leibniz rule gives
\begin{align}
\|\Lambda^{s-1}(ug)\|_{L^2_{x,v}} \lesssim \|u\|_{L^\infty_x} \|\Lambda^{s-1}g\|_{L^2_{x,v}} +\|\Lambda^{s-1}u\|_{L^p_x} \|g\|_{L^2_vL^q_x}. \label{eq:2d-tame-product}
\end{align}
Since $s-\theta>1$, the two-dimensional Sobolev embeddings imply
$$
\|u\|_{L^\infty_x}\lesssim\|u\|_{H^{s-\theta}_x}, \qquad \|g\|_{L^2_vL^q_x} \lesssim\|g\|_{L^2_vH^{s-1-\theta}_x}.
$$
Moreover,
$$
\|\Lambda^{s-1}u\|_{L^p_x} \lesssim\|u\|_{H^{s+1-\theta}_x}.
$$
Consequently,
\begin{align}
\|\Lambda^{s-1}(ug)\|_{L^2_{x,v}} &\lesssim \|u\|_{H^{s-\theta}_x} \|\Lambda^{s-1}g\|_{L^2_{x,v}} + \|u\|_{H^{s+1-\theta}_x} \|g\|_{L^2_vH^{s-1-\theta}_x}. \label{eq:2d-tame-product-final}
\end{align}
Insert~\eqref{eq:2d-tame-product-final} into the differentiated energy identity~\eqref{eq:2d-energy-high-s-correct}. The first term on the right-hand side of~\eqref{eq:2d-tame-product-final} is bounded by
$$
\varepsilon\left( \|\Lambda^{s+1}u\|_{L^2}^2+ \|\mathbf R_{s-1}\|_{L^2}^2 \right) + C_\varepsilon \|u\|_{H^{s-\theta}}^2 \|\Lambda^{s-1}g\|_{L^2}^2.
$$
The second one is treated in the same way and contributes
$$
\varepsilon\left( \|\Lambda^{s+1}u\|_{L^2}^2+ \|\mathbf R_{s-1}\|_{L^2}^2 \right) + C_\varepsilon \|u\|_{H^{s+1-\theta}}^2 \|g\|_{L^2_vH^{s-1-\theta}_x}^2.
$$
All the remaining products are estimated as in Proposition~\ref{prop:2d-basic-strong}. In particular, because $s-\theta>1$, the factor $\|u\|_{L^\infty}$ is controlled entirely by the lower-order norm.  For the convection term, the commutator estimate gives
$$
\left| \left\langle\Lambda^s(u\cdot\na u),\Lambda^su\right\rangle \right| \lesssim \|\na u\|_{L^\infty}\|\Lambda^su\|_{L^2}^2.
$$
Since $s+1-\theta>2$, we have
$$
\|\na u\|_{L^\infty} \lesssim\|u\|_{H^{s+1-\theta}},
$$
and this coefficient belongs to $L^1(0,T)$ by the assumed lower-order bound.  The convection term at level $s-1$ is handled in the same way. Thus no logarithm involving the level-$s$ dissipation is needed. After choosing $\varepsilon$ sufficiently small, we obtain \eqref{eq:2d-tame-energy} with, for example,
$$
G_{s,\theta}(t) = C_{s,\theta} \left( 1+\|u(t)\|_{H^{s-\theta}}^2 +\|g(t)\|_{L^2_vH^{s-1-\theta}_x}^2 \right) \left( 1+\|u(t)\|_{H^{s+1-\theta}}^2 \right).
$$
The assumed lower-order bounds show that $G_{s,\theta}\in L^1(0,T)$, which completes the proof.
\ep

Starting from Proposition~\ref{prop:2d-basic-strong} and iterating Lemma~\ref{lem:2d-tame-propagation} over intervals of length smaller than one proves the persistence of every Sobolev regularity $s>0$. Gr\"onwall's lemma applied at each step shows that the corresponding strong norms cannot blow up in finite time. We now combine these bounds with the local theory.

\subsection*{Global continuation of the local strong solution}
\label{subsection:2d-weak-to-strong}

We now complete the proof of the strong part of Theorem~\ref{theorem 2d}. Let $(g,u)$ be the maximal strong solution supplied by Theorem~\ref{theorem local strong solutions}, and denote its maximal existence time by $T_{\max}$. We show that the entropy--energy control and the two-dimensional Sobolev estimates prevent the blow-up alternative \eqref{blow up alternative strong solutions}.

\noindent The strong initial datum belongs automatically to the entropy--energy class. Indeed, the elementary inequality
\begin{equation}\label{eq:quadratic-controls-relative-entropy}
(1+z)\log(1+z)-z\leqslant z^2, \qquad z\geqslant-1,
\end{equation}
applied with $z=g_0/\sqrt F$, gives
\begin{align}
\int_{\TT^2\times\RR^2} \left(f_0\log\left(\frac{f_0}{F}\right)-f_0+F\right) \ud x \ud v
&= \int_{\TT^2\times\RR^2} F\left[ \left(1+\frac{g_0}{\sqrt F}\right) \log\left(1+\frac{g_0}{\sqrt F}\right) -\frac{g_0}{\sqrt F} \right] \ud x \ud v \nonumber\\
&\leqslant\|g_0\|_{L^2_{x,v}}^2. \label{eq:strong-data-entropy-bound}
\end{align}
Consequently,
\begin{equation}\label{eq:strong-data-energy-bound}
\mathcal E(f_0,u_0) \leqslant \frac12\|u_0\|_{L^2_x}^2+\|g_0\|_{L^2_{x,v}}^2.  
\end{equation}
The entropy--energy identity is first justified for the regularized solutions used in the proof of Theorem~\ref{theorem local strong solutions}. Passing to the strong limit and using lower semicontinuity gives, for every $T<T_{\max}$,
\begin{equation}\label{eq:uniform-low-order-2d}
\sup_{t\in[0,T]}\|u(t)\|_{L^2}^2 +\int_0^T\|\na u(t)\|_{L^2}^2\,\ud t \leqslant 2\mathcal E(f_0,u_0).
\end{equation}
In the notation of Proposition~\ref{prop:2d-basic-strong}, this provides a bound for $\mathcal E_0$ and shows that $\|\na u\|_{L^2}^2\in L^1(0,T)$ uniformly as $T\to  T_{\max}$.

\noindent Assume first that $0<s<2$. Applying
\eqref{eq:2d-double-exponential-bound} on $[0,T]$ gives
\begin{equation}\label{eq:2d-global-continuation-bound}
1+\log\bigl(1+\mathbf E(t)\bigr) \leqslant \left( 1+\log\bigl(1+\mathbf E(0)\bigr)+C_s \mathcal E_0 t \right) \exp\left( C_s\int_0^t\|\na u(\tau)\|_{L^2}^2\,\ud\tau \right)
\end{equation}
for every $t<T_{\max}$. If $T_{\max}<\infty$, the right-hand side is bounded uniformly for $t<T_{\max}$. Hence
$$
\sup_{t<T_{\max}} \left( \|g(t)\|_{L^2_vH^{s'}_x} +\|u(t)\|_{H^s_x} \right)<\infty,
$$
contradicting the blow-up alternative \eqref{blow up alternative strong solutions}. Therefore $T_{\max}=\infty$.

\noindent For $s\geqslant2$, choose $\sigma\in(1,2)$ with $\sigma<s$. The preceding argument first controls the solution at level $\sigma$. Starting from this level and applying Lemma~\ref{lem:2d-tame-propagation} successively on a finite chain of indices
$$
\sigma=s_0<s_1<\cdots<s_N=s, \qquad 0<s_j-s_{j-1}<1,
$$
propagates the $H^{s_j}$ norm of $u$ and the $L^2_vH^{s_j-1}_x$ norm of $g$. At each step the coefficient $G_{s_j,s_j-s_{j-1}}$ is integrable on finite time intervals because it depends only on norms controlled at the preceding level. Thus the strong norm at level $s$ cannot blow up at a finite time, and again $T_{\max}=\infty$.

\noindent The local time-continuity furnished by Theorem~\ref{theorem local strong solutions} persists on every finite interval. Hence, for all $T>0$,
$$
g\in C\bigl([0,T];L^2_vH^{s'}_x\bigr) \cap L^2\bigl(0,T;\mathcal V^{s'}\bigr)
\qquad
\text{ and }
\qquad
u\in C\bigl([0,T];H^s_\sigma\bigr) \cap L^2\bigl(0,T;H^{s+1}_\sigma\bigr).
$$
Uniqueness and continuous dependence follow by iterating the local stability estimate. Finally, the coercivity identity \eqref{K coercivity identity} and Assumption~\ref{A2} imply
$$
\na_vg,\;(\na_v\log F)g \in L^2\bigl(0,T;L^2_vH^{s'}_x\bigr).
$$
This completes the proof of the strong part of Theorem~\ref{theorem 2d}.


\subsection{Weak uniqueness in dimension two} \label{subsection:2d-weak-uniqueness}
The aim of this subsection is to prove the following uniqueness criterion for weak solutions in dimension two, under a logarithmic integrability condition on the velocity-weighted density

\begin{equation}\label{eq:def-qf}
    q_f(t,x):=\int_{\RR^2}|\na_v\log F(v)|^2f(t,x,v)\,\ud v.
\end{equation}

\begin{theorem}[Weak uniqueness criterion]\label{thm:2d-weak-uniqueness}
Let $(f_i,u_i)$, $i=1,2$, be two weak solutions in the sense of Definition~\ref{def weak solution}, emanating from the same initial data satisfying \eqref{initial data} and \eqref{L^p and moment} for some $r\in(0,1)$ and $p\in(1,1+r/2)$.
Assume, in addition, that
\begin{equation}\label{eq:q-LlogL-assumption}
q_{f_i}\in L^\infty\bigl(0,T;L\log L(\TT^2)\bigr), \qquad i=1,2.
\end{equation}
Then $(f_1,u_1)=(f_2,u_2)$ almost everywhere on $[0,T]\times\TT^2\times\RR^2$.
\end{theorem}

\begin{remark}
The condition \eqref{eq:q-LlogL-assumption} is intrinsic: it is exactly the dual condition to the exponential integrability supplied by the Trudinger--Moser inequality \eqref{eq:2d-rho-z2-Trudinger}.	
\end{remark}
The proof of Theorem~\ref{thm:2d-weak-uniqueness} combines an entropy comparison for the kinetic equations with the $L^2$ energy estimate for the difference of the fluid velocities. For smooth solutions, the two-dimensional logarithmic estimates control the coupling terms and yield a Gr\"onwall inequality. We then justify this argument at weak regularity using the kinetic chain rule and strong initial traces. We first record the strict-convexity lemma used to recover these traces. 

\begin{lemma}[Strong convergence from relative entropy] \label{lem:strong-L1-from-relative-entropy}
Let $f_n,f\geqslant0$ and assume that
$$
 f_n\rightharpoonup f\quad \hbox{ weakly in } L^1(\TT^2\times\RR^2),
$$
and
\begin{align*}
\int_{\TT^2\times\RR^2} \left[f_n\log\left(\frac{f_n}{F}\right)-f_n+F\right] \ud x \ud v \longrightarrow \int_{\TT^2\times\RR^2} \left[f\log\left(\frac{f}{F}\right)-f+F\right] \ud x \ud v<\infty.
\end{align*}
Then $f_n\to f$ strongly in $L^1(\TT^2\times\RR^2)$.
\end{lemma}

\noindent \bp Set $\ud\mu=F(v)\,\ud x \ud v$, $z_n=f_n/F$, and $z=f/F$. Then $\mu$ is finite and $z_n\rightharpoonup z$ in $L^1(\ud\mu)$. Let $\Phi(z)=z\log z-z+1$ for $z\geqslant0$, extended by $+\infty$ for $z<0$. Its convex conjugate $\Phi^*(a)=\ue^a-1$ is differentiable on $\RR$. The assumed convergence of the $\Phi$-integrals therefore yields $z_n\to z$ in $L^1(\ud\mu)$ by \cite[Theorem~3.7]{Borwein-Lewis-1994}. Since $\|z_n-z\|_{L^1(\ud\mu)} =\|f_n-f\|_{L^1(\ud x \ud v)}$, the conclusion follows.
\ep

We next establish the chain rule used for the kinetic entropy comparison at weak regularity.

\begin{proposition}[Chain rule for the kinetic equation] \label{prop:finite-action-chain-rule}
Let $d \geqslant 2$. Let $0<t_0<t_1<T$, $z\geqslant0$, and let $G$ be a vector field such that
\begin{equation}\label{eq:finite-action-chain-rule-hypotheses}
 (\partial_t+v\cdot\na_x)z=-\na_v\cdot G \quad \hbox{ in } \ \mathcal D'\bigl((t_0,t_1)\times\TT^d\times\RR^d\bigr),
\end{equation}
and, on this cylinder,
\begin{equation}\label{eq:finite-action-chain-rule-action}
z\in L^1,\qquad \na_vz\in L^1, \qquad \frac{|G|^2}{z}+\frac{|\na_vz|^2}{z}\in L^1.
\end{equation}
Let $b\in C^2([0,\infty))$ satisfy
\begin{equation}\label{eq:admissible-renormalization}
 b(0)=0,\qquad b'\in L^\infty(0,\infty), \qquad 0\leqslant zb''(z)\leqslant C_b.
\end{equation}
Then
\begin{equation}\label{eq:finite-action-renormalized-equation}
 (\partial_t+v\cdot\na_x)b(z) +\na_v\cdot\bigl(b'(z)G\bigr)  =b''(z)\na_vz\cdot G
\end{equation}
in distributions.  Moreover, for every $\psi\in C_c^\infty([t_0,t_1]\times\TT^d\times\RR^d)$, the corresponding scalar pairing has an absolutely continuous representative and, for every $s,t\in[t_0,t_1]$, $s<t$,
\begin{align}
&\int b(z(t))\psi(t)\,\ud x \ud v -\int b(z(s))\psi(s)\,\ud x \ud v\nonumber\\
&\quad=\int_s^t\!\!\int \left[b(z)(\partial_t+v\cdot\na_x)\psi +b'(z)G\cdot\na_v\psi +b''(z)\na_vz\cdot G\,\psi\right] \ud x \ud v\ud\tau. \label{eq:finite-action-chain-rule-integrated}
\end{align}
\end{proposition}

\noindent \bp We first work on a compact cylinder strictly contained in $(t_0,t_1)\times\TT^d\times\RR^d$ and convolve there in $(t,x,v)$ with a smooth product kernel $\varrho_\eta$ having scale $\eta$ in $(t,x)$ and scale $\eta^2$ in $v$.  With $z_\eta=\varrho_\eta*z$ and $G_\eta=\varrho_\eta*G$, one has
\begin{equation}\label{eq:mollified-equation-chain-rule-proposition}
 (\partial_t+v\cdot\na_x)z_\eta+\na_v\cdot G_\eta=r_\eta, \qquad  r_\eta=[v\cdot\na_x,\varrho_\eta*]z,
\end{equation}
where $r_\eta\to0$ in $L^1$ on every smaller compact cylinder. Indeed, the commutator contains one velocity increment of size $\eta^2$ and one spatial derivative of the mollifier of size $\eta^{-1}$. The classical chain rule gives
\begin{align}
(\partial_t+v\cdot\na_x)b(z_\eta) +\na_v\cdot\bigl(b'(z_\eta)G_\eta\bigr) =b''(z_\eta)\na_vz_\eta\cdot G_\eta+b'(z_\eta)r_\eta. \label{eq:smooth-chain-rule-proposition}
\end{align}
We justify explicitly the nonlinear limit.  The convexity of $(z,\xi)\mapsto |\xi|^2/z$ gives
\begin{equation}\label{eq:Jensen-finite-action-chain-rule}
\frac{|G_\eta|^2}{z_\eta} \leqslant\varrho_\eta*\left(\frac{|G|^2}{z}\right), \qquad  \frac{|\na_vz_\eta|^2}{z_\eta}  \leqslant\varrho_\eta*\left(\frac{|\na_vz|^2}{z}\right).
\end{equation}
By~\eqref{eq:admissible-renormalization},
\begin{align}
\left|b''(z_\eta)\na_vz_\eta\cdot G_\eta\right| &\leqslant \frac{C_b}{2}\left( \frac{|\na_vz_\eta|^2}{z_\eta} +\frac{|G_\eta|^2}{z_\eta}\right). \label{eq:uniform-integrability-chain-rule}
\end{align}
The right-hand side is uniformly integrable on compact subsets by \eqref{eq:Jensen-finite-action-chain-rule}.  Moreover, at almost every Lebesgue point where $z>0$, the integrand on the left converges to $b''(z)\na_vz\cdot G$. At almost every Lebesgue point where $z=0$, the integrability assumption \eqref{eq:finite-action-chain-rule-action} implies $G=\na_v z=0$, and the same conclusion follows from \eqref{eq:uniform-integrability-chain-rule}. Vitali's theorem therefore gives
$$
 b''(z_\eta)\na_vz_\eta\cdot G_\eta  \longrightarrow b''(z)\na_vz\cdot G  \quad\hbox{in } L^1_{\rm loc}.
$$
All the other terms in~\eqref{eq:smooth-chain-rule-proposition} pass to the limit directly; in particular,
$$ \|b'(z_\eta)r_\eta\|_{L^1}\leqslant \|b'\|_{L^\infty}\|r_\eta\|_{L^1}\to 0 .$$
This proves~\eqref{eq:finite-action-renormalized-equation} in the open cylinder. For every fixed $\psi\in C_c^\infty([t_0,t_1]\times\TT^d\times\RR^d)$, all the terms in the resulting scalar identity belong to $L^1(t_0,t_1)$. Hence the scalar pairing belongs to $W^{1,1}(t_0,t_1)$ and admits an absolutely continuous representative on $[t_0,t_1]$. Integrating this identity between $s$ and $t$ yields \eqref{eq:finite-action-chain-rule-integrated}.

\ep

\noindent Before turning to the proof of Theorem~\ref{thm:2d-weak-uniqueness}, we establish the following consequence of the Trudinger--Moser inequality, which will be used to estimate the remaining coupling terms.

\begin{lemma}\label{lem:rho-u4-2d}
Let $\rho\geqslant0$ satisfy
$$
  \rho\in L^1(\TT^2),  \qquad   \int_{\{\rho\geqslant1\}}\rho\log^2\rho\,\ud x<\infty.
$$
Then, for every $z\in H^1(\TT^2)$,
\begin{equation}\label{eq:rho-u4-2d}
\int_{\TT^2}\rho|z|^4\,\ud x  \leqslant  C\left(1+\|\rho\|_{L^1}+  \int_{\{\rho\geqslant1\}}\rho\log^2\rho\,\ud x\right) \left(\|z\|_{L^2}^4+\|\na z\|_{L^2}^4\right).
\end{equation}
In particular, \eqref{eq:rho-u4-2d} holds uniformly in time whenever $\rho\in L^\infty(0,T;L^p(\TT^2))$ for some $p>1$.
\end{lemma}
\noindent \bp
Write $z=\bar z+z_0$, where $\int_{\TT^2}z_0\,\ud x=0$.  The part containing $\bar z$ is bounded by
$$
C|\bar z|^4\|\rho\|_{L^1} \leqslant C\|z\|_{L^2}^4\|\rho\|_{L^1}.
$$
It therefore suffices to estimate $\int\rho|z_0|^4$.  If $\|\na z\|_{L^2}=0$, there is nothing to prove.  Otherwise, set
$$
    \Psi_z:=\frac{|z_0|}{\|\na z\|_{L^2}}.
$$
There exist universal constants $\kappa,C_\star>0$ such that
\begin{equation}\label{eq:Trudinger-used-uniqueness}
    \int_{\TT^2}\exp(\kappa|\Psi_z|^2)\,\ud x\leqslant C_\star.
\end{equation}
We decompose
\begin{align*}
\int_{\TT^2}\rho|z_0|^4\,\ud x &=\int_{\{\rho\leqslant1\}}\rho|z_0|^4\,\ud x + \int_{\{1<\rho\leqslant \exp(\kappa|\Psi_z|^2/2)\}} \rho|z_0|^4\,\ud x + \int_{\{\rho>\exp(\kappa|\Psi_z|^2/2)\}}  \rho|z_0|^4\,\ud x \\
      &=:J_1+J_2+J_3.
\end{align*}
The Gagliardo--Nirenberg inequality gives
$$
    J_1\leqslant\|z_0\|_{L^4}^4  \leqslant C\|z\|_{L^2}^2\|\na z\|_{L^2}^2.
$$
On the domain defining $J_2$, using $y^2\leqslant C\exp(y)$ for $y\geqslant0$, we obtain
$$
J_2 \leqslant C\|\na z\|_{L^2}^4 \int_{\TT^2}\exp(\kappa|\Psi_z|^2)\,\ud x \leqslant CC_\star\|\na z\|_{L^2}^4.
$$
Finally, on the domain defining $J_3$, $\kappa|\Psi_z|^2/2\leqslant\log\rho$, and hence
$$
|z_0|^4 \leqslant\frac{4}{\kappa^2}\|\na z\|_{L^2}^4\log^2\rho.
$$
Therefore,
$$
J_3\leqslant \frac{4}{\kappa^2}\|\na z\|_{L^2}^4 \int_{\{\rho\geqslant1\}}\rho\log^2\rho\,\ud x.
$$
This proves \eqref{eq:rho-u4-2d}.  If $\rho\in L^p$, $p>1$, the conclusion follows from
\begin{equation}\label{eq:Lp-implies-Llog2L}
 z\log^2z\,\mathbf 1_{\{z\geqslant1\}} \leqslant C_pz^p, \qquad z\geqslant0.
\end{equation}
\ep

\noindent\bpt {\emph{\ref{thm:2d-weak-uniqueness}.}} 
The proof has three steps. We first derive the entropy comparison for smooth solutions. We then estimate the coupling terms and apply Gr\"onwall's lemma. Finally, we justify the argument for weak solutions and recover the initial traces.

\paragraph{Step 1: entropy comparison for smooth solutions.}
Let
$$
h(z):=z\log z-z, \qquad h(0):=0,
$$
and define the nonnegative entropy functional
\begin{equation}\label{eq:def-entropy-semimetric}
\mathcal G(f_1,f_2) :=\int_{\TT^2\times\RR^2} \left[ h(f_1)+h(f_2)-2h\!\left(\frac{f_1+f_2}{2}\right) \right] \ud x \ud v.
\end{equation}
Set $ \ \ds w:=u_2-u_1$, $ \ds \widetilde u:= (u_1+u_2)/2$, and
\begin{equation}\label{eq:def-Y-relative-entropy-lemma}
\mathbf Y(t):= \mathcal G(f_1(t),f_2(t))+ \|w(t)\|_{L^2}^2.
\end{equation}

We summarize this step in the following lemma.

\begin{lemma}[Entropy comparison inequality] \label{lem:relative-entropy-two-solutions}
Let $(f_i,u_i)$, $i=1,2$, be two weak solutions of \eqref{VFPNS} in the sense of Definition~\ref{def weak solution}.  Assume that the two solutions emanate from the same initial data.  Then, for almost every $t\in[0,T]$,
\begin{align}
\mathbf Y(t)
+\int_0^t\|\na w\|_{L^2}^2\,\ud s +\frac78\int_0^t\!\!\int_{\TT^2\times\RR^2} |w|^2(f_1+f_2)\,\ud x \ud v\ud s \leqslant 2\int_0^t\bigl(|S_1|+|S_2|+|S_3|\bigr)\,\ud s, \label{eq:relative-entropy-two-solutions-inequality}
\end{align}
where
\begin{align}
S_1&:=\int_{\TT^2}w\cdot\na\widetilde u\cdot w\,\ud x, \label{eq:def-S1-relative-entropy}\\
S_2&:=\int_{\TT^2\times\RR^2} \na_v\log F\cdot w(f_1-f_2)\,\ud x \ud v, \label{eq:def-S2-relative-entropy}\\
S_3&:=\int_{\TT^2\times\RR^2} \widetilde u\cdot w(f_1-f_2)\,\ud x \ud v. \label{eq:def-S3-relative-entropy}
\end{align}
\end{lemma}

\begin{remark}
The left-hand side of \eqref{eq:relative-entropy-two-solutions-inequality} is finite under the hypotheses of Definition~\ref{def weak solution}. If the initial data are different, the same inequality holds after adding $\mathbf Y(0)$ to its right-hand side.
\end{remark}

\noindent \bpl \emph{\ref{lem:relative-entropy-two-solutions}.}
The functional in \eqref{eq:def-entropy-semimetric} is finite for nonnegative $L^1$ functions. It is the Gajewski entropy semimetric; see, for example, \cite{Chen-Jungel-Gajewski}. It satisfies the pointwise bounds
\begin{equation}\label{eq:Gajewski-controls-Hellinger-pointwise}
(\log 2)(\sqrt a-\sqrt b)^2 \leqslant h(a)+h(b)-2h\!\left(\frac{a+b}{2}\right) \leqslant (a+b)\log 2, \qquad a,b\geqslant0.
\end{equation}
Indeed, the case $a+b=0$ is immediate. Otherwise, dividing by $a+b$ and setting $\theta=a/(a+b)\in[0,1]$, the lower bound reduces to
$$
\theta\log(2\theta)+(1-\theta)\log(2(1-\theta)) \geqslant (\log 2)\bigl(1-2\sqrt{\theta(1-\theta)}\bigr).
$$
This follows by differentiation on $(0,1/2)$, symmetry about $\theta=1/2$, and continuity at the endpoints. The upper bound follows from $\theta\log\theta+(1-\theta)\log(1-\theta)\leqslant0$.   Integrating \eqref{eq:Gajewski-controls-Hellinger-pointwise} yields
\begin{equation}\label{eq:Gajewski-controls-Hellinger}
	\int_{\TT^2\times\RR^2} \bigl|\sqrt{f_1} - \sqrt{f_2}\bigr|^2 \, \ud x \ud v \lesssim \mathcal G(f_1,f_2) \lesssim \int_{\TT^2\times\RR^2} (f_1+f_2) \, \ud x \ud v, 
\end{equation}
for all nonnegative $f_1,f_2\in L^1(\TT^2\times\RR^2)$. \medskip

We now carry out the calculation for positive smooth solutions. Set
$$
\widetilde f :=\frac{f_1+f_2}{2} .
$$
Adding the two kinetic equations and dividing by two gives
\begin{align}
\partial_t \widetilde f+v\cdot\na_x \widetilde f +\na_v\cdot\left[(\widetilde u+\na_v\log F)\widetilde f-\na_v\widetilde f +\frac14w(f_2-f_1)\right]=0. \label{eq:equation-mean-density}
\end{align}
Indeed,
$$
\frac12(u_1f_1+u_2f_2) =\widetilde u\,\widetilde f+\frac14w(f_2-f_1).
$$
Multiplying the equations for $f_1$, $f_2$, and $\widetilde f$ by $h'(f_1)$, $h'(f_2)$, and $-2h'(\widetilde f)$, respectively, and adding, we obtain
\begin{align}
\frac{\ud}{\ud t}\mathcal G(f_1,f_2)+\mathcal I_G(f_1,f_2)
&=-\frac12\int w\cdot(f_2-f_1)\na_v\log \widetilde f \, \ud x \ud v, \label{eq:Gajewski-smooth-identity}
\end{align}
where all unlabelled integrals in this proof are over $\TT^2\times\RR^2$ and
\begin{align}
\mathcal I_G(f_1,f_2) &:=\int\left( \frac{|\na_vf_1|^2}{f_1}  +\frac{|\na_vf_2|^2}{f_2} -2\frac{|\na_v \widetilde f|^2}{\widetilde f} \right)  \ud x \ud v \nonumber\\
&=\int\frac{f_1f_2}{f_1+f_2} \left|\na_v\log f_1-\na_v\log f_2\right|^2  \ud x \ud v \geqslant0. \label{eq:Gajewski-dissipation}
\end{align}
The contributions of $\na_v\log F$ cancel because $f_1+f_2-2\widetilde f=0$; the same is true of the velocity-independent parts $u_i$ after \eqref{eq:equation-mean-density} is used. The term on the right-hand side of \eqref{eq:Gajewski-smooth-identity} contains no singular logarithmic ratio. Using the pointwise identity
$$
(f_2-f_1)\na_v\log\widetilde f = 2\frac{f_1f_2}{f_1+f_2} \left(\na_v\log f_1-\na_v\log f_2\right) +\na_v(f_2-f_1),
$$
and integrating in $v$, with $\int_{\RR^2}\na_v(f_2-f_1)\,\ud v=0$, we obtain
\begin{align*}
\int_{\RR^2}(f_2-f_1)\na_v\log \widetilde f \, \ud v =2\int_{\RR^2}\frac{f_1f_2}{f_1+f_2} \left(\na_v\log f_1-\na_v\log f_2\right) \ud v.
\end{align*}
Therefore, Young's inequality and $f_1f_2/(f_1+f_2)\leqslant(f_1+f_2)/4$ yield
\begin{equation}\label{eq:Gajewski-kinetic-inequality-smooth}
\frac{\ud}{\ud t}\mathcal G(f_1,f_2) +\frac12\mathcal I_G(f_1,f_2) \leqslant \frac18\int|w|^2(f_1+f_2) \, \ud x \ud v.
\end{equation}
The difference of the two Navier--Stokes equations, tested against $w$, gives
\begin{equation}\label{eq:exact-fluid-difference-smooth}
\frac12\frac{\ud}{\ud t}\|w\|_{L^2}^2 +\|\na w\|_{L^2}^2 +\frac12\int|w|^2(f_1+f_2) \, \ud x \ud v =- S_1+S_2+ S_3. 
\end{equation}
Indeed,
$$
(u_2\cdot\na)u_2-(u_1\cdot\na)u_1 = (\widetilde u\cdot\na)w + (w\cdot\na)\widetilde u, 
$$
and the first term is orthogonal to $w$ since $\na \cdot \widetilde u = 0$.  Moreover,
$$
u_2\rho_2-u_1\rho_1 =\frac12w(\rho_1+\rho_2) + \widetilde u(\rho_2-\rho_1).
$$
Adding \eqref{eq:Gajewski-kinetic-inequality-smooth} to twice \eqref{eq:exact-fluid-difference-smooth} yields
\begin{align}
\frac{\ud}{\ud t}\mathbf Y +2\|\na w\|_{L^2}^2 +\frac12\mathcal I_G(f_1,f_2) +\frac78\int_{\TT^2\times\RR^2}|w|^2(f_1+f_2)\, \ud x \ud v \leqslant 2 \bigl( |S_1|+|S_2|+|S_3| \bigr). \label{eq:smooth-entropy-semimetric-absorbed}
\end{align}
Dropping the nonnegative term $\mathcal I_G$ gives \eqref{eq:relative-entropy-two-solutions-inequality} at the smooth level.
\ep 

\paragraph{Step 2: estimates of the coupling terms and Gr\"onwall's lemma.}
We continue with the smooth solutions considered in Step 1 and estimate the terms $S_1$, $S_2$, and $S_3$ in \eqref{eq:relative-entropy-two-solutions-inequality}, defined by~\eqref{eq:def-S1-relative-entropy}--\eqref{eq:def-S3-relative-entropy}. For this purpose, we use the density estimate of Lemma~\ref{propagation moments} and the additional assumption~\eqref{eq:q-LlogL-assumption}:
\begin{equation}\label{eq:hypotheses-relative-entropy-lemma}
\rho_i\in L^\infty\bigl(0,T;L^p(\TT^2)\bigr), \qquad q_{f_i}\in L^\infty\bigl(0,T;L\log L(\TT^2)\bigr), \qquad i=1,2,
\end{equation}
where $p>1$ is the exponent fixed above. The validity of the density bound for arbitrary weak solutions will be justified in Step 3.

\paragraph{Estimate of $S_1$.} The standard two-dimensional estimates give
\begin{equation}\label{eq:2d-S1}
|S_1| \leqslant \|\na\widetilde u\|_{L^2}\|w\|_{L^4}^2\leqslant C\|\na\widetilde u\|_{L^2}\|w\|_{L^2}\|\na w\|_{L^2} \leqslant \delta\|\na w\|_{L^2}^2 +C_\delta\bigl(1+\|\na\widetilde u\|_{L^2}^2\bigr) \|w\|_{L^2}^2.
\end{equation}
\paragraph{Estimate of $S_2$.} Using the factorization $f_1-f_2=(\sqrt{f_1}-\sqrt{f_2})(\sqrt{f_1}+\sqrt{f_2})$ together with~\eqref{eq:Gajewski-controls-Hellinger-pointwise}, we obtain
\begin{equation}\label{eq:2d-S2-first}
|S_2|  \leqslant  C\mathcal G(f_1,f_2)^{1/2} \left(\int_{\TT^2}|w|^2(q_{f_1}+q_{f_2})\,\ud x\right)^{1/2}.
\end{equation}
Set 
$$
C_{q_f} := \operatorname*{sup}_{t \in [0,T]} \sum_{i=1}^2 \int_{\TT^2}q_{f_i}(t,x) \bigl(1+|\log q_{f_i}(t,x)|\bigr)\,\ud x .
$$
This quantity is finite by \eqref{int |na_v log F|^2 f lesssim int (1+|log F|) f} and the assumption $q_{f_i}\in L^\infty(0,T;L\log L(\TT^2))$. Then, applying \eqref{eq:2d-rho-z2-Trudinger} with $q_{f_i}$ in place of $\rho$ and $z=w$, and summing over $i=1,2$, gives, for almost every time,
$$
\int_{\TT^2}|w|^2(q_{f_1}+q_{f_2})\,\ud x  \leqslant C(1+C_{q_f}) \left(\|w\|_{L^2}^2+\|\na w\|_{L^2}^2\right).
$$
Consequently, Young's inequality yields, for every $\delta>0$,
\begin{equation}\label{eq:2d-S2-final}
|S_2| \leqslant \delta\|\na w\|_{L^2}^2+C(1+C_{q_f}) \mathbf Y,
\end{equation}

\paragraph{Estimate of $S_3$.} By the same factorization and H\"older's inequality,
\begin{align}
|S_3|  &\leqslant C \left(\int_{\TT^2}|\widetilde u|^4(\rho_1+\rho_2)\,\ud x\right)^{1/4}
    \left(\int_{\TT^2}|w|^4(\rho_1+\rho_2)\,\ud x\right)^{1/4}
    \mathcal G(f_1,f_2)^{1/2}. \label{eq:2d-S3-detailed}
\end{align}
Since $p>1$, \eqref{eq:Lp-implies-Llog2L} gives
\begin{equation}\label{eq:rho-log2-from-Lp}
\sup_{t\in[0,T]} \int_{\{\rho_i(t)\geqslant1\}}  \rho_i(t,x)\log^2\rho_i(t,x)\,\ud x<\infty.
\end{equation}
Thus the $L\log^2L$ bound used to estimate $S_3$ follows from the propagated $L^p$ bound and requires no additional assumption. Applying Lemma~\ref{lem:rho-u4-2d} first with $z=\widetilde u$ and then with $z=w$, we infer from \eqref{eq:2d-S3-detailed} that
$$
|S_3|  \leqslant C_{C_\rho}\|\widetilde u\|_{H^1}\|w\|_{H^1}  \mathcal G(f_1,f_2)^{1/2} \leqslant \delta\|\na w\|_{L^2}^2 +C_{\delta,C_\rho}\bigl(1+\|\widetilde u\|_{H^1}^2\bigr)
       \bigl(\|w\|_{L^2}^2+\mathcal G(f_1,f_2)\bigr).
$$
Hence
\begin{equation}\label{eq:2d-S3-final}
|S_3| \leqslant \delta\|\na w\|_{L^2}^2 +C_{\delta,C_\rho}\bigl(1+\|\widetilde u\|_{H^1}^2\bigr)\mathbf Y.
\end{equation}
Choosing $\delta$ sufficiently small in \eqref{eq:2d-S1}, \eqref{eq:2d-S2-final}, and \eqref{eq:2d-S3-final}, and inserting the resulting estimates into \eqref{eq:relative-entropy-two-solutions-inequality}, we obtain in the
integrated sense
$$
\mathbf Y(t) \leqslant C\int_0^t\bigl(1+\|u_1(s)\|_{H^1}^2+ \|u_2(s)\|_{H^1}^2\bigr)\mathbf Y(s)\,\ud s,
$$
where $C$ depends only on $F$, $C_\rho$ and $C_{q_f}$. The coefficient is integrable on every finite time interval.  Gr\"onwall's lemma yields $\mathbf Y(t)=0$ for every $t \in [0,T]$.  Hence $\|w\|_{L^2}=\mathcal G(f_1,f_2)=0$. Consequently, $u_1=u_2$ and \eqref{eq:Gajewski-controls-Hellinger} implies $f_1=f_2$ almost everywhere.

\paragraph{Step 3: passage to weak solutions.}
We now justify the comparison argument of Steps 1 and 2 for weak solutions in the sense of Definition~\ref{def weak solution}. Put
$$
G_i:=(u_i+\na_v\log F)f_i-\na_vf_i, \qquad J:=\frac14w(f_2-f_1), \qquad \widetilde G:=\frac{G_1+G_2}{2}.
$$
Thus
$$
(\partial_t+v\cdot\na_x)f_i=-\na_v\cdot G_i, \qquad (\partial_t+v\cdot\na_x)\widetilde f=-\na_v\cdot\widetilde G,
$$
and
$$
\widetilde G=(\widetilde u+\na_v\log F)\widetilde f-\na_v \widetilde f+J.
$$
By Remark~\ref{rem:2d-independent-coupling-estimates} and the entropy--energy inequality, we have, for $i=1,2$,
$$
|G_i|^2/f_i, \qquad |u_i|^2f_i,\qquad |\na_v\log F|^2f_i \in L^1\bigl((0,T)\times\TT^2\times\RR^2\bigr).
$$
In addition,
$$
\int_0^T\!\!\int_{\TT^2}q_{f_i}\,\ud x\ud t = \int_0^T\!\!\int_{\TT^2\times\RR^2} |\na_v\log F|^2f_i\,\ud x\ud v\ud t<\infty , 
$$
and  
\begin{equation}\label{eq:absolute-Fisher-uniqueness}
\int_0^T\!\!\int\frac{|\na_vf_i|^2}{f_i} \, \ud x \ud v \ud t \leqslant 2\int_0^T\!\!\int\frac{|G_i|^2}{f_i}\, \ud x \ud v \ud t +2\int_0^T\!\!\int|u_i+\na_v\log F|^2f_i\, \ud x \ud v \ud t<\infty. 
\end{equation}
The mean flux and the extra flux satisfy the estimates
\begin{align}
\frac{|\widetilde G|^2}{\widetilde f} &\leqslant\frac12\left(\frac{|G_1|^2}{f_1} +\frac{|G_2|^2}{f_2}\right), \label{eq:mean-flux-action}\\
\frac{|J|^2}{\widetilde f} &\leqslant\frac18|w|^2(f_1+f_2), \label{eq:extra-flux-action}
\end{align}
The right-hand side of~\eqref{eq:mean-flux-action} is integrable by the entropy dissipation bound. To control the extra flux, we use~\eqref{eq:2d-rho-LlogL-energy} and the Trudinger--Moser inequality \eqref{eq:2d-rho-z2-Trudinger}, applied with $\rho=\rho_i$ and $z=w$. They give
$$
\int_0^T\!\!\int_{\TT^2\times\RR^2}
\frac{|J|^2}{\widetilde f}\,\ud x\ud v\ud t \leqslant\frac18\int_0^T\!\!\int_{\TT^2} (\rho_1+\rho_2)|w|^2\,\ud x\ud t \leqslant C_T\int_0^T\|w\|_{H^1}^2\,\ud t<\infty.
$$
We specify the truncation used in the chain rule.  Choose a nonincreasing $\eta\in C^\infty([0,\infty);[0,1])$ such that $\eta \equiv 1$ on $[0,1]$ and $\eta\equiv 0$ on $[2,\infty)$.  For $\delta>0$ and $M>1$, define
\begin{equation}\label{eq:definition-truncated-entropy}
h_{\delta,M}''(z):=\frac{\eta(z/M)}{z+\delta}, \qquad h_{\delta,M}'(z):=-\int_z^\infty h_{\delta,M}''(s)\,\ud s, \qquad h_{\delta,M}(z):=\int_0^z h_{\delta,M}'(s)\,\ud s.
\end{equation}
Then $h_{\delta,M}$ is smooth and convex, $h_{\delta,M}(0)=0$, and $h_{\delta,M}'=0$ on $[2M,\infty)$.  Moreover, $h_{\delta,M}''(z)=(z+\delta)^{-1}$ on $[0,M]$; hence, on that interval, $h_{\delta,M}$ differs by an affine function from $(z+\delta)\log(z+\delta)-(z+\delta)$.  Affine functions disappear from the combination defining the entropy functional.
Let $\chi_R\in C_c^\infty(\RR^2)$ satisfy
$$
0\leqslant\chi_R\leqslant1, \quad \chi_R \equiv 1\ \hbox{on }B_R, \quad \chi_R \equiv 0\ \hbox{outside }B_{2R}, \quad |\na_v\chi_R|\leqslant C/R.
$$
Fix $0<\tau<t<T$.  We apply Proposition~\ref{prop:finite-action-chain-rule} to the three distributional kinetic equations. Indeed, $h_{\delta,M}'$ is bounded and
\begin{equation}\label{eq: z h'' <1}
	0\leqslant z h_{\delta,M}''(z) =\frac{z}{z+\delta}\eta(z/M)\leqslant1.
\end{equation}
The proposition is therefore applicable to $(f_i,G_i)$ and to $(\widetilde f,\widetilde G)$ by \eqref{eq:absolute-Fisher-uniqueness}--\eqref{eq:mean-flux-action}. We use~\eqref{eq:finite-action-chain-rule-integrated} for the three renormalizations $h_{\delta,M}(f_1)$, $h_{\delta,M}(f_2)$, and $-2h_{\delta,M}(\widetilde f)$, multiply their sum by $\chi_R$, and add the three identities.  This gives the truncated counterpart of \eqref{eq:Gajewski-smooth-identity}, integrated on $[\tau,t]$. More precisely,
\begin{align*}
&\left[ \int\bigl(h_{\delta,M}(f_1)+h_{\delta,M}(f_2) -2h_{\delta,M}(\widetilde f)\bigr)\chi_R\,\ud x\ud v \right]_\tau^t\\
&\quad= \int_\tau^t\!\!\int\chi_R \left[ h_{\delta,M}''(f_1)\na_vf_1\cdot G_1 +h_{\delta,M}''(f_2)\na_vf_2\cdot G_2 -2h_{\delta,M}''(\widetilde f) \na_v\widetilde f\cdot\widetilde G \right]\,\ud x\ud v\ud s\\
&\qquad+ \int_\tau^t\!\!\int \left[ h_{\delta,M}'(f_1)G_1+h_{\delta,M}'(f_2)G_2 -2h_{\delta,M}'(\widetilde f)\widetilde G \right]\cdot\na_v\chi_R\,\ud x\ud v\ud s.
\end{align*}
The quadratic terms are integrable. Indeed, the Cauchy--Schwarz inequality with \eqref{eq: z h'' <1} give the pointwise bounds
\begin{align*}
\left|h_{\delta,M}''(f_i)\na_vf_i\cdot G_i\right| &\leqslant\frac12\left( \frac{|\na_vf_i|^2}{f_i}+\frac{|G_i|^2}{f_i} \right),\\
\left|h_{\delta,M}''(\widetilde f) \na_v\widetilde f\cdot\widetilde G\right| &\leqslant\frac12\left( \frac{|\na_v\widetilde f|^2}{\widetilde f} +\frac{|\widetilde G|^2}{\widetilde f} \right) .
\end{align*}
Thus, the $L^1$ bounds follow from \eqref{eq:mean-flux-action} and the inequality 
$$
\frac{|\na_v\widetilde f|^2}{\widetilde f} \leqslant\frac12\left( \frac{|\na_vf_1|^2}{f_1} +\frac{|\na_vf_2|^2}{f_2} \right).
$$
For fixed $\delta$ and $M$, we first let $R\to\infty$. Since
$$
\|h_{\delta,M}'\|_{L^\infty} \leqslant\int_0^{2M}\frac{\ud z}{z+\delta} =\log\left(1+\frac{2M}{\delta}\right),
$$
the cutoff term satisfies
\begin{align*}
&\left| \int_\tau^t\!\!\int \left[ h_{\delta,M}'(f_1)G_1+h_{\delta,M}'(f_2)G_2 -2h_{\delta,M}'(\widetilde f)\widetilde G \right]\cdot\na_v\chi_R\,\ud x\ud v\ud s \right|\\
&\quad\leqslant \frac CR\log\left(1+\frac{2M}{\delta}\right) \int_\tau^t\!\!\int_{\TT^2\times\{R\leqslant|v|\leqslant2R\}} \bigl(|G_1|+|G_2|+2|\widetilde G|\bigr)\,\ud x\ud v\ud s \longrightarrow0.
\end{align*}
Here the fluxes belong to $L^1$ since
$$
\int_\tau^t\!\!\int|G_i|\,\ud x\ud v\ud s \leqslant \left(\int_\tau^t\!\!\int f_i\,\ud x\ud v\ud s\right)^{1/2} \left(\int_\tau^t\!\!\int\frac{|G_i|^2}{f_i}\,\ud x\ud v\ud s\right)^{1/2} <\infty.
$$
The same inequality holds with $(\widetilde f, \widetilde G)$. Moreover, $|h_{\delta,M}(z)|\leqslant \log(1+2M/\delta)z$. The endpoint terms and the quadratic terms therefore converge by dominated convergence. Hence,
\begin{align*}
&\left[ \int\bigl[h_{\delta,M}(f_1)+h_{\delta,M}(f_2) -2h_{\delta,M}(\widetilde f)\bigr] \,\ud x\ud v \right]_\tau^t\\
&\quad= \int_\tau^t\!\!\int \left[ h_{\delta,M}''(f_1)\na_vf_1\cdot G_1 +h_{\delta,M}''(f_2)\na_vf_2\cdot G_2 -2h_{\delta,M}''(\widetilde f) \na_v\widetilde f\cdot\widetilde G \right] \ud x\ud v\ud s .
\end{align*}
We next let $M\to\infty$, keeping $\delta>0$ fixed.
From the definition of $h_{\delta,M}''$,
$$
\left| \left(h_{\delta,M}''(f_i)-\frac1{f_i+\delta}\right) \na_vf_i\cdot G_i \right| \leqslant \frac12\mathbf1_{\{f_i>M\}} \left(\frac{|\na_vf_i|^2}{f_i}+\frac{|G_i|^2}{f_i}\right).
$$
The same estimate holds with $(f_i,G_i)$ replaced by $(\widetilde f,\widetilde G)$. The right-hand sides are integrable and converge almost everywhere to zero, which justifies the limit in every quadratic flux term. For the entropy terms, set
$$
h_\delta(z):=(z+\delta)\log(z+\delta)-z-\delta\log\delta.
$$
On $[0,M]$, the functions $h_{\delta,M}$ and $h_\delta$ differ
by an affine function. Hence, for fixed $a,b\geqslant0$,
$$
h_{\delta,M}(a)+h_{\delta,M}(b) -2h_{\delta,M}\left(\frac{a+b}{2}\right) \longrightarrow h_\delta(a)+h_\delta(b) -2h_\delta\left(\frac{a+b}{2}\right).
$$
The convexity of $h_{\delta,M}$ and of $h-h_{\delta,M}$ gives
$$
0\leqslant h_{\delta,M}(a)+h_{\delta,M}(b) -2h_{\delta,M}\left(\frac{a+b}{2}\right) \leqslant(a+b)\log2.
$$
The same upper bound holds for the entropy combination with $h_\delta$. Thus the entropy terms converge by dominated convergence at the two endpoints.
To expand the limiting flux terms, we use
$$
D_{\delta,M}(z):=zh_{\delta,M}'(z)-h_{\delta,M}(z) =\int_0^z\frac{y}{y+\delta}\eta(y/M)\,\ud y.
$$
In particular,
\begin{equation}\label{eq:entropy-defect-bound}
0\leqslant D_{\delta,M}(z)\leqslant z.
\end{equation}
For fixed $z$, letting $M\to\infty$ gives
$$
D_\delta(z):=\int_0^z\frac{y}{y+\delta}\,\ud y =z-\delta\log\left(1+\frac z\delta\right).
$$
Since $D_\delta'(z)=z/(z+\delta)$, integration by parts yields
$$
\int (u_i+\na_v\log F)\cdot \frac{f_i\na_vf_i}{f_i+\delta}\,\ud x\ud v =\int(u_i+\na_v\log F)\cdot \na_vD_\delta(f_i)\,\ud x\ud v =-\int(\Delta_v\log F)D_\delta(f_i)\,\ud x\ud v.
$$
The same identity holds with $(f_i,u_i)$ replaced by $(\widetilde f,\widetilde u)$. These integrations by parts are justified by $0\leqslant D_\delta(z)\leqslant z$, the Fisher-information bounds, and the weighted drift bounds established above. For the mean velocity, the relation $\widetilde u\,\widetilde f=(u_1f_1+u_2f_2)/2-J$ gives
$$
|\widetilde u|^2\widetilde f \leqslant |u_1|^2f_1+|u_2|^2f_2 +2\frac{|J|^2}{\widetilde f},
$$
so the same weighted integrability is available.
Substituting the expressions for $G_i$ and $\widetilde G$, we obtain
\begin{align*}
&\left[ \int\bigl(h_\delta(f_1)+h_\delta(f_2) -2h_\delta(\widetilde f)\bigr)\,\ud x\ud v \right]_\tau^t + \int_\tau^t\!\!\int \left[ \frac{|\na_vf_1|^2}{f_1+\delta} +\frac{|\na_vf_2|^2}{f_2+\delta} -2\frac{|\na_v\widetilde f|^2}{\widetilde f+\delta} \right]\,\ud x\ud v\ud s\\
&=-\int_\tau^t\!\!\int(\Delta_v\log F) \bigl[D_\delta(f_1)+D_\delta(f_2) -2D_\delta(\widetilde f)\bigr]\,\ud x\ud v\ud s -2\int_\tau^t\!\!\int \frac{\na_v\widetilde f}{\widetilde f+\delta} \cdot J\,\ud x\ud v\ud s.
\end{align*}
At this stage the diffusion integrand is nonnegative, since
$$
\frac{|\na_vf_1|^2}{f_1+\delta} +\frac{|\na_vf_2|^2}{f_2+\delta} -2\frac{|\na_v\widetilde f|^2}{\widetilde f+\delta} = \frac{(f_1+\delta)(f_2+\delta)}{f_1+f_2+2\delta} \left| \frac{\na_vf_1}{f_1+\delta} -\frac{\na_vf_2}{f_2+\delta} \right|^2 \geqslant0.
$$
We finally let $\delta\to0$. Since $f_1+f_2=2\widetilde f$,
$$
\left|D_\delta(f_1)+D_\delta(f_2) -2D_\delta(\widetilde f)\right| \leqslant \delta\log\left(1+\frac{f_1}{\delta}\right) +\delta\log\left(1+\frac{f_2}{\delta}\right) +2\delta\log\left(1+\frac{\widetilde f}{\delta}\right) \leqslant2(f_1+f_2).
$$
The expression on the left-hand side converges almost everywhere to zero as $\delta \to 0$. Consequently,
$$
\int_\tau^t\!\!\int(\Delta_v\log F) \bigl[D_\delta(f_1)+D_\delta(f_2) -2D_\delta(\widetilde f)\bigr]\,\ud x\ud v\ud s \longrightarrow0
$$
as $\delta \to 0$, by dominated convergence, mass conservation, and $\Delta_v\log F\in L^\infty$. For the remaining flux term, Cauchy--Schwarz and Young's inequality give
$$
\left| \frac{\na_v\widetilde f}{\widetilde f+\delta}\cdot J \right| \leqslant \frac{|\na_v\widetilde f|}{\sqrt{\widetilde f}} \frac{|J|}{\sqrt{\widetilde f}} \leqslant\frac12\left( \frac{|\na_v\widetilde f|^2}{\widetilde f} +\frac{|J|^2}{\widetilde f} \right).
$$
The right-hand side is integrable by \eqref{eq:absolute-Fisher-uniqueness} and \eqref{eq:extra-flux-action}. Therefore,
$$
\int_\tau^t\!\!\int \frac{\na_v\widetilde f}{\widetilde f+\delta}\cdot J\,\ud x\ud v\ud s \longrightarrow \int_\tau^t\!\!\int\na_v\log\widetilde f\cdot J\,\ud x\ud v\ud s \quad \text{ as } \ \delta \to 0 .
$$
The entropy combination converges to the density defining $\mathcal G$, with the integrable majorant $(f_1+f_2)\log2$. For the nonnegative diffusion integrand, Fatou's lemma gives
$$
\int_\tau^t\mathcal I_G(f_1,f_2)\,\ud s \leqslant\liminf_{\delta\to0} \int_\tau^t\!\!\int \left[ \frac{|\na_vf_1|^2}{f_1+\delta} +\frac{|\na_vf_2|^2}{f_2+\delta} -2\frac{|\na_v\widetilde f|^2}{\widetilde f+\delta} \right] \ud x\ud v\ud s.
$$
The limiting dissipation also has the expression
\begin{equation}\label{eq:Gajewski-dissipation-square-roots}
\mathcal I_G(f_1,f_2) =4\int \frac{|\sqrt{f_2}\,\na_v\sqrt{f_1} -\sqrt{f_1}\,\na_v\sqrt{f_2}|^2}{f_1+f_2}\,\ud x\ud v.
\end{equation}
We conclude that
$$
\mathcal G(f_1(t),f_2(t)) +\int_\tau^t\mathcal I_G(f_1,f_2)\,\ud s \leqslant \mathcal G(f_1(\tau),f_2(\tau)) -2\int_\tau^t\!\!\int\na_v\log\widetilde f\cdot J\,\ud x\ud v\ud s.
$$
The velocity integration by parts used above remains justified here, since
$$
\int_\tau^t\!\!\int|w|\,|\na_vf_i|\,\ud x\ud v\ud s \leqslant \left(\int_\tau^t\!\!\int|w|^2f_i\,\ud x\ud v\ud s\right)^{1/2} \left(\int_\tau^t\!\!\int\frac{|\na_vf_i|^2}{f_i}\,\ud x\ud v\ud s\right)^{1/2} <\infty.
$$
Using $J=w(f_2-f_1)/4$ and the pointwise identity established in Step 1, we therefore obtain
\begin{align*}
\left|-2\int_\tau^t\!\!\int \na_v\log\widetilde f\cdot J\,\ud x\ud v\ud s\right| &= \left| \int_\tau^t\!\!\int \frac{f_1f_2}{f_1+f_2} w\cdot(\na_v\log f_1-\na_v\log f_2)\,\ud x\ud v\ud s \right|\\
& \leqslant \left(\int_\tau^t\mathcal I_G(f_1,f_2)\,\ud s\right)^{1/2} \left(\int_\tau^t\!\!\int
\frac{f_1f_2}{f_1+f_2}|w|^2\,\ud x\ud v\ud s\right)^{1/2}\\
& \leqslant \frac12\int_\tau^t\mathcal I_G(f_1,f_2)\,\ud s +\frac18\int_\tau^t\!\!\int|w|^2(f_1+f_2)\,\ud x\ud v\ud s.
\end{align*}
Thus, for almost every $0<\tau<t<T$,
$$
\mathcal G(f_1(t),f_2(t)) +\frac12\int_\tau^t\mathcal I_G(f_1,f_2)\,\ud s \leqslant \mathcal G(f_1(\tau),f_2(\tau)) +\frac18\int_\tau^t\!\!\int|w|^2(f_1+f_2)\,\ud x\ud v\ud s.
$$
This is the integrated form of \eqref{eq:Gajewski-kinetic-inequality-smooth} for the weak solutions.
\medskip

We now justify the fluid identity. For this purpose, we first recover the density bound needed to test the difference equation against $w$.
The moment estimates hold for every weak solution in the sense of Definition~\ref{def weak solution}, independently of its construction. Indeed, the integrability established above allows us to apply Proposition~\ref{prop:finite-action-chain-rule} to bounded approximations of powers and truncated velocity weights. The arguments of Lemmas~\ref{propagation L^p norm} and~\ref{propagation moments} therefore apply to both solutions. At fixed truncations, the initial terms are recovered using weak continuity and the entropy--energy inequality, together with Lemma~\ref{lem:strong-L1-from-relative-entropy}. Since the common initial datum satisfies~\eqref{L^p and moment}, we obtain
$$
\rho_i\in L^\infty\bigl(0,T;L^p(\TT^2)\bigr), \qquad i=1,2,
$$
for the exponent $p>1$ appearing in that assumption.

Returning to the fluid equation, the difference $w=u_2-u_1$ satisfies
$$
\partial_tw-\Delta w +\mathbb P\bigl[ (\widetilde u\cdot\na)w+(w\cdot\na)\widetilde u \bigr] = \mathbb P\left[ \int_{\RR^2}(\na_v\log F)(f_1-f_2)\,\ud v -\rho_2u_2+\rho_1u_1 \right].
$$
We show that the force on the right-hand side belongs to $L^2\bigl(0,T;L^{2p/(p+1)}(\TT^2)\bigr)$. By the Cauchy--Schwarz inequality in $v$, 
$$
\left| \int_{\RR^2}(\na_v\log F)(f_1-f_2)\,\ud v \right| \leqslant \bigl[(\rho_1+\rho_2)(q_{f_1}+q_{f_2})\bigr]^{1/2}.
$$
H\"older's inequality consequently gives
$$ \int_0^T \left\|\int_{\RR^2}(\na_v\log F)(f_1-f_2)\,\ud v \right\|_{L^{2p/(p+1)}_x}^2 \ud t \leqslant \|\rho_1+\rho_2\|_{L^\infty(0,T;L^p)} \int_0^T\!\!\int_{\TT^2} (q_{f_1}+q_{f_2})\,\ud x\ud t<\infty.
$$
Moreover, H\"older's inequality and the embedding $H^1(\TT^2)\hookrightarrow L^{2p'}(\TT^2)$ give
$$
\|\rho_i u_i\|_{L^2(0,T;L^{2p/(p+1)})} \leqslant \|\rho_i\|_{L^\infty(0,T;L^p)} \|u_i\|_{L^2(0,T;L^{2p'})} \leqslant C\|\rho_i\|_{L^\infty(0,T;L^p)} \|u_i\|_{L^2(0,T;H^1)} <\infty.
$$
Since $\mathbb P$ is bounded on $L^{2p/(p+1)}(\TT^2)$, the full force belongs to the announced space, which is continuously embedded in $L^2\bigl(0,T;H^{-1}(\TT^2)\bigr)$ since $2p/(p+1)>1$. It follows from the difference equation that
$$
\partial_tw\in L^2\bigl(0,T;H^{-1}(\TT^2)\bigr).
$$
Here we also used the two-dimensional estimate $u_i\in L^4(0,T;L^4(\TT^2))$, which places the convection term in $L^2(0,T;H^{-1})$. The regularity $w\in L^2(0,T;H^1)$ and $\partial_t w\in L^2(0,T;H^{-1})$ justifies testing the fluid difference equation with $w$, giving \eqref{eq:exact-fluid-difference-smooth}. Combining this identity with the kinetic inequality yields the corresponding estimate on $[\tau,t]$, with $\mathbf Y(\tau)$ on the right-hand side.

Finally, weak continuity at the initial time and the entropy--energy inequality imply convergence of the relative kinetic entropies and the fluid $L^2$ norms as $\tau\to0$. Lemma~\ref{lem:strong-L1-from-relative-entropy} and weak convergence in $L^2$ therefore give $f_i(\tau)\to f_0$ strongly in $L^1$ and $u_i(\tau)\to u_0$ strongly in $L^2$. Moreover,
$$
0\leqslant\mathcal G(f_1(\tau),f_2(\tau)) \leqslant(\log 2)\|f_1(\tau)-f_2(\tau)\|_{L^1} \longrightarrow0.
$$
Hence $\mathbf Y(\tau)\to0$, and letting $\tau\to0$ yields~\eqref{eq:relative-entropy-two-solutions-inequality}. For distinct initial data, the same argument leaves $\mathbf Y(0)$ on the right-hand side. The weak solutions therefore satisfy the Gr\"onwall inequality obtained in Step 2, with $\mathbf Y(0)=0$. Consequently, $\mathbf Y(t)=0$ on $[0,T]$, and hence $f_1=f_2$ and $u_1=u_2$. This completes the proof.
\ep

\begin{remark}\label{remark: condition q_f}
As mentionned in Remark~\ref{remark weak uniqueness}, if $\na_v\log F\in L^\infty(\RR^2)$, then
$$
q_f\leqslant\|\na_v\log F\|_{L^\infty_v}^2\rho.
$$
The propagated density bound therefore gives
$$
q_f\in L^\infty\bigl(0,T;L^p(\TT^2)\bigr).
$$
Since $p>1$ and the torus has finite measure, inequality \eqref{L^p embedded in LlogL} gives $q_f\in L^\infty\bigl(0,T;L\log L(\TT^2)\bigr)$. Thus the logarithmic condition on $q_f$ is automatically satisfied. The boundedness of $\na_v\log F$ alone is not sufficient to deduce an $L^p_x$ bound on $q_f$ from $f\in L^p_{x,v}$, since the velocity space has infinite measure.  One needs either a suitable velocity moment, or a direct bound on the spatial density.  
\end{remark}


\section{The classical Maxwellian equilibrium}\label{Maxwellian equilibrium case}

In this section, we specialize the main results of the paper to the normalized Maxwellian equilibrium
\begin{equation}\label{eq:Maxwellian-appendix}
    F(v)=\mu(v):=(2\pi)^{-d/2}\ue^{-|v|^2/2}.
\end{equation}
In this case,
\begin{equation}\label{eq:Maxwellian-identities-appendix}
\na_v\log\mu=-v, \qquad \Delta_v\log\mu=-d, \qquad |\na_v\log\mu|^2=|v|^2\lesssim 1+|\log\mu|.
\end{equation}
Consequently, Assumptions~\ref{A1}--\ref{A2}, and hence Properties~\ref{A3}--\ref{A4}, are automatically satisfied, and the quantity appearing in the weak uniqueness criterion becomes the local kinetic-energy density
\begin{equation}\label{eq:q-Maxwellian-appendix}
    q_f(t,x)=\int_{\RR^d}|v|^2f(t,x,v)\,\ud v.
\end{equation}
We now explain how the hypotheses of the main existence theorems simplify for this equilibrium. We then derive a sufficient initial-data condition for weak uniqueness in dimension two.

\paragraph{Global weak solutions.}
Let $d\geqslant2$, $r\in(0,1)$, and $p\in(1,1+r/d)$. Assume that $f_0\geqslant0$, $\mathrm{div}_x u_0=0$, and
\begin{equation}\label{eq:Maxwellian-weak-energy-data}
\int_{\TT^d\times\RR^d} f_0\bigl(1+f_0^{2p-2}+|v|^2\bigr)\,\ud x\ud v<\infty, \qquad \mathcal E(f_0,u_0)<\infty.
\end{equation}
We show that these assumptions imply the weighted $L^p$ condition in Theorem~\ref{global weak solutions}. Set
\begin{equation}\label{eq:Maxwellian-interpolation-exponent}
q_{r,p}:=\frac{2p-r}{2-r}.
\end{equation}
H\"older's inequality gives
\begin{align}
\int_{\TT^d\times\RR^d}\la v\ra^r f_0^p\,\ud x\ud v &=\int_{\TT^d\times\RR^d} \bigl(\la v\ra^2f_0\bigr)^{r/2} f_0^{p-r/2}\,\ud x\ud v \nonumber\\
&\leqslant \left(\int_{\TT^d\times\RR^d} \la v\ra^2f_0\,\ud x\ud v\right)^{r/2} \left(\int_{\TT^d\times\RR^d} f_0^{q_{r,p}}\,\ud x\ud v\right)^{(2-r)/2}. \label{eq:Maxwellian-weight-from-energy}
\end{align}
Since $0<r<1$, we have $1<q_{r,p}<2p-1$. Interpolation between $L^1$ and $L^{2p-1}$ therefore gives $f_0\in L^{q_{r,p}}$. Consequently,
$$
\la v\ra^r f_0^p\in L^1(\TT^d\times\RR^d).
$$
Moreover, $|\log\mu|\lesssim\la v\ra^2$, so the required logarithmic velocity weight is controlled by the mass and kinetic energy. Theorem~\ref{global weak solutions} thus provides a global weak solution in every dimension $d\geqslant2$, with all the bounds stated there. In particular, the weighted $L^p$ condition is not an additional assumption in the Maxwellian case.

\paragraph{Strong solutions.}
Let $d\geqslant2$, $s>d/2-1$, and $s'=\max\{0,s-1\}$. For initial data satisfying
$$
f_0=\mu+\sqrt\mu\,g_0\geqslant0, \qquad g_0\in L^2_vH^{s'}_x, \qquad u_0\in H^s_\sigma,
$$
Theorem~\ref{theorem local strong solutions} gives a unique local strong solution. Since the Maxwellian satisfies the Poincar\'e inequality~\eqref{weighted Poincare F}, it also satisfies the macroscopic coercivity condition~\eqref{assumption MC}. Thus Theorem~\ref{global existence-strong} applies whenever
$$
\int_{\TT^d\times\RR^d}\sqrt\mu\,g_0\,\ud x\ud v=0, \qquad \int_{\TT^d}u_0\,\ud x +\int_{\TT^d\times\RR^d}v\sqrt\mu\,g_0\,\ud x\ud v=0,
$$
and
\begin{equation}\label{eq:Maxwellian-small-data}
\|u_0\|_{H^s_x}+\|g_0\|_{L^2_vH^{s'}_x} \leqslant\eps
\end{equation}
for $\eps>0$ sufficiently small. The resulting solution is global and satisfies all the estimates of Theorem~\ref{global existence-strong}. In particular,
\begin{align*}
    g\in C_b\bigl(\RR_+;L^2_vH^{s'}_x\bigr), \qquad K(g) \in L^2\bigl(\RR_+;L^2_vH^{s'}_x\bigr), \qquad  u\in C_b\bigl(\RR_+;H^s_\sigma\bigr) \cap L^2\bigl(\RR_+;H^{s+1}_\sigma\bigr).
\end{align*}

\begin{remark}
For the Maxwellian equilibrium,
$$
K(g)=\na_vg+\tfrac v2g,
$$
and the coercivity identity gives
$$
\left\|\na_vg\right\|_{\mathcal H^{s'}}^2 +\tfrac14\left\|vg\right\|_{\mathcal H^{s'}}^2 =\left\|K(g)\right\|_{\mathcal H^{s'}}^2 +\tfrac d2\left\|g\right\|_{\mathcal H^{s'}}^2.
$$
Consequently, for every $T>0$, one has
\begin{equation}\label{eq:Maxwellian-velocity-regularity-small}
g\in L^2\bigl(0,T;H^1_vH^{s'}_x\bigr), \qquad \la v\ra g\in L^2\bigl(0,T;L^2_vH^{s'}_x\bigr).
\end{equation}
These estimates exhibit velocity regularization and decay in an integrated-in-time sense: neither $\na_vg_0$ nor $vg_0$ is assumed to belong to $L^2_vH^{s'}_x$, whereas both quantities belong to $L^2(0,T;L^2_vH_x^{s'})$ for every $T>0$.
\end{remark}

\begin{remark}
The preceding velocity estimate implies
$$
v\cdot\nabla_xg \in L^2\bigl(0,T;L^2_vH^{s'-1}_x\bigr).
$$
Combining this property with
$$
(\partial_t+v\cdot\nabla_x)g \in L^2\bigl(0,T;(\mathcal V^{s'})'\bigr),
$$
which follows from Theorem~\ref{theorem local strong solutions}, we obtain
\begin{equation}\label{eq:Maxwellian-time-derivative-g}
\partial_tg \in L^2\left(0,T; (\mathcal V^{s'})'+ L^2_vH^{s'-1}_x \right).
\end{equation}
Thus, unlike the general equilibrium case, the two terms $\partial_tg$ and $v\cdot\nabla_xg$ can be interpreted separately.
\end{remark}

\paragraph{Weak uniqueness in dimension two.}
In the Maxwellian case, the logarithmic integrability condition in Theorem~\ref{thm:2d-weak-uniqueness} concerns the local kinetic-energy density $q_f$ given by~\eqref{eq:q-Maxwellian-appendix}. The following corollary ensures this condition by propagating a weighted $L^p$ moment of the kinetic density.

\begin{corollary}[Two-dimensional weak uniqueness] \label{cor:Maxwellian-2d}
Assume that $d=2$ and $F=\mu$. Let $r\in(0,1)$ and $p\in(1,1+r/2)$. Assume that $f_0\geqslant0$, $\mathrm{div}_x u_0=0$, and that~\eqref{eq:Maxwellian-weak-energy-data} holds. If, in addition, for some $m>4p-2$,
\begin{equation}\label{eq:Maxwellian-uniqueness-data-appendix}
\la v\ra^m f_0^p\in L^1(\TT^2\times\RR^2),
\end{equation}
then the system admits a global weak solution which is unique in the class considered in Theorem~\ref{thm:2d-weak-uniqueness}. Moreover,
$$
q_f=\int_{\RR^2}|v|^2f\,\ud v \in L^\infty_{\mathrm{loc}}\bigl(\RR_+;L^p(\TT^2)\bigr) \subset L^\infty_{\mathrm{loc}}\bigl(\RR_+;L\log L(\TT^2)\bigr).
$$
\end{corollary}

\begin{remark}
For $0<\eps<1/2$, the exponents in Corollary~\ref{cor:Maxwellian-2d} can be chosen as
$$
r=2\eps, \qquad p=1+\frac\eps2, \qquad 2p-1=1+\eps.
$$
Then $r\in(0,1)$ and $p\in(1,1+r/2)$, while $m>4p-2$ becomes $m>2+2\eps$. Thus, under the remaining assumptions of the corollary, weak uniqueness follows from
$$
\begin{gathered}
f_0\in L^1(\TT^2\times\RR^2) \cap L^{1+\eps}(\TT^2\times\RR^2),\\
\la v\ra^m f_0^{1+\eps/2} \in L^1(\TT^2\times\RR^2), \qquad m>2+2\eps.
\end{gathered}
$$
\end{remark}

\noindent\bpc {\it \ref{cor:Maxwellian-2d}.}  The existence assertion follows from Theorem~\ref{global weak solutions} and \eqref{eq:Maxwellian-weight-from-energy}. To apply Theorem~\ref{thm:2d-weak-uniqueness}, we need to control $q_f$ in $L^\infty(0,T;L\log L)$. For this purpose, we first propagate the higher-order weighted moment in~\eqref{eq:Maxwellian-uniqueness-data-appendix}.
Fix $T>0$. As justified in the proof of Theorem~\ref{thm:2d-weak-uniqueness}, the $L^p$ and moment estimates apply to every entropy--energy weak solution with these initial data. In particular,
$$
f\in L^\infty\bigl(0,T;L^1_{x,v}\cap L^{2p-1}_{x,v}\bigr), \qquad \rho\in L^\infty\bigl(0,T;L^p_x\bigr), \qquad u\in L^2\bigl(0,T;H^1_x\bigr).
$$
Set
$$
M_{m,p}(t):= \int_{\TT^2\times\RR^2}\la v\ra^m f(t,x,v)^p\,\ud x\ud v.
$$
We first perform the computation for a smooth solution. Testing the kinetic equation against $p\la v\ra^m f^{p-1}$ and using $\na_v\log\mu=-v$ gives
\begin{align}
\frac{\ud}{\ud t}M_{m,p} +\frac{4(p-1)}p \int_{\TT^2\times\RR^2} \la v\ra^m\bigl|\na_vf^{p/2}\bigr|^2\,\ud x\ud v \leqslant C_{m,p}(1+M_{m,p})+C_m I_{m,p}, \label{eq:Maxwellian-high-moment-differential}
\end{align}
where
$$
I_{m,p}:= \int_{\TT^2\times\RR^2} \la v\ra^{m-1}|u|f^p\,\ud x\ud v.
$$
The terms involving the Maxwellian drift and the second derivatives of the weight are controlled by $C_{m,p}(1+M_{m,p})$. To estimate $I_{m,p}$, H\"older's inequality gives
\begin{align}
I_{m,p} =\int_{\TT^2\times\RR^2} \bigl(\la v\ra^m f^p\bigr)^{(m-1)/m} |u|f^{p/m}\,\ud x\ud v \leqslant M_{m,p}^{(m-1)/m} \left(\int_{\TT^2\times\RR^2}|u|^m f^p\,\ud x\ud v\right)^{1/m}. \label{eq:Maxwellian-high-moment-Holder1}
\end{align}
A second application of H\"older's inequality yields
\begin{align}
\left(\int_{\TT^2\times\RR^2}|u|^m f^p\,\ud x\ud v\right)^{1/m} \leqslant \left(\int_{\TT^2\times\RR^2}|u|^{2m}f\,\ud x\ud v\right)^{1/(2m)} \left(\int_{\TT^2\times\RR^2}f^{2p-1}\,\ud x\ud v\right)^{1/(2m)}. \label{eq:Maxwellian-high-moment-Holder2}
\end{align}
Writing $p'=p/(p-1)$, we also have
\begin{align*} 
\int_{\TT^2\times\RR^2}|u|^{2m}f\,\ud x\ud v =\int_{\TT^2}\rho|u|^{2m}\,\ud x \leqslant \|\rho\|_{L^p}\|u\|_{L^{2mp'}}^{2m} \leqslant C_{m,p}\|\rho\|_{L^p}\|u\|_{H^1}^{2m},
\end{align*}
where we used the embedding $H^1(\TT^2)\hookrightarrow L^{2mp'}(\TT^2)$. The bounds on $\rho$ and $f$ therefore imply
\begin{equation}\label{eq:Maxwellian-high-moment-I}
I_{m,p}(t) \leqslant C_T M_{m,p}(t)^{1-1/m}\|u(t)\|_{H^1}.
\end{equation}
Set $Y(t):=(1+M_{m,p}(t))^{1/m}$. It follows from \eqref{eq:Maxwellian-high-moment-differential} and~\eqref{eq:Maxwellian-high-moment-I} that
$$
\frac{\ud}{\ud t}Y(t) \leqslant C_TY(t)+C_T\|u(t)\|_{H^1}.
$$
Since $u\in L^2(0,T;H^1_x)\subset L^1(0,T;H^1_x)$, Gr\"onwall's lemma gives a bound on $M_{m,p}$. Integrating~\eqref{eq:Maxwellian-high-moment-differential} in time then controls the weighted velocity dissipation.

For weak solutions, the preceding computation is justified at the approximation level with a truncated velocity weight. Passing first to the limit in the approximation and then removing the truncation gives 
\begin{equation}\label{eq:Maxwellian-high-moment-propagated}
\sup_{t\in[0,T]}\int_{\TT^2\times\RR^2}\la v\ra^m f^p\,\ud x\ud v + \int_0^T\!\!\int_{\TT^2\times\RR^2} \la v\ra^m\bigl|\na_vf^{p/2}\bigr|^2\,\ud x\ud v\ud t \leqslant C_T,	
\end{equation}
by lower semicontinuity, where $C_T$ depends only on $T$ and the quantities appearing in \eqref{eq:Maxwellian-weak-energy-data} and \eqref{eq:Maxwellian-uniqueness-data-appendix}.

\noindent We now estimate $q_f$. By H\"older's inequality in velocity,
$$
q_f(t,x)^p \leqslant \left(\int_{\RR^2}\la v\ra^m f(t,x,v)^p\,\ud v\right) \left(\int_{\RR^2} \la v\ra^{(2-m/p)p'}\,\ud v\right)^{p/p'}.
$$
The last velocity integral is finite if and only if
$$ 
(2-m/p)p'<-2, \qquad\text{equivalently}\qquad m>4p-2.
$$
which is precisely our assumption. Integrating in $x$ and using \eqref{eq:Maxwellian-high-moment-propagated}, we obtain
$$
q_f\in L^\infty\bigl(0,T;L^p(\TT^2)\bigr).
$$
Since $p>1$ and the torus has finite measure, this gives $q_f\in L^\infty(0,T;L\log L(\TT^2))$. Theorem~\ref{thm:2d-weak-uniqueness} therefore proves the uniqueness assertion.
\ep

\begin{remark}
The higher-moment propagation above uses only the fluid regularity supplied by the entropy--energy inequality, together with the propagated bounds on $f$ in $L^{2p-1}$ and on $\rho$ in $L^p$. The two-dimensional embedding $H^1(\TT^2)\hookrightarrow L^q(\TT^2)$ for every finite $q$ allows the argument to apply to every finite order $m>1$, provided the corresponding initial weighted moment is finite. Neither $f_0\in L^\infty$ nor $u_0\in L^\infty$ is required.
\end{remark}

\begin{remark}
The weighted assumption \eqref{eq:Maxwellian-uniqueness-data-appendix} is a sufficient initial-data condition for the logarithmic bound on $q_f$. The estimates available in the entropy--energy weak class do not allow us to propagate the initial condition $q_{f_0}\in L\log L(\TT^2)$ alone into a bound
$$
q_f\in L^\infty\bigl(0,T;L\log L(\TT^2)\bigr).
$$
\end{remark}

\paragraph{Comparison with two-dimensional uniqueness results.}
For the diffusive VFP--NS system on $\TT^2$, Flandoli, Leocata and Ricci~\cite[Theorem~4.1]{Flandoli-Leocata-Ricci-2021} prove uniqueness in a class where both the kinetic density and the fluid velocity are bounded, assuming a finite initial velocity moment of order $4+\eta$ for some $\eta>0$. They also note that their proof can be adapted to fluid velocities in $L^2(0,T;L^\infty_x)$. Corollary~\ref{cor:Maxwellian-2d} removes these boundedness assumptions. The proof uses the fluid energy regularity
$$
u\in L^\infty\bigl(0,T;L^2(\TT^2)\bigr) \cap L^2\bigl(0,T;H^1(\TT^2)\bigr),
$$
without imposing an $L^2(0,T;L^\infty_x)$ bound. Under the remaining entropy--energy assumptions, weak uniqueness holds for initial kinetic densities in $L^1\cap L^{1+\eps}$, with arbitrarily small $\eps>0$, provided
$$
\int_{\TT^2\times\RR^2} \la v\ra^m f_0^{1+\eps/2}\,\ud x\ud v<\infty, \qquad m>2+2\eps.
$$
This condition yields the required $L^\infty(0,T;L\log L_x)$ control of the local kinetic-energy density and does not require a finite fourth velocity moment. For example, $f_0(x,v)=\la v\ra^{-6}$ and $u_0=0$ satisfy these assumptions for some $m>2+2\eps$, whereas
$$
\int_{\TT^2\times\RR^2}|v|^4f_0\,\ud x\ud v=\infty.
$$
The result also concerns a broader regularity class than the global smooth solutions considered in~\cite{Chae-Kang}.

A related comparison argument is used for the Vlasov--Navier--Stokes system without velocity diffusion in \cite{HanKwan-Miot-Moussa-Moyano-2d}. That work proves weak uniqueness on $\TT^2$ and $\RR^2$ for bounded kinetic densities under an admissibility condition on the initial velocity tails, satisfied in particular when $f_0(x,v)\lesssim\la v\ra^{-q}$ for some $q>4$. Its proof combines the fluid difference energy estimate with a Wasserstein-type comparison of the kinetic solutions, using optimal transport and Hardy's maximal function. For the diffusive system considered here, we combine the fluid $L^2$ difference with the nonnegative entropy functional $\mathcal G(f_1,f_2)$, which controls the $L^2$ distance between $\sqrt{f_1}$ and $\sqrt{f_2}$. Velocity diffusion supplies the entropy dissipation and Fisher-information estimates, while the Trudinger--Moser inequality controls the weighted coupling terms and closes the Gr\"onwall argument.

\paragraph{Acknowledgment.} T. H. has been supported by Tamkeen under the NYU Abu Dhabi Research Institute grant. 

\paragraph{Declaration on the use of AI.} 
The manuscript was written entirely by the authors, ChatGPT was used solely for occasional English language corrections and minor rephrasing of a few paragraphs originally written by the authors. All mathematical results, proofs, and arguments were developed independently by the authors.

\appendix
\section{Auxiliary results}\label{Section tools}

This appendix collects the structural and functional results used in the proofs. We first derive two consequences of the assumptions imposed on the equilibrium distribution. We then recall the Sobolev spaces on the torus and the product estimate used in the strong theory, collect the logarithmic inequalities needed in the two-dimensional estimates, and establish a lemma identifying weak limits of products. Finally, we state the abstract parabolic existence theorem used in the construction of regularized kinetic solutions.

\subsection{Consequences of the assumptions on the equilibrium} \label{subsection:consequences-equilibrium}

We first show that the growth and compatibility properties of the equilibrium force are consequences of Assumptions~\ref{A1}--\ref{A2}. We then prove an exponential integrability estimate for the same force, which will be used in the study of the large-time behavior of weak solutions.
We shall use the following standard elliptic estimate, which is a direct consequence of the interior gradient estimate for Poisson's equation and the inhomogeneous Harnack inequality; see \cite[Theorem~3.9 and Section~3.5]{Gilbarg-Trudinger}.

\begin{lemma}\label{lem:nonnegative-Poisson-gradient} 
Let $U\in C^2(\RR^d)$ be nonnegative and assume that
$$
\|\Delta U\|_{L^\infty(\RR^d)}\leqslant M.
$$
Then
\begin{equation}\label{eq:nonnegative-Poisson-gradient}
|\nabla U(x)|^2\leqslant C_dM U(x), \qquad x\in\RR^d,
\end{equation}
with the usual interpretation that $\nabla U=0$ when $M=0$.
\end{lemma}

\noindent \bp  Fix $x\in\RR^d$ and $r>0$. The local Harnack inequality for nonnegative
solutions of Poisson equations gives
$$
\sup_{B_r(x)}U \leqslant C_d\bigl(U(x)+Mr^2\bigr).
$$
On the other hand, the interior gradient estimate applied in $B_r(x)$ yields
$$
|\nabla U(x)| \leqslant C_d\left( \frac{1}{r}\sup_{B_r(x)}U+Mr \right).
$$
Combining the two estimates, we find
\begin{equation}\label{eq:gradient-U-radius}
|\nabla U(x)| \leqslant C_d\left(\frac{U(x)}{r}+Mr\right).
\end{equation}
If $M>0$ and $U(x)>0$, we choose
$$
r=\sqrt{\frac{U(x)}{M}}.
$$
It follows that
$$
|\nabla U(x)| \leqslant C_d\sqrt{M U(x)},
$$
which proves \eqref{eq:nonnegative-Poisson-gradient}. If $U(x)=0$, then $\nabla U(x)=0$ because $U\geqslant0$. Finally, if $M=0$, letting $r\to\infty$ in \eqref{eq:gradient-U-radius} gives $\nabla U(x)=0$.
\ep

\begin{lemma}\label{lem:consequences-equilibrium-assumptions}
Assume that $F$ satisfies Assumptions~\ref{A1}--\ref{A2}. Then
\begin{equation}\label{eq:derived-A4}
|\nabla_v\log F(v)|^2 \lesssim 1+|\log F(v)|, \qquad v\in\RR^d,
\end{equation}
and
\begin{equation}\label{eq:derived-A3}
|\nabla_v\log F(v)| \lesssim \langle v\rangle, \qquad v\in\RR^d.
\end{equation}
In particular, Properties~\ref{A3}--\ref{A4} follow from Assumptions~\ref{A1}--\ref{A2}.
\end{lemma}

\noindent \bp First, by mollifying $\log F$, we may assume that $\log F\in C^2(\RR^d)$ when deriving the following estimates and then pass to the limit in $C^1_{\mathrm{loc}}(\RR^d)$, since the assumptions $\log F\in L^1_{\mathrm{loc}}(\RR^d)$ and $\Delta_v\log F\in L^\infty(\RR^d)$ in the sense of distributions imply $\log F\in C^{1,\alpha}_{\mathrm{loc}}(\RR^d)$ for every $0<\alpha<1$ by local elliptic regularity. Now, set
$$
\phi:=\log F \qquad\text{and}\qquad M:=\|\Delta_v\phi\|_{L^\infty(\RR^d)}.
$$
We first prove that $\phi$ is bounded from above. For a fixed $v_0\in\RR^d$, consider
$$
w(v):=\phi(v)+\frac{M}{2d}|v-v_0|^2.
$$
Since $\Delta_v\phi\geqslant-M$, we have
$$
\Delta_vw=\Delta_v\phi+M\geqslant0.
$$
Thus, $w$ is subharmonic. The mean-value inequality on $B_1(v_0)$ gives
$$
\phi(v_0)=w(v_0) \leqslant \frac{1}{|B_1|} \int_{B_1(v_0)}w(v)\,\ud v.
$$
Consequently,
$$
\phi(v_0) \leqslant \frac{1}{|B_1|} \int_{B_1(v_0)}\phi(v)\,\ud v+C_dM.
$$
By Jensen's inequality,
$$
\frac{1}{|B_1|} \int_{B_1(v_0)}\phi(v)\,\ud v \leqslant \log\left( \frac{1}{|B_1|} \int_{B_1(v_0)}F(v)\,\ud v \right).
$$
Since $F$ is normalized,
$$
\int_{B_1(v_0)}F(v)\,\ud v \leqslant \int_{\RR^d}F(v)\,\ud v=1.
$$
It follows that
$$
\phi(v_0) \leqslant -\log|B_1|+C_dM.
$$
Since $v_0$ is arbitrary, there exists a constant $C_0$ such that
\begin{equation}\label{eq:log-F-upper-bound}
\log F(v)\leqslant C_0, \qquad v\in\RR^d.
\end{equation}
Choose a constant $A>C_0$ and define
$$
U(v):=A-\phi(v)=A-\log F(v).
$$
Then $U\geqslant A-C_0>0$ and
$$
\|\Delta_vU\|_{L^\infty} = \|\Delta_v\log F\|_{L^\infty} = M.
$$
Lemma~\ref{lem:nonnegative-Poisson-gradient} therefore yields
$$
|\nabla_v\log F|^2 = |\nabla_vU|^2 \leqslant C_d M U.
$$
Moreover, because $\phi$ is bounded from above,
$$
U=A-\phi\lesssim1+|\phi|.
$$
Hence
$$
|\nabla_v\log F(v)|^2 \lesssim 1+|\log F(v)|,
$$
which proves \eqref{eq:derived-A4}. It remains to prove the linear growth estimate. Since $U$ is bounded from below by a positive constant, the preceding estimate implies
$$
|\nabla_v\sqrt U| = \frac{|\nabla_vU|}{2\sqrt U} \leqslant C.
$$
Therefore,
$$
\sqrt{U(v)} \leqslant \sqrt{U(0)}+C|v|,
$$
and hence
\begin{equation}\label{eq:quadratic-growth-log-F}
U(v)\lesssim1+|v|^2.
\end{equation}
Using once again
$$
|\nabla_v\log F|^2 \lesssim U,
$$
we obtain
$$
|\nabla_v\log F(v)| \lesssim \sqrt{U(v)} \lesssim 1+|v| \lesssim \langle v\rangle.
$$
This proves \eqref{eq:derived-A3} and completes the proof.
\ep

\begin{lemma}[Exponential integrability of the equilibrium force] \label{lem:wr-score}
Assume that the equilibrium $F$ satisfies Assumptions~\ref{A1}--\ref{A2}. Then there exists $\kappa>0$ such that
\begin{equation}\label{eq:exponential-integrability-equilibrium-force}
\int_{\RR^d}\ue^{\kappa|\na_v\log F(v)|^2}F(v)\,\ud v<\infty.
\end{equation}
\end{lemma}

\begin{remark}
For the equilibria considered in the Introduction, \eqref{eq:exponential-integrability-equilibrium-force} can also be verified directly. 

\noindent For the standard Maxwellian $F=\mu$, one has $\na_v\log\mu=-v$, so the estimate holds for every $0<\kappa<1/2$. For the profiles~\eqref{F=expo},
$$
\na_v\log F(v) =-a\alpha\langle Bv\rangle^{\alpha-2}B^{\mathsf T}Bv, \qquad |\na_v\log F(v)|^2\lesssim\langle Bv\rangle^{2\alpha-2}.
$$
If $0<\alpha<2$, then $2\alpha-2<\alpha$, so the decay of $F$ gives~\eqref{eq:exponential-integrability-equilibrium-force} for every $\kappa>0$. If $\alpha=2$, the estimate holds for all sufficiently small $\kappa>0$. 

\noindent Finally, for the algebraic profiles~\eqref{F=heavy tail}, $\na_v\log F$ is bounded, so the estimate follows from the normalization of $F$ for every $\kappa>0$.
\end{remark} 

We now prove inequality~\eqref{eq:exponential-integrability-equilibrium-force} for a general equilibrium satisfying Assumptions~\ref{A1}--\ref{A2}. \medskip

\noindent\bpl {\it \ref{lem:wr-score}. }Set $\phi := \log F$. We first assume that $\phi$ is smooth and remove this assumption at the end of the proof. Fix $y\in\RR^d$ and a unit vector $\xi\in\RR^d$. Let $\ud\sigma(\omega)$ denote the surface measure on the unit sphere $\mathbb S^{d-1}$, normalized so that $\int_{\mathbb S^{d-1}}\ud\sigma(\omega)=1$. For $r>0$, set
$$
m_0(r):=\int_{\mathbb S^{d-1}}\phi(y+r\omega)\,\ud\sigma(\omega), \qquad m_1(r):=\int_{\mathbb S^{d-1}} (\xi\cdot\omega)\phi(y+r\omega)\,\ud\sigma(\omega).
$$
The first average will estimate $\phi(y)$, while the second will estimate its derivative in the direction $\xi$.
Differentiation in $r$ gives the average of the outward normal derivative of $\phi$ on $\partial B_r(y)$. Hence the divergence theorem gives
$$
m_0'(r) =\int_{\mathbb S^{d-1}} \na_v\phi(y+r\omega)\cdot\omega\,\ud\sigma(\omega) =\frac{1}{|\partial B_r|}  \int_{B_r(y)}\Delta_v\phi(z)\,\ud z.
$$
Since $|B_r|/|\partial B_r|=r/d$, we have $|m_0'(r)|\leqslant (r/d)\|\Delta_v\phi\|_{L^\infty}$. Integrating from $0$ to $r$ and using $m_0(0)=\phi(y)$, we obtain
$$
m_0(r) \geqslant \phi(y)-\frac{r^2}{2d}\|\Delta_v\phi\|_{L^\infty}.
$$
To estimate $m_1(r)$, apply Green's second identity on $B_r(y)$ to $\phi$ and the linear function $z\mapsto\xi\cdot(z-y)$. The latter is harmonic. At $z=y+r\omega$, its value is $r\,\xi\cdot\omega$ and its outward normal derivative is $\xi\cdot\omega$. Thus
$$
\begin{aligned}
\frac{1}{|\partial B_r|} \int_{B_r(y)}\xi\cdot(z-y)\,\Delta_v\phi(z)\,\ud z &=\int_{\mathbb S^{d-1}}(\xi\cdot\omega) \bigl[r\,\na_v\phi(y+r\omega)\cdot\omega -\phi(y+r\omega)\bigr]\,\ud\sigma(\omega)\\
&=r m_1'(r)-m_1(r).
\end{aligned}
$$
Dividing by $r^2$ and using $|\xi\cdot(z-y)|\leqslant r$ on $B_r(y)$ gives
$$
\left|\frac{\ud}{\ud r}\left(\frac{m_1(r)}r\right)\right| \leqslant \frac{r|B_r|}{r^2|\partial B_r|}\|\Delta_v\phi\|_{L^\infty} =\frac1d\|\Delta_v\phi\|_{L^\infty}.
$$
To integrate this estimate from $0$ to $r$, observe that, by symmetry, $\int_{\mathbb S^{d-1}}\xi\cdot\omega\,\ud\sigma(\omega)=0$. Hence
$$
\begin{aligned}
\lim_{r\to0}\frac{m_1(r)}r &=\lim_{r\to0}\int_{\mathbb S^{d-1}}(\xi\cdot\omega) \frac{\phi(y+r\omega)-\phi(y)}r\,\ud\sigma(\omega)\\
&=\int_{\mathbb S^{d-1}}(\xi\cdot\omega)  (\na_v\phi(y)\cdot\omega)\,\ud\sigma(\omega) =\frac1d\,\xi\cdot\na_v\phi(y),
\end{aligned}
$$
where the last equality follows from $\int_{\mathbb S^{d-1}}\omega_i\omega_j\,\ud\sigma(\omega) =\delta_{ij}/d$. It follows that
$$
m_1(r)\geqslant\frac rd\,\xi\cdot\na_v\phi(y) -\frac{r^2}{d}\|\Delta_v\phi\|_{L^\infty}.
$$
We now choose $\xi$ in the direction of $\na_v\log F(y)$, taking any unit vector when the gradient vanishes. Adding the bounds on $m_0$ and $m_1$ gives
$$
m_0(r)+m_1(r)\geqslant \phi(y)+\frac rd|\na_v\phi(y)| -\frac{3r^2}{2d}\|\Delta_v\phi\|_{L^\infty}.
$$
On the other hand, $m_0(r)+m_1(r)$ is the average of $\phi(y+r\omega)$ with respect to the probability measure $(1+\xi\cdot\omega)\,\ud\sigma(\omega)$. Jensen's inequality and $0\leqslant1+\xi\cdot\omega\leqslant2$ therefore give
$$
\ue^{m_0(r)+m_1(r)} \leqslant\int_{\mathbb S^{d-1}}F(y+r\omega) (1+\xi\cdot\omega)\,\ud\sigma(\omega) \leqslant2\int_{\mathbb S^{d-1}}F(y+r\omega)\,\ud\sigma(\omega).
$$
Combining these two inequalities, we obtain
$$
F(y)\,\ue^{(r/d)|\na_v\phi(y)|} \leqslant 2\ue^{(3r^2/(2d))\|\Delta_v\phi\|_{L^\infty}} \int_{\mathbb S^{d-1}}F(y+r\omega)\,\ud\sigma(\omega).
$$
For each $\omega$, translation invariance gives $\int_{\RR^d}F(y+r\omega)\,\ud y=\int_{\RR^d}F(v)\,\ud v=1$. Integrating in $y$ and taking $r=d\lambda$, we conclude that
$$
\int_{\RR^d}F(v)\,\ue^{\lambda|\na_v\log F(v)|}\,\ud v \leqslant 2\ue^{(3d/2)\lambda^2\|\Delta_v\log F\|_{L^\infty}}, \qquad \lambda>0.
$$
It remains to obtain exponential integrability of the square. For $s,\lambda>0$, Markov's inequality yields
$$
\begin{aligned}
\int_{\{|\na_v\log F|>s\}}F(v)\,\ud v &\leqslant \ue^{-\lambda s} \int_{\RR^d}F(v)\,\ue^{\lambda|\na_v\log F(v)|}\,\ud v \leqslant 2\ue^{-\lambda s+(3d/2)\lambda^2\|\Delta_v\log F\|_{L^\infty}}.
\end{aligned}
$$
Choose $\kappa>0$ such that $12d\kappa\|\Delta_v\log F\|_{L^\infty}\leqslant1$ and take $\lambda=4\kappa s$. Then the exponent on the right is at most $-2\kappa s^2$, so
$$
\int_{\{|\na_v\log F|>s\}}F(v)\,\ud v \leqslant2\ue^{-2\kappa s^2}.
$$
Finally, using $\ue^{\kappa t^2}-1=\int_0^t2\kappa s\,\ue^{\kappa s^2}\,\ud s$ and Tonelli's theorem, we obtain
$$
\begin{aligned}
\int_{\RR^d}F(v) \bigl(\ue^{\kappa|\na_v\log F(v)|^2}-1\bigr)\,\ud v =\int_0^\infty 2\kappa s\,\ue^{\kappa s^2} \left(\int_{\{|\na_v\log F|>s\}}F(v)\,\ud v\right)\ud s  \leqslant4\kappa\int_0^\infty s\,\ue^{-\kappa s^2}\,\ud s =2.
\end{aligned}
$$
To remove the smoothness assumption, mollify $\phi$ with a nonnegative mollifier $\varphi_\varepsilon$ of unit mass. The bound on $\|\Delta_v\phi\|_{L^\infty}$ is preserved, and Jensen's inequality gives
$$
\ue^{\phi*\varphi_\varepsilon} = \ue^{(\log F)*\varphi_\varepsilon} \leqslant F*\varphi_\varepsilon.
$$
The regularized densities therefore have mass at most one, which suffices for all the upper bounds above. The same $\kappa$ applies uniformly in $\varepsilon$. Since $\phi*\varphi_\varepsilon \to\phi$ in $C^1_{\rm loc}(\RR^d)$ by the local regularity recalled above, Fatou's lemma gives~\eqref{eq:exponential-integrability-equilibrium-force}.
\ep

\subsection{Functional tools and useful inequalities}\label{appendix:functional-tools}

We first recall the Sobolev spaces on the torus and the product estimate used in the strong theory. We then collect the logarithmic inequalities used in the two-dimensional estimates and the product-identification lemma used in the weak compactness argument.

\paragraph{Sobolev spaces on the torus.}
We work on $\TT^d:=\RR^d/(2\pi\mathbb Z^d)$. For a periodic integrable function $h$, its Fourier coefficients are
$$
\widehat h(k):=\frac1{(2\pi)^d}\int_{\TT^d}h(x)\, \ue^{-\ui k\cdot x}\,\ud x, \qquad k\in\mathbb Z^d.
$$
The same notation is used for periodic distributions. For $s\in\RR$, the Sobolev space $H^s(\TT^d)$ consists of the periodic distributions satisfying
$$
\|h\|_{H^s}^2:= \sum_{k\in\mathbb Z^d} (1+|k|^2)^s \bigl|\widehat h(k)\bigr|^2<\infty.
$$
In particular, $H^0(\TT^d)=L^2(\TT^d)$, and $H^{-s}(\TT^d)$ is the dual of $H^s(\TT^d)$ with $L^2$ as pivot space. We use the same notation for vector fields, with the norm taken componentwise, and set
$$
H^s_\sigma(\TT^d):=\bigl\{u\in H^s(\TT^d;\RR^d):\na_x\cdot u=0\bigr\}.
$$
For $s>0$, the operator $\Lambda^s:=(-\Delta_x)^{s/2}$ is defined by
$$
\widehat{\Lambda^s h}(k):=|k|^s \, \widehat h(k) \quad \text{ for } k\ne0, \qquad \widehat{\Lambda^s h}(0):=0,
$$
and $\Lambda^0$ is the identity. For $s>0$, one has the equivalent norm
$$
\|h\|_{H^s}^2\simeq\|h\|_{L^2}^2+\|\Lambda^s h\|_{L^2}^2.
$$

\paragraph{Sobolev product estimate.}
The following product law will be used throughout the analysis of strong solutions.

\begin{lemma}[Sobolev product estimate]\label{lem:Sobolev-product}
Let $s_1,s_2,s_3\in\RR$ satisfy
$$
s_1+s_2>0,\qquad s_3\leqslant\min\{s_1,s_2\}, \qquad s_1+s_2-s_3>\tfrac d2.
$$
Then multiplication defines a continuous bilinear map
$$
H^{s_1}(\TT^d)\times H^{s_2}(\TT^d)
\longrightarrow H^{s_3}(\TT^d),
$$
and one has
$$
\|ab\|_{H^{s_3}}\leqslant C\|a\|_{H^{s_1}}\|b\|_{H^{s_2}},
$$
where $C$ depends only on $d,s_1,s_2$, and $s_3$.
\end{lemma}

\noindent\bp The estimate follows from Bony's decomposition, the paraproduct estimates in~\cite[Theorems~2.82 and~2.85, pp.~103--104]{BCD}, and Sobolev embeddings. The same argument applies in the periodic setting.
\ep

\paragraph{Logarithmic inequalities} 

We collect here the two logarithmic inequalities used to close the two-dimensional estimates. The first one allows logarithmic factors to be absorbed by the highest-order dissipation, whereas the second one provides the critical $L^\infty$ control of the fluid velocity in dimension two.

\begin{lemma}[Logarithmic Young-type inequality]\label{lem:log-young}
Let $\delta>0$. There exists a constant $C_\delta>0$ such that for all $x,y\geqslant 0$, 
\begin{equation}\label{eq:log-young}
x\,\log(1+y) \leqslant  \delta y + C_\delta (1+x) \log(1+x).
\end{equation}
\end{lemma}

\noindent \bp The case $x=0$ is immediate, so assume that $x>0$. If $0\leqslant y\leqslant 1$, then
$$
x\log(1+y) \leqslant x\log 2 \leqslant (\log 2)(1+x)\log(1+x),
$$
where we used
$$
x\leqslant (1+x)\log(1+x).
$$
Suppose now that $y\geqslant 1$. We distinguish two cases. \smallskip

\noindent\textbf{Case 1: $y\leqslant x$.}
Since $\log(1+y)\leqslant\log(1+x)$, we have
$$
x\log(1+y) \leqslant x\log(1+x) \leqslant (1+x)\log(1+x).
$$
\textbf{Case 2: $y>x$.}
Using the elementary bound
$$
\log(1+y)\leqslant \log y+1, \qquad y\geqslant 1,
$$
we obtain
$$
x\log(1+y) \leqslant x\log\frac{y}{x}+x\log x+x.
$$
For fixed $x>0$, consider
$$
\varphi(y) = \delta y-x\log\frac{y}{x}, \qquad y>0.
$$
Since
$$
\varphi'(y)=\delta-\frac{x}{y}, \qquad \varphi''(y)=\frac{x}{y^2}>0,
$$
the function $\varphi$ attains its minimum at $y=x/\delta$. Consequently,
$$
\varphi(y) \geqslant \varphi\left(\frac{x}{\delta}\right) = (1+\log\delta)x,
$$
or equivalently,
$$
x\log\frac{y}{x} \leqslant \delta y-(1+\log\delta)x.
$$
It follows that
$$
x\log(1+y) \leqslant \delta y+x\log x-x\log\delta = \delta y+x\log\frac{x}{\delta}.
$$
Moreover,
\begin{align*}
x\log\frac{x}{\delta} \leqslant x\log(1+x) +\log_+\left(\frac1\delta\right)x  \leqslant \left(1+\log_+\left(\frac1\delta\right)\right) (1+x)\log(1+x),
\end{align*}
where $\log_+(t):=\max\{\log t,0\}$. Thus, in all cases,
$$
x\log(1+y) \leqslant \delta y+C_\delta(1+x)\log(1+x),
$$
with, for example, 
$$ 
C_\delta = 1+\log_+\left(\frac1\delta\right).
$$
Hence, the proof of \eqref{eq:log-young} is complete. \ep

\begin{lemma}[Brezis--Gallou\"et inequality on $\TT^2$ \cite{Brezis-Gallouet}]  \label{lem:BG}
Let $s>0$ and let $u\in H^{s+1}(\TT^2)$.   Then there exists a constant $C>0$, depending only on $s$ and $\TT^2$, such that
\begin{equation}\label{eq:BG}
\|u\|_{L^\infty} \leqslant C\left[ \|u\|_{L^2} +\|\na u\|_{L^2} \left( 1+\log\left(1+\frac{\|\Lambda^{s+1} u\|_{L^2}}{\|\na u\|_{L^2}}\right) \right)^{1/2} \, \right].
\end{equation} 
When $\|\na u\|_{L^2}=0$, the logarithmic term is understood as zero; in that case $u$ is constant and the estimate is immediate. 
\end{lemma}

\paragraph{Identification of weak limits of products.} 
We record an elementary lemma used to identify the nonlinear coupling terms.

\begin{lemma}[Identification of weak limits of products] \label{lem:density-velocity-product}
Let $(A,\mu)$ be a finite measure space. Let $d\geqslant1$, and $p_1,p_2\in(1,\infty)$. Assume that
$$
f_n\rightharpoonup f \quad\text{in } \, L^{p_1}(A), \qquad u_n\longrightarrow u \quad \text{almost everywhere in }A,
$$
where $f_n$ is scalar-valued and $u_n$ takes values in $\RR^d$. If $(f_nu_n)$ is bounded in $L^{p_2}(A;\RR^d)$, then $fu\in L^{p_2}(A;\RR^d)$ and
$$ 
f_nu_n\rightharpoonup fu \quad\text{in } \, L^{p_2}\bigl(A;\RR^d\bigr).
$$
In particular,  $f_nu_n$ converges to $fu$ in the sens of distributions.
\end{lemma}

\noindent\bp By reflexivity, after extraction,
$$
m_n:=f_n u_n\rightharpoonup m \quad\text{ in }L^{p_2}\bigl(A;\RR^d\bigr).
$$
Set
$$
\mathbf a_n:=\frac1{1+|u_n|}, \qquad \mathbf b_n:=\frac{u_n}{1+|u_n|}, \qquad \mathbf a:=\frac1{1+|u|}, \qquad \mathbf b:=\frac{u}{1+|u|}.
$$
These functions are bounded in absolute value by one and converge almost everywhere to their respective limits. Since $\mu(A)<\infty$, dominated convergence gives
$$
\mathbf a_n\longrightarrow\mathbf a \quad\text{strongly in }L^{p_2'}(A), \qquad \mathbf b_n\longrightarrow\mathbf b \quad\text{strongly in }L^{p_1'}(A).
$$
For every $\varphi\in L^\infty(A;\RR^d)$, the identity $\mathbf a_nm_n=f_n\mathbf b_n$ and weak--strong duality yield
$$
\int_A\mathbf a m\cdot\varphi\,\ud\mu =\lim_{n\to\infty}\int_A\mathbf a_nm_n\cdot\varphi\,\ud\mu =\lim_{n\to\infty}\int_Af_n\mathbf b_n\cdot\varphi\,\ud\mu =\int_Af\mathbf b\cdot\varphi\,\ud\mu.
$$
Thus $\mathbf a m=f\mathbf b=f\mathbf a u$ almost everywhere. Since $\mathbf a>0$ almost everywhere, we obtain $m=fu$. Every weakly convergent subsequence has the same limit, which proves the asserted convergence.
\ep

\subsection{An abstract parabolic existence theorem} \label{subsection:Lions-parabolic}

We conclude this appendix by recalling the abstract parabolic existence theorem used in the construction of solutions to the regularized Vlasov--Fokker--Planck equation. We state it in the form needed in Section~\ref{Section: VFP}; for the proof and related results, we refer to \cite[Chapter III, Theorem 4.4]{Lions-Magenes}. 

\begin{theorem}[J.-L. Lions] \label{thm:lions-parabolic} 
Let $V$ and $H$ be Hilbert spaces such that $V \subset H$ densely and continuously, with dual $V'$.   Consider the evolution problem
\begin{equation} \label{eq:linear-parabolic}
\frac{d}{dt} u(t) + A(t) u(t) = f(t), \quad u(0) = u_0,
\end{equation}
where for almost every $t \in [0,T]$, $A(t): V \to V'$ is a linear operator satisfying the following properties:
\begin{enumerate}
	\item The map $t \mapsto \langle A(t) v, w \rangle_{V',V}$ is measurable for every $v, w \in V$. 
    \item (Boundedness) There exists $M > 0$ such that
  $$
        | \langle A(t) v, w \rangle_{V',V} | \leqslant M \|v\|_V \|w\|_V, \quad \forall v,w \in V.
  $$
    
    \item (G{\aa}rding-type coercivity) There exist constants $\alpha > 0$, $\lambda \geqslant 0$ such that
  $$
        \langle A(t) v, v \rangle_{V',V} + \lambda \|v\|_H^2 \geqslant \alpha \|v\|_V^2, \quad \forall v \in V.
  $$
\end{enumerate}
Then, for any $u_0 \in H$ and $f \in L^2(0,T; V')$, there exists a unique function
$$
u \in L^2\bigl(0,T; V\bigr) \cap C\bigl([0,T]; H\bigr), \quad \partial_t u \in L^2\bigl(0,T; V'\bigr),
$$
satisfying \eqref{eq:linear-parabolic} in the sense of distributions. Moreover, $u$ depends continuously on the data $u_0$ and $f$. 
\end{theorem}


 {\footnotesize
\bibliography{fluid-kinetic}} 

@unpublished{Dechicha-whole,
  author = {Dechicha, Dahmane},
  title  = {The generalized {V}lasov--{F}okker--{P}lanck--{N}avier--{S}tokes
            system in the whole space},
  note   = {Preprint},
  year   = {2026}
}

@book{BCD,
  author    = {Bahouri, Hajer and Chemin, Jean-Yves and Danchin, Rapha\"el},
  title     = {Fourier Analysis and Nonlinear Partial Differential Equations},
  series    = {Grundlehren der mathematischen Wissenschaften},
  volume    = {343},
  publisher = {Springer},
  year      = {2011},
  doi       = {10.1007/978-3-642-16830-7}
}

@article{Alexandre-Villani-2002,
  author  = {Alexandre, R. and Villani, C.},
  title   = {On the {Boltzmann} equation for long-range interactions},
  journal = {Comm. Pure Appl. Math.},
  year    = {2002},
  volume  = {55},
  number  = {1},
  pages   = {30--70},
  doi     = {10.1002/cpa.10012}
}

@misc{Choi-Song-2025,
  author       = {Choi, Young-Pil and Song, Sihyun},
  title        = {Global weak solutions to nonlinear kinetic
                  {Fokker--Planck} equations in bounded domains
                  under physical initial data},
  year         = {2025},
  howpublished = {arXiv:2510.06656},
  doi          = {10.48550/arXiv.2510.06656}
}

@article{He-2010,
  author  = {He, Lingbing},
  title   = {On the global smooth solution to {2-D} fluid/particle system},
  journal = {Discrete and Continuous Dynamical Systems},
  year    = {2010},
  volume  = {27},
  number  = {1},
  pages   = {237--263},
  doi     = {10.3934/dcds.2010.27.237}
}

@article{DiPerna-Lions-Meyer-1991,
  author  = {DiPerna, R. J. and Lions, P.-L. and Meyer, Y.},
  title   = {{$L^p$} regularity of velocity averages},
  journal = {Ann. Inst. H. Poincar{\'e} Anal. Non Lin{\'e}aire},
  year    = {1991},
  volume  = {8},
  number  = {3-4},
  pages   = {271--287},
  doi     = {10.1016/S0294-1449(16)30264-5}
}

@article{Bouin-Dolbeault-Lafleche-Schmeiser-2021,
  author  = {Bouin, Emeric and Dolbeault, Jean and
             Lafl{\`e}che, Laurent and Schmeiser, Christian},
  title   = {Hypocoercivity and sub-exponential local equilibria},
  journal = {Monatshefte f{\"u}r Mathematik},
  volume  = {194},
  pages   = {41--65},
  year    = {2021},
  doi     = {10.1007/s00605-020-01483-8}
}

@article{Takagi-et-al-2008,
  author  = {Takagi, Hiroaki and Sato, Masayuki J. and
             Yanagida, Toshio and Ueda, Masahiro},
  title   = {Functional Analysis of Spontaneous Cell Movement
             under Different Physiological Conditions},
  journal = {PLoS ONE},
  volume  = {3},
  number  = {7},
  pages   = {e2648},
  year    = {2008},
  doi     = {10.1371/journal.pone.0002648}
}

@article{Simon-compactness,
  author  = {Simon, Jacques},
  title   = {Compact sets in the space $L^p(0,T;B)$},
  journal = {Ann. Mat. Pura Appl. (4)},
  volume  = {146},
  pages   = {65--96},
  year    = {1987},
  doi     = {10.1007/BF01762360}
}

@article{Hauray-Mischler-2014,
  author  = {Hauray, Maxime and Mischler, St{\'e}phane},
  title   = {On {Kac}'s chaos and related problems},
  journal = {Journal of Functional Analysis},
  volume  = {266},
  number  = {10},
  pages   = {6055--6157},
  year    = {2014},
  doi     = {10.1016/j.jfa.2014.02.030}
}

@article{Yu-2013,
  author  = {Yu, Cheng},
  title   = {Global weak solutions to the incompressible
             {Navier--Stokes--Vlasov} equations},
  journal = {Journal de Math\'ematiques Pures et Appliqu\'ees},
  volume  = {100},
  number  = {2},
  pages   = {275--293},
  year    = {2013},
  doi     = {10.1016/j.matpur.2013.01.001}
}

@book {Ertzbischoff-Han-Kwan,
    AUTHOR = {Ertzbischoff, Lucas and Han-Kwan, Daniel},
     TITLE = {On well-posedness for thick spray equations},
    SERIES = {Memoirs of the European Mathematical Society},
    VOLUME = {26},
 PUBLISHER = {EMS Press, Berlin},
      YEAR = {2026},
     PAGES = {viii+172},
      ISBN = {978-3-98547-097-6; 978-3-98547-597-1},
   MRCLASS = {35Q35 (35A01 35A02 35Q30 35Q83 76D03 76X05)},
  MRNUMBER = {5021501},
}

@misc{Choi-Shvydkoy-2026,
  author        = {Choi, Young-Pil and Shvydkoy, Roman},
  title         = {Finite-energy weak solutions and relaxation for a
                   compressible kinetic--fluid system with locally
                   averaged {Brinkman} force},
  year          = {2026},
  eprint        = {2608.13777},
  archivePrefix = {arXiv},
  note          = {Preprint},
  url           = {https://arxiv.org/abs/2608.13777}
}

@article{Flandoli-Leocata-Ricci-2021,
  author  = {Flandoli, Franco and Leocata, Marta and Ricci, Cristiano},
  title   = {The {Navier--Stokes--Vlasov--Fokker--Planck} System
             as a Scaling Limit of Particles in a Fluid},
  journal = {Journal of Mathematical Fluid Mechanics},
  volume  = {23},
  pages   = {40},
  year    = {2021},
  doi     = {10.1007/s00021-021-00570-6}
}

@article{Tan-Fan-2023,
  author  = {Tan, Lihua and Fan, Yingzhe},
  title   = {Global solutions and exponential time decay rates to
             the {Navier--Stokes--Vlasov--Fokker--Planck} system
             in low regularity space},
  journal = {Journal of Mathematical Physics},
  volume  = {64},
  number  = {3},
  pages   = {031504},
  year    = {2023},
  doi     = {10.1063/5.0132586}
}

@article{Borwein-Lewis-1994,
  author  = {Borwein, J. M. and Lewis, A. S.},
  title   = {Strong rotundity and optimization},
  journal = {SIAM Journal on Optimization},
  volume  = {4},
  number  = {1},
  pages   = {146--158},
  year    = {1994}, 
  doi     = {10.1137/0804008}
}

@book{Gilbarg-Trudinger,
  author    = {Gilbarg, David and Trudinger, Neil S.},
  title     = {Elliptic Partial Differential Equations of Second Order},
  series    = {Classics in Mathematics},
  publisher = {Springer-Verlag},
  address   = {Berlin},
  year      = {2001},
  doi       = {10.1007/978-3-642-61798-0},
  note      = {Reprint of the 1998 edition}
}

@book {Lions,
    AUTHOR = {Lions, Pierre-Louis},
     TITLE = {Mathematical topics in fluid mechanics. {V}ol. 2},
    SERIES = {Oxford Lecture Series in Mathematics and its Applications},
    VOLUME = {10},
      NOTE = {Compressible models,
              Oxford Science Publications},
 PUBLISHER = {The Clarendon Press, Oxford University Press, New York},
      YEAR = {1998},
     PAGES = {xiv+348},
      ISBN = {0-19-851488-3},
   MRCLASS = {76-02 (35-02 35Q30 76N10)},
  MRNUMBER = {1637634},
MRREVIEWER = {Denis\ Serre},
}

@book {CDGG,
    AUTHOR = {Chemin, J.-Y. and Desjardins, B. and Gallagher, I. and
              Grenier, E.},
     TITLE = {Mathematical geophysics},
    SERIES = {Oxford Lecture Series in Mathematics and its Applications},
    VOLUME = {32},
      NOTE = {An introduction to rotating fluids and the Navier-Stokes
              equations},
 PUBLISHER = {The Clarendon Press, Oxford University Press, Oxford},
      YEAR = {2006},
     PAGES = {xii+250},
      ISBN = {978-0-19-857133-9; 0-19-857133-X},
   MRCLASS = {76U05 (35Q30 76D03 76D05 86A05 86A10)},
  MRNUMBER = {2228849},
MRREVIEWER = {Xiaoming\ Wang},
}

@article {Brezis-Gallouet,
    AUTHOR = {Br\'{e}zis, H. and Gallouet, T.},
     TITLE = {Nonlinear {S}chr\"{o}dinger evolution equations},
   JOURNAL = {Nonlinear Anal.},
  FJOURNAL = {Nonlinear Analysis. Theory, Methods \& Applications. An
              International Multidisciplinary Journal},
    VOLUME = {4},
      YEAR = {1980},
    NUMBER = {4},
     PAGES = {677--681},
      ISSN = {0362-546X,1873-5215},
   MRCLASS = {35Q20 (46E35 49A29)},
  MRNUMBER = {582536},
MRREVIEWER = {Hans\ Kaper},
       DOI = {10.1016/0362-546X(80)90068-1},
       URL = {https://doi.org/10.1016/0362-546X(80)90068-1},
}

@article {Carrillo,
    AUTHOR = {Carrillo, Jos\'{e} A.},
     TITLE = {Global weak solutions for the initial-boundary-value problems
              to the {V}lasov-{P}oisson-{F}okker-{P}lanck system},
   JOURNAL = {Math. Methods Appl. Sci.},
  FJOURNAL = {Mathematical Methods in the Applied Sciences},
    VOLUME = {21},
      YEAR = {1998},
    NUMBER = {10},
     PAGES = {907--938},
      ISSN = {0170-4214,1099-1476},
   MRCLASS = {35D10 (35Q99 76X05 82C31 82D10)},
  MRNUMBER = {1634851},
MRREVIEWER = {R.\ Glassey},
       DOI =
              {10.1002/(SICI)1099-1476(19980710)21:10<907::AID-MMA977>3.3.CO;2-N},
       URL =
              {https://doi.org/10.1002/(SICI)1099-1476(19980710)21:10<907::AID-MMA977>3.3.CO;2-N},
}

@article {Danchin-VNS-3D,
    AUTHOR = {Danchin, Rapha\"el},
     TITLE = {Fujita-{K}ato solutions and optimal time decay for the
              {V}lasov-{N}avier--{S}tokes system in the whole space},
   JOURNAL = {Arch. Ration. Mech. Anal.},
  FJOURNAL = {Archive for Rational Mechanics and Analysis},
    VOLUME = {250},
      YEAR = {2026},
    NUMBER = {2},
     PAGES = {Paper No. 13},
      ISSN = {0003-9527,1432-0673},
   MRCLASS = {35Q30 (35Q83 76D03 76D05)},
  MRNUMBER = {5041103},
       DOI = {10.1007/s00205-026-02171-x},
       URL = {https://doi.org/10.1007/s00205-026-02171-x},
}

@book {Lions-Magenes,
    AUTHOR = {Lions, J.-L. and Magenes, E.},
     TITLE = {Probl\`emes aux limites non homog\`enes et applications.
              {V}ol. 1},
    SERIES = {Travaux et Recherches Math\'{e}matiques, No. 17},
 PUBLISHER = {Dunod, Paris},
      YEAR = {1968},
     PAGES = {xx+372},
   MRCLASS = {35.00 (46.00)},
  MRNUMBER = {247243},
MRREVIEWER = {R.\ S.\ Freeman},
}

@article {Chae-Kang,
    AUTHOR = {Chae, Myeongju and Kang, Kyungkeun and Lee, Jihoon},
     TITLE = {Global existence of weak and classical solutions for the
              {N}avier-{S}tokes-{V}lasov-{F}okker-{P}lanck equations},
   JOURNAL = {J. Differential Equations},
  FJOURNAL = {Journal of Differential Equations},
    VOLUME = {251},
      YEAR = {2011},
    NUMBER = {9},
     PAGES = {2431--2465},
      ISSN = {0022-0396,1090-2732},
   MRCLASS = {35Q35 (35A01 35A09 35D30 76B03 76D03)},
  MRNUMBER = {2825335},
       DOI = {10.1016/j.jde.2011.07.016},
       URL = {https://doi.org/10.1016/j.jde.2011.07.016},
}

@article{choi2026quantitative,
  title={Quantitative light-particle limit for the {V}lasov-{F}okker-{P}lanck-{N}avier-{S}tokes system},
  author={Choi, Young-Pil and Jung, Jinwook},
  journal={arXiv preprint arXiv:2601.19110},
  year={2026}
}

@article{Duan-Shi-Wang-Yu-2026,
  author={Duan, Renjun and Shi, Fengqiang and Wang, Wendong and Yu, Jianbo},
  title={Existence and partial regularity of suitable weak solutions to the
  three-dimensional {N}avier--{S}tokes--{V}lasov--{F}okker--{P}lanck equations},
  journal={arXiv preprint arXiv:2602.03131},
  year={2026}
}

@article{HanKwan-Miot-Moussa-Moyano-2d,
  author={Han-Kwan, Daniel and Miot, {\'E}velyne and Moussa, Ayman and Moyano, Iv{\'a}n},
  title={Uniqueness of the solution to the two-dimensional
  {V}lasov--{N}avier--{S}tokes system},
  journal={Rev. Mat. Iberoam.},
  volume={36},
  number={1},
  pages={37--60},
  year={2020},
  doi={10.4171/RMI/1120},
  url={https://doi.org/10.4171/RMI/1120}
}

@article{HanKwan-Moussa-Moyano-large-time,
  author={Han-Kwan, Daniel and Moussa, Ayman and Moyano, Iv{\'a}n},
  title={Large time behavior of the {V}lasov--{N}avier--{S}tokes system on the torus},
  journal={Arch. Ration. Mech. Anal.},
  volume={236},
  pages={1273--1323},
  year={2020},
  doi={10.1007/s00205-020-01491-w},
  url={https://doi.org/10.1007/s00205-020-01491-w}
}

@article{HanKwan-Miot-Moussa-Moyano-3d,
  author={Han-Kwan, Daniel and Miot, {\'E}velyne and Moussa, Ayman and Moyano, Iv{\'a}n},
  title={On uniqueness for the three-dimensional
  {V}lasov--{N}avier--{S}tokes system},
  journal={arXiv preprint arXiv:2511.10099},
  year={2025}
}

@article{choi2019asymptotic,
  title={Asymptotic analysis for {V}lasov-{F}okker-{P}lanck/compressible {N}avier-{S}tokes equations with a density-dependent viscosity},
  author={Choi, Young-Pil and Jung, Jinwook},
  journal={arXiv preprint arXiv:1901.01221},
  year={2019}
}

@article {Me-Va--GWS,
    AUTHOR = {Mellet, A. and Vasseur, A.},
     TITLE = {Global weak solutions for a
              {V}lasov-{F}okker-{P}lanck/{N}avier-{S}tokes system of
              equations},
   JOURNAL = {Math. Models Methods Appl. Sci.},
  FJOURNAL = {Mathematical Models and Methods in Applied Sciences},
    VOLUME = {17},
      YEAR = {2007},
    NUMBER = {7},
     PAGES = {1039--1063},
      ISSN = {0218-2025,1793-6314},
   MRCLASS = {35Q35 (35D05 76N10 82C22)},
  MRNUMBER = {2337430},
MRREVIEWER = {Beno\^{i}t\ P.\ Desjardins},
       DOI = {10.1142/S0218202507002194},
       URL = {https://doi.org/10.1142/S0218202507002194},
}

@article {Me-Va,
    AUTHOR = {Mellet, A. and Vasseur, A.},
     TITLE = {Asymptotic analysis for a
              {V}lasov-{F}okker-{P}lanck/compressible {N}avier-{S}tokes
              system of equations},
   JOURNAL = {Comm. Math. Phys.},
  FJOURNAL = {Communications in Mathematical Physics},
    VOLUME = {281},
      YEAR = {2008},
    NUMBER = {3},
     PAGES = {573--596},
      ISSN = {0010-3616,1432-0916},
   MRCLASS = {35Q35 (35B40 76N15)},
  MRNUMBER = {2415460},
MRREVIEWER = {Donatella\ Donatelli},
       DOI = {10.1007/s00220-008-0523-4},
       URL = {https://doi.org/10.1007/s00220-008-0523-4},
}

@article{Danchin-VNS-2d,
  title={Large-time asymptotics of periodic two-dimensional Vlasov--Navier--Stokes flows},
  author={Danchin, Rapha{\"e}l and Shou, Ling-Yun},
  journal={Journal of the London Mathematical Society},
  volume={113},
  number={1},
  pages={e70435},
  year={2026},
  publisher={Wiley Online Library}
}

@article {GJV-2d,
    AUTHOR = {Goudon, Thierry and Jabin, Pierre-Emmanuel and Vasseur,
              Alexis},
     TITLE = {Hydrodynamic limit for the {V}lasov-{N}avier-{S}tokes
              equations. {I}. {L}ight particles regime},
   JOURNAL = {Indiana Univ. Math. J.},
  FJOURNAL = {Indiana University Mathematics Journal},
    VOLUME = {53},
      YEAR = {2004},
    NUMBER = {6},
     PAGES = {1495--1515},
      ISSN = {0022-2518},
   MRCLASS = {35Q35 (76D05 76X05 82C40)},
  MRNUMBER = {2106333},
MRREVIEWER = {Luc Paquet},
       DOI = {10.1512/iumj.2004.53.2508},
       URL = {https://doi.org/10.1512/iumj.2004.53.2508},
}

@article {GJV-RN,
    AUTHOR = {Goudon, Thierry and Jabin, Pierre-Emmanuel and Vasseur,
              Alexis},
     TITLE = {Hydrodynamic limit for the {V}lasov-{N}avier-{S}tokes
              equations. {II}. {F}ine particles regime},
   JOURNAL = {Indiana Univ. Math. J.},
  FJOURNAL = {Indiana University Mathematics Journal},
    VOLUME = {53},
      YEAR = {2004},
    NUMBER = {6},
     PAGES = {1517--1536},
      ISSN = {0022-2518},
   MRCLASS = {35Q35 (76D05 76X05 82C40)},
  MRNUMBER = {2106334},
MRREVIEWER = {Luc Paquet},
       DOI = {10.1512/iumj.2004.53.2509},
       URL = {https://doi.org/10.1512/iumj.2004.53.2509},
}

@article {GHMZ,
    AUTHOR = {Goudon, Thierry and He, Lingbing and Moussa, Ayman and Zhang,
              Ping},
     TITLE = {The {N}avier-{S}tokes-{V}lasov-{F}okker-{P}lanck system near
              equilibrium},
   JOURNAL = {SIAM J. Math. Anal.},
  FJOURNAL = {SIAM Journal on Mathematical Analysis},
    VOLUME = {42},
      YEAR = {2010},
    NUMBER = {5},
     PAGES = {2177--2202},
      ISSN = {0036-1410},
   MRCLASS = {35Q35 (35A01 35A09 35B10 35B40 76D05 82C31)},
  MRNUMBER = {2729436},
MRREVIEWER = {Gleb Germanovitch Doronin},
       DOI = {10.1137/090776755},
       URL = {https://doi.org/10.1137/090776755},
}

@article{choi2022temporal,
  title={Temporal decays and asymptotic behaviors for a {V}lasov equation with a flocking term coupled to incompressible fluid flow},
  author={Choi, Young-Pil and Kang, Kyungkeun and Kim, Hwa Kil and Kim, Jae-Myoung},
  journal={Nonlinear Analysis: Real World Applications},
  volume={63},
  pages={103410},
  year={2022},
  publisher={Elsevier}
}

@article{boudin2017global,
  title={Global existence of solutions to the incompressible {N}avier--{S}tokes--{V}lasov equations in a time-dependent domain},
  author={Boudin, Laurent and Grandmont, C{\'e}line and Moussa, Ayman},
  journal={Journal of Differential Equations},
  volume={262},
  number={3},
  pages={1317--1340},
  year={2017},
  publisher={Elsevier}
}

@article{hamdache1998global,
  title={Global existence and large time behaviour of solutions for the {V}lasov-{S}tokes equations},
  author={Hamdache, Kamal},
  journal={Japan journal of industrial and applied mathematics},
  volume={15},
  pages={51--74},
  year={1998},
  publisher={Springer}
}

@article{desvillettes2010some,
  title={Some aspects of the modeling at different scales of multiphase flows},
  author={Desvillettes, Laurent},
  journal={Computer methods in applied mechanics and engineering},
  volume={199},
  number={21-22},
  pages={1265--1267},
  year={2010},
  publisher={Elsevier}
}

@article{choi2015global,
  title={Global well-posedness and large-time behavior for the inhomogeneous {V}lasov--{N}avier--{S}tokes equations},
  author={Choi, Young-Pil and Kwon, Bongsuk},
  journal={Nonlinearity},
  volume={28},
  number={9},
  pages={3309},
  year={2015},
  publisher={IOP Publishing}
}

@book{williams1985combustion,
  author    = {Williams, Forman A.},
  title     = {Combustion Theory: The Fundamental Theory
               of Chemically Reacting Flow Systems},
  edition   = {2},
  publisher = {Benjamin/Cummings Publishing Company},
  address   = {Menlo Park, California},
  year      = {1985},
  isbn      = {0-8053-9801-5}
}

@phdthesis{o1981collective,
  title={Collective drop effects on vaporizing liquid sprays},
  author={O'Rourke, Peter John},
  year={1981},
  school={Princeton University}
}

@article{boudin2015modelling,
  title={Modelling and numerics for respiratory aerosols},
  author={Boudin, Laurent and Grandmont, C{\'e}line and Lorz, Alexander and Moussa, Ayman},
  journal={Communications in Computational Physics},
  volume={18},
  number={3},
  pages={723--756},
  year={2015},
  publisher={Cambridge University Press}
}

@article{Chen-Jungel-Gajewski,
  author={Chen, Xiuqing and J\"ungel, Ansgar},
  title={A note on the uniqueness of weak solutions to a class of cross-diffusion systems},
  journal={Journal of Evolution Equations},
  volume={18},
  pages={805--820},
  year={2018},
  doi={10.1007/s00028-017-0420-4}
}

@article{Albritton-Armstrong-Mourrat-Novack,
  author  = {Albritton, Dallas and Armstrong, Scott and Mourrat, Jean-Christophe and Novack, Matthew},
  title   = {Variational methods for the kinetic {F}okker--{P}lanck equation},
  journal = {Analysis \& PDE},
  volume  = {17},
  number  = {6},
  pages   = {1953--2010},
  year    = {2024},
  doi     = {10.2140/apde.2024.17.1953}
}
 
\end{document}